\documentclass[reqno,12pt,a4paper]{amsart}
\usepackage[T1]{fontenc}
\usepackage[utf8]{inputenc}
\usepackage{lmodern}
\usepackage{a4wide,eucal}
\usepackage{amsmath,amssymb,amsthm,mathrsfs}
\usepackage{xurl}
\usepackage[hidelinks,bookmarksnumbered,bookmarksdepth=3]{hyperref}
\usepackage{bookmark}
\usepackage{tikz}

\numberwithin{equation}{section}
\newtheorem{theorem}{Theorem}[section]
\newtheorem{proposition}[theorem]{Proposition}
\newtheorem{lemma}[theorem]{Lemma}
\newtheorem{corollary}[theorem]{Corollary}
\newtheorem{definition}[theorem]{Definition}
\theoremstyle{remark}
\newtheorem{remark}[theorem]{Remark}
\newcommand{\Aclass}{\mathcal A_{n,C_0}}
\DeclareMathOperator{\osc}{osc}

\title[Classical rigidity and interior regularity for the infinity Laplacian]{Classical rigidity and interior regularity for the infinity Laplacian}
\author{Yi Ru-Ya Zhang}
\date{\today}

\address{State Key Laboratory of Mathematical Sciences, Academy of Mathematics and Systems Science, Chinese Academy of Sciences, Beijing 100190, China}
\address{Institute of mathematics, Academy of Mathematics and Systems Science, the Chinese Academy of Sciences, Beijing 100190, China}
\email{yzhang@amss.ac.cn}
 \thanks{The author is funded by the National Key R\&D Program of China (Grant No. 2025YFA1018400 \&  No. 2021YFA1003100), NSFC Grant No. 12288201 \& No. 12571128, the Chinese Academy of Sciences, and CAS Project for Young Scientists in Basic Research, Grant No. YSBR-031. }
\endgraf
\begin{document}
\raggedbottom

\begin{abstract}
We give a detailed exposition of the proof of interior $C^{1,\alpha}$-regularity for infinity-harmonic functions in higher dimensions, presented in the AI-generated manuscript of OpenAI \cite{openai2026}. The present manuscript deliberately includes sufficient detail for readers with a standard background in elliptic partial differential equations to see how one might arrive at the proof; experts can read Section~\ref{sec:intro-ideas} directly for the main idea of the proof.

We begin with classical solutions, whose speed is constant along each gradient trajectory. This observation also suggests what to look for when only the values of the solution are available. For nonconstant $C^2$-solutions, we adapt an argument of Evans \cite{E1993} to bound $D\log|Du|$ in terms of the distance to the boundary. It follows that every entire $C^2$-solution is affine, without any growth assumption.

For viscosity solutions, the key step in \cite{openai2026} is a Liouville theorem for the equation
$$ D^2v[(D_x v,1),(D_x v,1)]=0,$$
which arose in the earlier work of Evans and Savin \cite{ES2008}. The Liouville theorem states that, every entire viscosity solution of this equation that admits suitable affine approximations at all points and scales, must be affine. Such a solution arises by blowing up the error in an affine approximation. 

The limiting equation is obtained by blowing-up the error in an affine approximation of the original solution. In the proof of the Liouville theorem, we blow up a second time,  at points of contact. The difficulty is to preserve the failure of affinity in the limit. If the class contains a nonaffine solution, Proposition~\ref{prop:extremal-admissible-pair} gives an extremal member $v$ whose barycentric envelope yields a subsolution
$$W(x,t)=\mathcal C_t v(x,t)-\Lambda t, \quad \Lambda>0,$$
touching $v$ from below at $(0,1)$. At every contact, the normalized difference $\frac{\mathcal C_t v-v} t$ equals $\Lambda$. By propagating contact towards $t=0$, Theorem~\ref{thm:coercive-contact-principle} yields a sequence of blow-ups with an affine limit. The normalized difference persists in this limit, whereas it vanishes for every affine function, leading to a contradiction.

Finally, we explain how anisotropic rescaling reduces the interior regularity problem to this Liouville theorem and how to obtain estimates uniform in the regularization parameter as well.

\end{abstract}

\maketitle
\clearpage
\tableofcontents

\section{Introduction}\label{sec:introduction}

Let $\Omega$ be a domain in $\mathbb R^n$, $n\ge2$. We consider the infinity Laplace equation
\begin{equation}\label{eq:intro-infty}
 \Delta_\infty u:=D^2u\,Du\cdot Du=0\qquad\text{in }\Omega.
\end{equation}
The starting point of this exposition is a Liouville question. 
\begin{center}
    \emph{Under what assumptions must an entire solution of \eqref{eq:intro-infty} be affine?}
\end{center} 
We will encounter this question twice, first for classical solutions of \eqref{eq:intro-infty}, and then for viscosity solutions of an equation that arises when we rescale the error in an affine approximation.

For a $C^2$-solution, the equation has a simple geometric interpretation. Along a gradient trajectory $X'=Du(X)$ we have
$$
 \frac{d}{ds}\frac{|Du(X(s))|^2}{2}=\Delta_\infty u(X(s))=0.
$$
Thus the speed is constant along each trajectory. When $Du\ne0$, the curvature vector of the trajectory is $D\log|Du|$. Following Evans \cite{E1993}, we estimate this quantity on a ball in terms of its radius alone. This gives a Liouville theorem for entire $C^2$-solutions, without any growth assumption.

For a continuous viscosity solution of \eqref{eq:intro-infty}, which we call an infinity-harmonic function, the chain rule used above is no longer available. There is a more fundamental difficulty. Aronsson's example \cite{A1984,A1986}
$$
 u(x)=|x_1|^{\frac43}-|x_2|^{\frac43}
$$
is infinity-harmonic in $\mathbb R^n$ and is neither affine nor $C^2$; see also \cite[Example~4.12 and p.~476]{ACJ2004}. Thus, the Liouville theorem for classical solutions fails for general viscosity solutions.

To study interior regularity, we follow the idea of Evans--Smart \cite{ESAdjoint2011,ES2011}, and consider smooth solutions of the regularized equation
\begin{equation}\label{eq:intro-eta}
 \Delta_\infty u+\eta\Delta u=0,\qquad \eta>0.
\end{equation}
Along a gradient trajectory, the derivative of $\frac 1 2|Du|^2$ now equals $-\eta\Delta u$. The smallness of $\eta$ alone gives no control of the second derivatives transverse to $Du$ that enter $\Delta u$. Thus, even for the smooth approximations, we have lost the conservation law on which the curvature estimate rests.

The proof of OpenAI \cite{openai2026} suggests a different use of a Liouville theorem. If the desired rate of affine approximation fails, one magnifies the error to obtain an entire nonaffine solution of a limiting equation. The very choice of the scales at which to magnify the error imposes an additional restriction on this solution. It is under this restriction that one can prove affinity. The argument is explained in Section~\ref{sec:intro-ideas}.

Before giving a specific explanation, let us first recall some literature on infinity harmonic functions. 

\medskip
\noindent{\bf Absolute minimizers and comparison.}
We start with how the question of affine approximation arises in the regularity theory.
The equation arose in Aronsson's study of absolute minimizers \cite{A1965,A1966,A1967,A1968}. A function $u\in W^{1,\infty}_{\rm loc}(\Omega)$, taken with its continuous representative, is an absolute minimizer of the Lipschitz functional if
$$
 \|Du\|_{L^\infty(V)}\le\|Dw\|_{L^\infty(V)}
$$
for every open set $V\subset\subset\Omega$ and every $w\in W^{1,\infty}(V)\cap C(\overline V)$ with $w=u$ on $\partial V$. The comparison is required on every such $V$. Aronsson \cite[Theorems~8 and~10]{A1967} identified the equation in the $C^2$-case and established the existence of absolutely minimizing extensions.

Jensen \cite{J1993} proved the equivalence with viscosity solutions and the uniqueness of the solution of the Dirichlet problem on bounded domains. We use the convention that a $C^2$-function $\phi$ touching $u$ from above satisfies $\Delta_\infty\phi\ge0$ at the contact point, with the reverse inequality at a contact from below; see \cite{CIL1992} and also Section~\ref{sec:fitted-liouville} below. An equivalent characterization due to Crandall, Evans and Gariepy \cite{CEG2001} is comparison from above and below with cones $a+b|x-x_0|$ on open sets $V\subset\subset\Omega$ with $x_0\notin V$. In particular, the values on spheres about a point control the slopes of $u$ at that point.

For other approaches to comparison and uniqueness, see \cite{BB2001,CGW2007,PSSW2009,AS2010,AS2012}, and for accounts of the theory, see \cite{ACJ2004,C2008}. We refer to \cite{LM1995,B2001} for the Harnack inequality, to \cite{LW2008} for the normalized equation and to \cite{JS2007,ACJS2011,PWZ2021,PMZ2021} for comparison and regularity results for more general Hamiltonians. The comparison of the maximum and the minimum on small balls also enters the difference scheme of Oberman \cite{O2005}, the tug-of-war interpretation of Peres, Schramm, Sheffield and Wilson \cite{PSSW2009} and the asymptotic mean value characterization in the viscosity sense of Manfredi, Parviainen and Rossi \cite{MPR2010}. For applications to image and shape interpolation, see \cite{CMS1998,CEPB2004} as well as the discussion in \cite[Section~1.3]{PZZ2025}.

\medskip
\noindent{\bf Differentiability and continuity of the gradient.}
Fix $x\in\Omega$ and consider
$$
 u_r(y)=\frac{u(x+ry)-u(x)}{r}.
$$
By local Lipschitz continuity, any sequence $r_j\to0^+$ has a subsequence along which $u_{r_j}$ converges locally uniformly in $\mathbb R^n$. Crandall and Evans \cite{CE2001} proved that every such limit is linear and that the length of its gradient is independent of the subsequence. The direction could a priori depend on the subsequence. In arbitrary dimension, Evans and Smart \cite{ESAdjoint2011,ES2011} proved differentiability at every point. 

To deduce continuity of $Du$, one still has to compare the approximating planes as the center varies. In the plane, Savin \cite{S2005} had earlier proved that $u$ is $C^1_{\rm loc}$, and later Evans and Savin \cite{ES2008} obtained an interior $C^{1,\alpha}$-estimate for some $\alpha>0$. In dimensions $n\ge3$, the recent AI-generated manuscript of OpenAI \cite[Theorem~1.1]{openai2026} gives a uniform interior $C^{1,\alpha}$-estimate with $\alpha=\alpha(n)>0$.

In the plane, the speed $|Du|$ also has Sobolev regularity. Koch, Zhang and Zhou \cite{KZZ2019} proved that, for every $\alpha>0$,
$$
 |Du|^\alpha\in W^{1,2}_{\rm loc}(\Omega),\qquad
 D(|Du|^\alpha)\cdot Du=0\quad\text{a.e. in }\Omega,
$$
where the second identity is an almost everywhere counterpart of the conservation law along smooth gradient trajectories. The Sobolev estimate for $\alpha=1$ is used in   an alternative  proof of Savin's theorem via conformal capacity by Zhang and Zhou \cite{ZZ2020}. Koch, Zhang and Zhou also proved that $-\det D^2u$ is a nonnegative Radon measure in the distributional sense. Later, Dong, Peng, Zhang and Zhou \cite{DPZZ2024} extended this result to the distributional Jacobians $-\det D(|Du|^bDu)$, $b>-1$, where the vector field is extended by zero at critical points.

In the plane, the geometry of the streamlines provides another approach to regularity. For solutions with nonvanishing gradient and an orientation in the sense of Moser \cite[Definition~2 and Theorem~3]{Moser2022}, $-\log|Du|$ is a weak solution of the level set equation for inverse mean curvature flow. For planar solutions, under the assumptions that $Du$ is nowhere zero and that
$$|Du(x)-Du(y)|\ge c|x-y| \qquad \text{for some} \ c>0,$$ Brustad \cite{Brustad2026} used the heat equation to prove local $C^{1,\frac13}$-regularity. Xu \cite[Theorem~1.1]{Xu2026} proved that every planar infinity-harmonic function belongs to $C^{1,\frac13}_{\rm loc}$.  A bound for the endpoint seminorm in terms of the oscillation alone is a separate question, as pointed out in \cite[Remark~1.5(i)]{Xu2026}. 

\medskip
\noindent{\bf Approximation and infinity-harmonic potentials.}
Another natural way to study \eqref{eq:intro-infty} is to prescribe the same boundary values for the $p$-harmonic functions $u_p$,
$$
 \operatorname{div}(|Du_p|^{p-2}Du_p)=0,
$$
and let $p\to\infty$. For instance, on a smooth bounded domain with Lipschitz boundary data, one obtains convergence to the infinity-harmonic extension in $C^{0,\beta}$ for $0<\beta<1$ and weakly in $W^{1,q}$ for $1<q<\infty$. See Bhattacharya, DiBenedetto and Manfredi \cite{BDM1989}, Jensen \cite{J1993}, Lindqvist and Manfredi \cite{LM1995} and also \cite{Janfalk1996}. For rates of uniform convergence, see Bungert \cite{Bungert2023}. The classical interior $C^{1,\alpha}$-estimates for fixed $p$ have constants depending on $p$ (see, for example, \cite{U1977,E1982,IM1989}). Therefore, these estimates alone do not give local uniform convergence of $Du_p$.

Consider, in particular, the ring $\Omega_0\setminus K$, where $\Omega_0$ is a bounded convex domain and $K\subset\subset\Omega_0$ is a nonempty compact convex set. The infinity-harmonic potential $u$ and the $p$-harmonic potential $u_p$ both take the value $0$ on $\partial\Omega_0$ and $1$ on $\partial K$. In the approximation, we take $p>n$, so that even when $K$ is a single point we can prescribe the value there. For early results on the level sets and lower bounds for the gradient, see \cite{Lewis1977,Rosset1996,BRings2002}. In the plane, Lindgren and Lindqvist \cite{LL2019,LL2021} proved uniqueness of the ascending streamline from each interior point. Different streamlines can merge, and the speed is nondecreasing along them. They also proved that $|Du_p|\to|Du|$ locally uniformly. In every dimension $n\ge2$, Peng, Zhang and Zhou \cite[Theorem~1.1]{PZZ2025} proved that $Du$ is continuous and nowhere zero and that $Du_p\to Du$ locally uniformly. They further obtained Sobolev estimates for powers of the speed, $Du\in BV_{\rm loc}$ and, in the plane, twice differentiability almost everywhere \cite[Theorems~1.3, 1.5 and~1.6]{PZZ2025}.

Even for $K=\{x_0\}$, the potential can be $C^2$ throughout the ring only if $\Omega_0$ is a ball centered at $x_0$. See Savin, Wang and Yu \cite[Corollary~1.2]{SWY2008} in the plane and \cite[Theorem~1.4]{PZZ2025} in arbitrary dimension. For the square with its center removed, Brustad \cite[Proposition~2.7]{BSquare2026} described the failure of twice differentiability on the diagonals.

On smooth bounded planar domains with fixed Lipschitz boundary data, Dong, Peng, Zhang and Zhou \cite[Theorem~1.5]{DPZZ2024} proved that the Jacobians $-\det D(|Du_p|^bDu_p)$ converge as measures to $-\det D(|Du|^bDu)$ when tested against functions in $C_c(\Omega)$. More recently, Xu \cite[Theorem~5.2]{Xu2026} proved that if $p_j\to\infty$ and planar $p_j$-harmonic functions converge locally uniformly to an infinity-harmonic function, then the convergence is in $C^1_{\rm loc}$.

To compare this approximation with \eqref{eq:intro-eta}, observe that for $p>2$, the $p$-Laplace equation can be written, wherever $Du_p\ne0$, as
$$
 \Delta_\infty u_p+\frac{|Du_p|^2}{p-2}\Delta u_p=0.
$$
In \eqref{eq:intro-eta}, the coefficient of the Laplacian is constant, which allows us to track its size as we change scale in Sections~\ref{sec:selected-scale} and~\ref{sec:budgeted-power}.

\subsection{Main results}\label{sec:intro-results}

The two results below concern the original equation. The proof of the second one rests on a Liouville theorem for a different equation (see Theorem~\ref{thm:fitted-liouville}). We explain how this equation and the assumptions of the theorem arise in Section~\ref{sec:intro-ideas}.

\medskip
\noindent{\bf Classical solutions.}
In the plane, Aronsson \cite[Theorem~9]{A1968} proved that every entire $C^2$ infinity-harmonic function is affine. In arbitrary dimension, the same conclusion for $C^4$ solutions follows from the estimates of Evans \cite[Theorem~3.1]{E1993}. Yu \cite[Theorem~1.1]{Y2006} proved that a nonconstant $C^2$-solution has no critical point and discussed the Liouville question under this regularity assumption in \cite[Remark~2.3]{Y2006}.

Let $u$ be such a nonconstant $C^2$-solution. Write $\nu=|Du|^{-1}Du$ for the unit tangent to its gradient trajectories. Differentiating $\nu$ with respect to arclength yields the curvature vector
$$
 \xi=D\nu\,\nu=D\log|Du|,\qquad \kappa=|\xi|.
$$
Indeed, $\xi=|Du|^{-2}D^2u\,Du$ since $|Du|$ is constant along each trajectory. Theorem~\ref{thm:classical-deficit} below tells, for every ball $B_R(x_0)\subset\subset\Omega$ on which $|Du|\le S$,
\begin{equation}\label{eq:intro-curvature}
 R\kappa(x_0)\le4\sqrt{1-\frac{|Du(x_0)|^2}{S^2}}.
\end{equation}
If $\Omega=\mathbb R^n$, we may take $S=\max_{\overline B_R(x_0)}|Du|$ separately for each $R$. The right-hand side of \eqref{eq:intro-curvature} is at most $4$, independently of how fast $S$ grows. Letting $R\to\infty$ gives $\kappa=0$ at every point. Hence $|Du|$ is constant, and the trajectories are straight lines. On each such line, $u$ attains its Lipschitz bound. Comparing $u$ at a fixed point with its values far out on the two ends of one line leads to the same affine upper and lower bounds in the limit.

\begin{theorem}\label{thm:intro-classical}
Let $n\ge2$. Every $C^2$ solution of $\Delta_\infty u=0$ in $\mathbb R^n$ is affine.
\end{theorem}

See Corollary~\ref{cor:c2-cone-liouville} for the proof. For viscosity solutions, Aronsson's example shows the need for an additional assumption. In the plane, Savin \cite[Theorem~4]{S2005} proved affinity under at most linear growth. For a version with an averaged growth condition, see also \cite[Theorem~1.1(ii)]{DPZZ2024}. For earlier results on the behavior at infinity in higher dimensions, see \cite{HZ2020,HZ2021}. We return to globally Lipschitz entire solutions in Remark~\ref{rem:lift-liouville}.

\medskip
\noindent{\bf Interior estimates for viscosity solutions and their regularizations.}
We state Theorem~\ref{thm:interior-uniform} on a ball of radius $R$. The gradient estimate in the viscosity case is due to OpenAI \cite[Theorem~1.1]{openai2026}. We give the argument in a form that also applies to the whole regularized family \eqref{eq:intro-eta}.

\begin{theorem}\label{thm:intro-interior}
Let $n\ge3$. There exist $\alpha=\alpha(n)\in(0,\frac13]$ and $C=C(n)$ with the following property. Let $\eta\ge0$ be constant and let $u\in C(B_R)$ be a bounded solution of
$$
 \Delta_\infty u+\eta\Delta u=0 \qquad\text{in } B_R\subset\mathbb R^n.
$$
For $\eta=0$ we understand the equation in the viscosity sense. For $\eta>0$ we assume $u\in C^3(B_R)$.
Then $u\in C^{1,\alpha}_{\rm loc}(B_R)$ and
\begin{equation}\label{eq:intro-interior}
 \begin{aligned}
 R\|Du\|_{L^\infty(B_{R/2})}+R^{1+\alpha}[Du]_{C^{0,\alpha}(B_{R/2})}
     &\le C\osc_{B_R}u,\\
 R^{2+2\alpha}[|Du|^2]_{C^{0,2\alpha}(B_{R/2})}
     &\le C(\osc_{B_R}u)^2.
 \end{aligned}
\end{equation}
\end{theorem}

The constants are independent of $\eta$. For $\eta>0$, the conclusion also holds in dimension two. Both of the claims follow from Theorem~\ref{thm:interior-uniform} by applying it to $x\mapsto u(Rx)$, which solves the equation in $B_1$ with parameter $R^2\eta$. That theorem also tells a pointwise estimate for the error in the first order expansion, while the compactness argument does not give an explicit value of $\alpha$.

\subsection{Ideas of the proofs}\label{sec:intro-ideas}

A comparison along a curve occurs in both Liouville arguments. In the classical case, the curve is a gradient trajectory. For the limiting equation, we have to find a substitute for such a trajectory using only the values of a continuous function.

Section~\ref{sec:classical} can be read independently. On the other hand, to explain the proof of Theorem~\ref{thm:intro-interior}, we start with the local problem in Section~\ref{sec:regularity} and ask what an obstruction to regularity would look like after rescaling. This leads to the entire solution in Theorem~\ref{thm:fitted-liouville}. In the proof of that theorem we rescale a second time, at a sequence of points of contact with a subsolution. We will explain why this second blow-up must be affine and how the contacts can be chosen so that this is impossible.

\subsubsection{Classical solutions and the curvature equation}
To make the curvature vanish after letting the radius of a ball tend to infinity, we seek a bound for the curvature $\kappa=|D\log|Du||$ independent of the size of $u$. One might try to differentiate the equation for $\log|Du|$ in space, as in the proof of Evans \cite{E1993}. For $u\in C^2$, however, $\xi=D\log|Du|$ is only known to be continuous. 

Nevertheless, we do have an identity which we can differentiate once. Let $Y_s(x)$ be the point at signed arclength $s$ on the gradient trajectory starting at $x$, so that $\partial_sY_s=\nu(Y_s)$. Differentiating 
$$\log|Du(Y_s(x))|=\log|Du(x)|$$
once with respect to $x$ gives
$$
 DY_s(x)^{\mathsf T}\xi(Y_s(x))=\xi(x).
$$
Since $DY_s$ is invertible and continuously differentiable in $s$, we may now differentiate $\xi$ along the trajectory. To avoid differentiating $\xi$ a second time, we approximate it by the difference quotient of the unit tangent
$$
 V_h(x)=\frac{\nu(Y_h(x))-\nu(x)}{h}.
$$
Write $f'$ for differentiation along $Y_s$ and set 
$$\mathcal P f=f''+\xi\cdot Df.$$
The point of this choice is that $\nu'=\xi$ and $\mathcal P\nu=-\kappa^2\nu$ by \eqref{eq:Pnu}. In computing $\mathcal P V_h$, we can therefore replace the difference quotient of $\nu''$ together with the drift term by the two first order quotients in \eqref{eq:flow-difference-tangent}. Both have limits by the identity for $DY_s$ above. Applying the product rule to $|V_h|^2$ and passing to the limit yields Theorem~\ref{thm:c2-bernstein},
$$
 \mathcal P(\kappa^2)=6|D\nu\,\xi|^2+2\kappa^4 \qquad \text{ with }\   \mathcal P f=D^2f[\nu,\nu]+2\xi\cdot Df, 
$$
where the first identity holds in the test function sense of Section~\ref{sec:c2-characteristics}, and the second holds for smooth $f$. Indeed, $f''=D^2f[\nu,\nu]+\xi\cdot Df$.

There is a reason to keep the first term on the right-hand side, including its coefficient $6$. When passing to the radius of curvature $\sigma=\kappa^{-1}$ where $\kappa>0$, the chain rule produces a square of an arclength derivative. A part of the first term cancels this square and the remaining part has a favorable sign. See Remark~\ref{rem:Evans-C4} and Proposition~\ref{prop:c2-reciprocal}. 

This leads to $\mathcal P\sigma\le-\sigma^{-1}$. At an interior maximum of the speed, $D\log|Du|=0$. To measure how small the curvature must be when the speed is close to its upper bound $S$, we look for a multiplier $b(|Du|)$ vanishing at $S$ such that $\rho=b(|Du|)\sigma$ satisfies the same differential inequality as $\sigma$. Since the multiplier is constant along each trajectory, only the drift term differentiates it. This leads to
$$
 zb'(z)-b(z)=-\frac1{b(z)},\qquad
 b(z)=\sqrt{1-\frac{z^2}{S^2}}\quad \text{ for any } \ 0<z<S.
$$
Where $\kappa>0$ and $|Du|<S$, the resulting inequality is $\mathcal P\rho\le-\rho^{-1}$. Thus, a small radius of curvature yields a large negative term. After rescaling to the unit ball, we compare $\rho$ from below with a multiple of $1-|x|^2$ and obtain \eqref{eq:intro-curvature}. See the proof of Theorem~\ref{thm:classical-deficit} for more details.

The square root in \eqref{eq:intro-curvature} has another use. In Theorem~\ref{thm:classical-flatness}, we assume
$$
 \sup_{B_1}|u(x)-x_n-b|\le\delta,\qquad\text{with } \ 0\le\delta\le1 \ \text{ and } \ b\in\mathbb R.
$$
For a nonconstant solution, comparison along short gradient trajectories leads to 
$$|Du|\le1+8\delta \qquad \text{ in } \ B_{\frac78}.$$ Let $S=1+9\delta$. We would like to estimate $S^2-|Du|^2$ and $|Du-e_n|^2$. Their sum has the advantage of being affine in $Du$,
$$
 E:=(S^2-|Du|^2)+|Du-e_n|^2=S^2+1-2\partial_nu.
$$
Flatness bounds the integral of $E$ on a vertical segment by $C\delta$. In order to pass to a pointwise estimate, observe that
$$
 \partial_n(S^2-|Du|^2)=Du\cdot DE=-2D^2u\,Du\cdot(e_n-Du).
$$
By \eqref{eq:intro-curvature}, the absolute value of the last expression is bounded by 
$$C\sqrt{S^2-|Du|^2}\,|e_n-Du|\le CE.$$
Since $0\le S^2-|Du|^2\le E$, the speed deficit is small somewhere on a vertical segment of fixed length. The estimate for its vertical derivative shows that it is small at the initial point as well. We now follow $X'=Du(X)$ from that point. The speed deficit stays constant and
$$
 E(X(s))= S^2+1-2|Du(X(s))|^2+2\frac{d}{ds}\big(u(X(s))-X_n(s)\big).
$$
Thus flatness also bounds the integral of $E$ along a short trajectory by $C\delta$. The estimate for $Du\cdot DE$ then tells $E\le C\delta$ at the initial point. This proves the gradient bound in \eqref{eq:classical-flatness}. Moreover, \eqref{eq:intro-curvature} implies 
$$|D^2u\,Du|\le C\sqrt\delta.$$
This bounds both the acceleration of a gradient trajectory and the gradient of $\frac12|Du|^2$. Comparing two curves with a common endpoint then gives the Taylor remainder estimate \eqref{eq:classical-action}.

In Section~\ref{sec:hodographs}, we revisit curvature and use the planar hodograph to connect it with the heat equation and inverse curvature flow, and Appendix~\ref{app:hodograph} explains which part of the planar argument breaks down in higher dimensions.

\subsubsection{From the local estimate to an entire solution}

For the regularized equation \eqref{eq:intro-eta} we have lost the conservation law along gradient trajectories. Then we try to detect the regularity of $Du$ by comparing values of $u$.

Recall that differentiability at $y$ yields an affine approximation with error $o(r)$ on $B_r(y)$. To estimate the gradient at different points, we would like to have an error bounded by $Cr^{1+\alpha}$, with $C$ and $\alpha>0$ independent of the center on a smaller ball. The reason is elementary. If two planes approximate the same function to accuracy $Cr^{1+\alpha}$ on a common ball of radius comparable to $r$, subtracting their values at the ends of a diameter bounds the difference of their slopes in that direction by $C'r^\alpha$.

There are two difficulties towards this. We first need an approximation at all sufficiently small scales, uniformly in the center and the solution, and  then need a power rate of decay for the error divided by $r$. We follow \cite[Sections~2 and~3]{openai2026}, keeping track of the additional term $\eta\Delta u$.

\medskip
\noindent{\bf From one scale to all smaller scales.}
Suppose $u$ is within $\epsilon$ of a plane on $B_1$. The midpoint difference below vanishes for every affine function. The triangle inequality therefore bounds it by $4\epsilon$, which is of little use if $|x-y|\ll\epsilon$. 

To overcome this issue, for a $C^2$-solution of $\Delta_\infty u+\eta\Delta u=0$ with $0\le\eta\le\bar\eta$, $|Du|\le L$ on $B_1$ and $0<\epsilon\le1$, we prove Theorem~\ref{thm:regularized-three-point}, which implies
$$
 \left|u(x)+u(y)-2u\left(\frac{x+y}2\right)\right|
 \le C(n,L,\bar\eta)\sqrt\epsilon\,|x-y|,
 \qquad x,y\in B_{\frac14}.
$$
The factor $|x-y|$ on the right-hand side allows us to use the same estimate at every smaller scale. The proof follows the idea in \cite[Proposition~2.5]{openai2026}, where we let the middle point move and penalize its distance from the midpoint. We can then move the three points in their respective gradient directions to obtain the infinity Laplacians. Translating all three points together yields the Laplacians with the same coefficients; see Appendix~\ref{app:regularized-three-point} for details.

To see why this is useful, consider a sequence of normalized solutions with $\eta\to0^+$ converging locally uniformly to an infinity-harmonic function. By Crandall and Evans \cite{CE2001}, at a fixed center the limit is as close to a plane as we wish after rescaling a sufficiently small ball. We can transfer this information to the sequence on that \emph{fixed} ball. Uniform convergence alone tells no such information on balls shrinking with the sequence, while the factor $|x-y|$ above fills precisely this gap. Mollifying at any smaller radius $r$, the midpoint bound controls both $u$ minus its mollification and the variation of the tangent plane to the mollification. Thus, Proposition~\ref{prop:uniform-fits-v16}  gives an affine approximation with error at most $\theta r$ for any prescribed $\theta>0$, provided $r$ and $\eta$ are sufficiently small. However, so far we have no power rate.

\medskip
\noindent{\bf The choice of scale.}
Suppose we subtract an approximating plane of slope $p$ at $y$ and divide the error by $\lambda r$. The usual rescaling
$$
 w(x)=\frac{u(y+rx)-u(y)-rp\cdot x}{\lambda r}
$$
tells only 
$$D^2w[p+\lambda Dw,p+\lambda Dw]+\eta\Delta w=0.$$ For fixed $p\ne0$ the formal limiting equation as $\lambda,\eta\to0^+$ is $D^2w[p,p]=0$. Every function of the variables perpendicular to $p$ solves this equation. For $p=0$ this formal passage to the limit, without any further normalization, leads to only $0=0$.

To retain the effect of the change in the gradient, we use the anisotropic rescaling of Evans and Savin \cite{ES2008}. We follow the direction $p$ over a length parameter $r$ and allow an additional displacement of size $\rho$. More precisely, with $x\in\mathbb R^n$ and an auxiliary spatial variable $t\in\mathbb R$, set
$$
 Y=y+rpt+\rho x,\qquad
 v(x,t)=\frac{u(Y)-u(y)-p\cdot(Y-y)-rqt}{\lambda r}.
$$
Since $D_xv=\rho(\lambda r)^{-1}(Du(Y)-p)$, we have
$$
 DY(D_xv,1)=rp+\frac{\rho^2}{\lambda r}(Du(Y)-p).
$$
In order to make this vector equal $rDu(Y)$ for every value of the gradient, we must take $\rho=r\sqrt\lambda$; see Remark~\ref{rem:transverse-scale}. With this choice, the bound $|v|\le1$ for $|x|\le1$ and $|t|\le1$ amounts to the following version of affine approximation:
\begin{equation}\label{eq:intro-fit}
 \begin{gathered}
 |u(y+h)-u(y)-p\cdot h-q\ell|\le\lambda r \qquad
 \text{whenever }\  |\ell|\le r,\ |h-p\ell|\le r\sqrt\lambda.
 \end{gathered}
\end{equation}
We call $(p,q)$ a \emph{fit} at $(y,r)$ with tolerance $\lambda$. When $|Du|\le L_0$, we require $|p|\le L_0+1$ as in \eqref{eq:sheared-fit}. The same $p$ tells the horizontal slope of the plane and the direction in which the centers of the slices move. Although $u$ is independent of the auxiliary variable, we keep the term $q\ell$. Observe that, on the central slice, an error of order $\sqrt\lambda$ in $p$ is allowed, while along $h=p\ell$, this error can contribute a term of order $r\sqrt\lambda$, which $q\ell$ can cancel. For further details, we refer to the affine example after \eqref{eq:sheared-bounds}.

This choice of $\rho$ also explains the equation for $v$. The second derivative in the direction $(D_xv,1)$ is $r\lambda^{-1}\Delta_\infty u(Y)$, and $\Delta_x v=r\Delta u(Y)$. Hence
\begin{equation}\label{eq:intro-stretched}
 \mathscr F[v]+\frac{\eta}{\lambda}\Delta_xv=0,\qquad
 \mathscr F[v]=D^2v[(D_xv,1),(D_xv,1)].
\end{equation}
Thus when $\frac{\eta}\lambda\to0$, the direction of differentiation in the limiting equation still depends on the unknown gradient.

\medskip
\noindent{\bf The first blow-up.}
Consider the family \eqref{eq:regularized-class} of $C^3$-solutions in $B_4$ with $u(0)=0$, $|Du|\le L_0$ and $0<\eta\le1$. We seek fits with $\lambda=A_0r^\gamma$ on a fixed interior ball for all sufficiently small $r$. In view of \eqref{eq:intro-stretched}, we first impose $\eta\le\delta\lambda$ for a small constant $\delta>0$. This is the estimate we need from Theorem~\ref{thm:budgeted-power}.

Suppose the estimate fails for every choice of the constants. We need a scale where the error is large enough to survive rescaling, but where we also have upper bounds nearby to obtain compactness. Simply choosing the smallest admissible $\lambda$ would be problematic, since increasing $\lambda$ enlarges the cylinder as well as the allowed error. Therefore, we consider all tolerances at which the fit fails. 

For each $s$, we take their supremum over the family, all centers $y\in B_{\frac34}$ and all radii $r$ with $r\le s\,\operatorname{dist}(y,\partial B_{\frac34})$, keeping the restriction $\eta\le\delta\lambda$. If this supremum decreased by a fixed factor whenever $s$ was divided by some fixed factor $M>1$, iteration would give a power bound. We can therefore find scales on which it changes very little even over a large range of radii. See Steps~1 and~2 of the proof of Theorem~\ref{thm:budgeted-power}.

Letting $\delta\to0^+$ in this selection, we obtain tolerances $\lambda_i$ for which the fit fails, and slightly larger tolerances $\mu_i$ for which it holds at all nearby centers over a growing range of rescaled radii. Here $\lambda_i/\mu_i\to1$ while $\eta_i/\mu_i\to0$. Also $\lambda_i\to0$, since a tolerance bounded away from zero would be met by the approximation on a ball containing the entire cylinder, by Proposition~\ref{prop:uniform-fits-v16}. Thus $\mu_i\to0$. 
After normalization with $\mu_i$, the neighboring fits give local boundedness and equicontinuity. By \eqref{eq:intro-stretched} and viscosity stability, a subsequence converges locally uniformly to an entire solution $v$ of 
$$\mathscr F[v]=0\qquad  \text{ in }\ \mathbb R^{n+1}.$$ Passing the fits to the limit provides the following condition of Definition~\ref{def:fitted-class}: At every $(x,t)$ and every $R>0$ there are $p\in\mathbb R^n$ and $q\in\mathbb R$ such that
$$
 |v(x+h,t+\ell)-v(x,t)-p\cdot h-q\ell|\le C_0R
 \qquad\text{if }|\ell|\le R,\quad |h-p\ell|\le R.
$$
The constant $C_0$ is independent of the center and the radius. In fact, here we can take $C_0=1$.

On the other hand, $v(0,0)=0$, and for \emph{every} pair of slopes $(P,Q)$ we have
$$
 \sup_{\substack{|\ell|\le1\\ |h-P\ell|\le1}}
 |v(h,\ell)-P\cdot h-Q\ell|\ge1.
$$
Indeed, undoing the change of variables for this particular plane yields a candidate for the failed fit at tolerance $\lambda_i$. For fixed $P$, the change in horizontal slope is $\sqrt{\mu_i}P$, and then the candidate is admissible for large $i$ by \eqref{eq:sheared-bounds}. Its normalized error must exceed $\lambda_i/\mu_i$ somewhere in the displayed cylinder. We may pass to the limit since this cylinder is fixed and compact. See Step~7 of the proof of Theorem~\ref{thm:budgeted-power}. Testing every plane is essential here, since a nonzero linear function also vanishes at the origin.

We have thus obtained an entire nonaffine solution in the fitted class $\Aclass$. Theorem~\ref{thm:fitted-liouville}, due to OpenAI \cite[Theorem~3.1]{openai2026}, states that every member of this class is affine. This is exactly the Liouville theorem needed to finish the argument.

We note that the equation $\mathscr F[v]=0$ alone would not suffice. For example, $v(x,t)=x_1t-\frac13t^3$ solves the equation and is affine on every horizontal slice, but violates the fit condition (see Remark~\ref{rem:two-conditions}).

\subsubsection{The Liouville theorem for the limiting equation}
We now turn to the proof of Theorem~\ref{thm:fitted-liouville}. We follow \cite[Sections~4--8]{openai2026}. In the classical proof, it sufficed to find a complete line on which the Lipschitz bound was attained. Here we first have to decide which inequality should become an equality on a line.

For a smooth solution, $\mathscr F[v]=0$ can be written as
$$
 (\partial_t+D_xv\cdot D_x)\left(v_t+\frac12|D_xv|^2\right)=0.
$$
Thus $v_t+\frac12|D_xv|^2$ plays the role of the conserved quantity along $x'(t)=D_xv(x(t),t)$. To recover it from values of $v$, consider a segment with velocity $Q$. Completing the square provides
$$
 v_t+D_xv\cdot Q-\frac12|Q|^2
 =v_t+\frac12|D_xv|^2-\frac12|Q-D_xv|^2.
$$
The maximizing velocity is precisely the one we would like to follow. We can carry out this maximization over finite segments even when we cannot differentiate $v$.

For $\ell>0$ we thus consider the forward and backward slopes
$$
 \begin{aligned}
 S_\ell^+v(x,t)&=\sup_Q\left\{\frac{v(x+\ell Q,t+\ell)-v(x,t)}{\ell}-\frac{|Q|^2}{2}\right\},\\
 S_\ell^-v(x,t)&=\sup_Q\left\{\frac{v(x,t)-v(x-\ell Q,t-\ell)}{\ell}-\frac{|Q|^2}{2}\right\}.
 \end{aligned}
$$
In the notation of \eqref{eq:quadratic-envelopes}, $P_\ell v=v+\ell S_\ell^+v$ and $M_\ell v=v-\ell S_\ell^-v$. Remark~\ref{rem:envelope-expansion} gives the expansions in the smooth case. The fits imply subquadratic growth in the horizontal variables, so the extrema are attained.

Here is how the equation enters the comparison. Suppose a smooth function $\psi$ touches $s\mapsto P_s v(x,t)$ from above at $s=\ell>0$. Then
$$
 (y,t+s)\longmapsto\psi(s)+\frac{|y-x|^2}{2s}
$$
touches $v$ from above at an optimizing endpoint $(y_*,t+\ell)$. The horizontal gradient of this test function there is $Q=\ell^{-1}(y_*-x) $. Along $y=x+sQ$, the cost is linear in $s$. Hence, the viscosity inequality in the direction $(Q,1)$ implies exactly $\psi''(\ell)\ge0$. Thus, $P_\ell v$ is convex in $\ell$, and similarly $M_\ell v$ is concave; see Lemma~\ref{lem:quadratic-envelopes}.

It follows that both slopes are nondecreasing in $\ell$. To compare them, use an optimal backward segment as a competitor going forward from its other endpoint. The two costs agree. First increasing the forward length to a fixed $h>\ell$, then letting $\ell\to0^+$ and finally $h\to0^+$ yields one inequality between the limiting slopes. Reversing the roles gives the other. We denote their common limit by $H_v(x,t)$, allowing the value $-\infty$ (see Lemma~\ref{lem:envelope-slopes}).

Suppose for a moment that, at a single point, both slopes equal the same finite number $a$ for \emph{every} length. By comparison with distant slices, Lemma~\ref{lem:all-length-rigidity} first indicates
$$
 v(y,t+\ell)-v(x,t)\le a\ell+\frac{|y-x|^2}{2\ell}
 \qquad\text{for all }x,y,t\text{ and }\ell>0.
$$
Join a backward and a forward optimizing segment through that point. Equality holds on both segments. If their velocities differed, the straight segment joining their endpoints would have strictly smaller quadratic cost, contradicting the inequality. Varying both lengths yields a complete line of equality. Comparison with its two ends now gives affinity, just as in Corollary~\ref{cor:c2-cone-liouville}.

\medskip
\noindent{\bf A quantity to preserve in the second blow-up.}
At a fixed point with finite limiting slope, the two slopes agree in the limit as the length tends to zero. A blow-up turns small lengths into fixed lengths. We can therefore hope to obtain equality at every length for a blow-up limit. However, even a nonaffine function can have an affine tangent plane at every point. We need some evidence of nonaffinity which persists at the scales at which we blow up.

The value of an affine function at a barycenter is the corresponding weighted average of its values. Subtracting an affine function does not change the difference between such an average and the value at the barycenter. This is useful since each rescaling involves subtracting a different plane. To keep distant points from dominating the average, we subtract a quadratic cost, as in the definition of the slopes. At height $t>0$, we take the supremum over finite configurations on that slice,
$$
 \mathcal C_t v(x,t)=\sup\sum_i\theta_i
 \left(v(y_i,t)-\frac{|y_i-x|^2}{2t}\right),
 \qquad \theta_i>0,\quad \sum_i\theta_i=1,\quad \sum_i\theta_i y_i=x.
$$

The one-point choice $y_1=x$ tells $\mathcal C_t v\ge v$. For an affine function, equality holds. The particular normalization we need is
$$
 \frac{\mathcal C_t v(x,t)-v(x,t)}{t}.
$$
Indeed, straighten the fitted axis at $(x,t)$, subtract the fitted plane and rescale by $t$, taking $(x,t)$ to $(0,1)$. The displayed quantity is then exactly the excess $\mathcal C_1\bar v(0,1)-\bar v(0,1)$ for the rescaled function, by \eqref{eq:frame-barycentric}.

This suggests maximizing the excess at $(0,1)$ over the entire centered class. Centering means that the function vanishes there and admits the zero fit of radius one. Lemma~\ref{lem:fitted-compactness} implies compactness and a common subquadratic growth bound. The quadratic penalty then confines the optimizing configurations to a fixed compact set by Lemma~\ref{lem:barycentric-attainment}. Hence, the maximum $\Lambda$ is attained.

Let us explain why $\Lambda$  must be positive if the class contains a nonaffine function. If $\Lambda=0$, the same change of coordinates gives $\mathcal C_s v(x,t)=v(x,t)$ for every penalty parameter $s>0$ on each fixed slice, by \eqref{eq:Cff-upper-bound}. Letting $s\to\infty$ with the points and weights fixed implies concavity in $x$. Applying the argument to $-v(x,-t)$ gives convexity. Thus, the slices are  affine. As the example in Remark~\ref{rem:two-conditions} warns us, their slopes may still depend on $t$. By \eqref{eq:P-ell}, the forward envelopes are also affine in $x$. Their convexity in the length forces the horizontal slope to depend affinely on $t$, since two affine functions ordered on all of $\mathbb R^n$ have the same slope. The fits bound the variation of the slope from $-R$ to $R$ by $2C_0$ for every $R$. Hence, the slope is constant and the equation yields affinity in $t$ as well; see Proposition~\ref{prop:extremal-admissible-pair}.

Suppose then that $\Lambda>0$, and now denote by $v$ a maximizer. For $t>0$, set
$$
 W(x,t)=\mathcal C_t v(x,t)-\Lambda t.
$$
The definition of $\Lambda$ and the change of scale give $W\le v$ with equality at $(0,1)$. Thus, finding a point at which the normalized excess is still $\Lambda$ amounts to finding another contact between $W$ and $v$. See also Remark~\ref{rem:barycentric-variance}.

For comparison to be useful we need $W$ to be a subsolution. This explains a second advantage of taking the penalty parameter equal to the height. The quadratic costs of successive displacements over lengths $t$ and $h$ combine, after minimization over the intermediate displacement, into the cost for length $t+h$. Applying this calculation to the displacements from the barycenter indicates, by \eqref{eq:barycentric-interchange},
$$
 P_h W(x,t)=\mathcal C_t(P_h v)(x,t)-\Lambda(t+h).
$$
On the right the configurations in the supremum are independent of $h$. Since 
$$h\mapsto P_hv(y,t)$$
is convex for each $y$, the right-hand side is convex in $h$. This gives the subsolution property by Lemma~\ref{lem:forward-criterion} and Corollary~\ref{cor:barycentric-subsolution}.

\medskip
\noindent{\bf The contact point and the fixed endpoint.}
The two requirements for our blow-up concern different points. To retain the positive excess, we need contacts $(x_j,r_j)$ with $r_j\to0^+$. To obtain equality of the slopes at all lengths, we further need a \emph{fixed} point $(x_{\rm end},0)$ with finite limiting slope. Note that, the convergence of the slopes is only pointwise. Even if $x_j\to x_{\rm end}$, we cannot apply this convergence at the moving points $(x_j,r_j)$.

For a fit $(p_j,q_j)$ of radius $r_j$ at a contact, the axis meets $t=0$ at $x_j-r_jp_j$. Thus, we want
$$
 |x_{\rm end}-(x_j-r_jp_j)|\le Kr_j.
$$
This is precisely what keeps the fixed point within bounded distance of the contact in the rescaled coordinates. Proposition~\ref{prop:common-terminal} yields such a point for infinitely many dyadic heights. This is the main step in the proof of Theorem~\ref{thm:coercive-contact-principle}.

To see how one might propagate contact, compare the forward envelope of the lower function with the backward envelope of the upper one. By \eqref{eq:contact-gap-expansion},
$$
 J_\epsilon=\frac{P_\epsilon W-M_\epsilon v}{2\epsilon}
 =\frac{S_\epsilon^+W+S_\epsilon^-v}{2}-\frac{v-W}{2\epsilon}.
$$
At $(0,1)$, the gap vanishes and $J_\epsilon$ tends to $H_v(0,1)$ by \eqref{eq:J-upper-initial}. Proposition~\ref{prop:extremal-admissible-pair} gives the finiteness of this initial slope in \eqref{eq:contact-persistent-defect}. Conversely, if $z_\epsilon\to z$ at positive height and $J_\epsilon(z_\epsilon)$ stays bounded below, then \eqref{eq:J-contact-limit} tells
$$
 0\le\lim_{\epsilon\to0^+}2\epsilon J_\epsilon(z_\epsilon)=W(z)-v(z)\le0.
$$
Therefore, it  suffices to propagate a lower bound for $J_\epsilon$.

For $z=(x,t)$ with $t>\epsilon$, take the midpoints $z^\pm=(x\pm\epsilon Q_\pm,t\pm\epsilon)$ of optimizing segments for $P_{2\epsilon}W$ and $M_{2\epsilon}v$, respectively. We optimize at twice the step size so that the remaining half of each segment still realizes an envelope of length $\epsilon$ at the new point, as in \eqref{eq:halfway-identities}. Fix these choices and write $\mathcal T_\epsilon F(z)$ for the average of $F$ at $z^+$ and $z^-$. Lemma~\ref{lem:coercive-drift} indicates
$$
 (\mathcal T_\epsilon-I)J_\epsilon\ge c|Q_+-Q_-|^2.
$$
The square comes from allowing opposite horizontal displacements in the comparison. Here, we use another property of the barycentric envelope. The function $$W(x,t)-\frac{|x|^2}{2t}$$
is concave in $x$, which gives an upper quadratic support for $P_\ell W$ with opening independent of $\ell$ (see Lemma~\ref{lem:forward-supports}). The gain is linear in the displacement, with coefficient $Q_--Q_+$, and the cost is quadratic. Optimizing yields the square. Its role is geometric. The midpoint of $z^+$ and $z^-$ differs from $z$ by $\frac12\epsilon(Q_+-Q_-,0)$. The square absorbs the first order error due to this displacement when we use a spatial barrier. See Remark~\ref{rem:half-characteristics} and \eqref{eq:contact-spatial-barrier}.

\medskip
\noindent{\bf One endpoint for infinitely many heights.}
Fix a large $R$ and take $K=R+1$. For $r_j=2^{-j}$, let $F_j$ be the set of bottom points in $\overline B_{R+1}$ within distance $Kr_j$ of the foot of a fitted axis at a contact $(x_j,r_j)$ with $|x_j|\le R$, as in \eqref{eq:contact-window}. Showing that each $F_j$ is nonempty would not suffice as the sets might be disjoint. It is enough, however, to find one finite measure $\mu$ giving each $F_j$ mass at least $\frac12$.

Once the successors are fixed, $\mathcal T_\epsilon$ is linear; this is the key to the discrete Dirichlet problem. In a bounded cylinder, we keep the mesh points at which $J_\epsilon$ exceeds a fixed lower bound. A successor leaving this set is an exit. Retain the bottom exits at height $4\epsilon$ for which $J_\epsilon$ exceeds the threshold and the spatial cutoff holds. Prescribe $f(x)$ there and zero at all other exits, with $f$ continuous on $\overline B_{R+1}$. Evaluating the harmonic extension at $(0,1)$ yields a positive linear functional of the bottom data, represented by a measure $\mu_\epsilon$. Here the harmonicity is defined before Lemma~\ref{lem:det-green}, and see also Lemma~\ref{lem:det-green} together with the comparison with Green's formula in Remark~\ref{rem:discrete-green}. For related uses of averaging and finite differences see \cite{PSSW2009,AS2010,AS2012}.

We use the barrier \eqref{eq:contact-barrier} twice in the proof. First prescribe the value one on the retained bottom exits. The value of the extension at $(0,1)$ is the total mass of $\mu_\epsilon$. To bound its loss through the sides and the top, we compare one minus the extension with the barrier in the original coordinates. A multiple of the superharmonic function $C_R-J_\epsilon$, where $C_R$ bounds $J_\epsilon$ from above, accounts for exits where $J_\epsilon$ is too small; here the superharmonicity is defined before Lemma~\ref{lem:det-green}. By \eqref{eq:contact-mass} we obtain a weak limit $\mu$ of mass at least $\frac{11}{16}$. On its support, the limiting slope is finite. Indeed, the lower bound for $J_\epsilon$ on the retained exits passes first to the slopes of $v$ at each fixed length by \eqref{eq:J-upper-initial} and monotonicity, and only then do we let the length tend to zero.

Now fix $j$ and prescribe bottom data $0\le f\le1$ vanishing on $F_j$. At each retained point of height $r_j$, we straighten the fitted axis and use the barrier again. For a sufficiently fine mesh, all retained bottom exits inside this smaller cylinder project into $F_j$. Indeed, the lower bound for $J_\epsilon$ forces any limit of the starting points at this fixed height to be a contact. The feet of the corresponding axes converge along a subsequence. In the limit the bottom points are within $Rr_j$ of the foot, and we have allowed $(R+1)r_j$ in the definition of $F_j$.

Thus the bottom data in the smaller cylinder vanish. Comparison leads to an upper bound $\frac3{16}$ for the extension at height $r_j$ by \eqref{eq:contact-first-r-bound}, and hence also at $(0,1)$. Since the successors have stayed fixed, this is a bound for $\int f\,d\mu_\epsilon$. Letting the mesh tend to zero and then approximating the indicator of the complement of $F_j$ from below gives $\mu(F_j^c)\le\frac3{16}$ for the \emph{same} measure $\mu$. Hence $\mu(F_j)\ge\frac12$ for every $j$. Since $\mu$ is finite, continuity from above implies
$$
 \mu\left(\bigcap_{k\ge1}\bigcup_{j\ge k}F_j\right)\ge\frac12.
$$
We can choose $x_{\rm end}$ in this intersection and in the support of $\mu$.

We can now see the contradiction. Rescale at the corresponding contacts, taking each to $(0,1)$ as in \eqref{eq:contact-principle-normalization}. The fixed point becomes $(b_j,0)$, where $b_j=r_j^{-1}(x_{\rm end}-x_j+r_jp_j)$ is bounded. Pass to a subsequence such that $b_j\to b$ and $\bar v_j\to L$ locally uniformly. The change of coordinates subtracts $q_j+\frac12|p_j|^2$ from both slopes at every length. Taking the difference as in \eqref{eq:same-endpoint-cancellation} tells, for each $\ell>0$,
$$
 \begin{aligned}
 S_\ell^\pm\bar v_j(b_j,0)-S_1^+\bar v_j(b_j,0)  =S_{r_j\ell}^\pm v(x_{\rm end},0)-S_{r_j}^+v(x_{\rm end},0)\to0.
 \end{aligned}
$$
Both terms on the right tend to the same finite value at one fixed point. On the left-hand side, the lengths are fixed. The common subquadratic growth bound \eqref{eq:common-subquadratic} keeps the optimizers in a compact set for each fixed length, and then we can pass to the limit. Thus,
$$S_\ell^\pm L(b,0)=S_1^+L(b,0)\qquad \text{ for every } \ \ell>0,$$ and Lemma~\ref{lem:all-length-rigidity} indicates affinity of $L$.

On the other hand, every rescaling was made at a contact. Hence 
$$\mathcal C_1\bar v_j(0,1)-\bar v_j(0,1)=\Lambda.$$ The same growth bound allows us to pass to the limit in the barycentric envelope by Lemma~\ref{lem:barycentric-attainment}. We obtain $\mathcal C_1L(0,1)-L(0,1)=\Lambda>0$, whereas an affine function has zero excess. This proves Theorem~\ref{thm:fitted-liouville}.

\subsubsection{Returning to the interior estimate}
By the first blow-up argument, we now have the fits of Theorem~\ref{thm:budgeted-power}. On setting $\ell=0$ in \eqref{eq:intro-fit}, the error on the ball of radius $\rho=r\sqrt\lambda$ is at most $\lambda r=\rho\sqrt\lambda$. For $\lambda=A_0r^\gamma$ this is of order $\rho^{1+\alpha}$ with $\alpha=\frac{\gamma}{2+\gamma}$. Once fits are available at every sufficiently small scale, comparing the planes on successively smaller balls tells convergence of the slopes to $Du$. Comparing them on overlapping balls gives the interior H\"older estimate. Theorem~\ref{thm:normalized-target-gradient} also uses the rest of the cylinder to estimate $|Du|^2$.

For an infinity-harmonic function, one may fix $r$ and $\lambda$ first and let $\eta\to0^+$ in the approximations. Then $\eta\le\delta\lambda$ eventually holds, and the fits pass to the limit by uniform convergence of the functions and boundedness of the slopes. No convergence of the gradients is needed at this stage. 

However, when $\eta>0$ is fixed, this condition must fail as $\lambda=A_0r^\gamma$ tends to zero.
Thus, for the normalized family with $0<\eta<\frac12\delta$, we  stop at $\lambda_*=\delta^{-1}\eta$, the smallest tolerance allowed by $\eta\le\delta\lambda$. The quadratic form of \eqref{eq:intro-stretched} at this scale is
$$
 \delta|\xi|^2+(D_xv\cdot\xi+\tau)^2,\qquad
 (\xi,\tau)\in\mathbb R^n\times\mathbb R.
$$
Taking $\tau=-D_xv\cdot\xi$ shows why we still need to bound $D_xv$ to obtain uniform ellipticity. The original gradient bound is insufficient since $D_xv=\lambda_*^{-\frac12}(Du(Y)-p)$. In Lemma~\ref{lem:critical-gradient}, we use the neighboring fits to obtain a modulus of continuity, then use a doubling of variables argument to bound $Dv$. We can now use interior elliptic estimates to bound $D^2v$. By increasing the constant in the power bound, we ensure that every cylinder still to be considered lies inside the ball of the Hessian estimate in the new coordinates. At such a relative radius $s$, the Taylor error is of order $s^2$, which suffices since $s^2\le s^{1+\gamma}$. This proves the small parameter case of Theorem~\ref{thm:all-parameter-fits}. For $\frac12\delta\le\eta\le1$, we work in the original coordinates. For larger parameters a change of amplitude reduces the equation to the case $\eta=1$ in Theorem~\ref{thm:interior-uniform}.

\bigskip
\noindent{\bf AI disclaimer.} 
The discussion of classical solutions in Section~\ref{sec:classical} grew out of some earlier observations of the author, inspired by Evans \cite{E1993}; see Remark~\ref{rem:Evans-C4}. By analogy with the hodograph method, the author originally tried to find a change of coordinates that would allow him to prove Proposition~\ref{prop:c2-reciprocal} first and then deduce Theorem~\ref{thm:c2-bernstein}. The argument was rather involved, and the author, who has always found it difficult to write out long proofs in detail, hesitated to do so. The first complete draft of this part, prepared with the help of ChatGPT 6, ran to about 40 pages. During the final revisions, ChatGPT 6.3 helped simplify the argument to its present form. The author claims no credit for this part and wishes to give the credit to Evans \cite{E1993} and Yu \cite{Y2006}.

The remaining sections are devoted to the proof in the AI-generated manuscript \cite{openai2026}. The author first asked ChatGPT 6 to fill in the details and then worked through the expanded proof line by line with the aid of AI. At times he had the impression that, only AI could understand what AI had written.

Even after he understood the main ideas, the author kept coming back to one question: How could one have thought of such a proof? In rewriting the manuscript, he tried to reconstruct the reasoning that might have led to the main steps and was able to simplify several arguments along the way. More recently, he asked ChatGPT~6.3 to polish the manuscript. In the process, it further simplified some arguments and sharpened several estimates. The author retained some of these revisions, while omitting material he did not understand, including some of the probabilistic arguments, as well as material he considered less relevant to the main question. He has checked the manuscript several times and takes full responsibility for it. 

Moreover, he finds the existing proof in \cite{openai2026} unsatisfactory and will look for an alternative that better matches his intuition.

\medskip
\noindent{\bf Acknowledgment.} In 2017, the author took part in a summer school at the University of Reading in the UK, where Professor L. C. Evans delivered a series of lectures on the adjoint method and its applications. In his last lecture, Professor Evans introduced the infinity Laplacian. The author recalls one remark in particular:
\begin{center}
 {\it "If someone proves the $C^1$-regularity of infinity harmonic functions in the higher dimension, please put his paper in front of my grave."}
\end{center}
The remark made a lasting impression on the author. He first took up the study of the infinity Laplacian with Herbert Koch and Yuan Zhou while holding his first postdoctoral position. He has pursued that research ever since.

In October 2026, one of the AI-generated manuscripts released by OpenAI \cite{openai2026} announced a solution to this very problem. The author immediately decided to read the proof, understand it and rewrite it. To be frank, working through the AI-generated manuscript was  tedious and painful. Several friends, including Alessio Figalli and Nicola Fusco, encouraged him along the way. Some others suggested that he use AI to solve "major open problems", or choose a more "popular" topic for an exposition, while he stayed with the infinity Laplacian, as the question had mattered to him personally. Moreover, an answer to the question alone does not satisfy him; he also wants to understand the reasoning behind it. Anyway, he is sincerely grateful  to all of them for their suggestions and help

\section{A Liouville theorem for classical solutions}\label{sec:classical}

Write $B_r(x_0)$ for the open Euclidean ball of radius $r>0$ centered at $x_0$ and $B_r=B_r(0)$. We indicate the ambient space when it is not clear from the context.

Let $\Omega\subseteq\mathbb R^n$ be open, $n\ge2$, and let $u\in C^2(\Omega)$ be infinity-harmonic, i.e.,
\begin{equation}\label{eq:infty}
 \Delta_\infty u:=D^2u\,Du\cdot Du
 =\sum_{i,j=1}^n u_{x_i}u_{x_j}u_{x_ix_j}=0\quad\text{in }\Omega.
\end{equation}
We regard gradients as column vectors and write $D^2u[v,w]=(D^2u\,v)\cdot w$.

We first recall the gradient flow interpretation of \eqref{eq:infty} and fix notation for the curvature of a trajectory. See Aronsson \cite[pp.~396--397]{A1968} in the plane and Evans \cite[(22)--(24) and the remark following Theorem~3.1]{E1993} in arbitrary dimension.

Let $X_t(x)$ solve
$$
 \frac{d}{dt}X_t(x)=Du(X_t(x)),\qquad X_0(x)=x.
$$
Since $Du$ is $C^1$, the flow exists locally and is unique. Along itm the chain rule implies
\begin{equation}\label{eq:gradient-flow-energy}
 \frac{d}{dt}\frac{|Du(X_t(x))|^2}{2}
 =D^2u[Du,Du](X_t(x))=\Delta_\infty u(X_t(x))=0.
\end{equation}
Thus the speed is constant along each trajectory. Conversely, constancy along the trajectory starting at each $x$ implies \eqref{eq:infty} by taking $t=0$.

The speed may vary from one trajectory to another. We will see that this variation determines how the trajectories bend. In particular, a bound on their curvature will control the oscillation of $\log|Du|$ on the set where $Du\ne0$. For the Liouville theorem, the important point is to bound the curvature at the center of a ball by a constant times the reciprocal of its radius, independently of the size of $u$. Then for an entire solution, we can  let the radius tend to infinity.

\subsection{Gradient trajectories and their curvature}\label{sec:energy}

Fix $x$ with $Du(x)\ne0$. By \eqref{eq:gradient-flow-energy}, the gradient stays nonzero along the trajectory through $x$. The (signed) arclength measured from $x$ at time $t$ is
$$
 s=\int_0^t |Du(X_\tau(x))|\,d\tau=t|Du(x)|.
$$
Write 
$$\nu=\frac{Du}{|Du|} \quad  \text{ and }\quad Y_s(x)=X_{\frac{s}{|Du(x)|}}(x).$$ 
Then $\frac{d}{ds}Y_s(x)=\nu(Y_s(x))$. The curvature vector of this unit speed curve is $D\nu\,\nu$.
As observed by Evans \cite[p.~8, remark after Theorem~3.1]{E1993}, this vector is the gradient of the logarithm of the speed. We denote it and its length by
\begin{equation}\label{eq:energy-curvature-fields}
 \xi=D\log|Du|,\qquad \kappa=|\xi|.
\end{equation}
In particular, where the trajectory bends, it bends towards neighboring trajectories of higher speed.

For a $C^2$ solution of \eqref{eq:infty}, wherever $Du\ne0$ we have $D|Du|=D^2u\,\nu$ and
\begin{equation}\label{eq:energy-curvature}
 \xi\cdot\nu=0,\qquad D\nu\,\nu=\xi,\qquad
 D\nu=\frac{D^2u}{|Du|}-\nu\otimes\xi.
\end{equation}
Here $(D\nu)_{ij}=\partial_j\nu_i$ and $(\nu\otimes\xi)v=(\xi\cdot v)\nu$. In particular $D\nu$ need not be symmetric. We will have to distinguish $D\nu$ from its transpose when differentiating with respect to the initial point.

For example, if $u(x)=|x|$ away from the origin, then $Du=\frac x {|x|}$ and $|Du|=1$. The trajectories are straight rays, although their directions vary from ray to ray. For another  example, take a continuous branch of $u(x)=\arg(x_1+i x_2)$ in a planar sector, as in \cite[p.~396]{A1968}. Then
$$
 Du=\frac{(-x_2,x_1)}{|x|^2},\qquad |Du|=\frac 1 {|x|},
$$
and we have $x\cdot Du(x)=|x|^{-2}(-x_1x_2+x_2x_1)=0$. Hence,
$$
 \frac{d}{dt}|X_t(x)|^2=2X_t(x)\cdot Du(X_t(x))=0.
$$ 
Observe that the trajectories are arcs of circles and the speed is constant on each circle. Both of the examples solve \eqref{eq:infty}. Moreover, in the second one, $\xi=-|x|^{-2}x$ points towards the center, and its length is the reciprocal radius.

The trajectories also minimize length under a natural constraint. Along the arc from $x$ to $Y_s(x)$, $s>0$, we have
$$
 \frac{d}{ds}u(Y_s(x))
 =Du(Y_s(x))\cdot\nu(Y_s(x))=|Du(x)|.
$$
If a second rectifiable curve $\gamma$ in the same level set of $|Du|$ joins these points, parametrize it by arclength on $[0,L]$. Then
$$
 s|Du(x)|=u(Y_s(x))-u(x)
 =\int_0^L Du(\gamma(\tau))\cdot\gamma'(\tau)\,d\tau
 \le L|Du(x)|.
$$
Hence $s\le L$. The restriction on the competing curves matters, as the example $u=\arg(x_1+i x_2)$ illustrates.

The occurrence of the gradient direction in \eqref{eq:gradient-flow-energy} has a useful analogue for other Hamiltonians. Recall that a locally Lipschitz function $u$ is an absolute minimizer for a Hamiltonian $H$ if
\begin{equation}\label{eq:energy-am-inequality}
 \operatorname*{ess\,sup}_{V}H(Du)
 \le \operatorname*{ess\,sup}_{V}H(D\widetilde u)
\end{equation}
for every open set $V$ with compact closure in $\Omega$ and every Lipschitz function $\widetilde u$ on $\overline V$ satisfying $\widetilde u=u$ on $\partial V$.

For $H(p)=\frac 1 2|p|^2$, the quantity on the left-hand side of \eqref{eq:energy-am-inequality} is $\frac 1 2\|Du\|_{L^\infty(V)}^2$. Equation~\eqref{eq:infty} expresses the constancy of the density $H(Du)$ along the gradient trajectories, since
\begin{equation}\label{eq:energy-euclidean}
 Du\cdot D\left(\frac{|Du|^2}{2}\right)
 =Du\cdot D^2u\,Du=\Delta_\infty u.
\end{equation}

For $H\in C^2(\mathbb R^n)$ and $u\in C^2(\Omega)$, consider the derivative of $H(Du)$ along a curve $\gamma$. The chain rule tells
$$
 \partial_{x_i}(H(Du))=\sum_j H_{p_j}(Du)u_{x_jx_i},
 \qquad
 \frac{d}{dt}H(Du(\gamma(t)))
 =\big(D^2u\,DH(Du)\big)(\gamma(t))\cdot\gamma'(t).
$$
Choosing $\gamma'=DH(Du(\gamma))$ therefore yields
\begin{equation}\label{eq:energy-transport}
 \frac{d}{dt}H(Du(\gamma(t)))
 =\big(D^2u\,DH(Du)\cdot DH(Du)\big)(\gamma(t)).
\end{equation}
Setting the right hand side equal to zero gives the Aronsson equation for $H$. 
Here we  use only this identity for smooth functions. In Section~\ref{sec:fitted-liouville}, for instance, the Hamiltonian is $$(p,q)\mapsto q+\frac 1 2|p|^2$$
in the variables dual to $(x,t)$, and its derivative is $(p,1)$. Then the corresponding direction for a function $v(x,t)$ is $(D_xv,1)$.

\subsection{The curvature equation along the flow}\label{sec:c2-characteristics}
Recall that $u\in C^2(\Omega)$. We work on the open set $\{Du\ne0\}$. We have just expressed the curvature in terms of the second derivatives of $u$. 

In order to estimate it, we look for an equation for $\kappa^2$. The assumption $u\in C^2$ implies continuity of $\xi$, but we cannot assume that its spatial derivatives exist. We first show how to differentiate $\xi$ \emph{along a trajectory}.

We use a prime to denote differentiation in arclength,
$$
 f'(x)=\left.\frac{d}{ds}f(Y_s(x))\right|_{s=0}.
$$
Uniqueness for the equation $\frac{dY_s}{ds}=\nu(Y_s)$ yields
$$
 Y_h(Y_s(x))=Y_{s+h}(x)=Y_s(Y_h(x)).
$$
Indeed, as functions of $h$, the first two expressions solve the same initial value problem at $h=0$, and interchanging $s$ and $h$ gives the other equality. In particular, whenever $f'$ exists along the arc,
$$
 \frac{d}{ds}f(Y_s(x))
 =\lim_{h\to0}\frac{f(Y_h(Y_s(x)))-f(Y_s(x))}{h}
 =f'(Y_s(x)).
$$
For a scalar function $f\in C^1$, this derivative at $s=0$ is $Df(x)\cdot\nu(x)$. For vector fields we differentiate componentwise. The definition by the limit also makes sense when we cannot differentiate $f$ in arbitrary directions.

Following the idea of Aronsson \cite[Lemma~1]{A1968} in the plane, we vary the starting point in the conservation law. We keep the full derivative of the flow to track the curvature vector in arbitrary dimension. Let us first recall the dependence of the flow on the starting point. On a compact subset of $\{Du\ne0\}$ we may choose a common short time interval near zero, on which all trajectories remain in a slightly larger compact subset of this open set. In fact, an arc of length $|s|$ moves its starting point by at most $|s|$. Since $\nu$ is $C^1$, the $C^1$ dependence theorem for ordinary differential equations applies. In particular, differentiating
$$
 Y_s(x)=x+\int_0^s\nu(Y_\tau(x))\,d\tau
$$
with respect to $x$ indicates, for every vector $v$,
\begin{equation}\label{eq:flow-jacobian-integral}
 DY_s(x)v=v+\int_0^s D\nu(Y_\tau(x))\,DY_\tau(x)v\,d\tau.
\end{equation}
Here and below, $DY_s$ is the spatial derivative, and $DY_s(x)v$ measures the change of the point reached at time $s$ under an initial displacement in the direction $v$. Differentiating the integral in $s$ yields
$$
 \frac{d}{ds}DY_s(x)=D\nu(Y_s(x))\,DY_s(x),\qquad DY_0(x)=I.
$$
Also $Y_{-s}(Y_s(x))=x$, and hence $DY_{-s}(Y_s(x))\,DY_s(x)=I$. Thus $DY_s(x)$ is invertible.

We now differentiate the identity 
$$\log|Du(Y_s(x))|=\log|Du(x)|$$
in the direction $v$ at the starting point. This leads to
$$
 \big(DY_s(x)^{\mathsf T}\xi(Y_s(x))\big)\cdot v
 =\xi(Y_s(x))\cdot DY_s(x)v
 =\xi(x)\cdot v.
$$
Since this holds for every $v$,
\begin{equation}\label{eq:c2-transport-flow}
 DY_s(x)^{\mathsf T}\xi(Y_s(x))=\xi(x).
\end{equation}
Note that the $C^1$ function $\log|Du|$ is only differentiated once in space. We can now solve for its gradient at the moving point,
$$
 \xi(Y_s(x))=\big(DY_s(x)^{\mathsf T}\big)^{-1}\xi(x).
$$
The right hand side is continuously differentiable in $s$, since $DY_s(x)$ is invertible and continuously differentiable in $s$. This proves the existence of the derivative we need. It also shows that if $\xi$ vanishes at one point of a trajectory then it vanishes on a neighborhood of that point in the trajectory. By continuity the zero set is relatively closed as well. Hence, a trajectory is either straight or has positive curvature everywhere. In the plane this alternative is due to Aronsson \cite[Lemma~1]{A1968}.

We may now apply the product rule to \eqref{eq:c2-transport-flow}. The right hand side is independent of $s$, and on the left both factors vary. Hence
$$
 \begin{aligned}
 0&=\frac{d}{ds}\big(DY_s(x)^{\mathsf T}\xi(Y_s(x))\big)\\
 &=\left(\frac{d}{ds}DY_s(x)\right)^{\mathsf T}\xi(Y_s(x))
   +DY_s(x)^{\mathsf T}\frac{d}{ds}\xi(Y_s(x)).
 \end{aligned}
$$
At $s=0$ we have $Y_0(x)=x$, $DY_0(x)=I$ and
$\left.\frac d{ds} DY_s(x)\right|_{s=0}=D\nu(x)$. Substituting these values, we arrive at
$$
 0=(D\nu)^{\mathsf T}\xi+\xi'.
$$
To remove the transpose, apply \eqref{eq:energy-curvature} in the two possible orders,
$$
 \begin{aligned}
 (D\nu)^{\mathsf T}\xi
   &=\frac{D^2u\,\xi}{|Du|}-(\nu\cdot\xi)\xi
    =\frac{D^2u\,\xi}{|Du|},\\
 D\nu\,\xi
   &=\frac{D^2u\,\xi}{|Du|}-(\xi\cdot\xi)\nu
    =\frac{D^2u\,\xi}{|Du|}-\kappa^2\nu.
 \end{aligned}
$$
Together with $\nu'=D\nu\,\nu$, this yields
\begin{equation}\label{eq:c2-flow-derivatives}
 \nu'=\xi,\qquad
 \xi'=-(D\nu)^{\mathsf T}\xi
     =-\frac{D^2u\,\xi}{|Du|}
     =-D\nu\,\xi-\kappa^2\nu.
\end{equation}
In particular, $\xi'$ is continuous as a function of the point $x$, and $\nu''=\xi'$ exists even though $\nu$ is only known to be $C^1$ in space.

The last formula in \eqref{eq:c2-flow-derivatives} suggests putting the two terms $\xi'$ and $D\nu\,\xi$ on the same side. Let $f$ be a $C^1$ function on a neighborhood on which $Du\ne0$. We further require that the two arclength derivatives $f'$ and $f''$ exist and that $x\mapsto f'(x)$ and $x\mapsto f''(x)$ be continuous on this neighborhood. In particular, the derivatives must vary continuously as we move from one trajectory to another. Set
\begin{equation}\label{eq:c2-operator}
 \mathcal P f=f''+\xi\cdot Df.
\end{equation}
For a vector field we apply $\mathcal P$ to each component. Then the first order term for $\nu$ is $D\nu\,\xi$, and \eqref{eq:c2-flow-derivatives} becomes
\begin{equation}\label{eq:Pnu}
     \mathcal P\nu=\xi'+D\nu\,\xi=-\kappa^2\nu.
\end{equation}

For later use, let us also compute $\mathcal P$ in the original coordinates. If $f\in C^2$, we can differentiate $f'=Df\cdot\nu$ along the arc. With all terms on the right-hand side evaluated at $x$, we get
 \begin{align*}
 f''(x)
 &=\left.\frac{d}{ds}\big(Df(Y_s(x))\cdot\nu(Y_s(x))\big)\right|_{s=0}\\
 &=\sum_{i,j=1}^n f_{x_ix_j}\nu_j\nu_i
    +\sum_{i=1}^n f_{x_i}\nu_i'\\
 &=D^2f[\nu,\nu]+Df\cdot\xi.
 \end{align*}
Consequently, 
\begin{equation}\label{eq:classical-P-coordinates}
 \mathcal P f=D^2f[\nu,\nu]+2\xi\cdot Df \quad\text{for any } f\in C^2,
\end{equation}
where one copy of the first order term comes from the acceleration of the curve. The same factor of two occurs in the linearization of the original equation. In fact, differentiating the three factors in $\Delta_\infty(u+\tau f)$ gives
$$
 \begin{aligned}
 \left.\frac{d}{d\tau}\Delta_\infty(u+\tau f)\right|_{\tau=0}
 &=D^2 f[Du,Du]+D^2u[Df,Du]+D^2u[Du,Df]\\
 &=|Du|^2D^2f[\nu,\nu]+2Df\cdot D^2u\,Du\\
 &=|Du|^2\mathcal P f ,
 \end{aligned}
$$
where $D^2u\,Du=|Du|D|Du|=|Du|^2\xi$.

We would like to differentiate \eqref{eq:Pnu} along the trajectory to get an equation for $\nu'=\xi$. One cannot simply apply $\mathcal P$ to $\xi$, since the term $D\xi\,\xi$ would require a derivative across trajectories. We will apply $\mathcal P$ to differences of tangents instead, and pass to the limit using test functions.

For a continuous function $F$, we say that $\mathcal P F=G$ in the test function sense if at each point $x_0$ we have
$$
 \begin{aligned}
 \mathcal P\phi(x_0)&\ge G(x_0) &&\text{if $\phi$ touches $F$ from above at $x_0$},\\
 \mathcal P\phi(x_0)&\le G(x_0) &&\text{if $\phi$ touches $F$ from below at $x_0$}.
 \end{aligned}
$$
An upper contact at $x_0$ means that $F(x_0)=\phi(x_0)$ and $F\le\phi$ near $x_0$. For a lower contact we reverse the inequality. In both cases we use the class specified before \eqref{eq:c2-operator}. Thus $\phi$ is $C^1$ in space and $\phi'$ and $\phi''$ exist and are continuous functions of $x$ near $x_0$. This class allows us to divide a test by a positive $C^1$ function of $|Du|$ in Theorem~\ref{thm:classical-deficit}, since the denominator is constant along each trajectory.

\begin{theorem}\label{thm:c2-bernstein}
Let $u\in C^2(\Omega)$ solve $\Delta_\infty u=0$. On $\{Du\ne0\}$ the squared curvature satisfies
\begin{equation}\label{eq:c2-1}
 \mathcal P(\kappa^2)=6|D\nu\,\xi|^2+2\kappa^4
\end{equation}
in the test function sense.
\end{theorem}

Dropping the first term on the right of \eqref{eq:c2-1} gives $\mathcal P(\kappa^2)\ge2\kappa^4$. For $C^4$ solutions this is the differential inequality obtained by Evans \cite[Theorem~3.1, (27)--(33)]{E1993}. His starting point in \cite[(27)]{E1993} is the identity
\begin{equation}\label{eq:evans-log-speed}
 0=\nu'\cdot D\log|Du|+D^2\log|Du|[\nu,\nu]
   =\kappa^2+D^2\log|Du|[\nu,\nu].
\end{equation}
Evans differentiates \eqref{eq:evans-log-speed} in space. For $C^2$ solutions, $\log|Du|$ is a priori only $C^1$.   Here we take $z=\kappa^2$ and the coefficients as in Evans \cite[(27), (33)]{E1993}, and use \eqref{eq:c2-flow-derivatives} in place of the spatial differentiation of \eqref{eq:evans-log-speed}.

\begin{proof}[Proof of Theorem~\ref{thm:c2-bernstein}]
\noindent{\bf Step 1: Difference quotients along a trajectory.}
The derivative of the unit tangent along a trajectory is its curvature vector. We therefore start with the difference quotient
$$
 V_h(x)=\frac{\nu(Y_h(x))-\nu(x)}h,\qquad\text{for any sufficiently small } h\ne0.
$$
Our aim is to compute $\mathcal P(|V_h|^2)$ and show that both $|V_h|^2$ and $\mathcal P(|V_h|^2)$ have locally uniform limits. We will then verify the test inequalities at a point of contact. This last step is needed since uniform convergence of the functions alone gives no information on their spatial derivatives.

First fix a compact subset of $\{Du\ne0\}$ and take $|h|$ sufficiently small that the flow is defined on a neighborhood of this compact set. The map $x\mapsto \nu(Y_h(x))$ is $C^1$. For derivatives along the trajectory we have the additional identity
$$
 (\nu\circ Y_h)(Y_s(x))=\nu(Y_{s+h}(x)).
$$
Keeping $h$ fixed and differentiating the right hand side first once and then twice in $s$ gives
$$
 \begin{aligned}
 \frac{d}{ds}\nu(Y_{s+h}(x))&=\xi(Y_{s+h}(x)),\\
 \frac{d^2}{ds^2}\nu(Y_{s+h}(x))&=\xi'(Y_{s+h}(x)).
 \end{aligned}
$$
By \eqref{eq:c2-flow-derivatives}, $\nu$ is $C^2$ along the trajectory and $\xi=\nu'$ is $C^1$ along it. 
At $s=0$ this says that 
\begin{equation}\label{eq:nu''}
(\nu\circ Y_h)'=\nu'\circ Y_h\quad \text{ and }\quad (\nu\circ Y_h)''=\nu''\circ Y_h.
\end{equation}
Thus
\begin{equation}\label{eq:flow-quotient-derivatives}
     V_h'(x)=\frac{\xi(Y_h(x))-\xi(x)}h,\qquad
 V_h''(x)=\frac{\xi'(Y_h(x))-\xi'(x)}h.
\end{equation}
The formula for $V_h''$ in \eqref{eq:flow-quotient-derivatives} is continuous for each fixed $h\ne0$, which suffices to apply $\mathcal P$ to $V_h$. To pass to the limit in $V_h''$ alone we would need a derivative of $\xi'$ along the trajectory. The point of keeping the two parts of $\mathcal P$ together is that \eqref{eq:Pnu} will remove this difference quotient.

By the fundamental theorem of calculus along the trajectory,
$$
 \begin{aligned}
 V_h(x)&=\frac1h\int_0^h \xi(Y_s(x))\,ds
         =\int_0^1 \xi(Y_{\tau h}(x))\,d\tau,\\
 V_h'(x)&=\frac1h\int_0^h \xi'(Y_s(x))\,ds
         =\int_0^1 \xi'(Y_{\tau h}(x))\,d\tau.
 \end{aligned}
$$
Since $|Y_{\tau h}(x)-x|\le |h|$ for $0\le\tau\le1$, uniform continuity of $\xi$ and $\xi'$ on a slightly larger compact set gives
$$
 V_h\to  \xi,\qquad V_h'\to  \xi'
 \quad\text{locally uniformly}\text{ as } h\to0.
$$

\medskip
\noindent{\bf Step 2: Compare $\mathcal P(\nu\circ Y_h)$ with $(\mathcal P\nu)\circ Y_h$.}
We next compute the first order part of $\mathcal P(\nu\circ Y_h)$. Here the order of the two operations matters. For the $i$-th component, the spatial chain rule gives
$$
 \partial_j(\nu_i\circ Y_h)(x)
 =\sum_{k=1}^n(\partial_k\nu_i)(Y_h(x))\,\partial_j(Y_h)_k(x).
$$
Multiplying by $\xi_j(x)$ and summing in $j$ gives
$$
 \begin{aligned}
 \sum_j \xi_j(x)\,\partial_j(\nu_i\circ Y_h)(x)
 &=\sum_k(\partial_k\nu_i)(Y_h(x))
               \sum_j\partial_j(Y_h)_k(x)\,\xi_j(x)\\
 &=\sum_k(\partial_k\nu_i)(Y_h(x))\,(DY_h(x)\xi(x))_k.
 \end{aligned}
$$
Thus, when we differentiate the composite function, the direction at $Y_h(x)$ is $DY_h(x)\xi(x)$. If we apply $\mathcal P$ to $\nu$ first and then evaluate at $Y_h(x)$, the direction is $\xi(Y_h(x))$. The second arclength derivatives agree by \eqref{eq:nu''}. Hence
\begin{equation}\label{eq:tangent-two-orders}
 \begin{aligned}
 \mathcal P(\nu\circ Y_h)(x)
    &=\nu''(Y_h(x))+D\nu(Y_h(x))\,DY_h(x)\xi(x),\\
 (\mathcal P\nu)(Y_h(x))
    &=\nu''(Y_h(x))+D\nu(Y_h(x))\,\xi(Y_h(x)).
 \end{aligned}
\end{equation}
Subtracting the two identities in \eqref{eq:tangent-two-orders} cancels the second derivatives. Using linearity of $\mathcal P$ and $\mathcal P\nu=-\kappa^2\nu$ from \eqref{eq:Pnu}, we obtain
\begin{equation}\label{eq:flow-difference-tangent}
 \begin{aligned}
 \mathcal P V_h(x)
 &=\frac{\mathcal P(\nu\circ Y_h)(x)-\mathcal P\nu(x)}h\\
 &=\frac{(\mathcal P\nu)(Y_h(x))-\mathcal P\nu(x)}h +D\nu(Y_h(x))\,\frac{DY_h(x)\xi(x)-\xi(Y_h(x))}h\\
 &=-\frac{(\kappa^2\nu)(Y_h(x))-(\kappa^2\nu)(x)}h +D\nu(Y_h(x))\,\frac{DY_h(x)\xi(x)-\xi(Y_h(x))}h.
 \end{aligned}
\end{equation}

\medskip
\noindent{\bf Step 3: The limit of $\mathcal P V_h$.}
We take the limits of the two terms on the right of \eqref{eq:flow-difference-tangent} separately as $h\to0$. Since $\kappa^2=\xi\cdot\xi$, we know from \eqref{eq:c2-flow-derivatives} that $(\kappa^2)'=2\xi\cdot\xi'$ is continuous, even where $\xi=0$. Hence, the first term tends to
\begin{equation}\label{eq:first-term}
 -(\kappa^2\nu)'=-(\kappa^2)'\nu-\kappa^2\xi.
\end{equation}
For the other term, add and subtract $\xi(x)$ in the numerator. This gives
$$
 \frac{DY_h(x)\xi(x)-\xi(Y_h(x))}h
 =\frac{DY_h(x)-I}{h}\,\xi(x)-V_h'(x).
$$
The integral equation \eqref{eq:flow-jacobian-integral} for $DY_h$ yields
$$
 \frac{DY_h(x)-I}h
 =\int_0^1 D\nu(Y_{\tau h}(x))\,DY_{\tau h}(x)\,d\tau
 \to  D\nu(x)\quad \text{ as } \ h\to 0.
$$
Indeed, $DY_{\tau h}(x)\to I$ as $h\to0$, uniformly for $\tau\in[0,1]$ and for $x$ on compact sets by joint continuity in the time and starting point. This argument and the integral representation used for $V_h$ show that all these limits are locally uniform. It follows from \eqref{eq:c2-flow-derivatives} that the last term in \eqref{eq:flow-difference-tangent} tends to
\begin{equation}\label{eq:second-term}
 D\nu\,(D\nu\,\xi-\xi')
 =D\nu\,(2D\nu\,\xi+\kappa^2\nu) =2(D\nu)^2\xi+\kappa^2\xi,
\end{equation}
where in the last equality of \eqref{eq:second-term} we applied $D\nu\,\nu=\xi$. Here $(D\nu)^2\xi$ means the matrix product $D\nu(D\nu\,\xi)$ at a single point. It involves only first derivatives of $\nu$. The $\kappa^2\xi$ terms in \eqref{eq:first-term} and \eqref{eq:second-term} now cancel each other out, leaving
$$
 \mathcal P V_h\to  -(\kappa^2)'\nu+2(D\nu)^2\xi\quad\text{as }h\to0.
$$

\medskip
\noindent{\bf Step 4: The equation for the squared length.}
The term $-(\kappa^2)'\nu$ in the limit is perpendicular to $\xi$. To eliminate it, we take the scalar product of $\mathcal P V_h$ with $V_h$ and use $V_h\to\xi$. This scalar product occurs naturally in the equation for $|V_h|^2$. The product rules for the two parts of $\mathcal P$ give
\begin{equation}\label{eq:tangent-square-rule}
 \begin{aligned}
 (|V_h|^2)'&=2V_h\cdot V_h',\\
 (|V_h|^2)''&=2|V_h'|^2+2V_h\cdot V_h'',\\
 \xi\cdot D(|V_h|^2)
 &=\sum_j \xi_j\,2V_h\cdot\partial_j V_h
   =2V_h\cdot(DV_h\,\xi).
 \end{aligned}
\end{equation}
Adding the last two lines of \eqref{eq:tangent-square-rule} gives $2|V_h'|^2+2V_h\cdot\mathcal P V_h$. In passing to the limit in this expression, we use two orthogonality relations. First, $\xi\cdot\nu=0$. Secondly, differentiating $|\nu|^2=1$ in each coordinate gives $\nu\cdot\partial_j\nu=0$, whence $\nu\cdot D\nu\,\xi=0$. By \eqref{eq:c2-flow-derivatives},
\begin{equation}\label{eq:tangent-contractions}
 \begin{aligned}
 |\xi'|^2
 &=|D\nu\,\xi+\kappa^2\nu|^2
   =|D\nu\,\xi|^2+\kappa^4,\\
 \xi\cdot(D\nu)^2\xi
 &=\big((D\nu)^{\mathsf T}\xi\big)\cdot D\nu\,\xi\\
 &=\big(D\nu\,\xi+\kappa^2\nu\big)\cdot D\nu\,\xi
   =|D\nu\,\xi|^2.
 \end{aligned}
\end{equation}
In particular, the second identity in \eqref{eq:tangent-contractions} holds even though $D\nu$ need not be symmetric. Combining these identities with the limits of $V_h$, $V_h^\prime$ and $\mathcal P V_h$, we obtain locally uniformly
\begin{equation}\label{eq:c2-diff-square}
 \begin{aligned}
 \mathcal P(|V_h|^2)
 &=2|V_h'|^2+2V_h\cdot\mathcal P V_h\\
 &\xrightarrow{\,h\to0\,} 2|\xi'|^2
       -2(\kappa^2)'\xi\cdot\nu+4\xi\cdot(D\nu)^2\xi\\
 &=2\big(|D\nu\,\xi|^2+\kappa^4\big)+4|D\nu\,\xi|^2\\
 &=6|D\nu\,\xi|^2+2\kappa^4.
 \end{aligned}
\end{equation}

\medskip
\noindent{\bf Step 5: Pass to the limit at a point of contact.}
It remains to show that the limit in \eqref{eq:c2-diff-square} gives the equation for $\kappa^2$ in the stated sense. Suppose $\phi$ touches $\kappa^2$ from above at $x_0$. Replacing $\phi$ by $\phi+|x-x_0|^4$ makes the contact strict. The added function has zero gradient and Hessian at $x_0$, so it does not change $\mathcal P\phi(x_0)$. We continue to denote the modified test by $\phi$.

Take a small closed ball $\overline B_r(x_0)$ in the contact neighborhood, contained in $\{Du\ne0\}$. Let $x_h$ maximize $|V_h|^2-\phi$ on this ball. Any limit point of $x_h$ maximizes $\kappa^2-\phi$, since
\begin{equation}\label{eq:comparison}
 |V_h(x_h)|^2-\phi(x_h)\ge |V_h(x_0)|^2-\phi(x_0)
\end{equation}
and $|V_h|^2\to\kappa^2$ uniformly on the ball as $h\to0$. In detail, if $h_j\to0$ and $x_{h_j}\to y$, then
$$
 \big||V_{h_j}(x_{h_j})|^2-\kappa^2(y)\big| \le \sup_{\overline B_r(x_0)}\big||V_{h_j}|^2-\kappa^2\big|+|\kappa^2(x_{h_j})-\kappa^2(y)|\to0 \quad\text{as }j\to\infty.
$$
Passing to the limit in \eqref{eq:comparison} gives
$\kappa^2(y)-\phi(y)\ge\kappa^2(x_0)-\phi(x_0)$. The maximum of $\kappa^2-\phi$ is attained only at $x_0$. Thus $x_h\to x_0$ as $h\to0$, and $x_h$ is an interior point for all sufficiently small $|h|$.

At $x_h$ we can differentiate once in every spatial direction, so
$D(|V_h|^2)(x_h)=D\phi(x_h)$. To compare second derivatives, restrict to the single curve through $x_h$. The function
$$
 s\longmapsto |V_h(Y_s(x_h))|^2-\phi(Y_s(x_h))
$$
has a local maximum at zero. Its second derivative there is therefore nonpositive, giving $(|V_h|^2)''(x_h)\le\phi''(x_h)$. Adding the equal first order terms gives
$$
 \mathcal P(|V_h|^2)(x_h)\le\mathcal P\phi(x_h).
$$
By the locally uniform convergence in \eqref{eq:c2-diff-square} and the continuity of $\mathcal P\phi$, we have
$$
 \begin{aligned}
 \mathcal P(|V_h|^2)(x_h)&\to 6|D\nu(x_0)\xi(x_0)|^2+2\kappa(x_0)^4
      &&\quad \text{as }h\to0,\\
 \mathcal P\phi(x_h)&\to\mathcal P\phi(x_0)
      &&\quad  \text{as }h\to0.
 \end{aligned}
$$ This is the desired upper test inequality. At lower contact we subtract $|x-x_0|^4$ from the test and take minima. The gradients still agree, while the second derivative along the curve is now nonnegative for the difference. This gives the reverse inequality.
\end{proof}

\begin{remark}\label{rem:Evans-C4}
For smooth solutions, one can now locate both contributions to the coefficient $6$ in Evans's calculation \cite[pp.~6--7, (27)--(33)]{E1993}. Indeed, his $z$ in \cite[(27)]{E1993} is $|D\log|Du||^2=\kappa^2$. His inequalities are written with the negative of the second order term on the left. In our notation the term computed in \cite[(31)]{E1993} is
$$
 -4\sum_{j,i,k}\xi_j(\partial_i\nu_j)(\partial_k\nu_i)\xi_k
 =-4\xi\cdot(D\nu)^2\xi=-4|D\nu\,\xi|^2.
$$
Replacing it by zero in passing to \cite[(32)]{E1993} accounts for the first loss. Moving the first order term to the left and reversing signs, \cite[(32)]{E1993} reads
$$
 \mathcal P(\kappa^2)\ge 2|D^2\log|Du|\,\nu|^2=2|\xi'|^2.
$$
Next, $\nu\cdot\xi'=-\nu'\cdot\xi=-\kappa^2$ by differentiation of $\nu\cdot\xi=0$. Keeping only this component in the passage to \cite[(33)]{E1993} gives
$$
 2|\xi'|^2=2|\nu\cdot\xi'|^2+2|D\nu\,\xi|^2\ge 2\kappa^4.
$$
Thus the two estimates together discard exactly the term $6|D\nu\,\xi|^2$ in \eqref{eq:c2-diff-square}.
\end{remark}

Let us interpret the term $|D\nu\,\xi|^2$ in \eqref{eq:c2-1} geometrically. At a point of positive curvature, $e=\frac{\xi}{\kappa}$ is the principal normal to the trajectory. Since $e\perp\nu$, it is also tangent to the level surface of $u$. The derivative $D\nu\,e$ is tangent to the same surface, as $|\nu|=1$. Decompose it into its component along $e$ and its orthogonal component,
\begin{equation}\label{eq:c2-frame}
 e=\frac{\xi}{\kappa},\qquad
 D\nu\,e=\alpha e+\beta,\qquad \beta\perp\nu,e.
\end{equation}
In particular $\alpha=e\cdot D\nu\,e$. We use the convention that the shape operator of the level surface is the restriction of $D\nu$ to the tangent space. For tangent vectors $v,w$, formula \eqref{eq:energy-curvature} gives
$$
 w\cdot D\nu\,v=\frac{D^2u[v,w]}{|Du|}=v\cdot D\nu\,w.
$$
Thus, the restriction is symmetric. In this convention, $\alpha$ is the normal curvature in the direction $e$, and $\beta=0$ precisely when $e$ is a principal direction of the level surface.

We compute the variations of the curvature and the principal normal along the trajectory. Differentiating $\kappa^2=\xi\cdot\xi$ and using $\xi=\kappa e$, we find
$$
 \kappa'=\frac{\xi\cdot\xi'}{\kappa}
 =e\cdot(-\kappa D\nu\,e-\kappa^2\nu)=-\alpha\kappa.
$$
Hence
$$
 e'=\frac{\xi'}{\kappa}-\frac{\kappa'}{\kappa}e
 =-(\alpha e+\beta)-\kappa\nu+\alpha e
 =-\kappa\nu-\beta.
$$
The resulting equations are
\begin{equation}\label{eq:c2-moving-frame}
 \nu'=\xi,\quad \xi'=-D\nu\,\xi-\kappa^2\nu,\quad
 \kappa'=-\alpha\kappa,\quad e'=-\kappa\nu-\beta.
\end{equation}
The plane spanned by $\nu$ and $e$ is the osculating plane of the curve. The derivative of $\nu$ lies in this plane. The component of $e'$ perpendicular to the plane is $-\beta$, and hence $\beta$ measures its turning.

There is another way to see both parts of \eqref{eq:c2-frame}. Let $\sigma=\kappa^{-1}$ be the radius of curvature and $Q(x)=x+\sigma(x)e(x)$ the center of the osculating circle. The position vector has derivative $\nu$ along the trajectory. Therefore
\begin{equation}\label{eq:center-and-radius}
 \begin{aligned}
 \sigma'&=-\frac{\kappa'}{\kappa^2}=\alpha\sigma,\\
 Q'&=\nu+\sigma'e+\sigma e'
   =\nu+\alpha\sigma e-\sigma\kappa\nu-\sigma\beta
   =\sigma(\alpha e-\beta).
 \end{aligned}
\end{equation}
Squaring and using $e\perp\beta$ gives
\begin{equation}\label{eq:center-drift}
 |D\nu\,\xi|^2=\kappa^2|\alpha e+\beta|^2
 =\kappa^2(\alpha^2+|\beta|^2)=\kappa^4|Q'|^2.
\end{equation}
In particular, if $D\nu\,\xi$ vanishes along an arc of positive curvature, then $\alpha=\beta=0$ there. The center and radius are fixed. Moreover, $\nu'=\kappa e$ and $e'=-\kappa\nu$ keep both vectors in their initial plane, by uniqueness for this linear system. The arc is therefore circular.

The radius of curvature also describes the spacing between speed levels. Where $\kappa>0$, the gradient of $\log|Du|$ is $\kappa e$, whereas
$$
 D\left(\frac{u}{|Du|}\right)
 =\nu-\frac{u}{|Du|}\xi,\qquad
 \nu\cdot D\left(\frac{u}{|Du|}\right)=1.
$$
Thus, $\log|Du|$ and $|Du|^{-1}u$ have independent gradients. Along the arc $|Du|^{-1}u$ increases at unit rate, while motion in the direction $e$ changes $\log|Du|$ at rate $\kappa$, so an infinitesimal change $d\tau$ in $\tau=\log|Du|$ corresponds to a normal displacement of length $\sigma|d\tau|$.

By \eqref{eq:c2-moving-frame} and \eqref{eq:center-drift},
$$
 |D\nu\,\xi|^2=(\kappa')^2+\kappa^2|\beta|^2.
$$
To eliminate the derivative of the curvature, let us look formally at a power of $z=\kappa^2$. In the chain rule
$$
 \mathcal P(z^a)=a z^{a-1}\mathcal P z+a(a-1)z^{a-2}(z')^2,
$$
substituting \eqref{eq:c2-1} gives the coefficient of $(\kappa')^2$ as $[6a+4a(a-1)]z^{a-1}$, since $(z')^2=4z(\kappa')^2$. The only nonzero exponent for which it vanishes is $a=-\frac 1 2$. This gives exactly $z^a=\sigma$. The term due to the turning of the osculating plane remains. We justify the cancellation by changing the test function.

\begin{proposition}\label{prop:c2-reciprocal}
Under the assumptions of Theorem~\ref{thm:c2-bernstein}, on $\{|Du|>0,\ \kappa>0\}$ the radius of curvature satisfies
\begin{equation}\label{eq:c2-44}
 \mathcal P\sigma=-\frac1{\sigma}-3\sigma|\beta|^2
\end{equation}
in the test function sense.
\end{proposition}
\begin{proof}
Let $\phi$ touch $\sigma$ from above at a point of positive curvature. Near the point we have $\phi\ge\sigma>0$. The map $r\mapsto r^{-2}$ is decreasing for $r>0$, so $\phi^{-2}\le\sigma^{-2}=\kappa^2$, with equality at the point of contact. We can therefore use $\phi^{-2}$ as a lower test in Theorem~\ref{thm:c2-bernstein}.

We calculate its derivatives before evaluating at the contact point,
$$
 \begin{aligned}
 D(\phi^{-2})&=-2\phi^{-3}D\phi,\\
 (\phi^{-2})'&=-2\phi^{-3}\phi',\\
 (\phi^{-2})''&=6\phi^{-4}(\phi')^2-2\phi^{-3}\phi''.
 \end{aligned}
$$
The derivatives required in \eqref{eq:c2-operator} are continuous, and
$$
 \mathcal P(\phi^{-2})
 =-2\phi^{-3}\mathcal P\phi+6\phi^{-4}(\phi')^2.
$$
Along the trajectory through the contact point, $\phi-\sigma$ has a differentiable minimum. Hence $\phi'=\sigma'=\alpha\sigma$ there by \eqref{eq:center-and-radius}. Using \eqref{eq:center-drift} in the lower test inequality of Theorem~\ref{thm:c2-bernstein}, we get
$$
 \begin{aligned}
 -2\sigma^{-3}\mathcal P\phi+6\sigma^{-2}\alpha^2
 &\le 6|D\nu\,\xi|^2+2\kappa^4\\
 &=6\sigma^{-2}(\alpha^2+|\beta|^2)+2\sigma^{-4}.
 \end{aligned}
$$
Canceling $6\sigma^{-2}\alpha^2$ and multiplying by $-\frac{\sigma^3}{2}$ reverses the inequality and gives
$$\mathcal P\phi\ge-\sigma^{-1}-3\sigma|\beta|^2.$$
If $\phi$ touches from below, it is still positive on a sufficiently small neighborhood. Now $\phi^{-2}$ is an upper test for $\kappa^2$. With the same value of $\phi'$, we obtain 
$$\mathcal P\phi\le-\sigma^{-1}-3\sigma|\beta|^2.$$
\end{proof}

\subsection{The curvature estimate and the Liouville theorem}\label{sec:c2-consequences}

At an interior maximum of $|Du|$ with $Du\ne0$, we have $D|Du|=0$ and hence $\kappa=0$. We estimate the curvature at a point where the speed is only close to its upper bound. To work on a whole ball we use the nonvanishing theorem of Yu \cite[Theorem~1.1]{Y2006}, proved in the plane by Aronsson \cite[Theorem~6]{A1968}. For $C^4$ solutions in any dimension, see Evans \cite[Theorem~3.1]{E1993}.

\begin{theorem}\label{thm:classical-deficit}
Let $\Omega\subseteq\mathbb R^n$ be connected and open, and let $u\in C^2(\Omega)$ be a nonconstant solution of $\Delta_\infty u=0$. Then $|Du|>0$ throughout $\Omega$ by \cite[Theorem~1.1]{Y2006}. If $B_R(x_0)\subset\subset\Omega$ and $|Du|\le S$ on this ball for some $S>0$, then
\begin{equation}\label{eq:classical-deficit}
 R\kappa(x_0)\le 4\sqrt{1-\frac{|Du(x_0)|^2}{S^2}}.
\end{equation}
In particular,
\begin{equation}\label{eq:c2-cutoff-scaled}
 \sup_{B_R(x_0)}|D\log|Du||\le\frac4R
 \quad\text{whenever }B_{2R}(x_0)\subset\subset\Omega.
\end{equation}
\end{theorem}

\begin{proof}
\noindent{\bf Step 1: Choose a weight for the radius of curvature.}
By Yu's theorem \cite[Theorem~1.1]{Y2006}, $|Du|>0$. Suppose first that $|Du|<S$ on the ball. The right hand side of \eqref{eq:c2-44} contains the negative term $-\sigma^{-1}$. When the radius is small, this term is large in absolute value. We use it in a comparison from below, to prevent the radius from becoming too small in the interior.

To obtain the improvement at points of nearly maximal speed, we first look for a positive function $b\in C^1((0,S))$ with $\lim_{z\to S^-}b(z)=0$ such that the weighted radius $\rho=b(|Du|)\sigma$ satisfies the same equation as $\sigma$. Indeed, a lower bound $\rho(x_0)\ge cR$ with $c>0$ independent of the speed would give $\kappa(x_0)\le b(|Du(x_0)|)/(cR)$, which tends to zero as $|Du(x_0)|$ approaches $S$. We work where $\kappa>0$ during this calculation.

Since $|Du|$ is constant along each trajectory, both arclength derivatives of $b(|Du|)$ vanish, while its spatial derivative need not vanish. Thus, writing $b'$ for the ordinary derivative of $b$, we have
$$
 \begin{aligned}
 D(b(|Du|))&=b'(|Du|)D|Du|
            =|Du|b'(|Du|)\xi,\\
 \mathcal P(b(|Du|))&=\xi\cdot D(b(|Du|))
                     =|Du|b'(|Du|)\kappa^2.
 \end{aligned}
$$
Let $\phi$ be an upper test for $\rho$. Then $b(|Du|)^{-1}\phi$ touches $\sigma$ from above, since $b(|Du|)>0$. The quotient is an admissible test. Indeed, the denominator is $C^1$ and constant along the flow, so both arclength derivatives act only on the numerator. For the spatial derivative we use the quotient rule. Thus,
$$
 \begin{aligned}
 \left(\frac{\phi}{b(|Du|)}\right)''
    &=\frac{\phi''}{b(|Du|)},\\
 \xi\cdot D\left(\frac{\phi}{b(|Du|)}\right)
    &=\frac{\xi\cdot D\phi}{b(|Du|)}
       -\frac{\phi}{b(|Du|)^2}|Du|b'(|Du|)\kappa^2.
 \end{aligned}
$$
By Proposition~\ref{prop:c2-reciprocal}, the sum of these two expressions at the contact point is at least $-\sigma^{-1}-3\sigma|\beta|^2$. Multiplying by $b(|Du|)$ and using $b(|Du|)^{-1}\phi=\sigma$ there, we obtain
\begin{equation}\label{eq:weight-comparison}
 \begin{aligned}
 \mathcal P\phi
 &\ge -\frac{b(|Du|)}{\sigma}-3b(|Du|)\sigma|\beta|^2
       +\sigma |Du|b'(|Du|)\kappa^2\\
 &=\frac{|Du|b'(|Du|)-b(|Du|)}{\sigma}-3\rho|\beta|^2 ,
 \end{aligned}
\end{equation}
since $\sigma\kappa^2=\sigma^{-1}$. The same division of a lower test gives the reverse inequality.

Since $\rho=b(|Du|)\sigma$, the first term in the last line of \eqref{eq:weight-comparison} equals $-\rho^{-1}$ provided that
$$
 zb'(z)-b(z)=-\frac1{b(z)},\qquad\text{for any }0<z<S.
$$
Multiplying by $2b(z)$ gives $z(b^2)'=2(b^2-1)$, or equivalently
$$
 \frac{d}{dz}\left(\frac{b(z)^2-1}{z^2}\right)
 =\frac{z(b^2)'(z)-2(b(z)^2-1)}{z^3}=0.
$$
The constant is $-S^{-2}$ by the boundary condition at $S$. Taking the positive square root gives the desired weight. We have thus proved that
\begin{equation}\label{eq:c2-weighted-radius}
 \rho=\sigma\sqrt{1-\frac{|Du|^2}{S^2}},\qquad
 \mathcal P\rho=-\frac1\rho-3\rho|\beta|^2
\end{equation}
in the test function sense wherever $\kappa>0$.

\medskip
\noindent{\bf Step 2: Compare the weighted radius with a quadratic function.}
Following the cutoff argument of Evans \cite[pp.~7--8, (34)--(35)]{E1993}, we look for a maximum of a quantity which vanishes on the boundary. We choose the cutoff so that, at this maximum, it gives a lower test for $\rho$.
To avoid any assumption on $\partial B_R(x_0)$, fix $0<r<R$ and consider $r^{-1}u(x_0+rx)$ on $\overline B_1$. Its gradient is $Du(x_0+rx)$ and its Hessian is $rD^2u(x_0+rx)$. It solves the same equation, its speed has the same upper bound, and its curvature is $r\kappa(x_0+rx)$ by \eqref{eq:energy-curvature-fields}. We use $u$ also for this rescaled function in the next calculation.

Take
$$
 f(x)=1-|x|^2,\qquad
 Z=\max_{\overline B_1}
      \frac{f(x)\kappa(x)}{\sqrt{1-S^{-2}|Du(x)|^2}}.
$$
The quotient is continuous on the closed ball, including at points of zero curvature. This is why we maximize the reciprocal of the weighted radius multiplied by $f$. If $Z=0$, the curvature vanishes throughout $B_1$. Otherwise, since $f=0$ on $\partial B_1$, the maximum occurs at an interior point $x$ with $\kappa(x)>0$. Near this point the inequality $\rho^{-1}f\le Z$ reads $Z^{-1}f\le\rho$, with equality at $x$. Hence $Z^{-1}f$ is a lower test for $\rho$. We get from \eqref{eq:c2-weighted-radius}
\begin{equation}\label{eq:cutoff-contact}
 \frac{\mathcal P f}{Z}\le-\frac1\rho-3\rho|\beta|^2
 \le-\frac{Z}{f}
 \quad\text{at }x.
\end{equation}
Since $Df=-2x$ and $D^2 f=-2I$, \eqref{eq:classical-P-coordinates} gives
$$
 \mathcal P f=-2|\nu|^2-4\xi\cdot x=-2-4\xi\cdot x.
$$
At the maximum, $f|\xi|=f\kappa=Z\sqrt{1-S^{-2}|Du|^2 }\le Z$. Multiplying \eqref{eq:cutoff-contact} by $Zf>0$ therefore gives
$$
 Z^2\le -f\mathcal P f=2(1-|x|^2)+4 f\xi\cdot x
 \le 2(1-|x|^2)+4|x|Z.
$$
Completing the square, $(Z-2|x|)^2\le 2+2|x|^2$. It follows that $Z\le2|x|+\sqrt{2+2|x|^2}\le4$.

Since $f(0)=1$, evaluating the quotient at the origin and undoing the dilation gives
$$
 r\kappa(x_0)\le4\sqrt{1-\frac {|Du(x_0)|^2}{S^{2}} }.
$$
Let $r\to R^-$. If we only know $|Du|\le S$, we may use $S+\epsilon $ throughout the argument and then let $\epsilon \to0^+$. This proves \eqref{eq:classical-deficit}.

Finally, for $x\in B_R(x_0)$ we have $\overline B_R(x)\subset\subset B_{2R}(x_0)$, since $|x-x_0|<R$. Using the maximum of $|Du|$ on this closed ball as the upper bound in \eqref{eq:classical-deficit} gives $\kappa(x)\le\frac 4 R$. Taking the supremum proves \eqref{eq:c2-cutoff-scaled}.
\end{proof}

Under the assumptions of Theorem~\ref{thm:classical-deficit}, we can compare our estimate with the planar argument of Aronsson \cite[Theorem~5]{A1968}. Let $[x,y]\subset\subset\Omega$ and set $d=\operatorname{dist}([x,y],\partial\Omega)$, with $d=\infty$ if $\Omega=\mathbb R^n$. For every $0<r<d$ the closed ball of radius $r$ about each point of the segment is contained in $\Omega$. Applying \eqref{eq:classical-deficit} at the center of each such ball with $S$ the maximum of $|Du|$ on the ball gives $\kappa\le 4 r^{-1}$ along the segment. Integrating $D\log|Du|$ along the segment and letting $r$ increase to $d$ gives, with the convention $1/\infty=0$,
$$
 \left|\log\frac{|Du(x)|}{|Du(y)|}\right|
 \le\frac{4|x-y|}{d}.
$$
Aronsson estimates the variation of the logarithm by integrating the curvature over a family of planar streamlines. The pointwise estimate \eqref{eq:classical-deficit} works in every dimension.

Aronsson \cite[Theorem~9]{A1968} proved the following Liouville theorem for $n=2$. Yu \cite[Remark~2.3]{Y2006} pointed out the implication of Evans's estimate for $C^4$ solutions.

\begin{corollary}\label{cor:c2-cone-liouville}
Let $n\ge2$ and let $u\in C^2(\mathbb R^n)$ satisfy $\Delta_\infty u=0$.
Then $u$ is affine. In particular, if
$$
 u(0)=0,\qquad u(x)-x_n=o(|x|)\quad\text{as }|x|\to\infty,
$$
then $u=x_n$.
\end{corollary}
\begin{proof}
We may assume that $u$ is nonconstant. For each $x$, we have $\kappa(x)\le 4 R^{-1}$ for every $R>0$ by \eqref{eq:c2-cutoff-scaled}. Hence $\kappa\equiv0$ and $|Du|$ is a positive constant $L$. In particular $u$ is globally $L$-Lipschitz.
Fix $x$. The unit speed trajectory through $x$ exists for all $s\in\mathbb R$ since its velocity is bounded. Its curvature is zero, so $Y_s(x)=x+s\nu(x)$. Along this line we have
\begin{equation}\label{eq:difference-identity}
 u(x+s\nu(x))-u(x)=s|Du(x)|\qquad \text{for any } \ s\in\mathbb R.
\end{equation}
The function $y\mapsto L^{-1}(u(x+y)-u(x))$ is $1$-Lipschitz and equals $s$ at $y=s\nu(x)$ for all real $s$. Thus it attains its Lipschitz bound on an entire line. The argument of Crandall and Evans \cite[pp.~126--127, (14)]{CE2001} therefore gives $u(x+y)-u(x)=L\nu(x)\cdot y$ for every $y\in\mathbb R^n$. The condition $u(0)=0$ fixes the constant term, and the limit of $r^{-1}u(r\omega)$ as $r\to\infty$ for every unit vector $\omega$ fixes the slope to be $e_n$.
\end{proof}

Crandall and Evans \cite[remark after (15), p.~127]{CE2001} trace this argument to a more general result of Crandall, Evans and Gariepy \cite{CEG2001}. The two ends of the line in \eqref{eq:difference-identity} give the upper and lower comparisons in \cite[(14)]{CE2001}. We will apply the same idea with quadratic costs in Section~\ref{sec:quadratic-envelopes}.

\subsection{Flatness and a uniform estimate for the gradient}\label{sec:classical-flatness}

The function $|x|$ illustrates the difficulty in going from the curvature of the trajectories to the variation of the whole gradient. Even straight trajectories can point in different directions. We first compare a trajectory with a fixed line when the function is close to an affine function, and then compare curves with one common endpoint to estimate the change of the gradient between two nearby points. Our aim is to estimate this change without a bound on the full Hessian.

Write $\osc_E u=\sup_Eu-\inf_Eu$ and
$$
 [g]_{C^{0,\alpha}(E)}
 =\sup_{\substack{x,y\in E\\x\ne y}}\frac{|g(x)-g(y)|}{|x-y|^\alpha}.
$$
In this subsection, unless we specify its dependence, $C$ denotes an absolute constant. Its value may change from line to line.

\begin{theorem}\label{thm:classical-flatness}
Let $u$ be a $C^2$ solution of $\Delta_\infty u=0$ in $B_1$ with
$$
 \sup_{B_1}|u(x)-x_n-b|\le\delta,\qquad\text{with } \ 0\le\delta\le1,
$$
for some $b\in\mathbb R$. Then in $B_{\frac12}$,
\begin{equation}\label{eq:classical-flatness}
 \big||Du|-1\big|+|\partial_nu-1|\le C\delta,\qquad
 |Du-e_n|\le C\sqrt\delta ,
\end{equation}
and
\begin{equation}\label{eq:classical-flat-holder}
 [Du]_{C^{0,\frac12}\big(B_{1/2}\big)}\le C\delta^{\frac14}.
\end{equation}
Without the flatness assumption, every bounded $C^2$ solution in $B_{2R}$ satisfies
\begin{equation}\label{eq:classical-holder}
 [Du]_{C^{0,\frac12}\big(B_{R/2}\big)}\le C R^{-\frac32}\osc_{B_{2R}}u.
\end{equation}
The same absolute constant $C$ works in \eqref{eq:classical-flatness}--\eqref{eq:classical-holder} in every dimension $n\ge2$.
\end{theorem}

The different orders of the longitudinal and transverse estimates in \eqref{eq:classical-flatness} occur also in the planar work of Evans and Savin \cite[Theorem~5.2(ii), (5.3)]{ES2008}. They assume flatness on a thin rectangle and estimate the gradient in the smaller rectangle for viscosity solutions. For a one-sided flatness estimate for solutions of the regularized equation, see Evans and Smart \cite[Theorem~2.2, (2.11)--(2.12), p.~293]{ES2011}. Here we use flatness on a ball and the geometry of classical solutions in arbitrary dimension.

\begin{proof}[Proof of Theorem~\ref{thm:classical-flatness}]
If $\delta=0$, then $u=x_n+b$ and $Du=e_n$. If $u$ is constant, the function $u-x_n-b$ has oscillation $2$ in $B_1$, so $2\le 2\delta$. This forces $\delta=1$ and both estimates under the flatness assumption hold. Thus in proving the flatness estimates we may assume that $\delta>0$ and $u$ is nonconstant.

\medskip
\noindent{\bf Step 1: The speed bound and the two derivatives of the error.}
We first need an upper bound for the speed with an error of order $\delta$. Through each $x\in B_{\frac 7 8}$, we follow the gradient trajectory for arclength $\frac 1 8$ in both directions. Indeed, $|Du|>0$ by Theorem~\ref{thm:classical-deficit}, and $|Y_s(x)-x|\le |s|$ keeps the arc in $\overline B_{\frac18}(x)\subset\subset B_1$. The difference of $u$ between the endpoints is $\frac{|Du(x)|} 4$, whereas their last coordinates differ by at most $\frac 14$. Indeed, writing the two endpoints as $Y_{\pm \frac 18}(x)$, we find
$$
 \begin{aligned}
 \frac1 4 |Du(x)|
 &=\int_{-\frac 1 8}^{\frac 18} Du(Y_s(x))\cdot\nu(Y_s(x))\,ds =u(Y_{\frac 1 8}(x))-u(Y_{-\frac 1 8}(x))\\
 &\le \big(Y_{\frac 1 8}(x)-Y_{-\frac 18}(x)\big)\cdot e_n+2\delta
 \le\frac 1 4+2\delta.
 \end{aligned}
$$
Here we used constancy of the speed on the arc in the first equality and bounded the chord by the length of the arc in the last inequality. Thus, 
$|Du|\le1+8\delta$ in $B_{\frac 78}$.

Set $S=1+9\delta$. We would like to bound both the deficit in the squared speed and the squared error in the gradient. Both are nonnegative there, and expanding 
$$|Du-e_n|^2=|Du|^2+1-2\partial_nu$$
shows why one adds them. Their sum
$$
 E:=S^2-|Du|^2+|Du-e_n|^2=S^2+1-2\partial_nu
$$
can be integrated along a vertical line using only the flatness assumption. 

To see how this controls the deficit at a point, we apply \eqref{eq:classical-deficit} with radius $\frac 1{16}$. More precisely, for $x\in B_{\frac{13}{ 16}}$, the ball of this radius centered at $x$ is contained in $B_{\frac 78}$, where $|Du|<S$. Since $S^{-1}|Du|^2\le S\le10$, the estimate \eqref{eq:classical-deficit} gives
\begin{equation}\label{eq:flat-acceleration}
 |D^2u\,Du|=|Du|^2\kappa
 \le 64\,\frac{|Du|^2}{S}\sqrt{S^2-|Du|^2}
 \le 640\sqrt{S^2-|Du|^2}.
\end{equation}
We can differentiate the deficit along a vertical line and the sum along a trajectory without estimating the whole Hessian. In fact
$$
 \begin{aligned}
 \partial_n(S^2-|Du|^2)
  &=-2\sum_{i=1}^n u_{x_i}u_{x_i x_n}=-2D^2u\,Du\cdot e_n,\\
 Du\cdot DE
  &=-2\sum_{i=1}^n u_{x_i}u_{x_n x_i}=-2D^2u\,Du\cdot e_n.
 \end{aligned}
$$
The derivatives agree by symmetry of $D^2u$. Since $D^2u\,Du\cdot Du=0$, their common value is $-2D^2u\,Du\cdot(e_n-Du)$.
The square root in \eqref{eq:flat-acceleration} now allows us to estimate this product by the sum of the two errors. Indeed,
\begin{equation}\label{eq:classical-two-curves}
 |\partial_n(S^2-|Du|^2)|=|Du\cdot DE|
 \le 1280\sqrt{S^2-|Du|^2}\,|Du-e_n|\le 640E,
\end{equation}
where in the last inequality  we employed the arithmetic-geometric mean inequality for $S^2-|Du|^2$ and $|Du-e_n|^2$. 

We will use \eqref{eq:classical-two-curves} twice, first to control the variation of the deficit on a vertical segment, then to control the variation of $E$ along a gradient trajectory.

\medskip
\noindent{\bf Step 2: Control the speed deficit on a vertical segment.}
Fix $x\in B_{\frac34}$ and $r=256^{-1}$. Both $x+te_n$ and $X_t(x)$ belong to $B_{\frac{13}{16}}$ for $0\le t\le r$, since the speed of each curve up to a possible first exit is at most $9$ and $9r<\frac{13}{16}-\frac 3 4$. On the vertical line we have
$$
 \begin{aligned}
 \int_0^r E(x+te_n)\,dt
 &=(S^2+1)r-2\int_0^r \frac d{dt}u(x+te_n)\,dt\\
 &=(S^2-1)r-2\big(u(x+re_n)-u(x)-r\big)\\
 &\le (18\delta+81\delta^2)r+4\delta\le C\delta.
 \end{aligned}
$$
Indeed, the difference in parentheses is the change of $u-x_n-b$ between the endpoints, so its absolute value is at most $2\delta$.

We need a pointwise bound at the initial point. For each $0\le t\le r$, integration of \eqref{eq:classical-two-curves} backwards along the segment gives
$$
 \begin{aligned}
 S^2-|Du(x)|^2
 &\le S^2-|Du(x+te_n)|^2+C\int_0^t E(x+se_n)\,ds\\
 &\le E(x+te_n)+C\int_0^r E(x+se_n)\,ds.
 \end{aligned}
$$
Averaging in $t$ therefore yields
\begin{equation}\label{eq:vertical-deficit}
 0\le S^2-|Du(x)|^2
 \le \left(\frac1r+C\right)\int_0^r E(x+te_n)\,dt\le C\delta ,
\end{equation}
where $r$ is a fixed number. It follows that
$$
 \big||Du(x)|-1\big|
 =\frac{\big||Du(x)|^2-1\big|}{|Du(x)|+1}
 \le (S^2-|Du(x)|^2)+(S^2-1).
$$
Together with \eqref{eq:flat-acceleration} and \eqref{eq:vertical-deficit}, this proves that in $B_{\frac 34}$
\begin{equation}\label{eq:flat-speed-control}
 S^2-|Du(x)|^2\le C\delta,\qquad
 \big||Du(x)|-1\big|\le C\delta,\qquad |D^2u(x)\,Du(x)|\le C\sqrt\delta.
\end{equation}

\medskip
\noindent{\bf Step 3: Control the gradient error along a trajectory.}
To estimate $E$ itself at $x$, we need to integrate in the direction $Du$ by \eqref{eq:classical-two-curves}. Along this trajectory $|Du|$ is constant, and
$$
 \frac d{dt}\big(u(X_t(x))-X_t(x)\cdot e_n\big)
 =|Du(x)|^2-\partial_nu(X_t(x)).
$$
Thus, integrating the identity
$$
 E(X_t(x))=S^2+1-2|Du(x)|^2+
 2\frac d{dt}\big(u(X_t(x))-X_t(x)\cdot e_n\big)
$$
gives
$$
 \int_0^r E(X_t(x))\,dt
 \le r\big(2(S^2-|Du(x)|^2)-(S^2-1)\big)+4\delta\le C\delta.
$$
Here the endpoint contribution is at most $4\delta$ by flatness. The first term requires a lower bound for $|Du(x)|^2$. This is why we first estimated the deficit on the vertical segment in \eqref{eq:vertical-deficit}.

Now $\frac d{dt}E(X_t(x))=DE(X_t(x))\cdot Du(X_t(x))$. Hence the second use of \eqref{eq:classical-two-curves} gives
$$
 E(x)\le E(X_t(x))+C\int_0^r E(X_s(x))\,ds\qquad \text{ for any} \ 0\le t\le r.
$$
Averaging over $t$ gives 
$$E(x)\le \left(\frac1r+C\right)\int_0^r E(X_t(x))\,dt\le C\delta.$$ Since $|Du-e_n|^2\le E$ and $2(\partial_nu-1)=S^2-1-E$, this proves \eqref{eq:classical-flatness}  on $B_{\frac 3 4}$.

\medskip
\noindent{\bf Step 4: A Taylor remainder from two curves with a common endpoint.}
We now show how to estimate the variation of $Du$ between two nearby points from the bounds
$$
 |Du|\le S,\qquad |D^2u\,Du|\le A\qquad\text{in }B_{\frac 3 4},
$$
where now $S>0$ and $A\ge0$ are any bounds of this form. The second inequality bounds the acceleration of each gradient trajectory and, at the same time, the gradient of $\frac 1 2|Du|^2$. We will use it in both ways.

For any $C^1$ curve $\Gamma$ we have
$$
 \frac d{dt}u(\Gamma)=Du(\Gamma)\cdot\dot\Gamma
 \le\frac12|\dot\Gamma|^2+\frac12|Du(\Gamma)|^2 ,
$$
since the difference between the right and left sides is $\frac12|\dot\Gamma-Du(\Gamma)|^2$. In particular, we have equality along the gradient flow. Here we need the time parameter for which $\dot X_t=Du(X_t)$. A unit speed parametrization gives equality only at points where $|Du|=1$. To compare the values at $x$ and $x+h$, start a curve at each point and require the two curves to meet at time $T$. We keep the gradient trajectory from $x$ and let the displacement of the other curve decrease linearly from $h$ to zero. In this way the two velocities differ by a constant vector. For $x\in B_{\frac 1 2}$, $|h|\le\frac 18$ and $0<T\le(8S)^{-1}$, take
$$
 \Gamma(t)=X_t(x)+\left(1-\frac t T\right)h,\qquad\text{for any } 0\le t\le T.
$$
We have $|X_t(x)-x|\le St\le\frac 1 8$ up to time $T$, since the trajectory cannot exit $B_{\frac 3 4}$ within this distance. Adding a vector of length at most $\frac 1 8$ keeps $\Gamma$ in $B_{\frac 34}$ as well. Integrating on the two curves gives
\begin{equation}\label{eq:action-paths}
 \begin{aligned}
 u(X_T(x))-u(x+h)
 &\le\frac12\int_0^T\!\left(\left|\dot X_t(x)-\frac{h}{T}\right|^2+|Du(\Gamma(t))|^2\right)\,dt,\\
 u(X_T(x))-u(x)
 &=\frac12\int_0^T\!\big(|\dot X_t(x)|^2+|Du(X_t(x))|^2\big)\,dt.
 \end{aligned}
\end{equation}
When we subtract the equality in \eqref{eq:action-paths} from the inequality, the common terminal value cancels. To isolate the term linear in $h$, we expand
$$
 \left|\dot X_t(x)-\frac hT\right|^2-|\dot X_t(x)|^2
 =-2\dot X_t(x)\cdot \frac h T+\frac{|h|^2}{T^2}.
$$
Consequently, 
\begin{equation}\label{eq:action-integrals}
 u(x)-u(x+h)\le \frac{|h|^2}{2T}-\frac1T\int_0^T\dot X_t(x)\cdot h\,dt +\frac12\int_0^T
\big(|Du(\Gamma(t))|^2-|Du(X_t(x))|^2\big)\,dt.
\end{equation}
In the first integral in \eqref{eq:action-integrals} we replace the average velocity by the initial velocity $Du(x)$. Since $\ddot X_t(x)=D^2u(X_t(x))Du(X_t(x))$, we have
$$
 |\dot X_t(x)-Du(x)|\le\int_0^t|\ddot X_s(x)|\,ds\le At,
$$
and hence
$$
 \left|\frac 1 T\int_0^T\dot X_t(x)\cdot h\,dt-Du(x)\cdot h\right|
 \le\frac{|h|}{T}\int_0^T At\,dt=\frac{AT|h|}{2}.
$$
For the second integral in \eqref{eq:action-integrals}, the segment joining $X_t(x)$ to $\Gamma(t)$ lies in $B_{\frac 34}$. Since $D\big(\frac12|Du|^2\big)=D^2u\,Du$, integration along this segment gives
$$
 \frac12\big||Du(\Gamma(t))|^2-|Du(X_t(x))|^2\big|
 \le A|\Gamma(t)-X_t(x)|=A\left(1-\frac t T\right)|h|.
$$
Its integral is at most $A|h|\big(T-\frac T2\big)=\frac 1 2AT|h|$.

Writing $R_x(h)=u(x+h)-u(x)-Du(x)\cdot h$, we have proved
$$
 -R_x(h)\le \frac{|h|^2}{2T}+AT|h|.
$$
For $-u$ the velocity is reversed, the two bounds $S,A$ are unchanged, and the remainder is $-R_x(h)$. Applying the argument along the flow of $-Du$ thus bounds $R_x(h)$ from above as well. Thus for every $0<T\le(8S)^{-1}$,
$$
 |R_x(h)|\le\frac{|h|^2}{2T}+AT|h|.
$$
To balance the two errors, we would like to choose $AT^2=|h|$. The curves also have to stay in the ball. Thus for $h\ne0$, we take 
$$T=\min\{(8S)^{-1},\sqrt{A^{-1}|h|}\},$$
omitting the second choice if $A=0$. To check the choice, when $T=(8S)^{-1}$ we have $AT^2\le |h|$, whence the two terms sum to at most $3|h|^2(2T)^{-1}=12S|h|^2$. When $T=\sqrt{A^{-1}|h|}$ their sum is $\frac32\sqrt A\,|h|^{\frac 3 2}$. For $h=0$ the remainder vanishes. In all cases we obtain
\begin{equation}\label{eq:classical-action}
 |R_x(h)|\le 12\big(S|h|^2+\sqrt A\,|h|^{\frac3 2}\big).
\end{equation}

\medskip
\noindent{\bf Step 5: Compare the slopes at two points.}
For $x,y\in B_{\frac12}$ with $0<d=|y-x|\le\frac1 {16}$ and any unit vector $\omega$, we now compare the expansions at $x$ and $y$ at the common point $y+d\omega$. Set $h=y-x$. Since $|h+d\omega|\le2d\le \frac 1 8$, we can use all three remainders in
$$
 \begin{aligned}
 u(y+d\omega)-u(y)
 &=Du(x)\cdot d\omega+R_x(h+d\omega)-R_x(h)\\
 &=Du(y)\cdot d\omega+R_y(d\omega).
 \end{aligned}
$$
The first line comes from subtracting the expansions of $u(y+d\omega)$ and $u(y)$ about $x$. Rearranging gives
$$
 d(Du(y)-Du(x))\cdot\omega=R_x(h+d\omega)-R_x(h)-R_y(d\omega).
$$
Applying \eqref{eq:classical-action} to each of these three remainders bounds the absolute value of their signed sum by $72(Sd^2+\sqrt A\,d^{\frac 3 2})$. Indeed, the three increments have lengths at most $2d,d,d$, respectively, and $12(2^{\frac32}+1+1)\le12(4+1+1)=72$. We now divide by $d$ and use
$$
 \sup_{|\omega|=1}|(Du(y)-Du(x))\cdot\omega|=|Du(y)-Du(x)|.
$$
Thus, we recover the full norm without summing over coordinate directions, and obtain
\begin{equation}\label{eq:classical-slope-modulus}
 |Du(y)-Du(x)|\le 72\big(Sd+\sqrt{A d}\big).
\end{equation}
For $d>\frac1{16}$, the same estimate follows from $|Du(y)-Du(x)|\le2S\le32Sd$.

\medskip
\noindent{\bf Step 6: The two H\"older estimates.}
In the flat case, \eqref{eq:flat-speed-control} and the bound 
$$|Du|\le1+8\delta$$
allow us to take $S\le C$ and $A\le C\sqrt\delta$. The term $Sd$ in \eqref{eq:classical-slope-modulus} reaches the order of the flatness bound $C\sqrt\delta$ at the scale $d=\sqrt\delta$. If $d\le\sqrt\delta$, \eqref{eq:classical-slope-modulus} yields
$$
 \frac{|Du(y)-Du(x)|}{\sqrt d}\le C(\sqrt d+\delta^{\frac 14})\le C\delta^{\frac 1 4}.
$$
If $d>\sqrt\delta$, \eqref{eq:classical-flatness} at the two points gives
$$
 \frac{|Du(y)-Du(x)|}{\sqrt d}
 \le\frac{|Du(y)-e_n|+|Du(x)-e_n|}{\sqrt d}
 \le C\frac{\sqrt\delta}{\delta^{\frac 1 4}}=C\delta^{\frac 1 4}.
$$ This proves \eqref{eq:classical-flat-holder}.

For a nonconstant solution in $B_2$, following the unit field for arclength $\frac 12$ in both directions from each point in $B_1$ gives $S=\sup_{B_1}|Du|\le\osc_{B_2}u$. Indeed the total arclength is one, so the increase in $u$ between the endpoints is exactly the speed at the center of the arc. For $x\in B_{\frac3 4}$ apply \eqref{eq:classical-deficit} on $B_{\frac 1 4}(x)\subset\subset B_1$ to get $\kappa(x)\le 4\times\big(\frac 1 4\big)^{-1}=16$. Hence, $|D^2u\,Du|=|Du|^2\kappa\le16S^2$. With this choice of $A$, \eqref{eq:classical-slope-modulus} gives
$$
 |Du(y)-Du(x)|\le CS(d+4\sqrt d)\le CS\sqrt d ,
$$
since $d\le1$. This proves \eqref{eq:classical-holder} for $R=1$, also for a constant solution.

Finally put $v(z)=u(Rz)$. Then $Dv(z)=RDu(Rz)$ and $D^2v(z)=R^2D^2u(Rz)$, so $\Delta_\infty v(z)=R^4\Delta_\infty u(Rz)=0$. For $x=Rz$, $y=Rz'$ with $z\ne z'$ we have
$$
 \frac{|Dv(z)-Dv(z')|}{|z-z'|^{\frac 1 2}}
 =R^{\frac 3 2}\frac{|Du(x)-Du(y)|}{|x-y|^{\frac 1 2}}.
$$
Taking the supremum for $z,z'\in B_{\frac 1 2}$ and using $\osc_{B_2}v=\osc_{B_{2R}}u$, we obtain \eqref{eq:classical-holder}.
\end{proof}

\subsection{The planar hodograph and inverse curvature flow}\label{sec:hodographs}

We relate Aronsson's planar hodograph \cite[Lemma~2, pp.~401--402]{A1968} to the support function of the streamlines. The link is the change in $u$ per unit turn of the tangent.

Let $u$ be a $C^2$ infinity-harmonic function in a planar domain. The speed $|Du|$ is constant along a gradient trajectory. Where the trajectory bends, we can use the speed to distinguish nearby trajectories and the angle of $Du$ to locate a point on each one.

To see this, work near a point where $Du\ne0$ and $\kappa>0$. Locally we can choose a $C^1$ angle $\theta$ for the unit tangent $\nu=|Du|^{-1}Du$. By \eqref{eq:energy-curvature-fields} and \eqref{eq:energy-curvature}, the vector $\xi=D\log|Du|$ is perpendicular to $\nu$ and has length $\kappa$. Thus we can write
$$
 \nu=(\cos\theta,\sin\theta),\qquad
 \nu^\perp=(-\sin\theta,\cos\theta),\qquad
 \xi=\epsilon \kappa\nu^\perp,\qquad \text{with } \ \epsilon \in\{-1,1\}.
$$
The sign $\epsilon $ is constant on a sufficiently small neighborhood by continuity. If $s$ denotes arclength along the trajectory, then
$$
 \nu^\perp\frac{d\theta}{ds}=\frac{d\nu}{ds}=\xi
       =\epsilon \kappa\nu^\perp,\qquad
 \frac{d\theta}{ds}=\epsilon \kappa.
$$
Across the trajectory, $D|Du|=|Du|\xi$ is nonzero. Thus $|Du|$ varies in the normal direction while $\theta$ varies along the trajectory. Equivalently, the gradient map is locally invertible. Indeed, in the orthonormal frame $(\nu,\nu^\perp)$ the first column of the Hessian is given by
$$
 D^2u\,\nu=D|Du|=\epsilon  |Du|\kappa\nu^\perp.
$$
By symmetry,
\begin{equation}\label{eq:planar-determinant}
 D^2u=\begin{pmatrix}0&\epsilon  |Du|\kappa\\
               \epsilon  |Du|\kappa& D^2u[\nu^\perp,\nu^\perp]\end{pmatrix},
 \qquad \det D^2u=-|Du|^2\kappa^2<0.
\end{equation}

We can now use a point $p$ in the gradient plane as the independent variable. Denote the local inverse of $Du$ by $X$, and define the local Legendre transform by
$$
 Du(X(p))=p,\qquad \Psi(p)=p\cdot X(p)-u(X(p)).
$$
The Hessian $D^2u$ is indefinite. Only local invertibility is needed for the identities in \cite[pp.~401--402]{A1968},
\begin{equation}\label{eq:hodograph-dual}
 D_p\Psi=X,\qquad D_p^2\Psi=D_pX=(D^2u(X))^{-1}.
\end{equation}

The first column of $D^2u$ in \eqref{eq:planar-determinant} already tells us the second column of its inverse. Multiplying $D^2u\,\nu=\epsilon  |Du|\kappa\nu^\perp$ by $D_p^2\Psi$, we find
\begin{equation}\label{eq:planar-tangential-column}
 D_p^2\Psi\,\nu^\perp=\frac{\epsilon }{|Du|\kappa}\nu,
 \qquad D_p^2\Psi[\nu^\perp,\nu^\perp]=0.
\end{equation}
Here and below all quantities in physical space are evaluated at $X(p)$.

Aronsson uses polar coordinates with the negative logarithm of the speed as the time variable,
$$
 \varrho=-\log|p|,\qquad
 p=e^{-\varrho}\nu(\theta),\qquad
 \psi(\varrho,\theta)=\Psi(e^{-\varrho}\nu(\theta)).
$$
Since $u\in C^2$, $Du\ne0$ and $\det D^2u\ne0$ on the patch, Aronsson's lemma and its proof \cite[Lemma~2, pp.~401--402]{A1968} give smoothness and the heat equation
\begin{equation}\label{eq:hodograph-heat}
 \psi_{\theta\theta}=\psi_\varrho=-p\cdot X.
\end{equation}
The last equality follows from $p_\varrho=-p$ and \eqref{eq:hodograph-dual}. The variable $\varrho$ increases as the speed decreases.

We also write $X$ for the inverse map in the coordinates $(\varrho,\theta)$. To recover the value of $u$ at $X$, we use the definition of $\Psi$ and \eqref{eq:hodograph-heat},
$$
 U(\varrho,\theta):=u(X)=p\cdot X-\psi=-\psi_\varrho-\psi.
$$
Both $U$ and $U_\theta$ solve the heat equation since differentiation commutes with $\partial_\varrho-\partial_{\theta\theta}$. To interpret $U_\theta$, keep the speed fixed. By \eqref{eq:planar-tangential-column} we have
$$
 X_\theta=D_pX\,p_\theta=e^{-\varrho}D_p^2\Psi\,\nu^\perp
 =\frac{\epsilon }{\kappa}\nu,\qquad
 U_\theta=Du(X)\cdot X_\theta
 =\frac{\epsilon  e^{-\varrho}}{\kappa}.
$$
We have thus obtained
\begin{equation}\label{eq:planar-heat-ratio}
 X_\theta=\frac{\epsilon \nu}{\kappa},
 \qquad V:=\epsilon  U_\theta=\frac{e^{-\varrho}}{\kappa}>0,
 \qquad V_\varrho=V_{\theta\theta}.
\end{equation}
A turn through $d\theta$ moves the point a signed arclength $\epsilon \kappa^{-1}\,d\theta$ along the trajectory. The function $V$ measures the change in $u$ per unit turn, in absolute value.

For the motion of the arcs of constant speed we use Moser's description by inverse curvature flow \cite[pp.~2125--2127, (2)--(5)]{Moser2022}. The outward normal is $N=-\epsilon\nu^\perp$, pointing away from the center of curvature. In physical space $\varrho(x)=-\log|Du(x)|$ and $D\varrho=-\xi=\kappa N$. Differentiating $\varrho(X(\varrho,\theta))=\varrho$ at fixed $\theta$ gives
$$
 1=D\varrho(X)\cdot X_\varrho=\kappa N\cdot X_\varrho.
$$
Thus the normal speed of the arcs is $\kappa^{-1}$.

Let $h=X\cdot N$ be the support function. We use the standard formulas for a locally strictly convex arc, with $\theta$ the angle of $\nu$ and $N_\theta=\epsilon\nu$. See Chow and Tsai \cite{CT1996} for the support function formulation of the flow and Urbas \cite[p.~639, (2.4)]{Urbas1999} for the radius of curvature. With our choice of orientation, the formulas in Xu \cite[(1.17), (1.22)--(1.24)]{Xu2026} read
\begin{equation}\label{eq:support-evolution}
 X=hN+\epsilon  h_\theta\nu,\qquad
 h_{\varrho}=\frac1\kappa=h_{\theta\theta}+h.
\end{equation}
To check the signs, $X_\theta$ is tangent, so $h_\theta=X\cdot N_\theta=\epsilon X\cdot\nu$. Differentiating the resulting decomposition of $X$ in $\theta$ gives $X_\theta=\epsilon(h+h_{\theta\theta})\nu$, in agreement with \eqref{eq:planar-heat-ratio}. At fixed angle $N$ is constant, so $h_\varrho=X_\varrho\cdot N$. Differentiating the first equality in \eqref{eq:support-evolution} at fixed angle, we obtain
$$
 X_{\varrho}=h_\varrho N+\epsilon (h_\varrho)_\theta\nu
             =\frac{1}{\kappa}N+
              \epsilon \partial_\theta\!\left(\frac{1}{\kappa}\right)\nu.
$$
The second term slides the point along the curve so as to keep its tangent direction fixed. Only the first term contributes to the motion of the curve as a set.

To relate the support function to Aronsson's heat equation, use $p_\theta=-\epsilon e^{-\varrho}N$ and \eqref{eq:planar-heat-ratio} to obtain
$$
 \psi_\theta=X\cdot p_\theta=-\epsilon  e^{-\varrho}h,
 \qquad V=e^{-\varrho}h_\varrho.
$$
In particular the factor $e^{-\varrho}$ exactly compensates for the term $h$ in \eqref{eq:support-evolution}, since
$$
 (e^{-\varrho}h)_\varrho=e^{-\varrho}(h_\varrho-h)
                         =e^{-\varrho}h_{\theta\theta}
                         =(e^{-\varrho}h)_{\theta\theta}.
$$

There are two families of curves here. The flow just described moves the level curves of $|Du|$. On a level curve of $u$, the direction $\nu^\perp$ is tangent, and the same sign $\epsilon $ tells us how the speed varies,
$$
 D|Du|\cdot\nu^\perp=|Du|\xi\cdot\nu^\perp=\epsilon  |Du|\kappa.
$$
Thus $\epsilon$ is the orientation of Moser \cite[Definition~2 and the discussion preceding Theorem~3]{Moser2022}. His condition requires local monotonicity of $|Du|$ along the level curves of $u$ with a continuous choice of sign. It allows intervals of constant speed. We used the stronger condition $\kappa>0$ to make $\varrho$ a coordinate.

For oriented planar $C^1$ infinity-harmonic functions with nonvanishing gradient, Moser \cite[Theorem~3]{Moser2022} proves that $\varrho=-\log|Du|$ satisfies the inverse curvature flow equation in the weak sense of \cite[Definition~1]{Moser2022}. On our smooth patch this reads
$$
 \operatorname{div}\left(\frac{D\varrho}{|D\varrho|}\right)=|D\varrho|.
$$
For general planar infinity-harmonic functions, Xu \cite[Theorem~1.1]{Xu2026} proves local $C^{1,\frac 1 3}$ regularity. Under Moser's orientation assumption, Xu also notes that one obtains local $C^{1,\frac 1 2}$ regularity \cite[discussion after (2.24)]{Xu2026}.

\begin{remark}
In the plane, \eqref{eq:planar-determinant} shows that wherever $Du\ne0$ and $\kappa>0$, the gradient map has a local inverse. In higher dimensions, a trajectory can bend even when the gradient map fails to be locally one-to-one. Extend $u=\arg(x_1+i x_2)$ from a planar sector by ignoring the other variables. The trajectories are still circular arcs, while $Du$ is independent of $x_3,\ldots,x_n$. Thus all the coordinate directions orthogonal to the first two lie in the kernel of $D^2u$. Appendix~\ref{app:hodograph} identifies the angular direction selected by the equation where $D^2u$ is invertible. The description in terms of the turning of $\nu$ in Section~\ref{sec:c2-characteristics} still applies where $Du\ne0$ and $D^2u$ is singular. Parts of Appendix~\ref{app:hodograph} were obtained in 2018 during discussions with Herbert Koch and Yuan Zhou.
\end{remark}

\section{A Liouville theorem for viscosity solutions}

In the proof of Corollary~\ref{cor:c2-cone-liouville}, a complete gradient line on which the Lipschitz bound is attained forces a classical solution to be affine. For viscosity solutions, we will again look for a line of equality. Here the bound for the increment of the function has two terms, one linear in the change of height and the other the quadratic cost of joining the two points by a segment. In a limit of rescalings, the segments on which equality holds will fit together to form a complete line. The equation we study here arises when we blow up the error in an affine approximation, as in Section~\ref{sec:selected-scale}.

\subsection{The fitted class and its changes of coordinates}
\label{sec:fitted-liouville}

Write $z=(x,t)\in\mathbb R^n\times\mathbb R$, $n\ge1$. We refer to $x$ as the horizontal variable and to $t$ as the vertical variable. Both are spatial variables. The equation in the $n+1$ variables $(x,t)$ is the limiting equation of Evans and Savin \cite[Sections~2.3--2.4, (2.7)]{ES2008},
\begin{equation}\label{eq:fitted-pde}
 \begin{aligned}
 \mathscr F[v]:=D^2v[(D_xv,1),(D_xv,1)]=D^2_{xx}v\,D_xv\cdot D_xv+2D_x\partial_tv\cdot D_xv+\partial^2_{tt}v=0.
 \end{aligned}
\end{equation}
Both mixed blocks of the Hessian contribute $D_xv_t\cdot D_xv$ to this expression. To understand the particular direction $(D_xv,1)$, first suppose that $v$ is $C^2$. The last component of $(D_xv,1)$ is one, so we may use $t$ to parametrize a curve tangent to this field. The horizontal part of the curve solves $x'(t)=D_xv(x(t),t)$. Along the curve the chain rule gives
$$
 \begin{aligned}
 \frac{d}{dt}v_t(x(t),t)
 &=v_{tt}+D_xv_t\cdot D_xv,\\
 \frac{d}{dt}\frac{|D_xv(x(t),t)|^2}{2}
 &=\sum_{i=1}^n v_{x_i}
   \left(v_{x_it}+\sum_{j=1}^n v_{x_ix_j}v_{x_j}\right) =D_xv_t\cdot D_xv+D^2_{xx}v\,D_xv\cdot D_xv.
 \end{aligned}
$$
All derivatives on the right are taken at $(x(t),t)$. Adding the derivatives of $v_t$ and $\frac12|D_xv|^2$, we see that the equation can be written as
\begin{equation}\label{eq:invariance-H}
 0=\mathscr F[v]=(\partial_t+D_xv\cdot D_x)
              \left(\partial_tv+\frac{|D_xv|^2}{2}\right).
\end{equation}
In the notation of Section~\ref{sec:energy}, the Hamiltonian and its gradient are
\begin{equation}\label{eq:joint-hamiltonian-motivation}
 \widehat H(p,q)=q+\frac{|p|^2}{2},\qquad
 D\widehat H(p,q)=(p,1).
\end{equation}
Thus the quantity conserved along the curve is $\widehat H(D_xv,v_t)$.

\phantomsection\label{sec:viscosity-conventions}
For continuous $v$, we apply the differential expression to smooth functions touching $v$. We say that $f$ touches $v$ from above at $z_0$ if $f(z_0)=v(z_0)$ and $v\le f$ in a neighborhood of $z_0$. A \emph{viscosity subsolution} of \eqref{eq:fitted-pde} satisfies $\mathscr F[f](z_0)\ge0$ for every such $C^2$ test function. For a \emph{supersolution} the test functions touch from below and $\mathscr F[f](z_0)\le0$. A solution has both properties. The test functions are in the joint variables $(x,t)$. The signs agree with the classical ones. At upper contact with a smooth solution, $Df=Dv$ gives the same direction for both quadratic forms, and $D^2f\ge D^2v$ gives the required inequality in that direction. For the original equation we use the same convention for $\Delta_\infty f=D^2f\,Df\cdot Df$, including tests with $Df=0$.

We use the stability of viscosity subsolutions and supersolutions under locally uniform convergence \cite[Lemma~6.1 and Remarks~6.2--6.3]{CIL1992}. In the sign convention of that reference, the operator is $-\mathscr F$, which is continuous and nonincreasing in the Hessian. We also use this result for continuous degenerate elliptic operators converging locally uniformly in the gradient and Hessian variables. For varying domains, we apply it on each ball whose closure lies in the limit domain and is contained in the domains of all sufficiently large indices.

In the absence of derivatives, we can still follow the characteristics of an approximating plane. If the plane has slopes $(p,q)$, these are straight lines of direction $(p,1)$. This suggests comparing $v$ with the plane on a cylinder whose axis has this same direction.

\begin{definition}\label{def:fitted-class}
Let $C_0\ge1$. A continuous entire viscosity solution $v$ of \eqref{eq:fitted-pde} belongs to $\Aclass$ if, for each $(x,t)\in\mathbb R^n\times\mathbb R$ and each $R>0$, there exist $p\in\mathbb R^n$ and $q\in\mathbb R$ such that
\begin{equation}\label{eq:fitted-class}
 \sup_{\substack{|\ell|\le R\\|h-p\ell|\le R}}
 \big|v(x+h,t+\ell)-v(x,t)-p\cdot h-q\ell\big|\le C_0R.
\end{equation}
We call $(p,q)$ a \emph{fit} of radius $R$ at $(x,t)$. It is required to work on the entire closed cylinder, including its two end faces.

We say that $v$ is \emph{centered} at $(x_0,t_0)$ if
$$
 v(x_0,t_0)=0,\qquad
 \sup_{|h|\le1,\,|\ell|\le1}|v(x_0+h,t_0+\ell)|\le C_0.
$$
Equivalently, $v$ vanishes there and admits the fit $(0,0)$ of radius one.
\end{definition}

At height $t+\ell$ the horizontal section of this cylinder is the closed ball of radius $R$ centered at $x+p\ell$. In particular the line through its centers has direction $(p,1)$. The slopes may vary with the base point and radius, and need not be unique. The constant $C_0$ is the same for all centers and radii. The essential restriction in \eqref{eq:fitted-class} is that the same vector $p$ controls both the horizontal slope of the approximating plane and the tilt of the cylinder.

\begin{theorem}[Fitted-class Liouville theorem]\label{thm:fitted-liouville}
Every $v\in\Aclass$ is affine. More precisely, there exist $p\in\mathbb R^n$ and $q,c\in\mathbb R$ such that
$$
 v(x,t)=p\cdot x+qt+c\qquad\text{for any }(x,t)\in\mathbb R^n\times\mathbb R.
$$
\end{theorem}

This is the Liouville theorem of OpenAI \cite[Theorem~3.1]{openai2026}. We may take $C_0\ge1$ by increasing the fit constant. The second fit parameter there is $a=\widehat H(p,q)$, and the coefficient of $\ell$ in \eqref{eq:fitted-class} is $q=a-\frac12|p|^2$. We follow \cite[Sections~4--8]{openai2026}. We first derive compactness from the fits and introduce the quadratic cost. To see what to maximize, recall that an affine function takes at the midpoint of a segment the average of its values at the two ends. In Section~\ref{sec:envelopes-contact} we use weighted averages on horizontal slices to measure the failure of this property. If the defect vanishes throughout the class, the equation and the fits give affinity also in the vertical variable. A positive maximum over the centered class gives two ordered functions touching at a point. We next find a sequence of further contacts such that rescaling at these points produces a limit with a line of equality. This limit must be affine. On the other hand, rescaling at a contact preserves the maximal defect, leading to a contradiction.

\begin{remark}\label{rem:lift-liouville}
As a first application of Theorem~\ref{thm:fitted-liouville}, suppose $u$ is infinity-harmonic on $\mathbb R^n$. By \cite[Lemma~2.1]{openai2026}, the lift $v(x,t)=u(x)+t$ is infinity-harmonic in $\mathbb R^{n+1}$. At any upper or lower contact, restriction to the vertical line gives $f_t=1$ for the test function $f$. Thus $\Delta_\infty f=\mathscr F[f]$ there, and $v$ solves \eqref{eq:fitted-pde}.

In particular, if $u$ is globally $L$-Lipschitz, then $(p,q)=(0,1)$ is a fit at every center and radius with $C_0=\max\{1,L\}$, since the error on the cylinder is 
$$|u(x+h)-u(x)|\le L|h|\le LR.$$ Theorem~\ref{thm:fitted-liouville} then implies that $u$ is affine.

For instance, suppose that $u(0)=0$ and $u(x)-x_n=o(|x|)$ as $|x|\to\infty$. We claim that the lift satisfies \eqref{eq:fitted-class} with $C_0=1$. Fix $x$ and $\delta>0$. On $\partial B_R(x)$,
$$
 |u(y)-u(x)|\le |u(y)-y_n|+|y_n-x_n|+|x_n-u(x)|
              \le (1+\delta)R
$$
for all sufficiently large $R$. Indeed, as $R-|x|\le |y|\le R+|x|$, the first term is $o(R)$ uniformly there, the second is at most $R$ and the third is fixed. Jensen's upper and lower cone comparisons \cite[Lemmas~3.1 and~3.5, pp.~71--72]{J1993}, with vertex $x$ and slopes $\pm(1+\delta)$, now give
\begin{equation}\label{eq:lift-cone}
 |u(y)-u(x)|\le (1+\delta)|y-x|\qquad\text{for any }y\in B_R(x).
\end{equation}
For each fixed $y$ and $\delta>0$, choose $R$ large enough that \eqref{eq:lift-cone} applies and then let $\delta\to0^+$. Thus $\operatorname{Lip}(u)\le1$ and the lift has the required fits with $C_0=1$. Hence, $u$ is affine. Since $u(0)=0$, for any unit vector $\omega$ we have $u(R\omega)=Ru(\omega)$. The asymptotic condition now gives
$$
 u(\omega)-\omega_n
 =\lim_{R\to\infty}\frac{u(R\omega)-R\omega_n}{R}=0.
$$
Hence $u(x)=x_n$.
\end{remark}

\begin{remark}\label{rem:two-conditions}
The equation alone allows the horizontal slope to vary even when all the horizontal slices are affine. Indeed, consider
$$
 v(x,t)=x_1t-\frac{t^3}3.
$$
Here $D_xv=te_1$, $D_{xx}^2v=0$, $D_xv_t=e_1$ and $v_{tt}=-2t$, so $\mathscr F[v]=2t-2t=0$. Suppose $(p,q)$ is a fit of radius $R$ at the origin. At height $\ell$, $|\ell|\le R$, the horizontal diameter in the first coordinate direction has endpoints $p\ell\pm Re_1$. Subtracting the two function values gives $2R\ell$, while the difference of the plane values is $2Rp_1$. Each of the two errors is at most $C_0R$ in absolute value, so
$$
 2R|\ell-p_1|\le 2C_0R.
$$
In particular $|R-p_1|\le C_0$ and $|-R-p_1|\le C_0$.
This is impossible if $R>C_0$. 

We return to this solution in Remark~\ref{rem:half-characteristics} when comparing the two directions selected at a positive scale.
\end{remark}

We next straighten the cylinder as in \cite[Lemma~4.1]{openai2026}. Simply subtracting an affine function changes the direction $(D_xv,1)$ in the equation. The shear which makes the axis vertical compensates for this change.

\begin{remark}
Let $v\in\Aclass$ and fix a fit $(p_0,q_0)$ of radius $R$ at $(x_0,t_0)$. Write
$$
 (x,t)=(x_0+R(y+p_0s),t_0+Rs).
$$
Then $|t-t_0|\le R$ and $|x-x_0-p_0(t-t_0)|\le R$ become $|s|\le1$ and $|y|\le1$. Subtracting the approximating plane and dividing by $R$ gives
\begin{equation}\label{eq:fitted-frame}
 \bar v(y,s)=\frac{v(x,t)-v(x_0,t_0)}R
       -p_0\cdot y-\big(q_0+|p_0|^2\big)s.
\end{equation}
Indeed,
$$
 \frac{p_0\cdot(x-x_0)+q_0(t-t_0)}R
 =p_0\cdot(y+p_0s)+q_0s=p_0\cdot y+(q_0+|p_0|^2)s.
$$
Consequently \eqref{eq:fitted-class} reads $|\bar v(y,s)|\le C_0$ for $|y|,|s|\le1$, and $\bar v(0,0)=0$.

\medskip
\noindent{\bf Step 1: Invariance of the equation under the shear.}
For a smooth function $v$, the derivatives of $(x,t)$ in the $y_i$ and $s$ directions are $(Re_i,0)$ and $R(p_0,1)$, respectively. The factor $R$ cancels the denominator of \eqref{eq:fitted-frame} in the first derivatives,
\begin{equation}\label{eq:frame-first-derivatives}
 \begin{aligned}
 \partial_{y_i}\bar v &= R^{-1}R\partial_{x_i}v-(p_0)_i,\\
 \partial_s\bar v &= R^{-1}R(\partial_tv+p_0\cdot D_xv)-q_0-|p_0|^2.
 \end{aligned}
\end{equation}
For the second derivative fix an arbitrary vector $(e,\tau)$. The line $(y+\zeta e,s+\zeta\tau)$ maps to $(x+R\zeta(e+p_0\tau),t+R\zeta\tau)$. Hence differentiating \eqref{eq:fitted-frame} twice in $\zeta$ at zero gives
\begin{equation}\label{eq:fit-hessian}
 D^2\bar v[(e,\tau),(e,\tau)]
 =\frac{R^2}{R}\left(D^2_{xx}v[e+p_0\tau,e+p_0\tau]  +2\tau D_xv_t\cdot(e+p_0\tau)+\tau^2v_{tt}\right).
\end{equation}
Both the subtracted plane and the second derivative of the change of variables contribute zero. Now choose $e=D_y\bar v(y,s)$ and $\tau=1$. The vector $e$ is held fixed at this point when taking the second derivative. Since \eqref{eq:frame-first-derivatives} gives $e+p_0=D_xv(x,t)$, \eqref{eq:fit-hessian} yields
\begin{equation}\label{eq:fit-pde-transform}
 \mathscr F[\bar v](y,s)=R\,\mathscr F[v](x,t).
\end{equation}
Using both equalities in \eqref{eq:frame-first-derivatives} and expanding the square gives
$$
 \begin{aligned}
 \partial_s\bar v+\frac{|D_y\bar v|^2}{2}
 &=\partial_tv+p_0\cdot D_xv-q_0-|p_0|^2
       +\frac{|D_xv|^2-2p_0\cdot D_xv+|p_0|^2}{2}\\
 &=\partial_tv+\frac{|D_xv|^2}{2}-\widehat H(p_0,q_0).
 \end{aligned}
$$
The terms linear in $D_xv$ cancel. Thus the Hamiltonian changes by a constant.

For the viscosity property, we make the calculation leading to \eqref{eq:fit-pde-transform} on the test functions. The inverse change of variables is
$$
 s=\frac{t-t_0}{R},\qquad y=\frac{x-x_0}{R}-p_0s.
$$
If $\phi$ touches $\bar v$ from above, define
$$
 f(x,t)=v(x_0,t_0)+R\big[\phi(y,s)+p_0\cdot y+(q_0+|p_0|^2)s\big].
$$
Then $f(x,t)-v(x,t)=R(\phi(y,s)-\bar v(y,s))$. Since $R>0$, the upper contact is preserved. Thus $\mathscr F[f]\ge0$ at the corresponding point. Solving for $\phi$ leaves the fixed constant $v(x_0,t_0)$ in the numerator of \eqref{eq:fitted-frame}. The derivatives in \eqref{eq:frame-first-derivatives} and \eqref{eq:fit-hessian} use only that this term is constant. Thus \eqref{eq:fit-pde-transform} on the tests gives $\mathscr F[\phi]=R\mathscr F[f]\ge0$. For a lower contact we obtain $\mathscr F[\phi]=R\mathscr F[f]\le0$ via a similar argument.

\medskip
\noindent{\bf Step 2: Transformation of the fits.}
To check the fits, fix any new center $(y,s)$ and radius $r>0$. At the corresponding old center $(x,t)$ choose a fit $(p,q)$ of radius $Rr$. An increment $(h,\ell)$ from $(y,s)$ gives the increment $(R(h+p_0\ell),R\ell)$ from $(x,t)$. Since $R(h+p_0\ell)-pR\ell=R(h-(p-p_0)\ell)$, the conditions on that increment become
$$
 |\ell|\le r,\qquad |h-(p-p_0)\ell|\le r.
$$
The change in the affine part after division by $R$ is
\begin{align*}
  p\cdot(h+p_0\ell)+q\ell-p_0\cdot h-(q_0+|p_0|^2)\ell =(p-p_0)\cdot h+\big(q-q_0+(p-p_0)\cdot p_0\big)\ell.
\end{align*}
The original error bound $C_0 Rr$ becomes $C_0r$. Thus $\bar v$ admits $(p-p_0,q-q_0+(p-p_0)\cdot p_0)$ as a fit on the entire new cylinder. The Hamiltonian of this pair satisfies
\begin{align*}
 &\widehat H\big(p-p_0,q-q_0+(p-p_0)\cdot p_0\big)\\
 = &\ q-q_0+(p-p_0)\cdot p_0
             +\frac{|p|^2-2p\cdot p_0+|p_0|^2}{2}\\
 =&\ \widehat H(p,q)-\widehat H(p_0,q_0).
\end{align*}
In particular, the horizontal slope and the Hamiltonian both transform by subtraction. This is why we will estimate their differences together.

Thus $\bar v\in\Aclass$. The calculations in Steps~1 and~2 work for arbitrary $(p_0,q_0)$. Choosing a fit of radius $R$ at $(x_0,t_0)$ ensures in addition that $\bar v$ is centered at the origin.

\medskip
\noindent{\bf Step 3: Orthogonal maps and reflection.}
For an orthogonal map $U$ of $\mathbb R^n$, the function $v(Ux,t)$ has fits $(U^{\mathsf T}p,q)$ whenever $v$ has fits $(p,q)$ at the corresponding points. Indeed $|Uh-p\ell|=|h-U^{\mathsf T}p\ell|$ and $p\cdot Uh=(U^{\mathsf T}p)\cdot h$. For a test $f$ in the old variables and $\widetilde f(x,t)=f(Ux,t)$, the direction $(D_x\widetilde f,1)$ is sent to $(UU^{\mathsf T}D_xf,1)=(D_xf,1)$. The map is linear, so its second derivative vanishes and $\mathscr F[\widetilde f](x,t)=\mathscr F[f](Ux,t)$. Both test inequalities are preserved.

For the reflection $\widetilde v(x,t)=-v(x,-t)$, the old increment is $(h,-\ell)$. Reversing the sign of the value gives slopes $(-p,q)$, and $|h-p(-\ell)|=|h-(-p)\ell|$. For any smooth $f$ let $\widetilde f(x,t)=-f(x,-t)$. Then
$$
 D_x\widetilde f=-D_xf,\quad D^2_{xx}\widetilde f=-D^2_{xx}f,\quad
 D_x\widetilde f_t=D_xf_t,\quad \widetilde f_{tt}=-f_{tt}
$$
at corresponding points. Hence $\mathscr F[\widetilde f](x,t)=-\mathscr F[f](x,-t)$. An upper test function for $v$ reflects to a lower test function for $\widetilde v$ and conversely. The sign change therefore sends subsolutions to supersolutions and preserves the class of solutions.
\end{remark}

The next estimates from \cite[Lemma~4.2]{openai2026} have three uses. They bound the possible changes of slope as we change scale, give compactness on bounded sets, and confine the points selected by the quadratic comparisons even though we will optimize on entire slices. Write 
\begin{equation}\label{eq:mathcalB-K}
\mathcal B_K=\overline B_K\times[-K,K]\subset\subset\mathbb R^{n+1},\qquad B_K\subset\subset\mathbb R^n.
\end{equation}

\begin{lemma}\label{lem:fitted-compactness}
Let $v\in\Aclass$ be centered at $(0,0)$ or $(0,1)$. For $K\ge2$ we have, with $C=C(C_0)$,
\begin{equation}\label{eq:fitted-growth}
 \sup_{\mathcal B_K}|v|\le CK(1+\log K)^2.
\end{equation}
Every fit $(p,q)$ of radius $r>0$ at $z\in\mathcal B_K$ satisfies
\begin{equation}\label{eq:fitted-parameters}
 |p|+|\widehat H(p,q)|\le C(1+\log K+|\log r|).
\end{equation}
For $(x,t)\in\mathcal B_K$, $0<|h|\le \frac 1 2$ and $0<|\tau|\le \frac 1 2$, we have
\begin{align}
 |v(x+h,t)-v(x,t)|
 &\le C|h|\left(1+\log\frac{K}{|h|}\right),\label{eq:fitted-horizontal}\\
 |v(x,t+\tau)-v(x,t)|
 &\le C|\tau|\left(1+\log\frac{K}{|\tau|}\right)^2.\label{eq:fitted-vertical}
\end{align}
Thus, every sequence of such functions with the same centering point has a locally uniformly convergent subsequence whose limit belongs to the same centered class.

Furthermore, on every compact interval $J\subset\subset\mathbb R$,
\begin{equation}\label{eq:common-subquadratic}
 \lim_{M\to\infty}\ \sup_v\ \sup_{t\in J,\,|x|\ge M} \frac{|v(x,t)|}{|x|^2}=0.
\end{equation}
Here the supremum over $v$ runs over this entire centered family.
\end{lemma}
\begin{proof}
We may assume that the centering point is the origin, since translation by one unit in $t$ sends $\mathcal B_K$ into $\mathcal B_{K+1}$. The constants in the proof depend only on $C_0$.

\medskip
\noindent{\bf Step 1: Comparison of fits at one center.}
First compare fits $(p,q)$ and $(p',q')$ at the same center with $r\le r'\le 2r$. On the intersection of the two cylinders, both planes approximate the same increment of $v$. By the triangle inequality,
\begin{equation}\label{eq:fits-same-center}
 |(p-p')\cdot h+(q-q')\ell|\le C_0(r+r').
\end{equation}
To isolate the horizontal slopes we first take $(h,\ell)=(re,0)$ for each unit vector $e$. Such increments lie in both cylinders since the horizontal sections at the center height are concentric balls. Thus
$$
 r|(p-p')\cdot e|\le C_0(r+r')\le 3C_0r,\qquad |p-p'|\le 3 C_0.
$$
The second bound follows by taking the supremum over unit vectors $e$. Taking $h=0$ would require $|p\ell|\le r$ and $|p'\ell|\le r'$, and then $\ell$ might have to be very small. At height $\ell$ the midpoint between the two centers is at distance $\frac12|p-p'|\,|\ell|$ from each of them. We therefore take
$$
 \ell=\frac{r}{1+3C_0},\qquad h=\frac{p+p'}{2}\ell.
$$
Indeed $|\ell|\le r$ and $|h-p\ell|=|h-p'\ell|=\frac12|p-p'|\ell\le\frac r2$. At this increment the difference of the affine parts is
\begin{equation}\label{eq:fits-midpoint-difference}
 \begin{aligned}
 (p-p')\cdot h+(q-q')\ell
 &=\left(\frac{(p-p')\cdot(p+p')}{2}+q-q'\right)\ell\\
 &=\big(\widehat H(p,q)-\widehat H(p',q')\big)\ell.
 \end{aligned}
\end{equation}
Insert \eqref{eq:fits-midpoint-difference} into \eqref{eq:fits-same-center} and divide by $\ell$. Since $r+r'\le3r$, we get
$$
 |\widehat H(p,q)-\widehat H(p',q')|
 \le \frac{3C_0r}{\ell}=3C_0(1+3C_0),
$$
irrespective of the sizes of the slopes. We will use the same two comparisons for the thinner cylinders in Section~\ref{sec:target-gradient}.

At the origin start with the fit $(0,0)$ of radius one. If $r\ge1$, choose an integer $j\ge0$ with $2^j\le r<2^{j+1}$ and compare fits at radii
$$
 1,2,\ldots,2^j,r,
$$
using successive powers of two and the prescribed fit at $r$. If $r<1$, use $1,2^{-1},\ldots,2^{-j},r$ with $2^{-j-1}<r\le2^{-j}$. In either case there are at most $1+(\log 2)^{-1}|\log r|$ comparisons. Both the initial horizontal slope and the initial Hamiltonian vanish. Summing the bounds for successive differences gives
\begin{equation}\label{eq:fits-origin}
 |p|+|\widehat H(p,q)|\le C(1+|\log r|).
\end{equation}
It follows that
$$
 |q|=\left|\widehat H(p,q)-\frac{|p|^2}{2}\right|
 \le|\widehat H(p,q)|+\frac{|p|^2}{2}\le C(1+|\log r|)^2.
$$
This is where the second power of the logarithm first appears.

\medskip
\noindent{\bf Step 2: Growth on $\mathcal B_K$.}
For a fit of radius $R$ at the origin, the center of the horizontal section at height $t$ is $p_Rt$. To cover $\mathcal B_K$, we thus need $R\ge K(1+|p_R|)$. In view of the logarithmic bound in \eqref{eq:fits-origin}, we set
$$
 R=AK(1+\log K)
$$
and choose a fit $(p_R,q_R)$ at the origin of radius $R$. By \eqref{eq:fits-origin}, $|p_R|\le C(1+\log R)$. For $A\ge1$, we have
$$
 \log R=\log A+\log K+\log(1+\log K)\le\log A+2\log K.
$$
Thus $K(1+|p_R|)\le C(1+\log A)K(1+\log K)$. Here $C$ depends only on $C_0$. Choose $A=A(C_0)$ so large that $$C(1+\log A)\le \frac A4.$$ 
This works simultaneously for every $K\ge2$, and yields
\begin{equation}\label{eq:box-estimate}
 |t|\le \frac R4,\qquad |x-p_Rt|\le K(1+|p_R|)\le \frac R4
 \quad\text{on }\mathcal B_K.
\end{equation}
This leaves enough room for the comparisons below. In particular, since $v(0,0)=0$, inserting $z=(x,t)\in\mathcal B_K$ in the fit gives
$$
 \begin{aligned}
 |v(z)| &\le C_0R+|p_R|K+|q_R|K\\
 &\le C_0 AK(1+\log K)+CK(1+\log R)^2 \le CK(1+\log K)^2.
 \end{aligned}
$$
This proves \eqref{eq:fitted-growth}. For $t\in J$, take $K=2+|x|+\max_{s\in J}|s|$. For $|x|\ge 2+\max_{s\in J}|s|$ we have $K\le2|x|$, so
$$
 \frac{|v(x,t)|}{|x|^2}\le \frac{2C(1+\log(2|x|))^2}{|x|}.
$$
The right hand side tends to zero independently of the function and the height in $J$. This proves \eqref{eq:common-subquadratic}.

\medskip
\noindent{\bf Step 3: Comparison at different centers.}
Now compare $(p_R,q_R)$ with any fit $(p_z,q_z)$ of the same radius at $z=(x,t)\in\mathcal B_K$. If $z$ and $(x+h,t+\ell)$ both lie in the cylinder at the origin, we can subtract the errors of the fit at the origin at these two points. Each error has absolute value at most $C_0R$, hence 
$$
 \left|v(x+h,t+\ell)-v(x,t)-p_R\cdot h-q_R\ell\right|\le2C_0R.
$$
If, in addition, $|\ell|,|h-p_z\ell|\le R$, comparison with the fit at $z$ yields
\begin{equation}\label{eq:fits-shifted-center}
 |(p_z-p_R)\cdot h+(q_z-q_R)\ell|\le3C_0R.
\end{equation}
For $h=\frac R2e$, $\ell=0$ and $|e|=1$, \eqref{eq:box-estimate} gives $|x+h-p_Rt|\le \frac R4+\frac R2<R$. Thus these increments are allowed and \eqref{eq:fits-shifted-center} gives $|(p_z-p_R)\cdot e|\le6C_0$ for all unit vectors $e$. We conclude $|p_z-p_R|\le6C_0$. For the second comparison take
$$
 \ell=\frac R{4(1+6C_0)},\qquad h=\frac{p_z+p_R}2\ell.
$$
Then $|t+\ell|\le \frac R2$ and
$$
 |x+h-p_R(t+\ell)|\le \frac R4+\frac12|p_z-p_R|\ell\le \frac R2.
$$
Since $|h-p_z\ell|\le \frac R4$ as well, both fits apply. Using \eqref{eq:fits-midpoint-difference} for these two pairs of slopes in \eqref{eq:fits-shifted-center} gives
$$
 \ell\big|\widehat H(p_z,q_z)-\widehat H(p_R,q_R)\big|\le 3C_0R.
$$
Since $\frac R\ell=4(1+6C_0)$, this bounds $|\widehat H(p_z,q_z)-\widehat H(p_R,q_R)|$ by a constant depending only on $C_0$. Using \eqref{eq:fits-origin} at radius $R$ and $1+\log R\le C(1+\log K)$ gives
$$
 |p_z|+|\widehat H(p_z,q_z)|\le C(1+\log K).
$$
To reach radius $r$ at $z$, compare fits by doubling or halving $R$ until the radius and $r$ differ by at most a factor of two, then comparing with the prescribed fit at $r$ as in the proof of \eqref{eq:fits-origin}. The extra number of comparisons is at most $1+(\log 2)^{-1}|\log R-\log r|$. Since $|\log R-\log r|\le\log R+|\log r|$, summation proves \eqref{eq:fitted-parameters}.

\medskip
\noindent{\bf Step 4: Horizontal and vertical increments.}
Taking $\ell=0$ in the fit of radius $r$ at $z$, we have $|v(x+h,t)-v(x,t)|\le C_0r+|p||h|$ for $|h|\le r$. Hence at every scale
\begin{equation}\label{eq:fitted-horizontal-all-radii}
 |v(x+h,t)-v(x,t)|\le Cr(1+\log K+|\log r|)\quad\text{for any }h\text{ with }|h|\le r.
\end{equation}
Taking $r=|h|$ yields \eqref{eq:fitted-horizontal}. For a vertical increment $(0,\tau)$ we need both $|\tau|\le r$ and $|p\tau|\le r$. To allow for the logarithmic growth of $|p|$ in \eqref{eq:fitted-parameters}, we take
$$
 r=A|\tau|\left(1+\log\frac K{|\tau|}\right).
$$
By \eqref{eq:fitted-parameters} we may choose $A=A(C_0)\ge1$ large enough that every fit of this radius satisfies
\begin{equation}\label{eq:estimate-pa}
 |p|+|\widehat H(p,q)|\le C\big(1+\log K+|\log r|\big)\le \frac r{|\tau|}.
\end{equation}
Indeed,
$$
 |\log r|\le\log A+\log\frac{1}{|\tau|}
      +\log\left(1+\log\frac{K}{|\tau|}\right)
\le \log A+2\log\frac{K}{|\tau|}.
$$
As in \eqref{eq:box-estimate}, we first fix the constant $C$ and then take $A$ so large that $3C(1+\log A)\le A$. Now $|p\tau|\le r$ and $|\tau|\le r$. The purely vertical increment belongs to the tilted cylinder, and
$$
 \begin{aligned}
 |v(x,t+\tau)-v(x,t)|
 &\le C_0r+\left(|\widehat H(p,q)|+\frac{|p|^2}{2}\right)|\tau|\\
 &\le (C_0+1)r+\frac{r^2}{2|\tau|}
 \le C\frac{r^2}{|\tau|}.
 \end{aligned}
$$
Substituting $r$ gives \eqref{eq:fitted-vertical}.

\medskip
\noindent{\bf Step 5: Compactness and passing to the limit.}
For two nearby points $(x,t)$ and $(y,s)$ of $\mathcal B_K$, insert the intermediate point $(y,t)$. Applying \eqref{eq:fitted-horizontal} and \eqref{eq:fitted-vertical} to the resulting differences gives a common modulus of continuity on $\mathcal B_K$, since $r(1+\log K-\log r)^2\to0$ as $r\to 0^+$. Together with \eqref{eq:fitted-growth} this allows us to apply Arzel\`a--Ascoli on each $\mathcal B_K$. Taking a diagonal subsequence over integer $K\ge2$ gives local uniform convergence $v_i\to v$. Viscosity stability as recalled in Section~\ref{sec:viscosity-conventions} gives \eqref{eq:fitted-pde} for $v$.

To show that the fits pass to the limit, now fix the center $(x,t)$ and radius $r>0$. Take a fit $(p_i,q_i)$ for each $v_i$. By \eqref{eq:fitted-parameters}, $p_i$ and $\widehat H(p_i,q_i)$ are bounded. Hence
$$q_i=\widehat H(p_i,q_i)-\frac12|p_i|^2$$
is bounded as well, and hence a further subsequence satisfies $(p_i,q_i)\to(p,q)$. For $|\ell|\le r$ and $|h-p\ell|\le r$, take
$$
 h_i=p_i\ell+(h-p\ell),\qquad
 |h_i-p_i\ell|\le r,\qquad h_i\to h\quad\text{as }i\to\infty.
$$
In this way $|h_i-p_i\ell|=|h-p\ell|$ even on the side of the cylinder. The values $v_i(x+h_i,t+\ell)$ tend to $v(x+h,t+\ell)$, since the evaluation points stay in a fixed compact set, $v_i\to v$ uniformly there, and $v$ is continuous. Thus
 \begin{align*}
 &\big|v(x+h,t+\ell)-v(x,t)-p\cdot h-q\ell\big|\\
   =& \lim_{i\to\infty}\big|v_i(x+h_i,t+\ell)-v_i(x,t)-p_i\cdot h_i-q_i\ell\big|
 \le C_0 r.
 \end{align*}
The same subsequence of slopes works for every increment in the whole closed cylinder. The subsequence may depend on the fixed center and radius since the function limit $v$ has already been chosen. The normalization at the centering point passes to the limit by uniform convergence on its closed unit cylinder.
\end{proof}

A family with a common prescribed value and a common fit at a fixed center and radius can be reduced to Lemma~\ref{lem:fitted-compactness} by the fixed transformation \eqref{eq:fitted-frame}. For an individual $v\in\Aclass$ we may choose any one of its fits. Solving \eqref{eq:fitted-frame} for $v$ adds an affine function to $R\bar v(y,s)$. For $t$ in a compact interval, $s$ ranges in a compact interval and $y=R^{-1}(x-x_0)-p_0s$. In particular $|y|\to\infty$ uniformly as $|x|\to\infty$, and $|y|\le 2R^{-1}|x|$ as soon as $|x|\ge |x_0|+R|p_0|\sup|s|$, where the supremum is over the chosen time interval. Dividing by $|x|^2$ and using \eqref{eq:common-subquadratic} for $\bar v$ proves the same growth for $v$. The growth estimate is uniform for a family with the same prescribed value and fit at this center and radius.

We will also use this argument on bounded domains. To estimate $v$ on $\mathcal B_K$ we needed only fits at the origin up to the finite radius $AK(1+\log K)$. For equicontinuity, suppose we already have a uniform bound on $\mathcal B_{K+r}$ for some fixed $r>0$. A fit of radius $r$ at $z\in\mathcal B_K$ applies on the straight box
\begin{equation}\label{eq:finite-fit-modulus}
 |h|\le\frac r2,\qquad |\ell|\le\frac{r}{2(1+|p|)}.
\end{equation}
Indeed,
$$
 |h-p\ell|\le |h|+|p|\,|\ell|
 \le\frac r2+\frac{|p|r}{2(1+|p|)}\le r.
$$
At $(h,\ell)=\left(\frac r2 e,0\right)$ the fit gives
$$
 \frac r2|p\cdot e|\le C_0r+2\sup_{\mathcal B_{K+r}}|v|\qquad\text{for any unit vector } e.
$$
At the vertical endpoint of \eqref{eq:finite-fit-modulus} we have
$$
 h=0,\qquad \ell=\frac{r}{2(1+|p|)},\qquad
 \frac{r|q|}{2(1+|p|)}\le C_0r+2\sup_{\mathcal B_{K+r}}|v|.
$$
Taking the supremum over unit $e$ in the horizontal estimate and combining it with the bound for $|q|$, we obtain
$$
 \max\left\{|p|,\frac{|q|}{1+|p|}\right\}
 \le 2 C_0+\frac4r\sup_{\mathcal B_{K+r}}|v|.
$$
For fixed $r$ this first bounds $|p|$ and then $|q|$, so the box in \eqref{eq:finite-fit-modulus} contains a common neighborhood of zero. To get an error less than $\epsilon >0$, choose an available radius $r$ so small that $C_0r<\frac{\epsilon }{2}$. Then choose the increments in that common neighborhood so small that $|p||h|+|q||\ell|<\frac{\epsilon }{2}$ for all the fits. This proves equicontinuity if arbitrarily small radii $r$ are available for which the bound on $\mathcal B_{K+r}$ is uniform and the fits exist at every center in $\mathcal B_K$ with the same $C_0$. For a sequence, we need these assumptions on each fixed box and at each such radius only for all sufficiently large indices. Once $r$ is fixed, the finitely many earlier functions defined on that box are dealt with by continuity on compact sets.

\subsection{Quadratic envelopes, slopes, and rigidity}\label{sec:quadratic-envelopes}

The tilted cylinders tell us how to compare a function with a plane. We now want to recover the Hamiltonian $v_t+\frac12|D_xv|^2$ from values of $v$ alone. The relevant cost comes from the Legendre transform of \eqref{eq:joint-hamiltonian-motivation},
\begin{equation}\label{eq:joint-lagrangian-motivation}
 \sup_{p,q}\{p\cdot Q+q\tau-\widehat H(p,q)\}
 =\begin{cases}
        \frac{|Q|^2}{2},&\text{if }\tau=1,\\[4pt]
        +\infty,&\text{if }\tau\ne1.
    \end{cases}
\end{equation}
Indeed the expression inside the supremum is
$$
 q(\tau-1)+p\cdot Q-\frac{|p|^2}{2}
 =q(\tau-1)+\frac{|Q|^2}{2}-\frac{|p-Q|^2}{2}.
$$
If $\tau\ne1$, we can send $q(\tau-1)$ to $+\infty$. If $\tau=1$, the maximum is attained at $p=Q$ and $q$ is arbitrary. Thus the parameter along a path of finite cost must increase at the same rate as the vertical coordinate.

Over a vertical increment $\ell>0$, a horizontal displacement $h$ therefore costs $\frac{|h|^2}{2\ell}$. Indeed every absolutely continuous horizontal path $\gamma$ with that displacement satisfies
$$
 |h|^2=\left|\int_0^\ell \dot\gamma(s)\,ds\right|^2
 \le\ell\int_0^\ell|\dot\gamma(s)|^2\,ds,
$$
and equality holds for the segment with constant velocity $\ell^{-1}h$. The cost can also be read from the increment of an affine function. Expanding $|h-\ell p|^2=|h|^2-2\ell p\cdot h+\ell^2|p|^2$ gives
\begin{equation}\label{eq:joint-hopf-lax-motivation}
 p\cdot h+q\ell-\frac{|h|^2}{2\ell}
 =\ell\left(q+\frac{|p|^2}2\right)-\frac{|h-\ell p|^2}{2\ell}.
\end{equation}
The maximizing increment $(\ell p,\ell)$ lies on the axis of the fit, the maximum divided by $\ell$ is precisely $\widehat H(p,q)$, and the square on the right of \eqref{eq:joint-hopf-lax-motivation} measures the loss away from the axis.

Let $I\subseteq\mathbb R$ be an open interval and let
$f\in C(\mathbb R^n\times I)$. Our growth assumption is
\begin{equation}\label{eq:subquadratic-growth}
  \lim_{M\to\infty}\sup_{t\in J,\,|y|\ge M}
 \frac{|f(y,t)|}{|y|^2}=0
 \qquad\text{for every compact interval }J\subset\subset I.
\end{equation}
For $\ell>0$ we compare $f(x,t)$ with values on the two horizontal slices at heights $t\pm\ell$. Whenever the corresponding height belongs to $I$, we put
\begin{equation}\label{eq:quadratic-envelopes}
 \begin{split}
 P_\ell f(x,t)&=\sup_y\left\{f(y,t+\ell)-\frac{|y-x|^2}{2\ell}\right\},\\
 M_\ell f(x,t)&=\inf_y\left\{f(y,t-\ell)+\frac{|y-x|^2}{2\ell}\right\}.
 \end{split}
\end{equation}
Set $P_0 f=M_0 f=f$. Both optimizations range over all of $\mathbb R^n$. The parameter $\ell$ measures the length of the comparison, while $t$ is a coordinate of the given function. Both operators preserve order. This gives no ordering between the envelopes and the original function. For example, $f(x,t)=-t$ gives $P_\ell f=f-\ell$ and $M_\ell f=f+\ell$, and the opposite order holds for $f(x,t)=t$.

These formulas belong to the Hamilton--Jacobi approach to the Aronsson equation. For instance, if the Hamiltonian is a spatial norm, the linear functional in the dual variable is bounded by that norm precisely on the dual unit ball. There the supremum defining the dual cost is zero, attained at the origin. Outside the ball one can multiply a vector giving a positive difference by arbitrarily large scalars, so the cost is infinite. This gives the ball maxima and minima underlying the finite difference comparisons in \cite{AS2010,AS2012}.

For Lipschitz functions on the whole space, Juutinen and Saksman \cite[Theorem~1.1]{JS2007} characterize viscosity subsolutions by convexity of the forward flow. Their assumptions include nonnegativity and superlinearity of the Hamiltonian. For bounded, locally Lipschitz absolute subminimizers, Armstrong, Crandall, Julin and Smart \cite[Proposition~2.3 and Lemma~2.6]{ACJS2011} prove local convexity and give a localization estimate for the flow under their assumptions (1.1). In particular, their Hamiltonian has minimum zero. Since $\widehat H$ is unbounded below in $q$, neither result applies directly. We follow \cite[Lemma~4.3]{openai2026}, including the case of a moving center. For instance, at lengths $0,\epsilon,2\epsilon$ we can place the centers at $x-b,x,x+b$, respectively. This  allows us to estimate the gain when the two optimizing segments have different velocities.

\begin{lemma}\label{lem:quadratic-envelopes}
Let $f\in C(\mathbb R^n\times I)$ satisfy \eqref{eq:subquadratic-growth}. The suprema and infima in \eqref{eq:quadratic-envelopes} are attained.
Their values are continuous in $(x,t,\ell)$ on the admissible parameter sets, including the locally uniform limit at $\ell=0$.

Additionally, for $\ell,h>0$ with $[t,t+\ell+h]\subset\subset I$ in the forward formula and $[t-\ell-h,t]\subset\subset I$ in the backward formula,
\begin{equation}\label{eq:envelope-composition}
 P_\ell(P_hf)=P_{\ell+h}f,\qquad
 M_\ell(M_hf)=M_{\ell+h}f.
\end{equation}
If $f$ is a viscosity subsolution of \eqref{eq:fitted-pde}, then for any $d\in \mathbb R^n$,
\begin{equation}\label{eq:moving-center-convexity}
 \ell\mapsto P_\ell f(x_0+d\ell,t)+|d|^2\ell\log\ell
 \quad\text{is convex},
\end{equation}
on the interval of lengths $\ell\ge0$ with $t+\ell\in I$, where $\ell\log\ell=0$ at zero. In particular $P_\ell f(x,t)$ is convex in $\ell$. For a supersolution $f$ of \eqref{eq:fitted-pde}, $M_\ell f(x,t)$ is concave in $\ell$.

Furthermore, if $f_j\in C(\mathbb R^n\times I)$, $f_j\to f$ locally uniformly and the subquadratic growth condition \eqref{eq:subquadratic-growth} holds uniformly in $j$ on every compact time interval, both envelopes converge locally uniformly at positive admissible lengths.
\end{lemma}
\begin{proof}
\noindent{\bf Step 1: Localization and continuity of the envelopes.}
Fix $|x|\le K$, $0<\ell\le\ell_0$ and take the time arguments in a compact interval $J\subset\subset I$. By \eqref{eq:subquadratic-growth} there is a constant $C=C(f,J,\ell_0)$ such that
$$
 |f(y,s)|\le C+\frac{|y|^2}{8\ell_0}\quad\text{for any }s\in J,\qquad \text{ and } \qquad 
 \frac{|y-x|^2}{2\ell}\ge\frac{|y|^2}{4\ell_0}-\frac{K^2}{2\ell_0}.
$$
For the estimate of $|f(y,s)|$, we use the growth condition outside a large ball and continuity on the remaining compact set. The lower bound for the cost follows from $|y|^2\le 2|y-x|^2+2|x|^2$ and $\ell\le\ell_0$. Consequently both
$$
 f(y,t+\ell)-\frac{|y-x|^2}{2\ell}
 \quad\text{and}\quad
 -f(y,t-\ell)-\frac{|y-x|^2}{2\ell}
$$
are bounded above by the same quadratic function
$$
 C+\frac{K^2}{2\ell_0}-\frac{|y|^2}{8\ell_0}.
$$
Here we use each expression only for heights in $J$. At $y=x$ each is bounded below by $-\sup_{\overline B_K\times J}|f|$. Outside a sufficiently large ball the upper bound is strictly smaller than this lower bound. Thus both optimizations, the second written as a maximization for $-M_\ell f$, reduce to a common compact ball. Continuity gives attainment there.

To see continuity of the values, use the elementary inequality
\begin{equation}\label{eq:localized-maxima}
 \left|\max_y F(y)-\max_y G(y)\right|\le\max_y|F(y)-G(y)|
\end{equation}
on this ball. It follows by bounding $F$ by $G+\max|F-G|$ and interchanging $F,G$. Near any admissible positive length the functions of $y$ defining $P_\ell f$ and $-M_\ell f$ are uniformly continuous in the parameters on compact sets, so their maxima are continuous. For a locally uniformly convergent sequence $f_j$ with the common growth in the lemma, the estimates on the complement of a large ball are uniform in $j$. On any fixed ball, the convergence gives a uniform bound. Thus we can localize all the optimizations to the same ball. Inequality \eqref{eq:localized-maxima} then bounds the difference of the envelope values by the supremum of $|f_j-f|$ on the product of this ball with $J$. This also permits both the center and the positive length to vary in a compact admissible set.

For an optimizer $y_\ell$ of either envelope, comparison again with $y=x$ gives
\begin{equation}\label{eq:optimizer-localization}
 \frac{|y_\ell-x|^2}{2\ell}\le |f(y_\ell,t\pm\ell)-f(x,t\pm\ell)|.
\end{equation}
The right hand side of \eqref{eq:optimizer-localization} is uniformly bounded, so $|y_\ell-x|\le C(f,J,K,\ell_0)\sqrt\ell$. Uniform continuity of $f$ on the compact set now shows that the right hand side of \eqref{eq:optimizer-localization} tends to zero uniformly as $\ell\to 0^+$. In the forward case,
$$
 f(x,t+\ell)\le P_\ell f(x,t)\le f(y_\ell,t+\ell).
$$
In the backward case,
$$
 f(y_\ell,t-\ell)\le M_\ell f(x,t)\le f(x,t-\ell).
$$
In each pair both bounds tend to $f(x,t)$ locally uniformly as $\ell\to 0^+$. In particular we have proven localization of \emph{every} optimizer near the starting point at small lengths, without choosing a unique one.

\medskip
\noindent{\bf Step 2: Composition of the envelopes.}
To compose the operators, we split the path at an intermediate point $y$. For fixed endpoints $x,z$ and lengths $\ell,h>0$ the total cost has gradient
$$
 \frac{y-x}{\ell}-\frac{z-y}{h}
$$
in $y$ and Hessian $(\ell^{-1}+h^{-1})I_n$, where $I_n$ denotes the identity matrix. The gradient vanishes precisely at the intermediate point at which the velocities agree,
$$
 y=\frac{hx+\ell z}{\ell+h},\qquad
 \frac{y-x}{\ell}=\frac{z-y}{h}=\frac{z-x}{\ell+h}.
$$
Here the cost is $\frac{|z-x|^2}{2(\ell+h)}$. The Taylor formula at this minimum is exact for a quadratic function and gives
\begin{equation}\label{eq:cost-completion}
 \frac{|y-x|^2}{2\ell}+\frac{|z-y|^2}{2h}
 =\frac{|z-x|^2}{2(\ell+h)}
 +\frac{\ell+h}{2\ell h}
       \left|y-\frac{hx+\ell z}{\ell+h}\right|^2.
\end{equation}
In the forward composition we take two successive suprema, so we may fix the final point $z$ and optimize first over the intermediate point $y$. By \eqref{eq:cost-completion},
\begin{align*}
 P_\ell(P_hf)(x,t)
 &=\sup_{y,z}\left\{f(z,t+\ell+h)
 -\frac{|z-y|^2}{2h}-\frac{|y-x|^2}{2\ell}\right\}\\
 &=\sup_z\left\{f(z,t+\ell+h)
 -\frac{|z-x|^2}{2(\ell+h)}\right\},
\end{align*}
where the intermediate optimizer is the point $y=(\ell+h)^{-1}(hx+\ell z)$. In the backward case one adds the cost and takes the infimum,
$$
 \begin{aligned}
 M_\ell(M_hf)(x,t)
 &=\inf_{y,z}\left\{f(z,t-\ell-h)
 +\frac{|z-y|^2}{2h}+\frac{|y-x|^2}{2\ell}\right\}\\
 &=\inf_z\left\{f(z,t-\ell-h)+\frac{|z-x|^2}{2(\ell+h)}\right\}.
 \end{aligned}
$$
Both identities in \eqref{eq:envelope-composition} therefore use the same minimizing broken path. The last square in \eqref{eq:cost-completion} measures the cost of deviating from the constant velocity path.

\medskip
\noindent{\bf Step 3: Convexity for a moving center.}
Let $f$ be a subsolution and let a $C^2$ function $\psi$ touch $\ell\mapsto P_\ell f(x_0+d\ell,t)$ from above at $\ell_0>0$. Take an optimizer $y_0$ at this length. We will transfer the one-dimensional test to the original function without differentiating an optimizer with respect to the length. Indeed, for every $y$ and every $\ell$ sufficiently close to $\ell_0$,
\begin{equation}\label{eq:moving-center-test}
 f(y,t+\ell)\le P_\ell f(x_0+d\ell,t)+\frac{|y-x_0-d\ell|^2}{2\ell}
 \le \psi(\ell)+\frac{|y-x_0-d\ell|^2}{2\ell}.
\end{equation}
Both inequalities in \eqref{eq:moving-center-test} are equalities at $(y_0,\ell_0)$. Since $(y,\ell)\mapsto (y,t+\ell)$ is a translation, the right hand side of \eqref{eq:moving-center-test} is an upper test function for $f$ in the joint variables. Its derivative in $y$ at contact is the velocity of the optimizing segment,
$$
 Q=\frac{y_0-(x_0+d\ell_0)}{\ell_0}.
$$
In \eqref{eq:fitted-pde} it is this horizontal derivative that determines the direction of the Hessian test. We must therefore differentiate the test function twice on the line $(y,\ell)=(y_0+sQ,\ell_0+s)$, holding $Q$ fixed. Along the line the horizontal displacement is
$$
 y_0+sQ-x_0-d(\ell_0+s)=(\ell_0+s)Q-sd,
$$
so the cost becomes
\begin{equation}\label{eq:moving-center-cost}
 \frac{|(\ell_0+s)Q-sd|^2}{2(\ell_0+s)}
 =\frac{\ell_0+s}{2}|Q|^2-sQ\cdot d+\frac{s^2|d|^2}{2(\ell_0+s)}.
\end{equation}
For a fixed center the cost in \eqref{eq:moving-center-cost} is affine in $s$. When $d\ne0$, only the term containing $s^2|d|^2$ has nonzero second derivative. Indeed, the product rule gives
$$
 \left.\frac{d^2}{ds^2}\left(s^2\frac{|d|^2}{2(\ell_0+s)}\right)\right|_{s=0}
 =2\frac{|d|^2}{2\ell_0}=\frac{|d|^2}{\ell_0},
$$
since both $s^2$ and its first derivative vanish at zero. The test function also contains $\psi(\ell_0+s)$, and the subsolution inequality gives
$$
 0\le\psi''(\ell_0)+\frac{|d|^2}{\ell_0}.
$$
This explains the correction in \eqref{eq:moving-center-convexity}. We want to add a function of $\ell$ whose second derivative is $|d|^2/\ell$ and whose value at zero is zero. Integrating twice gives $|d|^2\ell\log\ell$ up to a linear term.

Suppose now that $\phi$ touches the corrected function from above at $\ell_0$. Then
$$\psi(\ell)=\phi(\ell)-|d|^2\ell\log\ell$$
touches $P_\ell f(x_0+d\ell,t)$ from above at $\ell_0$. Since $(\ell\log\ell)''=\ell^{-1}$, we get
$$
 \phi''(\ell_0)=\psi''(\ell_0)+\frac{|d|^2}{\ell_0}\ge0.
$$

Let $F$ denote the function in \eqref{eq:moving-center-convexity} and $L$ a chord on an interval $[a,b]$ of positive admissible lengths. If $F>L$ somewhere, then for some sufficiently small $\delta>0$,
$$
 \max_{[a,b]}\big(F(\ell)-L(\ell)-\delta(\ell-a)(b-\ell)\big)>0.
$$
The difference vanishes at the endpoints, so the maximum is attained in the interior. Adding this maximum to $L(\ell)+\delta(\ell-a)(b-\ell)$ gives an upper test function there with second derivative $-2\delta$, a contradiction. Thus every chord lies above $F$, proving convexity. Continuity extends the chord inequalities to length zero.

Finally if $f$ is a supersolution, the reflection $\widetilde f(x,t)=-f(x,-t)$ is a subsolution on the reflected interval. Directly from \eqref{eq:quadratic-envelopes},
$$
 P_\ell\widetilde f(x,-t)=\sup_y\left\{-f(y,t-\ell)-\frac{|y-x|^2}{2\ell}\right\}
 =-M_\ell f(x,t).
$$
The convexity just proved for $d=0$ gives the claimed concavity.
\end{proof}

For $z=(x,t)$ and $\ell>0$ we use the two slopes
\begin{equation}\label{eq:envelope-slopes}
 S_\ell^+f(z)=\frac{P_\ell f(z)-f(z)}{\ell},\qquad
 S_\ell^-f(z)=\frac{f(z)-M_\ell f(z)}{\ell}.
\end{equation}
Both differences are oriented towards increasing $t$. If $f(x,t)=p\cdot x+qt+c$, then \eqref{eq:joint-hopf-lax-motivation} gives
\begin{equation}\label{eq:affine-envelope-model}
 \begin{aligned}
  P_\ell f&=f+\ell\widehat H(p,q),\qquad M_\ell f=f-\ell\widehat H(p,q),\\
  S_\ell^+f&=S_\ell^-f=\widehat H(p,q).
 \end{aligned}
\end{equation}
For the forward problem the maximizing endpoint is $x+\ell p$. For the backward problem, writing the endpoint as $x+h$ gives
$$
 f(x+h,t-\ell)+\frac{|h|^2}{2\ell}
 = f(x,t)-\ell\widehat H(p,q)+\frac{|h+\ell p|^2}{2\ell}.
$$
Thus the minimizing endpoint is $x-\ell p$. For a general fit these identities describe the approximating plane. To recover the Hamiltonian of the function itself, we let the length tend to zero.

\begin{remark}\label{rem:envelope-expansion}
For smooth functions, the slopes recover the Hamiltonian, and the difference of the slopes divided by $\ell$ recovers $\mathscr F[f]$.

Indeed, suppose $f\in C(\mathbb R^n\times I)$ satisfies \eqref{eq:subquadratic-growth} and is $C^2$ near $z$. We claim that
\begin{equation}\label{eq:smooth-envelope-expansion}
 \begin{aligned}
 P_\ell f&=f+\ell\left(f_t+\frac{|D_xf|^2}{2}\right)
                 +\frac{\ell^2}{2}\mathscr F[f]+o(\ell^2),\\
 M_\ell f&=f-\ell\left(f_t+\frac{|D_xf|^2}{2}\right)
                 +\frac{\ell^2}{2}\mathscr F[f]+o(\ell^2)
 \end{aligned}\qquad\text{as }\ell\to 0^+,
\end{equation}
where all functions are evaluated at $z$. Thus, at this point,
$$
 \lim_{\ell\to 0^+}S_\ell^\pm f=f_t+\frac{|D_x f|^2}{2},\qquad
 \lim_{\ell\to 0^+}\frac{P_\ell f+M_\ell f-2f}{\ell^2}=\mathscr F[f].
$$

\medskip
\noindent{\bf Step 1: The forward expansion.}
To justify \eqref{eq:smooth-envelope-expansion}, fix a closed ball about $z$ inside the smooth neighborhood. By \eqref{eq:optimizer-localization}, for all sufficiently small $\ell$ every optimizing endpoint lies in the interior of this ball. In both expansions the constants in the $O$ terms depend only on the bounds for $|D_x f|$ and $|D^2 f|$ on this ball and are uniform over the optimizers. Write a forward endpoint as $(x+\ell Q_\ell,t+\ell)$. Differentiation with respect to the optimizing horizontal variable gives
$$
 \begin{aligned}
 0&=D_x f(x+\ell Q_\ell,t+\ell)-\frac{x+\ell Q_\ell-x}{\ell},\\
 Q_\ell&=D_x f(x+\ell Q_\ell,t+\ell).
 \end{aligned}
$$
Since $D_x f$ is bounded on the ball, $Q_\ell$ is bounded, so the distance from $z$ to the endpoint is $\ell\sqrt{1+|Q_\ell|^2}=O(\ell)$. Integrating the Hessian along the joining segment now gives
\begin{equation}\label{eq:optimizer-velocity}
 |Q_\ell-D_xf(z)|\le
 \ell\sqrt{1+|Q_\ell|^2}\sup_{\text{ball}}|D^2f|=O(\ell)\qquad\text{as }\ell\to 0^+.
\end{equation}
Apply Taylor's formula at $z$ with increment $\ell(Q_\ell,1)$. In the first-order term subtract the cost using
$$
 D_xf(z)\cdot Q_\ell-\frac{|Q_\ell|^2}{2}
 =\frac{|D_xf(z)|^2}{2}-\frac{|Q_\ell-D_xf(z)|^2}{2}.
$$
This gives
\begin{align*}
 P_\ell f(z)
 &=f(x+\ell Q_\ell,t+\ell)-\frac\ell2|Q_\ell|^2\\
 &=f(z)+\ell\left(f_t(z)+\frac{|D_xf(z)|^2}{2}\right)
             -\frac{\ell}2|Q_\ell-D_xf(z)|^2\\
 &\qquad+\frac{\ell^2}2 D^2 f(z)[(Q_\ell,1),(Q_\ell,1)]+o(\ell^2)\quad\text{as }\ell\to 0^+.
\end{align*}
Here the Taylor remainder is $o(\ell^2)$ uniformly over all optimizers. Indeed its absolute value is bounded by half the squared length of the increment times the oscillation of $D^2f$ on the segment. By \eqref{eq:optimizer-velocity}, the term $\ell|Q_\ell-D_xf(z)|^2$ is $O(\ell^3)$. In the Hessian term we can replace $Q_\ell$ by $D_xf(z)$ at a cost of $o(\ell^2)$ by continuity of the quadratic form. This gives the first expansion in \eqref{eq:smooth-envelope-expansion}.

\medskip
\noindent{\bf Step 2: The backward expansion.}
For a backward optimizer write the endpoint as $(x-\ell Q_\ell,t-\ell)$, with $Q_\ell$ now the velocity of this second segment oriented towards $z$. The stationarity condition becomes
$$
 0=D_xf(x-\ell Q_\ell,t-\ell)+\frac{x-\ell Q_\ell-x}{\ell}.
$$
Hence $Q_\ell=D_xf(x-\ell Q_\ell,t-\ell)$. Applying the argument of \eqref{eq:optimizer-velocity} along the backward segment gives $Q_\ell=D_xf(z)+O(\ell)$ as $\ell\to 0^+$. The first-order term changes sign and the cost is added. Thus
\begin{align*}
 M_\ell f(z)
 &=f(x-\ell Q_\ell,t-\ell)+\frac\ell2|Q_\ell|^2\\
 &=f(z)-\ell\left(f_t(z)+\frac{|D_xf(z)|^2}{2}\right)
       +\frac\ell2|Q_\ell-D_xf(z)|^2\\
 &\qquad\qquad+\frac{\ell^2}2D^2f(z)[(Q_\ell,1),(Q_\ell,1)]+o(\ell^2)\quad\text{as }\ell\to 0^+.
\end{align*}
The second derivative has the same sign for both segments because both entries of the bilinear form have changed sign. The velocity estimate and the uniform Taylor remainder therefore yield the second identity in \eqref{eq:smooth-envelope-expansion}.
\end{remark}

Under their local boundedness and Lipschitz assumptions, Evans and Savin \cite[(3.1)--(3.10), Theorem~3.1]{ES2008} proved monotonicity of the corresponding slopes at small lengths and equality of their finite limits at a fixed center. For solutions of \eqref{eq:fitted-pde}, we assume only continuity and \eqref{eq:subquadratic-growth} on entire slices. We follow \cite[Lemmas~4.4 and~4.5]{openai2026}, using horizontal increments to sharpen the growth bound in \cite[(4.14)]{openai2026}. At the contact points considered below, we need a separate argument to rule out the limit $-\infty$.

\begin{lemma}\label{lem:envelope-slopes}
Let $f\in C(\mathbb R^n\times I)$ satisfy \eqref{eq:subquadratic-growth}. We use only lengths for which the indicated time arguments lie in $I$.
For a subsolution of \eqref{eq:fitted-pde}, $S_\ell^+f(z)$ is nondecreasing in $\ell$, and
\begin{equation}\label{eq:+control-}
 \limsup_{\ell\to 0^+}S_\ell^-f(z) \le\lim_{\ell\to 0^+}S_\ell^+f(z).
\end{equation}
For a supersolution of \eqref{eq:fitted-pde}, $S_\ell^-f(z)$ is nondecreasing and
\begin{equation}\label{eq:minus-control-plus}
 \limsup_{\ell\to 0^+}S_\ell^+f(z)
 \le\lim_{\ell\to 0^+}S_\ell^-f(z).
\end{equation}
For a solution the two slopes are nondecreasing and have a common limit
\begin{equation}\label{eq:common-slope-limit}
 H_f(z)=\lim_{\ell\to 0^+}S_\ell^+f(z)
       =\lim_{\ell\to 0^+}S_\ell^-f(z)\in[-\infty,\infty).
\end{equation}
This function is upper semicontinuous. By \eqref{eq:smooth-envelope-expansion}, $H_f=\widehat H(D_xf,f_t)$ wherever $f$ is $C^2$ in a neighborhood.

Moreover, for $v\in\Aclass$ centered at $(0,0)$ or $(0,1)$, $z\in\mathcal B_K$, $K\ge2$ and $0<\ell\le K$, we have
\begin{equation}\label{eq:uniform-slope-upper}
 S_\ell^+v(z),\ S_\ell^-v(z)\le C(1+\log K)^2,
\end{equation}
and every optimizing endpoint for $P_Kv(z)$ or $M_Kv(z)$ is at distance at most $CK(1+\log K)$ from $z$, where $C=C(C_0)$.
\end{lemma}
\begin{proof}
\noindent{\bf Step 1: Monotonicity and comparison of the two slopes.}
For a subsolution and $0<\ell<h$ with both forward lengths admissible, express $\ell$ as the convex combination $\ell=\left(1-\frac\ell h\right)0+\frac\ell h\,h$. Convexity and $P_0f=f$ give
$$
 P_\ell f(z)\le\left(1-\frac{\ell}{h}\right)f(z)+\frac{\ell}{h}P_h f(z).
$$
Subtract $f(z)$ and divide by $\ell$ to obtain $S_\ell^+f(z)\le S_h^+f(z)$. Thus the limit at zero is an infimum and may equal $-\infty$.

To compare the backward slope with a forward slope, we use the same segment in both comparisons. The backward endpoint must then serve as the starting point for the forward comparison. Choose a minimizer $y_\ell$ for $M_\ell f(z)$ and set $z_\ell^-=(y_\ell,t-\ell)$. Going forward from $z_\ell^-$ with length $\ell$, one possible endpoint is $z$ itself. This gives
$$
 P_\ell f(z_\ell^-)\ge f(z)-\frac{|y_\ell-x|^2}{2\ell}.
$$
The cost is the same as in the definition of $M_\ell f(z)$. Subtracting $f(z_\ell^-)$ and dividing by $\ell$ gives the first inequality in \eqref{eq:minus-le-plus}. Forward monotonicity at $z_\ell^-$ gives the second. Thus
\begin{equation}\label{eq:minus-le-plus}
 S_\ell^-f(z)=\frac{f(z)-f(z_\ell^-)}{\ell}-\frac{|y_\ell-x|^2}{2\ell^2}
 \le S_\ell^+f(z_\ell^-)\le S_h^+f(z_\ell^-)
\end{equation}
provided $0<\ell<h$ and $[t-h,t+h]\subset\subset I$. In particular, $t-\ell+h\in I$. First hold $h$ fixed. By \eqref{eq:optimizer-localization}, $z_\ell^-\to z$ as $\ell\to 0^+$, and $S_h^+f$ is continuous at the fixed positive length. Consequently
$$
 \limsup_{\ell\to 0^+}S_\ell^-f(z)\le S_h^+f(z).
$$
Only now let $h\to 0^+$. This proves \eqref{eq:+control-}, including the case when its right hand side is $-\infty$.

\medskip
\noindent{\bf Step 2: The common limit and its upper semicontinuity.}
For a supersolution, apply \eqref{eq:+control-} and forward monotonicity to $\widetilde f(x,t)=-f(x,-t)$. In fact
$$
 S_\ell^+\widetilde f(x,-t)=S_\ell^- f(x,t),\qquad
 S_\ell^-\widetilde f(x,-t)=S_\ell^+ f(x,t)
$$
by \eqref{eq:quadratic-envelopes} and \eqref{eq:envelope-slopes}. This proves \eqref{eq:minus-control-plus} and backward monotonicity. For a solution both limits exist by monotonicity. Each bounds the other by \eqref{eq:+control-} and \eqref{eq:minus-control-plus}, proving \eqref{eq:common-slope-limit}. This common limit is bounded above by every forward slope of positive admissible length, each of which is finite.

To check upper semicontinuity, let $z_i\to z$ and fix $h>0$ small enough to be admissible at $z$. Since $I$ is open, $h$ is also admissible at $z_i$ for all sufficiently large $i$. Then
$$
 \limsup_{i\to\infty} H_f(z_i)
 \le\lim_{i\to\infty} S_h^+f(z_i)=S_h^+f(z).
$$
Taking the infimum over arbitrarily small $h>0$ gives the bound by $H_f(z)$.

\medskip
\noindent{\bf Step 3: Bounds for the endpoints and the slopes.}
For the uniform estimates, monotonicity reduces the proof to length $K$. Write the optimizing horizontal endpoint as $x\pm KQ$, so $Q$ is the velocity of the segment. Comparison with the stationary competitor gives
\begin{equation}\label{eq:vy+-vx}
 \frac K2 |Q|^2\le |v(x\pm KQ,t\pm K)-v(x,t\pm K)|.
\end{equation}
The two values are on the same horizontal slice. In the following estimates $C=C(C_0)$. If $|Q|\ge1$, apply \eqref{eq:fitted-horizontal-all-radii} at $(x,t\pm K)\in\mathcal B_{2K}$ with radius $K|Q|$ to obtain
$$
 \frac K2 |Q|^2\le CK|Q|(1+\log K+\log |Q|).
$$
After division by $K|Q|$ this becomes $\frac{|Q|}{2}\le C(1+\log K)+C\log|Q|$. Since $s^{-1}\log s\to0$ as $s\to\infty$, there exists a threshold depending only on $C_0$ above which $C\log|Q|\le \frac{|Q|}{4}$. Thus $|Q|\le 4C(1+\log K)$ above the threshold. Below the threshold, including $|Q|<1$, we can simply increase $C$. The full distance to the endpoint is $K\sqrt{1+|Q|^2}$, bounded as claimed.

We still need a bound for the function values at these endpoints. Using \eqref{eq:fitted-growth} on a much larger box could lose a power of the logarithm. Instead use \eqref{eq:fitted-horizontal-all-radii} on the slice of height $t\pm K$, starting at $(x,t\pm K)\in\mathcal B_{2K}$ and with radius $r=CK(1+\log K)\ge K|Q|$, where $C\ge1$. Since $\log r\le\log C+2\log K$, it gives
$$
 |v(x\pm KQ,t\pm K)-v(x,t\pm K)|\le CK(1+\log K)^2.
$$
By \eqref{eq:fitted-growth} on $\mathcal B_{2K}$ both $|v(x,t\pm K)|$ and $|v(x,t)|$ satisfy the same bound. In the slope expression the cost appears with a negative sign in each case, so
$$
 S_K^\pm v(x,t)
 \le \frac{|v(x\pm KQ,t\pm K)-v(x,t)|}{K}
 \le C(1+\log K)^2.
$$
This proves \eqref{eq:uniform-slope-upper}.
\end{proof}

We need a converse to the fixed-center convexity statement in Lemma~\ref{lem:quadratic-envelopes}. It   allows us to verify the subsolution property of the barycentric envelope by comparing function values. To see the difficulty, suppose a smooth function $\phi$ of compact support touches $f$ from above at $z$. The forward comparison gives $S_\ell^+f(z)\le S_\ell^+\phi(z)$ for small $\ell$, but to read off the sign of $\mathscr F[\phi](z)$ in \eqref{eq:smooth-envelope-expansion} we need the two slopes to have the same limit. The backward comparison gives the missing lower bound.

\begin{lemma}\label{lem:forward-criterion}
Suppose $f\in C(\mathbb R^n\times I)$ satisfies \eqref{eq:subquadratic-growth}. Assume that each point has a neighborhood and a number $h_0>0$ such that, for every $z$ in that neighborhood, $\ell\mapsto P_\ell f(z)$ is defined and convex on $[0,h_0]$. Then $f$ is a viscosity subsolution of \eqref{eq:fitted-pde}.
\end{lemma}
\begin{proof}
\noindent{\bf Step 1: Comparison at a backward minimizing endpoint.}
Fix a point $z=(x,t)$ and a neighborhood and common interval as in the assumption. 

We first choose $0<h\le h_0$ small enough that $[t-h,t+h]\subset\subset I$. For a minimizing backward endpoint $z_\ell^-$, the localization in \eqref{eq:optimizer-localization} ensures $z_\ell^-$ belongs to this neighborhood for all sufficiently small $\ell$. Convexity in the assumption gives forward monotonicity at $z_\ell^-$, and hence the competitor argument of \eqref{eq:minus-le-plus} yields
$$
 S_\ell^- f(z)\le S_h^+f(z_\ell^-)
 \qquad\text{for all sufficiently small }\ell\in(0,h).
$$
Passing first to the upper limit as $\ell\to 0^+$ and then letting $h\to 0^+$ proves \eqref{eq:+control-} using only the assumed convexity.

\medskip
\noindent{\bf Step 2: The upper test inequality.}
Let $\phi$ be an upper test function at $z$. To apply \eqref{eq:smooth-envelope-expansion}, multiply $\phi$ by a smooth cutoff equal to one near $z$ and compactly supported where $\phi$ is defined, and extend by zero. We keep the notation $\phi$ for this test, which has the same derivatives at $z$. The inequality $f\le\phi$ need only hold near $z$. Indeed, for small lengths a maximizing endpoint for $P_\ell f(z)$ belongs to that neighborhood. Evaluating $\phi$ at this endpoint gives $$P_\ell f(z)\le P_\ell\phi(z).$$
For the backward comparison we need a minimizing endpoint for $M_\ell\phi(z)$. Indeed, if $y_\ell$ is such a minimizer, then \eqref{eq:optimizer-localization} applied to $\phi$ puts $(y_\ell,t-\ell)$ in the same neighborhood for small $\ell$, and
$$
 M_\ell f(z)\le f(y_\ell,t-\ell)+\frac{|y_\ell-x|^2}{2\ell}
 \le \phi(y_\ell,t-\ell)+\frac{|y_\ell-x|^2}{2\ell}=M_\ell\phi(z).
$$
Since $f(z)=\phi(z)$ and the slopes have opposite signs in front of the envelopes,
$$
 S_\ell^-\phi(z)\le S_\ell^-f(z),\qquad
 S_\ell^+f(z)\le S_\ell^+\phi(z).
$$
By \eqref{eq:+control-} and \eqref{eq:smooth-envelope-expansion}, this yields
$$
 \phi_t+\frac{|D_x\phi|^2}{2}
 \le\limsup_{\ell\to 0^+}S_\ell^-f
 \le\lim_{\ell\to 0^+}S_\ell^+f\le
 \phi_t+\frac{|D_x\phi|^2}{2}
 \quad\text{at }z.
$$
Forward monotonicity now implies
$$
 S_\ell^+\phi(z)\ge S_\ell^+f(z)\ge \phi_t(z)+\frac{|D_x\phi(z)|^2}{2}
$$
for all small $\ell>0$. Subtracting the right hand side and using the forward expansion in \eqref{eq:smooth-envelope-expansion} gives
$$
 \begin{aligned}
 0&\le S_\ell^+\phi(z)-\phi_t(z)-\frac{|D_x\phi(z)|^2}{2} =\frac{\ell}{2}\mathscr F[\phi](z)+o(\ell)
 \qquad\text{as }\ell\to 0^+.
 \end{aligned}
$$
Multiplying by $2\ell^{-1}$ and letting $\ell\to 0^+$ proves $\mathscr F[\phi](z)\ge0$.
\end{proof}

We complete this subsection by isolating the following rigidity result, an equality case that will be used at the end of the propagation argument. As in \cite[Lemma~8.1]{openai2026}, equality at one point for every length suffices. The idea is to obtain an upper bound for the increment between any two points, and then apply it to a backward and a forward optimizer. Going by way of the given point will cost exactly as much as joining the two optimizers directly. This forces the two segments to have the same velocity.

\begin{lemma}\label{lem:all-length-rigidity}
Let $v\in\Aclass$. Suppose there exist $(b,t_0)\in\mathbb R^n\times\mathbb R$
and $h\in\mathbb R$ with
$$
 S_\ell^+v(b,t_0)=S_\ell^-v(b,t_0)=h\qquad \text{for any }\ell>0.
$$
Then there exist $p\in\mathbb R^n$ and $c\in\mathbb R$ such that
$$v(x,t)=p\cdot x+\left(h-\frac{|p|^2}2\right)t+c$$
for every $(x,t)$.
\end{lemma}
\begin{proof}
\noindent{\bf Step 1: Bounds on each side of the slice $t=0$.}
By translating the point to the origin and subtracting $v(b,t_0)$, we may suppose that $v(0,0)=0$ and both slopes at the origin equal $h$ at every length. Then
$$
 P_s v(0,0)=hs,\qquad M_s v(0,0)=-hs\qquad\text{for every }s>0.
$$
In particular,
\begin{equation}\label{eq:rigidity-origin-upper}
 v(y,s)\le hs+\frac{|y|^2}{2s}\qquad\text{for any }y\in\mathbb R^n\text{ and }s>0.
\end{equation}
We first use comparisons with distant slices to carry the bound $h$ to other starting points. Fix $(x,t)$ with $t>0$ and apply \eqref{eq:rigidity-origin-upper} at height $t+\ell$. The cost of the straight path from $(0,0)$ to $(y,t+\ell)$ is at most that of the path through $(x,t)$. By \eqref{eq:cost-completion},
$$
 \frac{|y|^2}{2(t+\ell)}
 \le \frac{|x|^2}{2t}+\frac{|y-x|^2}{2\ell}.
$$
Thus for every $y$,
$$
 v(y,t+\ell)-\frac{|y-x|^2}{2\ell}
 \le h(t+\ell)+\frac{|x|^2}{2t}.
$$
Take the supremum in $y$, subtract $v(x,t)$ and divide by $\ell$. By monotonicity, for any fixed $0<r<\ell$ we obtain
\begin{equation}\label{eq:rigidity-slope-error}
 S_r^+ v(x,t)\le S_\ell^+v(x,t)
 \le h+\frac1\ell\left(ht+\frac{|x|^2}{2t}-v(x,t)\right).
\end{equation}
The expression in parentheses in \eqref{eq:rigidity-slope-error} is independent of $\ell$, so letting $\ell\to\infty$ gives $S_r^+v(x,t)\le h$ for each $r>0$. By continuity at this fixed length we may let $t\to 0^+$. In particular we do not need to control the error term uniformly as $t$ approaches zero. The reflected solution $-v(x,-t)$ has the same two slopes at the origin. Its forward bound for nonnegative heights gives $S_r^-v(x,t)\le h$ for $t\le0$.

\medskip
\noindent{\bf Step 2: Comparison across the slice $t=0$.}
We claim that
\begin{equation}\label{eq:rigidity-directed}
 \begin{gathered}
 v(y,t+\ell)-v(x,t)\le h\ell+\frac{|y-x|^2}{2\ell} \qquad
 \text{for any }x,y\in\mathbb R^n,\ t\in\mathbb R\text{ and }\ell>0.
 \end{gathered}
\end{equation}
If $t\ge0$, the endpoint $(y,t+\ell)$ is a competitor in $P_\ell v(x,t)$, so the forward bound gives \eqref{eq:rigidity-directed}. If $t+\ell\le0$, use $(x,t)$ as the competitor in $M_\ell v(y,t+\ell)$. In this case
$$
 v(y,t+\ell)-h\ell\le M_\ell v(y,t+\ell)
       \le v(x,t)+\frac{|y-x|^2}{2\ell}.
$$
If $t<0<t+\ell$, let $w=x-\frac{t}{\ell}(y-x)$ be the horizontal coordinate where the segment crosses height zero. Use the backward comparison up to $(w,0)$ and then the forward comparison from there. They give
$$
 \begin{aligned}
 v(w,0)-v(x,t)&\le -th+\frac{|w-x|^2}{2(-t)},\\
 v(y,t+\ell)-v(w,0)&\le (t+\ell)h+\frac{|y-w|^2}{2(t+\ell)}.
 \end{aligned}
$$
Since $w-x=-\frac{t}{\ell}(y-x)$ and $y-w=\frac{t+\ell}{\ell}(y-x)$, the velocities on the two segments agree,
$$
 \frac{w-x}{-t}=\frac{y-w}{t+\ell}=\frac{y-x}{\ell}.
$$
Thus the two costs add up to
$$
 \frac{|w-x|^2}{2(-t)}+\frac{|y-w|^2}{2(t+\ell)}
 =\frac{-t+(t+\ell)}{2}\left|\frac{y-x}{\ell}\right|^2
 =\frac{|y-x|^2}{2\ell}.
$$
Adding the two bounds for the increments of $v$ now gives \eqref{eq:rigidity-directed} also in the third case.

\medskip
\noindent{\bf Step 3: A common velocity at all lengths.}
Now choose arbitrary forward and backward optimizing endpoints $(\ell Q_+,\ell)$ and $(-rQ_-,-r)$ from the origin. Then
$$
 v(\ell Q_+,\ell)=h\ell+\frac\ell2|Q_+|^2,\qquad
 v(-rQ_-,-r)=-hr-\frac r2|Q_-|^2.
$$
Apply \eqref{eq:rigidity-directed} from the backward to the forward endpoint. The displacement is $\ell Q_++rQ_-$ in the horizontal variable and $\ell+r$ in the vertical variable. Substituting the endpoint values gives
$$
 h(\ell+r)+\frac{\ell|Q_+|^2+r|Q_-|^2}{2}
 \le h(\ell+r)+\frac{|\ell Q_++rQ_-|^2}{2(\ell+r)}.
$$
Cancel $h(\ell+r)$ and expand $|\ell Q_++rQ_-|^2$ to obtain
\begin{equation}\label{eq:equality-velocity-cost}
 0\ge\frac{\ell|Q_+|^2+r|Q_-|^2}{2}
        -\frac{|\ell Q_++rQ_-|^2}{2(\ell+r)}
   =\frac{\ell r}{2(\ell+r)}|Q_+-Q_-|^2.
\end{equation}
Thus $Q_+=Q_-$. Keeping one backward endpoint fixed and varying all forward choices, then keeping one forward endpoint fixed and varying all backward choices, we obtain a single velocity $p$ and a complete line of equality
$$
 v(ps,s)=\left(h+\frac{|p|^2}2\right)s\qquad\text{for any }s\in\mathbb R.
$$

\medskip
\noindent{\bf Step 4: Comparison with the two ends of the line.}
Finally fix $(x,t)$. For $s<t$, \eqref{eq:rigidity-directed} from $(ps,s)$ to $(x,t)$ gives
\begin{equation}\label{eq:line-remote-upper}
 \begin{aligned}
 v(x,t)&\le v(ps,s) + h(t-s) + \frac{|x-ps|^2}{2(t-s)}\\
 &=ht+\frac s2|p|^2+\frac{|(x-pt)+(t-s)p|^2}{2(t-s)}\\
 &=ht+\frac t2|p|^2+p\cdot(x-pt)+\frac{|x-pt|^2}{2(t-s)}\\
 &=p\cdot x+\left(h-\frac{|p|^2}2\right)t+\frac{|x-pt|^2}{2(t-s)}.
 \end{aligned}
\end{equation}
For $s>t$ compare in the reverse order. Since $ps-x=(s-t)p-(x-pt)$, this gives
\begin{equation}\label{eq:line-remote-lower}
 \begin{aligned}
 v(x,t)&\ge v(ps,s)-h(s-t)-\frac{|ps-x|^2}{2(s-t)}\\
 &=ht+\frac s2|p|^2-\frac{s-t}2|p|^2+p\cdot(x-pt)
       -\frac{|x-pt|^2}{2(s-t)}\\
 &=p\cdot x+\left(h-\frac{|p|^2}2\right)t-\frac{|x-pt|^2}{2(s-t)}.
 \end{aligned}
\end{equation}
Let $s\to-\infty$ in \eqref{eq:line-remote-upper} and $s\to+\infty$ in \eqref{eq:line-remote-lower}. Since $x-pt$ is fixed, the errors vanish. The two bounds coincide, proving the affine formula in the translated coordinates. Returning to the original ones adds the constant $v(b,t_0)-p\cdot b-\left(h-\frac12|p|^2\right)t_0$.
\end{proof}

\begin{remark}
The comparisons \eqref{eq:line-remote-upper} and \eqref{eq:line-remote-lower} have a counterpart in the proof of Corollary~\ref{cor:c2-cone-liouville}. There the gradient flow gives a complete line of equality in the Lipschitz bound. In the blow-up argument of Crandall and Evans \cite[pp.~126--127, (11)--(14)]{CE2001}, equality with a positive Lipschitz constant forces the two extremal points on each sphere to be antipodal. Here we optimize on different horizontal slices, and strict convexity of the quadratic cost in \eqref{eq:equality-velocity-cost} joins the segments into a single line. In each case, comparison with the two ends of the line determines the value at every other point.
\end{remark}

\subsection{The barycentric envelope and extremal contact}\label{sec:envelopes-contact}

Lemma~\ref{lem:all-length-rigidity} gives rigidity as soon as we have equality in two
comparisons at every length. Our first step towards these equalities is to find two ordered functions that agree at one point. The difficulty is to arrange that, when following the contact to smaller scales, we keep track of the failure of affinity of the original
function.

On a horizontal slice, the value of an affine function at a barycenter equals the weighted average of its values at the given points.
We would like to measure how much this average can exceed the value at the barycenter, while accounting for the spread of the points.
For instance, for $f(y)=|y|$ on the line, the average at $R$ and $-R$ with $R>0$ exceeds $f(0)$ by $R$, which can be arbitrarily large.

Following \cite[Section~5.1, (5.1)]{openai2026}, we use a quadratic penalty
for the spread of the points. Let $f\in C(\mathbb R^n\times I)$ satisfy
\eqref{eq:subquadratic-growth}. Fix a slice $t$ and consider finitely
many points $y_i$ with weights $\theta_i$ and barycenter $x$, so that
$$
 \theta_i>0,\qquad \sum_i\theta_i=1,\qquad
 \sum_i\theta_i y_i=x.
$$
For $s>0$ we define the barycentric envelope by
\begin{equation}\label{eq:barycentric-envelope}
 \mathcal C_s f(x,t)=\sup\left\{\sum_i\theta_i f(y_i,t)
                      -\frac{\rho^2}{2s}\right\},\qquad
 \rho^2=\sum_i\theta_i|y_i-x|^2,
\end{equation}
where the supremum runs over all such configurations. Thus $\rho$ is the root mean square distance to the barycenter. The one-point configuration $y_1=x$ gives 
$$\mathcal C_s f(x,t)\ge f(x,t).$$
For the two points $\pm R$ with equal weights in our example, we have $\rho=R$ and the excess after subtracting the penalty is
$$
 R-\frac{R^2}{2s}=\frac{s}{2}-\frac{(R-s)^2}{2s}.
$$
Thus the largest excess among these pairs is $\frac s2$, attained at $R=s$.
Increasing $s$ decreases the penalty without changing the slice. In particular, $s$ and $t$ play different
roles and later we will choose $s=t$ on the positive half-space.
This choice allows us to relate the envelopes at heights $t$ and $t+h$ by the forward comparison $P_h$ defined in \eqref{eq:quadratic-envelopes}.

We can also obtain the envelope by lowering paraboloids onto the graph
of the slice. For a fixed center $b$ the paraboloid

$$y\mapsto \frac{|y-b|^2}{2s}+c$$
first touches the graph from above when
$$
 c=\sup_y\left\{ f(y,t)-\frac{|y-b|^2}{2s}\right\}.
$$
Indeed, each $y$ gives a lower bound on the admissible values of $c$,
and the supremum of these bounds is attained since $f$ has
subquadratic growth. For any configuration as in
\eqref{eq:barycentric-envelope} we have
\begin{equation}\label{eq:variance}
 \sum_i\theta_i|y_i-b|^2
 =\sum_i\theta_i|y_i-x|^2
   +2(x-b)\cdot\sum_i\theta_i(y_i-x)+|x-b|^2 =\rho^2+|x-b|^2.
\end{equation}
The middle term vanishes by the barycenter condition. Hence
\begin{equation}\label{eq:barycentric-paraboloid-bound}
 \sum_i\theta_i f(y_i,t)-\frac{\rho^2}{2s}
 \le c+\frac1{2s}\sum_i\theta_i|y_i-b|^2-\frac{\rho^2}{2s}
 =c+\frac{|x-b|^2}{2s}.
\end{equation}
The right-hand side of \eqref{eq:barycentric-paraboloid-bound} is the height of the paraboloid at $x$. Equality
holds precisely when every $y_i$ is a contact point, since its weight
is positive. This suggests moving the center $b$ until the contact
points have $x$ in their convex hull.

Let us first do this for $f(y)=|y|$ as an example. For either choice of sign,
$$
 \pm y-\frac{(y-b)^2}{2s}
 =\pm b+\frac{s}{2}-\frac{(y-b\mp s)^2}{2s}.
$$
Taking the larger of the two maxima gives $c=|b|+\frac{s}{2}$.
We now minimize the height of the paraboloid at $x$ over $b$.
By symmetry we may assume $x\ge0$. Replacing $b$ by $|b|$ can only decrease the distance from $x$. Completing the square gives
$$
 |b|+\frac{s}{2}+\frac{(x-b)^2}{2s}
 =x+\frac{\big(b-(x-s)\big)^2}{2s}\qquad\text{for any } b\ge0.
$$
The nearest point in $[0,\infty)$ to $x-s$ is zero when $0\le x\le s$ and $x-s$ when $x\ge s$. Reflecting back, the minimizing center is zero for $|x|\le s$ and $x-s\,\mathrm{sign}(x)$ for $|x|\ge s$.

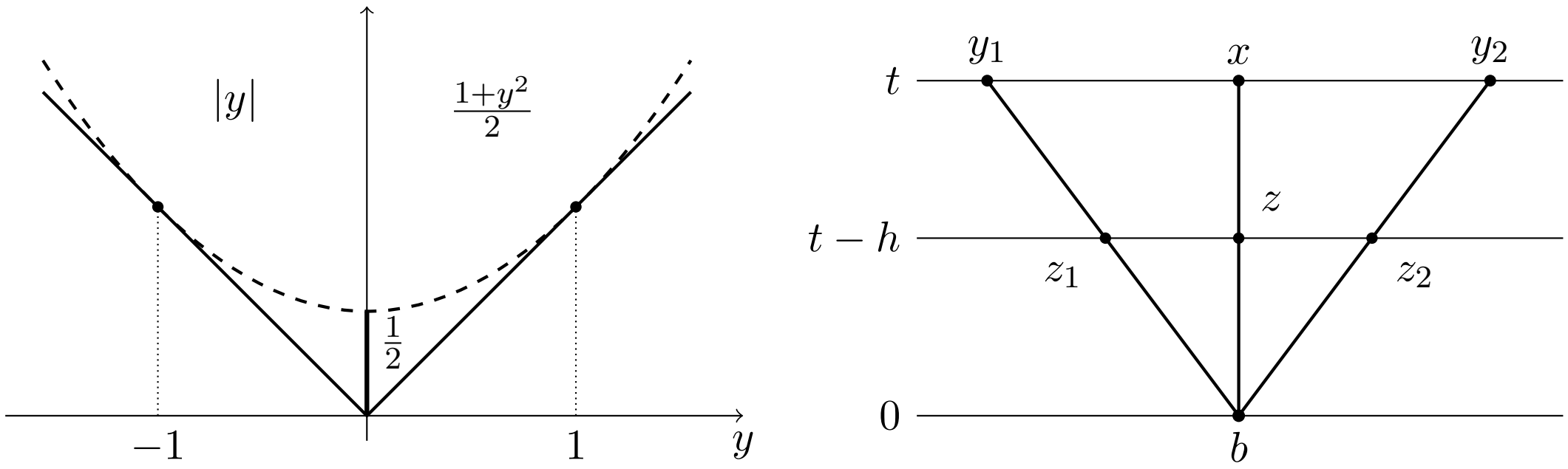
\begin{figure}[htbp]
\centering
\begin{tikzpicture}[x=1cm,y=1cm,black,font=\small]
\begin{scope}[x=1.87cm,y=1.87cm]
\draw[thin,->] (-1.73,0)--(1.8,0) node[below] {$y$};
\draw[thin,->] (0,-.12)--(0,1.96);
\draw[thick] (-1.55,1.55)--(0,0)--(1.55,1.55);
\draw[thick,dashed] (-1.55,1.70125) parabola bend (0,.5) (1.55,1.70125);
\draw[very thick] (0,0)--(0,.50);
\node at (.125,.35) {$\frac12$};
\foreach \x in {-1,1}{
  \draw[densely dotted] (\x,0) node[below] {$\x$}--(\x,1);
  \fill (\x,1) circle (1.45pt);}
\node at (-.63,1.51) {$|y|$};
\node at (.6,1.48) {$\frac{1+y^2}{2}$};
\end{scope}
\begin{scope}[xshift=7.8cm,x=2.25cm,y=3cm]
\foreach \t/\name in {0/0,0.53/{t-h},1/t}
  \draw[thin] (-1.28,\t) node[left] {$\name$}--(1.29,\t);
\foreach \x/\u/\v in {-1/y_1/z_1,0/x/z,1/y_2/z_2}{
  \draw[thick] (0,0)--(\x,1) node[above] {$\u$};
  \fill (\x,1) circle (1.5pt);
  \fill (.53*\x,.53) circle (1.45pt);}
\fill (0,0) circle (1.6pt) node[below] {$b$};
\node at (-.70,.42) {$z_1$};
\node at (.13,.64) {$z$};
\node at (.70,.42) {$z_2$};
\end{scope}
\end{tikzpicture}
\caption{On the left the parabola $\frac{1+y^2}{2}$ touches $|y|$
at $\pm1$, giving an excess of $\frac12$ at the origin when $s=1$.
On the right the segments start at $(b,0)$, so
$z_i-z=\left(1-\frac ht\right)(y_i-x)$.}
\label{fig:barycentric-rays}
\end{figure}

If $|x|\le s$, the paraboloid with center zero touches $|y|$ at $y=\pm s$. We give them weights $\frac{s\pm x}{2s}$, respectively, omitting a point of zero weight. The barycenter is $x$ and $\rho^2=s^2-x^2$ by \eqref{eq:variance} with $b=0$. Our average after
subtracting the penalty is
$$
 s-\frac{s^2-x^2}{2s}=\frac{s}{2}+\frac{x^2}{2s},
$$
exactly the height of the paraboloid at $x$. If $|x|\ge s$, the minimizing paraboloid touches at $x$ itself, and the single point $x$ suffices.
Suppressing $t$, we have proved
$$
 \mathcal C_s f(x)=
 \begin{cases}
 \frac{s^2+x^2}{2s},& \text{if } |x|\le s,\\[4pt]
 |x|,& \text{if } |x|\ge s.
 \end{cases}
$$
See the left panel of Figure~\ref{fig:barycentric-rays}. We need only the case of finite configurations in \cite[Lemma~5.1]{openai2026}. We use the classical description of the convex envelope on each slice and check the uniformity needed when the slice and the function vary.

\begin{lemma}\label{lem:barycentric-attainment}
Let $f\in C(\mathbb R^n\times I)$ satisfy \eqref{eq:subquadratic-growth}.
For every $x\in\mathbb R^n$, $t\in I$ and $s>0$ we have
\begin{equation}\label{eq:barycentric-dual}
 \mathcal C_s f(x,t)
 =\min_b\left\{\max_y\left(f(y,t)-\frac{|y-b|^2}{2s}\right) +\frac{|x-b|^2}{2s}\right\}.
\end{equation}
There is an attaining configuration in \eqref{eq:barycentric-envelope} with at most $n+1$ points. For any minimizing center $b$, every point of positive weight in any attaining configuration maximizes the inner expression in \eqref{eq:barycentric-dual}. The function
$$\mathcal C_s f(\cdot,t)-\frac{|\cdot|^2}{2s}$$
is concave, and $\mathcal C_s f(x,t)$ is continuous in $(x,t,s)$.
Furthermore, if $f_j\in C(\mathbb R^n\times I)$, $f_j\to f$ locally uniformly as $j\to\infty$ and \eqref{eq:subquadratic-growth} holds uniformly in $j$, then $\mathcal C_s f_j\to\mathcal C_s f$ locally uniformly in $(x,t,s)$ as $j\to\infty$.
\end{lemma}

\begin{proof}
\noindent{\bf Step 1: Uniform localization of both extrema.}
We first restrict the centers $b$ in \eqref{eq:barycentric-dual} to a fixed ball. Once $b$ is bounded, we can bound the maximizing points $y$ uniformly in $b$.
Fix a compact interval $J\subset\subset I$ and assume $|x|\le K$, $t\in J$ and $0<s_0\le s\le s_1$. By \eqref{eq:subquadratic-growth} and continuity, we can choose $C=C(f,J,s_1)$ such that
\begin{equation}\label{eq:f-upper-bound}
  |f(y,t)|\le C+\frac{|y|^2}{8s_1}
 \qquad\text{for any } y\in\mathbb R^n\text{ and }t\in J.   
\end{equation}

In fact, the second term suffices outside a large ball and the first one bounds $|f|$ on the remaining compact set. For the sequence in the lemma, the common growth condition and local uniform boundedness allow us to choose the same $C$ for $f$ and all the $f_j$.

The inequality $|y|^2\le2|y-x|^2+2|x|^2$ together with $0<s_0\le s\le s_1$ gives
$$
 \frac{|y-x|^2}{2s}\ge\frac{|y-x|^2}{2s_1}  \ge\frac{|y|^2}{4s_1}-\frac{K^2}{2s_1}.
$$
For the choice $b=x$ in \eqref{eq:barycentric-dual}, combining this with \eqref{eq:f-upper-bound} gives
$$
 f(y,t)-\frac{|y-x|^2}{2s}  \le C+\frac{K^2}{2s_1}-\frac{|y|^2}{8s_1}.
$$
Thus the infimum over $b$ is at most $C+\frac{K^2}{2s_1}$. For an arbitrary $b$, testing the inner maximum at $y=b$ gives the lower bound
$$
 f(b,t)+\frac{|x-b|^2}{2s}
 \ge -C-\frac{K^2}{2s_1}+\frac{|b|^2}{8s_1}.
$$
For $|b|$ large, this exceeds $C+\frac{K^2}{2s_1}$. We may therefore restrict $b$ to a fixed closed ball.

Applying the same estimate with $b$ in place of $x$ gives
\begin{equation}\label{eq:barycentric-localization}
 f(y,t)-\frac{|y-b|^2}{2s}
 \le C+\frac{|b|^2}{2s_1}-\frac{|y|^2}{8s_1}.
\end{equation}
The upper bound in \eqref{eq:barycentric-localization} tends uniformly to $-\infty$ as $|y|\to\infty$, whereas the
competitor $y=b$ gives $f(b,t)$ bounded below uniformly. Thus $y$ is confined to a second closed ball as well.

On these compact sets the expression
$$
 f(y,t)-\frac{|y-b|^2}{2s}+\frac{|x-b|^2}{2s}
$$
is uniformly continuous in all its variables.
Taking a maximum or a minimum changes the value by at most the uniform change in the function. Applying this observation first in $y$ and then in $b$ gives continuity of the right-hand side of \eqref{eq:barycentric-dual}. Both extrema are attained. 

For $f_j$ the same two balls work for every $j$. Thus the change in the right-hand side of \eqref{eq:barycentric-dual} is bounded uniformly in $(x,t,s)$ in the above range by the supremum of $|f_j-f|$ on the product of the second ball with $J$. This supremum tends to zero.

\medskip
\noindent{\bf Step 2: The convex envelope on one slice.}
Fix $t,s$ and let $g(y)=\frac{|y|^2}{2s}-f(y,t)$. Write $\operatorname{co}g$ for the greatest convex minorant of $g$. The function $g$ is continuous and $|y|^{-1}g(y)\to+\infty$ as $|y|\to\infty$ by \eqref{eq:subquadratic-growth}. 

For this continuous, superlinear $g$ we may therefore apply the representation and attainment results recalled by Zhang \cite[pp.~746--747, (2.1)--(2.3) and Remark~2.1]{KZ2008}. By \eqref{eq:variance} with $b=0$,
$$
 \mathcal C_s f(x,t)-\frac{|x|^2}{2s}
 =-\inf_{\sum_i\theta_i y_i=x}\sum_i\theta_i g(y_i)
 =-\operatorname{co}g(x).
$$
Here and below the weights are positive and sum to one. The infimum is attained with at most $n+1$ points after zero weights are discarded. This proves the claimed concavity and identifies $\mathcal C_s f(\cdot,t)$ with Zhang's quadratic upper compensated convex transform \cite[Definition~1.1, (1.3)--(1.4)]{KZ2008} at parameter $(2s)^{-1}$. Indeed, the upper quadratic growth coefficient of $f(\cdot,t)$ can be chosen strictly below $(2s)^{-1}$.

To recover the minimizing center, take a supporting affine function as in \cite[Remark~2.1]{KZ2008}. Write its slope as $\frac bs$ to match the linear term in $-\frac{|y-b|^2}{2s}$. Then
\begin{equation}\label{eq:barycentric-separation}
 g(y)\ge\operatorname{co}g(x)+\frac{b}{s}\cdot(y-x)
 \qquad\text{for every }y\in\mathbb R^n.
\end{equation}
Completing the square gives
$$
 f(y,t)-\frac{|y-b|^2}{2s}+\frac{|x-b|^2}{2s}
 \le\frac{|x|^2}{2s}-\operatorname{co}g(x)=\mathcal C_s f(x,t).
$$
The reverse bound for the maximum over $y$ holds for every center by \eqref{eq:barycentric-paraboloid-bound}. This proves \eqref{eq:barycentric-dual}. For any minimizing center and any attaining configuration, equality holds in \eqref{eq:barycentric-paraboloid-bound}. Thus each point of positive weight is a contact point of the same paraboloid.
\end{proof}

We next relate this construction to the comparisons in
\eqref{eq:quadratic-envelopes}. Whenever $t-s\in I$ the inner maximum in \eqref{eq:barycentric-dual} is $P_s f(b,t-s)$, since the terminal height is $(t-s)+s=t$. Therefore the outer minimum gives
$$
 \mathcal C_s f(x,t)  =\min_b\left\{P_s f(b,t-s)+\frac{|x-b|^2}{2s}\right\}.
$$
If also $t+s\in I$, then both $t-s$ and $t$ belong to the time interval of $P_s f$, and this minimum can be written as $M_s(P_s f)(x,t)$.
This notation is always available on the whole space.
For $v\in\Aclass$ and $t>0$ we take $s=t$. This puts all the starting points of the forward comparisons on the same plane, independently of $t$,
\begin{equation}\label{eq:barycentric-at-zero}
 \mathcal C_t v(x,t)=\min_b\left\{P_t v(b,0)+\frac{|x-b|^2}{2t}\right\}.
\end{equation}
This choice also ensures that taking a forward comparison of the new function amounts to taking forward comparisons of the individual values being averaged. We make this precise in
\eqref{eq:barycentric-interchange} below.

We look for a subsolution lying below $v$ and touching it somewhere.
Since the envelope lies above $v$, we first have to lower it. The natural correction is linear in $t$. Indeed, subtracting $\lambda t$ from a test function changes neither its horizontal gradient nor its
Hessian, the only derivatives entering \eqref{eq:fitted-pde}. The subsolution property below is a special case of \cite[Corollary~5.3]{openai2026}. We derive it from a finite-step identity that we will also use to compare slopes.

\begin{corollary}\label{cor:barycentric-subsolution}
For $v\in\Aclass$ and $\lambda\in\mathbb R$ let
$$
 W(x,t)=\mathcal C_t v(x,t)-\lambda t,\qquad\text{for any } t>0.
$$
Then $W$ is a continuous viscosity subsolution of \eqref{eq:fitted-pde}
in $\mathbb R^n\times(0,\infty)$ and
\begin{equation}\label{eq:barycentric-interchange}
 \begin{aligned}
 P_hW(x,t)&=\mathcal C_t(P_h v)(x,t)-\lambda(t+h) &&\text{for any } h\ge0,\\
 M_hW(x,t)&\ge\mathcal C_t(M_h v)(x,t)-\lambda(t-h) &&\text{for any } 0<h<t.
 \end{aligned}
\end{equation}
\end{corollary}

\begin{proof}
\noindent{\bf Step 1: Growth of $v$ and $W$.}
We first check that all the envelopes and slopes used in the proof are defined. By the change of frame \eqref{eq:fitted-frame} and the growth estimate \eqref{eq:common-subquadratic}, $v$ satisfies \eqref{eq:subquadratic-growth} even if it is not centered. Fix a compact interval $J$ of heights and take $0<h\le h_0$. On the interval enlarged by $h_0$ in both directions, for each $\delta>0$, we have
$$|v(y,t)|\le C+\delta|y|^2$$
with $C=C(v,J,h_0,\delta)$ independent of $h$. The dependence on $v$ matters here, since we can add any constant to an uncentered solution. If $4\delta h_0\le1$, then
$$
 |v(y,t\pm h)|-\frac{|y-x|^2}{2h}
 \le C+2\delta|x|^2+
     \left(2\delta-\frac1{2h}\right)|y-x|^2
 \le C+2\delta|x|^2.
$$
It follows that 
$$P_hv(x,t)\le C+2\delta|x|^2 \quad \text{ and } \quad M_hv(x,t)\ge -C-2\delta|x|^2.$$
A comparison with $y=x$ gives the other bounds. Since $\delta$ can be arbitrarily small, both envelopes satisfy \eqref{eq:subquadratic-growth}. They are continuous by Lemma~\ref{lem:quadratic-envelopes}. 

As for $W$, we note that
$$
 v(x,t)\le\mathcal C_t v(x,t)\le P_t v(x,0),
$$
where the upper bound comes from choosing $b=x$ in \eqref{eq:barycentric-at-zero}. On compact intervals of positive $t$, the same argument applies with $h=t$ and starting height zero. The term $\lambda t$ is bounded there, and then $W$ has the required growth. Its continuity follows from Lemma~\ref{lem:barycentric-attainment}.

\medskip
\noindent{\bf Step 2: The forward identity for $P_h$ and $\mathcal C_t$.}
The shift $-\lambda t$ contributes $-\lambda(t+h)$ to $P_h W(x,t)$,
since all its competitors have height $t+h$. Similarly it contributes
$-\lambda(t-h)$ to $M_h W(x,t)$. We may therefore prove both
comparisons in \eqref{eq:barycentric-interchange} with $\lambda=0$.

Fix $h>0$. We first take a forward maximum from each $y_i$ and then average over the points $y_i$ of mean $x$. For fixed weights and starting points, we may choose the endpoints $z_i$ at height $t+h$ independently. Thus
\begin{align*}
 \mathcal C_t(P_h v)(x,t)
 &=\sup_{\sum_i\theta_i y_i=x}
     \left\{\sum_i\theta_i P_hv(y_i,t)-\frac{\rho^2}{2t}\right\}\\
 &=\sup_{\sum_i\theta_i y_i=x}\ \sup_{(z_i)}
     \sum_i\theta_i\left(v(z_i,t+h)-\frac{|z_i-y_i|^2}{2h} -\frac{|y_i-x|^2}{2t}\right).
\end{align*}
For fixed weights we may choose the endpoints first, since we are taking a supremum over both sets of points. Now keep these endpoints fixed and write $\bar z=\sum_i\theta_i z_i$. Maximizing in the $y_i$ amounts to minimizing the total cost with their mean prescribed.

The displacement $z_i-y_i$ is the sum of the displacement $\bar z-x$ of the mean and the change $(z_i-\bar z)-(y_i-x)$ in the offset from the mean. The latter has weighted average zero, giving
$$
 \sum_i\theta_i|z_i-y_i|^2
 =|\bar z-x|^2+\sum_i\theta_i|(z_i-\bar z)-(y_i-x)|^2.
$$
For each offset the cost identity \eqref{eq:cost-completion} gives
\begin{equation}\label{eq:barycentric-offset}
\frac{|y_i-x|^2}{2t}+ \frac{|(z_i-\bar z)-(y_i-x)|^2}{2h} =\frac{|z_i-\bar z|^2}{2(t+h)}
 +\frac{t+h}{2th} \left|y_i-x-\frac{t}{t+h}(z_i-\bar z)\right|^2.
\end{equation}
The square on the right of \eqref{eq:barycentric-offset} vanishes for every $i$ if we choose
$$
 y_i=x+\frac{t}{t+h}(z_i-\bar z).
$$
This choice is allowed since $\sum_i\theta_i(z_i-\bar z)=0$. Consequently, the minimum cost is
$$
 \frac{|\bar z-x|^2}{2h}
 +\frac{1}{2(t+h)}\sum_i\theta_i|z_i-\bar z|^2.
$$
Here, we see a reason for the choice $s=t$. Had the initial penalty been $\frac{\rho^2}{2s}$, completing the square in \eqref{eq:barycentric-offset} would have given the denominator $2(s+h)$ in the second term. With $s=t$, this is precisely twice the new height.
For fixed $\bar z$, optimizing over the endpoints and weights of that mean now gives the barycentric envelope at height $t+h$. The remaining supremum is over the position of the new mean. Thus
$$
 \mathcal C_t(P_h v)(x,t)
=\sup_{\bar z}\left\{\mathcal C_{t+h}v(\bar z,t+h)
-\frac{|\bar z-x|^2}{2h}\right\}=P_h W(x,t)\qquad\text{when }\ \lambda=0.
$$
At $h=0$, $P_0W=W$ and $P_0v=v$, which proves the first
identity in \eqref{eq:barycentric-interchange} also in this case.

\medskip
\noindent{\bf Step 3: The backward inequality for $M_h$ and $\mathcal C_t$.}
The backward comparison involves an infimum inside a supremum. To obtain the inequality in \eqref{eq:barycentric-interchange}, we keep the starting configuration fixed and choose competitors for each prescribed final barycenter.

Fix $0<h<t$ and starting points $y_i$ with weights $\theta_i$ and mean $x$. In \eqref{eq:barycentric-offset}, the squared
norm on the right vanishes when the offsets grow in proportion to the height.
To run this motion backwards, for any mean $z$ at height $t-h$ take
$$
 z_i=z+\frac{t-h}{t}(y_i-x),\qquad\text{so that}\quad \frac{z_i-z}{t-h}=\frac{y_i-x}{t}.
$$
Indeed, these points have mean $z$. They lie on straight segments from the common point $(b,0)$ to $(y_i,t)$, where $b=x+\frac{t}{h}(z-x)$, since
$$
 \frac ht b+\frac{t-h}{t}y_i
 =x+(z-x)+\frac{t-h}{t}(y_i-x)=z_i.
$$
See Figure~\ref{fig:barycentric-rays}. The weighted sums of the squared distances to $z$ and of the squared displacements are
\begin{equation}\label{eq:barycentric-displacements}
 \begin{aligned}
 \sum_i\theta_i |z_i-z|^2&=\frac{(t-h)^2}{t^2}\rho^2,\\
 \sum_i\theta_i |z_i-y_i|^2
 &=\sum_i\theta_i\left|z-x-\frac ht(y_i-x)\right|^2
 =|z-x|^2+\frac{h^2}{t^2}\rho^2.
 \end{aligned}
\end{equation}
Using $z_i$ as a competitor for $M_h v(y_i,t)$ and then applying
\eqref{eq:barycentric-displacements} gives
\begin{equation}\label{eq:barycentric-backward-competitors}
 \begin{aligned}
 \sum_i\theta_i M_h v(y_i,t)-\frac{\rho^2}{2t} 
 \le &\ \sum_i\theta_i v(z_i,t-h)+\frac{|z-x|^2}{2h}
+\frac{h\rho^2}{2t^2}-\frac{\rho^2}{2t}\\
=&\ \sum_i\theta_i v(z_i,t-h)
-\frac{1}{2(t-h)}\sum_i\theta_i|z_i-z|^2+\frac{|z-x|^2}{2h}\\
 \le &\ \mathcal C_{t-h}v(z,t-h)+\frac{|z-x|^2}{2h}.
 \end{aligned}
\end{equation}
The equality in \eqref{eq:barycentric-backward-competitors} follows
from the first identity in \eqref{eq:barycentric-displacements}, since
$$
 \frac{h\rho^2}{2t^2}-\frac{\rho^2}{2t}
 =-\frac{(t-h)\rho^2}{2t^2}
 =-\frac{1}{2(t-h)}\sum_i\theta_i|z_i-z|^2.
$$
The left-hand side of \eqref{eq:barycentric-backward-competitors}
is independent of $z$. We may therefore take the infimum in $z$ on
the right to obtain $M_hW(x,t)$ for $\lambda=0$. This bound is
independent of the starting configuration. Taking the supremum
over these configurations gives the backward inequality
in \eqref{eq:barycentric-interchange}.

\medskip
\noindent{\bf Step 4: $W$ is a subsolution.}
For the subsolution claim, we need only the forward identity in \eqref{eq:barycentric-interchange}.
Restore the term $-\lambda t$. At fixed $x,t$ we have
$$
 P_h W(x,t)=
 \sup_{\sum_i\theta_i y_i=x}
 \left\{\sum_i\theta_i P_hv(y_i,t)-\frac{\rho^2}{2t}-\lambda(t+h)\right\}.
$$
For each configuration the weights are positive, $P_hv(y_i,t)$ is convex in $h$ by Lemma~\ref{lem:quadratic-envelopes}, and the remaining terms are affine in $h$. The configurations over which
we take the supremum do not depend on $h$. Thus the supremum is convex on $[0,\infty)$, since each convexity inequality is bounded above by the corresponding combination of the two suprema. This
holds at every point of the open half-space, and hence there is a common interval of forward lengths in every neighborhood contained in it.
Lemma~\ref{lem:forward-criterion} applies and proves the claim.
\end{proof}

The identity \eqref{eq:barycentric-offset} explains why
the direction $(D_xv,1)$ in \eqref{eq:fitted-pde} is useful here.
Its last component advances every point by the same height $h$.
For the minimizing offsets we have
$z_i-\bar z=\left(1+\frac ht\right)(y_i-x)$, so
$$
 \frac{1}{2(t+h)}\sum_i\theta_i|z_i-\bar z|^2
   =\frac{t+h}{2t^2}\rho^2.
$$
The right-hand side is affine in $h$. This is the finite version of
the synchronization in \cite[Lemma~5.2 and Corollary~5.3]{openai2026},
where the quadratic penalty has zero second derivative with respect to $h$.

Following the extremal contact construction in \cite[Proposition~5.4]{openai2026}, we now wish to lower $\mathcal C_t v$ just far enough to make it
touch $v$ from below. For $t>0$, the inequality
$\mathcal C_t v(x,t)-\lambda t\le v(x,t)$ is equivalent to
$$
 \frac{\mathcal C_t v(x,t)-v(x,t)}{t}\le\lambda.
$$
We seek the smallest $\lambda$ for which the inequality holds for all $v\in\Aclass$
and all $x,t$ with $t>0$. To obtain a contact, we must also attain the supremum of these ratios. There is no compactness in the choice of the
point or its height. We will move the point to $z_*=(0,1)$ and
absorb the change of scale into the choice of the function.

To see the precise scaling, take $f\in\Aclass$, a point $(x,t)$
and a fit $(p,q)$ there of radius $r>0$. Use
\eqref{eq:fitted-frame} with the new time translated by one,
$$
 \bar f(y,s)=
 \frac{f\big(x+r(y+p(s-1)),t+r(s-1)\big)-f(x,t)}{r}
       -p\cdot y-(q+|p|^2)(s-1).
$$
Then $\bar f\in\Aclass$ is centered at $z_*$. On the slice $s=1$
the displacement along the axis disappears and
$$
 \bar f(y,1)=\frac{f(x+ry,t)-f(x,t)}{r}-p\cdot y.
$$
For points $y_i$ of weighted mean zero we have, for any $\sigma>0$,
$$
 \begin{aligned}
 &\sum_i\theta_i\bar f(y_i,1)-\bar f(0,1)
             -\frac1{2\sigma}\sum_i\theta_i|y_i|^2\\
 =&\ \frac1r\left(\sum_i\theta_i f(x+ry_i,t)-f(x,t)
-\frac1{2r\sigma}\sum_i\theta_i|ry_i|^2\right).
 \end{aligned}
$$
Indeed, the affine correction sums to $-p\cdot\sum_i\theta_i y_i=0$.
The squared distances to the barycenter acquire a factor $r^2$ on returning to the original slice, while the values acquire only a factor $r$. This explains the parameter $r\sigma$ in the penalty. Every configuration of mean $x$ is obtained in this way by subtracting $x$ and dividing by $r$.
Taking suprema on both sides gives
\begin{equation}\label{eq:frame-barycentric}
 \mathcal C_\sigma\bar f(0,1)-\bar f(0,1)
  =\frac{\mathcal C_{r\sigma} f(x,t)-f(x,t)}{r}.
\end{equation}
In particular, taking $r=t>0$ and $\sigma=1$ brings every comparison in the maximization problem to $z_*$ and scale one. Conversely, any centered function at $z_*$ gives a comparison in the original problem by taking $x=0$, $t=1$. Thus, these two suprema agree.

\begin{proposition}\label{prop:extremal-admissible-pair}
For fixed $n,C_0$, the number
\begin{equation}\label{eq:extremal-envelope-squeeze}
 \Lambda=\max_{\substack{f\in\Aclass\\ f\ {\rm centered\ at}\ z_*}}\big(\mathcal C_1 f(z_*)-f(z_*)\big)
\end{equation}
is finite. If $\Aclass$ contains a nonaffine member, then $\Lambda>0$.
For any maximizer $v$, the function
$$
 W(x,t)=\mathcal C_t v(x,t)-\Lambda t,\qquad\text{for any } t>0,
$$
is a continuous subsolution of \eqref{eq:fitted-pde} and satisfies
$$
 v(x,t)-\Lambda t\le W(x,t)\le v(x,t),\qquad
 W(z_*)=v(z_*)=0.
$$
The function $W(\cdot,t)-\frac{|\cdot|^2}{2t}$ is concave. At every point
$(x,t)$ of contact between $v$ and $W$ with $t>0$ we have
\begin{equation}\label{eq:contact-persistent-defect}
 H_v(x,t)\in\mathbb R,\qquad
 \frac{\mathcal C_t v(x,t)-v(x,t)}t=\Lambda.
\end{equation}
\end{proposition}

\begin{proof}
\noindent{\bf Step 1: Finiteness and attainment of $\Lambda$.}
The centered class is nonempty since it contains the zero function.
Choose a sequence of centered functions $f_j$ for which the excess at $z_*$ tends to its supremum, allowing for the moment the value
$+\infty$. By Lemma~\ref{lem:fitted-compactness}, a subsequence, still denoted by $f_j$, converges locally uniformly to a member $v$ of the same centered class. It is important that we can also control values far from $z_*$, since the points in the average need not lie in a given bounded set. The common growth bound \eqref{eq:common-subquadratic} allows us to apply Lemma~\ref{lem:barycentric-attainment}. Thus
$$
 \mathcal C_1 f_j(z_*)\to\mathcal C_1 v(z_*),\qquad
 f_j(z_*)\to v(z_*)\qquad\text{as } j\to\infty.
$$
The difference $\mathcal C_1 v(z_*)-v(z_*)$ is finite and realizes the maximum in \eqref{eq:extremal-envelope-squeeze}.

Now we estimate the excess on any slice, even when the penalty parameter differs from the height. For $f\in\Aclass$ take a fit of radius $s$ at $(x,t)$. With $r=s$ and $\sigma=1$,
\eqref{eq:frame-barycentric} gives
$$
 \frac{\mathcal C_s f(x,t)-f(x,t)}s
 =\mathcal C_1\bar f(0,1)-\bar f(0,1)\le\Lambda.
$$
The one-point configuration gives $\mathcal C_s f(x,t)\ge f(x,t)$. Consequently, for every $f\in\Aclass$, every $(x,t)$ and every $s>0$,
\begin{equation}\label{eq:Cff-upper-bound}
 0\le \mathcal C_s f(x,t)-f(x,t)\le\Lambda s.
\end{equation}

\medskip
\noindent{\bf Step 2: $\Lambda=0$ implies affinity.}
Suppose $\Lambda=0$. Let $f\in\Aclass$ be arbitrary and fix the points and weights of a configuration with mean $x$. For every $s>0$ we have
\begin{equation}\label{eq:barycentric-zero-excess}
 \sum_i\theta_i f(y_i,t)-f(x,t)
 \le\mathcal C_s f(x,t)-f(x,t)+\frac{\rho^2}{2s}
 =\frac{\rho^2}{2s}.
\end{equation}
Letting $s\to\infty$ with the configuration fixed gives concavity in $x$. The function $(x,t)\mapsto-f(x,-t)$ also belongs to $\Aclass$.
Applying \eqref{eq:barycentric-zero-excess} to this function at height $-t$ and again letting $s\to\infty$ gives $\sum_i\theta_i f(y_i,t)\ge f(x,t)$.

Hence $f(\cdot,t)$ is both convex and concave, so it is affine. In particular, the horizontal derivative exists and
\begin{equation}\label{eq:barycentric-affine-slice}
 f(x,t)=f(0,t)+D_xf(0,t)\cdot x.
\end{equation}
Each component of $D_xf(0,t)$ is a difference of values of $f$ at a coordinate vector and at zero, and it is continuous in $t$.

The horizontal slope could still vary from slice to slice, as in Remark~\ref{rem:two-conditions}. To see what the equation tells us about this variation, compute $P_h f$ using \eqref{eq:barycentric-affine-slice}. For $h>0$ we have
\begin{align*}
 f(y,t+h)-\frac{|y-x|^2}{2h}
 &=f(x,t+h)+D_xf(0,t+h)\cdot(y-x)-\frac{|y-x|^2}{2h}\\
 &=f(x,t+h)+\frac h2|D_xf(0,t+h)|^2 -\frac{|y-x-hD_xf(0,t+h)|^2}{2h}.
\end{align*}
The minimum of $|y-x-hD_xf(0,t+h)|^2$ is zero, attained at $y=x+hD_xf(0,t+h)$. Thus, for $h\ge0$, including $h=0$ by definition,
\begin{equation}\label{eq:P-ell}
 P_h f(x,t)=f(x,t+h)+\frac h2|D_xf(0,t+h)|^2.
\end{equation}
For $t_1<t_2$ and $0<\theta<1$, convexity in the length from Lemma~\ref{lem:quadratic-envelopes} gives
$$
 P_{\theta(t_2-t_1)}f(x,t_1)
 \le (1-\theta)f(x,t_1)+\theta P_{t_2-t_1}f(x,t_1).
$$
By \eqref{eq:P-ell}, both sides are affine in $x$. Their linear parts agree, since otherwise their difference takes both signs on the line parallel to the difference of their gradients. Hence
\begin{equation}\label{eq:barycentric-slice-interpolation}
 D_xf(0,(1-\theta)t_1+\theta t_2)
 =(1-\theta)D_xf(0,t_1)+\theta D_xf(0,t_2).
\end{equation}

We use the fit to eliminate this possible linear variation in $t$.
Take a fit $(p_R,q_R)$ of radius $R$ at the origin. For $|\ell|\le R$ and every horizontal unit vector $e$, both points with horizontal increments $p_R\ell\pm Re$ lie on the cylinder at height $\ell$.
Thus
$$
 \big|f(p_R\ell\pm Re,\ell)-f(0,0) -p_R\cdot(p_R\ell\pm Re)-q_R\ell\big|\le C_0R.
$$
Subtract the two expressions inside absolute values. The terms independent of the sign cancel, so \eqref{eq:barycentric-affine-slice} gives
$$
 2R\,|(D_xf(0,\ell)-p_R)\cdot e|\le 2C_0R.
$$
Taking the supremum over $e$ gives $|D_xf(0,\ell)-p_R|\le C_0$.
In particular the two slopes at heights $R$ and $-R$ differ by at most $2C_0$, since the same fit works on both end faces. For fixed $t_1<t_2$ and $R>\max\{|t_1|,|t_2|\}$, interpolation by \eqref{eq:barycentric-slice-interpolation} between these faces now gives
$$
 |D_xf(0,t_2)-D_xf(0,t_1)|
 =\frac{t_2-t_1}{2R}|D_xf(0,R)-D_xf(0,-R)|
 \le C_0\,\frac{t_2-t_1}{R}.
$$
Let $R\to\infty$. The horizontal slope is constant.

At $x=0$ the term $\frac{h}{2}|D_x f(0,t+h)|^2$ in \eqref{eq:P-ell} is now linear in $h$.
Subtracting it preserves convexity, so $h\mapsto f(0,t+h)$ is convex on $[0,\infty)$ for every $t$. This proves convexity of $f(0,\cdot)$ on the whole line. Applying the argument to $-f(x,-t)$ gives concavity as well. We have proven that every $f\in\Aclass$ is affine in all variables if $\Lambda=0$. Since $\Lambda\ge0$, this proves the positivity claim.

\medskip
\noindent{\bf Step 3: The bounds relating $v$ and $W$.}
Let $v$ be any maximizer. Taking $s=t>0$ in \eqref{eq:Cff-upper-bound}
and subtracting $\Lambda t$ gives
$$
 v(x,t)-\Lambda t\le W(x,t)=\mathcal C_t v(x,t)-\Lambda t\le v(x,t).
$$
At $z_*$ we have $W(z_*)=v(z_*)$ by \eqref{eq:extremal-envelope-squeeze}, and
$v(z_*)=0$ by centering. Corollary~\ref{cor:barycentric-subsolution}
with $\lambda=\Lambda$ gives continuity and the subsolution property.
Subtracting the constant $\Lambda t$ on each slice preserves the
concavity in Lemma~\ref{lem:barycentric-attainment}. At any contact,
rewriting $W(x,t)=v(x,t)$ gives $\mathcal C_t v(x,t)-v(x,t)=\Lambda t$.

\medskip
\noindent{\bf Step 4: Finiteness of the slope at every contact.}
Fix such a contact $(x,t)$. By \eqref{eq:common-slope-limit}, the only possible obstruction to finiteness of $H_v(x,t)$ is the value $-\infty$. Since $P_hW\le P_hv$ and $W(x,t)=v(x,t)$, we have
\begin{equation}\label{eq:barycentric-forward-contact}
 S_h^+W(x,t)=\frac{P_hW(x,t)-W(x,t)}h
 \le\frac{P_hv(x,t)-v(x,t)}h=S_h^+v(x,t).
\end{equation}
Thus a lower bound for the forward slopes of $W$ near zero will suffice. We will obtain one from the backward slopes by \eqref{eq:+control-}. The reason to go backwards is that the dual description of $W$ already involves a minimum,
\begin{equation}\label{eq:barycentric-minimum-W}
 W(x,t)=\min_b\left\{P_t v(b,0)+\frac{|x-b|^2}{2t}\right\}-\Lambda t.
\end{equation}
For $0<h<t$, insert \eqref{eq:barycentric-minimum-W} at height $t-h$ into the backward comparison. The two minimizations give
$$
 M_h W(x,t)+\Lambda(t-h)
 =\min_{z,b}\left\{P_{t-h}v(b,0)+\frac{|z-b|^2}{2(t-h)}
 +\frac{|x-z|^2}{2h}\right\}.
$$
Indeed, a minimizer $z$ for $M_h W$ exists by Lemma~\ref{lem:quadratic-envelopes}, and for this $z$ the minimum defining $W(z,t-h)$ is attained. We can minimize in the opposite order. For each $b$, \eqref{eq:cost-completion} gives
$$
 \frac{|z-b|^2}{2(t-h)}+\frac{|x-z|^2}{2h}
 =\frac{|x-b|^2}{2t}+\frac{t}{2h(t-h)}
     \left|z-\frac ht b-\frac{t-h}{t}x\right|^2.
$$
The minimum is attained at $z=\frac ht b+\frac{t-h}{t}x$, the horizontal coordinate of the point of height $t-h$ on the segment from $(b,0)$ to $(x,t)$. Hence
\begin{equation}\label{eq:barycentric-backward-min}
 M_h W(x,t)=\min_b\left\{P_{t-h}v(b,0)+\frac{|x-b|^2}{2t}\right\}-\Lambda(t-h).
\end{equation}
In particular, the cost for the entire segment is independent of $h$.

Choose $b$ minimizing \eqref{eq:barycentric-minimum-W} and keep it fixed.
Testing \eqref{eq:barycentric-backward-min} at this same $b$ gives an upper bound for $M_h W$. Subtracting it from $W(x,t)$ we get
\begin{equation}\label{eq:barycentric-backward-contact}
 W(x,t)-M_hW(x,t)
 \ge P_t v(b,0)-P_{t-h}v(b,0)-\Lambda h.
\end{equation}
By convexity between lengths zero and $t$,
$$
 P_{t-h}v(b,0)\le\frac ht v(b,0)+\frac{t-h}t P_t v(b,0).
$$
Substituting this upper bound for $P_{t-h}v(b,0)$ in
\eqref{eq:barycentric-backward-contact} and dividing by $h$ gives
$$
 \begin{aligned}
 S_h^-W(x,t)&\ge\frac{P_t v(b,0)-P_{t-h}v(b,0)}h-\Lambda\\
 &\ge\frac{P_t v(b,0)-v(b,0)}t-\Lambda
 =S_t^+v(b,0)-\Lambda.
 \end{aligned}
$$
The lower bound $S_t^+v(b,0)-\Lambda$ is a finite number independent of $h$.
Combining it with \eqref{eq:+control-} for the subsolution $W$ and \eqref{eq:barycentric-forward-contact} gives
$$
 -\infty<S_t^+v(b,0)-\Lambda
 \le\limsup_{h\to0^+}S_h^-W(x,t)
 \le\lim_{h\to0^+}S_h^+W(x,t)
 \le H_v(x,t)<+\infty.
$$
This proves \eqref{eq:contact-persistent-defect}.
\end{proof}

In \cite[Proposition~5.4, (5.11)]{openai2026} the starting point is the supremum of the ratio of the Jensen excess to the root mean square radius for a fixed nonaffine function, after a possible reflection. In \eqref{eq:extremal-envelope-squeeze} we maximize the penalized excess over the whole centered class. This lets us use the same envelope in the choice of $v$ and in the passage to the affine limit. The next observation relates the two quantities.

\begin{remark}\label{rem:barycentric-variance}
Let $v$ be a maximizer in \eqref{eq:extremal-envelope-squeeze}. By \eqref{eq:Cff-upper-bound}, for every configuration of barycenter $x$ and every $s>0$ we have
\begin{equation}\label{eq:barycentric-excess-radius}
 \sum_i\theta_i v(y_i,t)-v(x,t)
 \le \Lambda s+\frac{\rho^2}{2s}.
\end{equation}
For $\Lambda>0$ we can minimize the right-hand side by writing
$$
 \Lambda s+\frac{\rho^2}{2s}
 =\sqrt{2\Lambda}\,\rho+\frac{\big(\sqrt{2\Lambda}\,s-\rho\big)^2}{2s}.
$$
If $\rho>0$ we take $s=(2\Lambda)^{-\frac12}\rho$. For $\rho=0$ all points equal $x$ and the excess is zero. When $\Lambda=0$, letting $s\to\infty$ gives the bound zero. Thus, in all cases the excess is
at most $\sqrt{2\Lambda}\,\rho$.

At a contact $(x,t)$, fix any configuration attaining
$\mathcal C_t v(x,t)$. Since 
$$\mathcal C_t v(x,t)-v(x,t)=\Lambda t,$$
the upper bound in \eqref{eq:barycentric-excess-radius} is attained at $s=t$.
Since the points and weights remain fixed as $s$ varies, the left-hand side of \eqref{eq:barycentric-excess-radius} is independent of $s$. Thus, the right-hand side has a minimum at the interior point $s=t$. Differentiating with respect to $s$ gives
$$
 0=\left.\frac{d}{ds}\left(\Lambda s+\frac{\rho^2}{2s}\right)\right|_{s=t}
   =\Lambda-\frac{\rho^2}{2t^2}.
$$
Substituting back in \eqref{eq:barycentric-excess-radius} at $s=t$ gives
\begin{equation}\label{eq:barycentric-contact-radius}
 \rho^2=2\Lambda t^2,\qquad
 \sum_i\theta_i v(y_i,t)-v(x,t)=2\Lambda t.
\end{equation}
For $\Lambda>0$, the radius is positive and the ratio of the excess to the radius attains its upper bound $\sqrt{2\Lambda}$. Thus, for this $v$ the supremum in \cite[(5.11)]{openai2026} is $\sqrt{2\Lambda}$.

Let $b$ minimize \eqref{eq:barycentric-dual} for $s=t$. The points $y_i$ are endpoints of optimal segments for $P_t v(b,0)$. The weighted mean of their horizontal velocities is $\frac{x-b}t$. The same number $\Lambda$ measures both the spread of these velocities and the difference between the weighted average of the limiting slopes and the limiting slope at the barycenter. More precisely,
\begin{equation}\label{eq:barycentric-variance}
 \Lambda=\frac12\sum_i\theta_i
 \left|\frac{y_i-b}t-\frac{x-b}t\right|^2
 =\sum_i\theta_i H_v(y_i,t)-H_v(x,t).
\end{equation}
Indeed, subtracting $\frac{x-b}t$ from each velocity gives $\frac{y_i-x}t$. Thus, the first sum equals $\frac{\rho^2}{2t^2}=\Lambda$ by \eqref{eq:barycentric-contact-radius}. For the second equality in \eqref{eq:barycentric-variance}, we use the attaining points and weights for $\mathcal C_t v(x,t)$ as competitors in both lines of \eqref{eq:barycentric-interchange}. For $0<h<t$, this gives
\begin{equation}\label{eq:barycentric-contact-averages}
 \begin{aligned}
 M_hW(x,t)&\ge\sum_i\theta_i M_hv(y_i,t)-\frac{\rho^2}{2t}-\Lambda(t-h),\\
 W(x,t)&=\sum_i\theta_i v(y_i,t)-\frac{\rho^2}{2t}-\Lambda t,\\
 P_hW(x,t)&\ge\sum_i\theta_i P_hv(y_i,t)-\frac{\rho^2}{2t}-\Lambda(t+h).
 \end{aligned}
\end{equation}
The denominator of the penalty is $2t$ in all three lines of \eqref{eq:barycentric-contact-averages}. Subtract the first line from the second to bound $W-M_hW$ from above, and the second from the third to bound $P_hW-W$ from below. The penalty cancels and the change of the linear correction is $-\Lambda h$ in each case. At the contact the order $W\le v$ gives $W-M_hW\ge v-M_hv$ and $P_hW-W\le P_hv-v$. After division by $h$ we obtain
\begin{equation}\label{eq:barycentric-contact-slopes}
 \begin{aligned}
 S_h^-v(x,t)&\le S_h^-W(x,t) \le\sum_i\theta_i S_h^-v(y_i,t)-\Lambda,\\
 \sum_i\theta_i S_h^+v(y_i,t)-\Lambda&\le S_h^+W(x,t)
\le S_h^+v(x,t).
 \end{aligned}
\end{equation}
By \eqref{eq:common-slope-limit} the slopes of $v$ have limits in
$[-\infty,\infty)$ as $h\to0^+$. If one of the limits at $y_i$ were $-\infty$,
the sum in the first line of \eqref{eq:barycentric-contact-slopes} would tend to $-\infty$,
since $\theta_i>0$ and every other summand is bounded above. This
contradicts the convergence of $S_h^-v(x,t)$ to the finite number
$H_v(x,t)$ as $h\to0^+$. Thus all limits for $v$ in \eqref{eq:barycentric-contact-slopes} are finite.
Taking $h\to0^+$ in the outer terms of both lines gives
$$
 H_v(x,t)\le\sum_i\theta_i H_v(y_i,t)-\Lambda\le H_v(x,t),
$$
proving \eqref{eq:barycentric-variance}. The point $b$
used here may vary with the contact. 

In Section~\ref{sec:common-terminal}, we need a single point at height zero that works at infinitely many scales.
\end{remark}

\subsection{Reduction to contact propagation}\label{sec:admissible-pairs}

Suppose $\Lambda>0$ and let $v,W$ be as in Proposition~\ref{prop:extremal-admissible-pair}. At a contact of height $r>0$, the difference $\mathcal C_r v-v$ equals $\Lambda r$ by
\eqref{eq:contact-persistent-defect}. Dividing lengths and values by $r$ restores the original excess $\Lambda$ at height one. Thus, to reach a contradiction it suffices to find contacts at heights tending to zero for which the rescaled functions converge to an affine function.
Indeed, under the common growth bound \eqref{eq:common-subquadratic}, the excess would then tend to zero. We isolate the properties of the pair that allow us to find such contacts.

\begin{definition}[Admissible comparison pair]\label{def:admissible-comparison-pair}
Fix $n\ge1$, $C_0\ge1$ and $\kappa_0\in[0,\infty)$, and write
$\mathbb H=\mathbb R^n\times(0,\infty)$.
An admissible comparison pair consists of a function $v\in\Aclass$ and
a continuous viscosity subsolution $W$ of \eqref{eq:fitted-pde} in
$\mathbb H$ such that
\begin{equation}\label{eq:admissible-pair-gap}
 0\le v(x,t)-W(x,t)\le \kappa_0 t \qquad \text{for all } (x,t)\in\mathbb H
\end{equation}
and
\begin{equation}\label{eq:admissible-pair-semiconcavity}
 x\mapsto W(x,t)-\frac{|x|^2}{2t}
 \quad\text{is concave on }\mathbb R^n\text{ for any } t>0.
\end{equation}
\end{definition}

The bound \eqref{eq:admissible-pair-gap} gives the continuous
extension $W(x,0)=v(x,0)$. In fact,
$$
 |W(y,t)-v(x,0)|\le \kappa_0t+|v(y,t)-v(x,0)| \to 0\qquad\text{as }(y,t)\to(x,0)\text{ with }t>0.
$$
As $|W(y,t)|\le |v(y,t)|+\kappa_0t$, the growth condition \eqref{eq:subquadratic-growth} for $v$ carries over to $W$ on every compact interval of positive heights.

The concavity in \eqref{eq:admissible-pair-semiconcavity} bounds the upward bending of each slice. For instance, apply the midpoint inequality at $x+b$ and $x-b$ and move the squares to the right.
This gives
$$
 W(x+b,t)+W(x-b,t)-2W(x,t)  \le\frac{|x+b|^2+|x-b|^2-2|x|^2}{2t} =\frac{|b|^2}{t}.
$$
The factor $t^{-1}$ is allowed to grow as we approach the boundary.
To see how it disappears under rescaling, take $b=t\,y$ and divide
the second difference by $t$. Then
$$
 \frac{W(x+t\,y,t)+W(x-t\,y,t)-2W(x,t)}{t}
 \le \frac{|t\,y|^2}{t^2}=|y|^2 .
$$
This is why the same concavity condition
can be used at every height.

We impose the fitted condition only on $v$. For $W$, we use the bound on the gap and the concavity on each slice in addition to the subsolution property. Its construction by averaging enters again only when we deduce the Liouville theorem. The following theorem combines the localization in \cite[Proposition~7.1]{openai2026} with the limiting argument in \cite[Section~8]{openai2026}, here formulated for admissible pairs.

\begin{theorem}[Contact propagation leading to an affine blow-up]
\label{thm:coercive-contact-principle}
Let $(v,W)$ be an admissible comparison pair. Suppose that $v$ is centered
at $z_*=(0,1)$ and
\begin{equation}\label{eq:admissible-initial-contact}
 W(z_*)=v(z_*),\qquad H_v(z_*)\in\mathbb R.
\end{equation}
Let $r_j=2^{-j}$. There exist a point $x_{\rm end}\in\mathbb R^n$,
a finite constant $K=K(n,C_0,\kappa_0,|H_v(z_*)|)$ and an infinite set
$\mathcal J\subseteq\{1,2,\ldots\}$ with the following property.
For every $j\in\mathcal J$ we can choose $x_j\in\mathbb R^n$ and a
fit $(p_j,q_j)$ for $v$ at $(x_j,r_j)$ of radius $r_j$ such that
\begin{equation}\label{eq:contact-principle-endpoint}
 \begin{gathered}
 W(x_j,r_j)=v(x_j,r_j),\qquad H_v(x_{\rm end},0)\in\mathbb R,\\
 |x_{\rm end}-x_j+p_jr_j|\le Kr_j\qquad\text{for any } j\in\mathcal J,\\
 x_j\to x_{\rm end}\qquad\text{as }j\to\infty\text{ with }j\in\mathcal J.
 \end{gathered}
\end{equation}
As in Definition~\ref{def:fitted-class}, the fit holds on the entire
closed sheared cylinder.

Moreover, after subtracting the fit in the coordinates of
\eqref{eq:fitted-frame} centered at height one, we obtain
\begin{equation}\label{eq:contact-principle-normalization}
 \bar v_j(y,s)
  =\frac{v\big(x_j+r_j(y+p_j(s-1)),r_js\big)-v(x_j,r_j)}{r_j} -p_j\cdot y-(q_j+|p_j|^2)(s-1).
\end{equation}
These functions satisfy the common growth bound
\eqref{eq:common-subquadratic} and along a subsequence in $\mathcal J$
converge locally uniformly on $\mathbb R^{n+1}$ to an affine function
$L$ with $L(0,1)=0$.
\end{theorem}

To interpret the localization in \eqref{eq:contact-principle-endpoint},
put $s=0$ in \eqref{eq:contact-principle-normalization}. The axis
$y=0$ meets the original plane $t=0$ at $x_j-r_jp_j$. On the same
plane the point $(x_{\rm end},0)$ has new horizontal coordinate
$$
 y=\frac{x_{\rm end}-x_j}{r_j}+p_j,\qquad
 |y|=\frac{|x_{\rm end}-x_j+r_jp_j|}{r_j}\le K.
$$
Knowing only that $x_j\to x_{\rm end}$ as $j\to\infty$ in $\mathcal J$
would give no such bound after division by $r_j$. Thus one and the same point remains visible in
the rescaled coordinates along the entire sequence. At this point
the two slopes of $v$ have the same finite limit, so for each fixed
$\ell>0$,
$$
 \lim_{\substack{j\to\infty\\j\in\mathcal J}}
 \left(S^\pm_{r_j\ell}v(x_{\rm end},0)
             -S^+_{r_j}v(x_{\rm end},0)\right)=0.
$$
The reference length $r_j$ becomes length one in each rescaled frame.
By taking differences of slopes we cancel the contribution of the fitting plane,
which may vary with $j$. Then we can  compare all lengths with length one in the limit.
Having a fixed point matters here, since the definition of $H_v$ gives
pointwise convergence. We will see in Section~\ref{sec:common-terminal}
how this vanishing difference passes to the limit and gives the
equalities required by Lemma~\ref{lem:all-length-rigidity}.
First we complete the reduction, following \cite[Section~8]{openai2026}.

\begin{proof}[Proof of Theorem~\ref{thm:fitted-liouville} assuming
Theorem~\ref{thm:coercive-contact-principle}]\label{sec:final-rigidity}
\noindent{\bf Step 1: Choose an extremal pair.}
Suppose that $\Aclass$ contains a nonaffine member. By
Proposition~\ref{prop:extremal-admissible-pair} we have $\Lambda>0$.
For a centered maximizer $v$ let $W(x,t)=\mathcal C_t v(x,t)-\Lambda t$.
The proposition gives both conditions of an admissible pair with
$\kappa_0=\Lambda$, as well as \eqref{eq:admissible-initial-contact}.
We may therefore apply Theorem~\ref{thm:coercive-contact-principle}.

\medskip
\noindent{\bf Step 2: Rescale at the contacts.}
Take the contacts and normalized functions in \eqref{eq:contact-principle-endpoint} and \eqref{eq:contact-principle-normalization}.
At each of these contacts the formula for $W$ gives
$$
 \mathcal C_{r_j}v(x_j,r_j)-v(x_j,r_j)
 =W(x_j,r_j)-v(x_j,r_j)+\Lambda r_j=\Lambda r_j.
$$
The excess $\mathcal C_{r_j}v(x_j,r_j)-v(x_j,r_j)$ tends to zero
as $j\to\infty$ in $\mathcal J$. Dividing by $r_j$ in the blow-up
recovers the same positive excess $\Lambda$ at every scale. Indeed
\eqref{eq:contact-principle-normalization} is the change of frame
in \eqref{eq:frame-barycentric} with $r=r_j$ and $\sigma=1$. Thus, 
$$
 \mathcal C_1\bar v_j(0,1)-\bar v_j(0,1)
 =\frac{\mathcal C_{r_j}v(x_j,r_j)-v(x_j,r_j)}{r_j}
 =\Lambda.
$$

\medskip
\noindent{\bf Step 3: Pass the excess to the affine limit.}
Pass to the subsequence for which $\bar v_j\to L$ locally uniformly as $j\to\infty$.
The value $\bar v_j(0,1)$ then converges to $L(0,1)$. To pass to the limit
in $\mathcal C_1\bar v_j(0,1)$ we must also control the supremum over configurations
in the entire slice. The common growth bound
\eqref{eq:common-subquadratic} gives precisely the uniform localization
in Lemma~\ref{lem:barycentric-attainment}, so that
$\mathcal C_1\bar v_j(0,1)\to\mathcal C_1L(0,1)$ as $j\to\infty$. Hence
\begin{equation}\label{eq:Cv=v-positive-gap}
 \mathcal C_1L(0,1)-L(0,1)=\Lambda>0.
\end{equation}
On the other hand, for any points of mean zero on this slice,
affinity gives
$$
 \sum_i\theta_i L(y_i,1)-\frac12\sum_i\theta_i|y_i|^2
=L\Big(\sum_i\theta_i y_i,1\Big)-\frac12\sum_i\theta_i|y_i|^2 \le L(0,1).
$$
Equality holds for the single point $y=0$. Taking the supremum gives
$\mathcal C_1L(0,1)=L(0,1)$, contradicting \eqref{eq:Cv=v-positive-gap}.
\end{proof}

\subsection{Propagation of contact and the two velocities}
\label{sec:discrete-propagation}

Let $v,W$ be as in Theorem~\ref{thm:coercive-contact-principle}. We know that they agree at $z_*=(0,1)$ and want to find other points of contact closer to $t=0$. Even for the original equation, the set of contacts can be very thin. In the example of Evans
\cite[remark following Theorem~2.1]{E1993}, the two smooth infinity-harmonic functions $|x|$ and $x_n$ in $B_1(2e_n)\subset\subset\mathbb R^n$, $n\ge2$, agree on the $x_n$-axis, with $|x|>x_n$ everywhere else in the ball.

Starting from $z=(x,t)$ with $t>\epsilon>0$, we choose two points, one at height $t+\epsilon$ and the other at height $t-\epsilon$. To decide where to place them horizontally we use the forward envelope of the lower function $W$ and the backward envelope of the upper function $v$.
Following \cite[Section~6, (6.1)]{openai2026}, set
\begin{equation}\label{eq:discrete-J}
 J_\epsilon(z)=\frac{P_\epsilon W(z)-M_\epsilon v(z)}{2\epsilon},
 \qquad\text{for any }\epsilon>0\text{ and }z=(x,t)\in\mathbb H.
\end{equation}
We can see the role of the two different functions by adding and subtracting their values at $z$,
\begin{equation}\label{eq:contact-gap-expansion}
 J_\epsilon(z)=\frac{S_\epsilon^+W(z)+S_\epsilon^-v(z)}2
            -\frac{v(z)-W(z)}{2\epsilon}.
\end{equation}
The order of $W$ and $v$ is important. With the opposite order, a positive gap would contribute $\frac{v(z)-W(z)}{2\epsilon}$, and hence a lower bound on the quotient would give no reason for the gap to close. With the sign in \eqref{eq:contact-gap-expansion}, a lower bound will suffice. To see this, we multiply by $2\epsilon$ before passing to the limit, so that we need no bounds on the individual slopes.

At a point where $W<v$, the numerator stays strictly negative as $\epsilon\to0^+$. Indeed, by \eqref{eq:admissible-pair-gap} the growth condition \eqref{eq:subquadratic-growth} for $v$ holds also
for $W$ on compact intervals of positive times. Thus Lemma~\ref{lem:quadratic-envelopes} gives
\begin{equation}\label{eq:J-contact-limit}
 2\epsilon J_\epsilon =W-v+(P_\epsilon W-W)+(v-M_\epsilon v) \to W-v \qquad\text{as }\epsilon\to0^+
\end{equation}
locally uniformly in $\mathbb H$. In particular, if $z_\epsilon\to z\in
\mathbb H$ as $\epsilon\to0^+$ and $J_\epsilon(z_\epsilon)$ stays bounded below, then
$W(z)=v(z)$. Indeed, the lower bound gives
$\liminf_{\epsilon\to0^+}2\epsilon J_\epsilon(z_\epsilon)\ge0$.
Hence \eqref{eq:J-contact-limit} gives $W(z)-v(z)\ge0$. The reverse inequality is part of the
definition of an admissible pair. This is how we will recover exact contact in the limit.

At the starting point $z_*$ we can say more. We claim that
\begin{equation}\label{eq:J-upper-initial}
 \begin{aligned}
 J_\epsilon(z)&\le\frac{S_\epsilon^+v(z)+S_\epsilon^-v(z)}{2}
                   &&\text{for any }z\in\mathbb H,\ \epsilon>0,\\
 J_\epsilon(z_*)&\to H_v(z_*) &&\text{as }\epsilon\to0^+.
 \end{aligned}
\end{equation}
Since $W\le v$, we have $P_\epsilon W\le P_\epsilon v$. Hence, 
$$
 2\epsilon J_\epsilon
 \le (P_\epsilon v-v)+(v-M_\epsilon v)
 =\epsilon\big(S_\epsilon^+v+S_\epsilon^-v\big).
$$
Suppose now that $W(z)=v(z)$ and $H_v(z)$ is finite.
We have both $P_\ell W(z)\le P_\ell v(z)$ and
$M_\ell W(z)\le M_\ell v(z)$ for $0<\ell<t$. The sign of the second envelope in the backward slope is negative. Subtracting the common central value in the forward comparison, and subtracting the backward envelopes from this value in the other comparison, gives
$$
 S_\ell^+W(z)\le S_\ell^+v(z),\qquad
 S_\ell^-W(z)\ge S_\ell^-v(z).
$$
Combining these two comparisons with \eqref{eq:+control-} for $W$ and \eqref{eq:common-slope-limit} for $v$ gives
$$
 H_v(z)\le\limsup_{\ell\to0^+}S_\ell^-W(z)
 \le\lim_{\ell\to0^+}S_\ell^+W(z)\le H_v(z).
$$
Since $2J_\epsilon(z_*)=S_\epsilon^+W(z_*)+S_\epsilon^-v(z_*)$
by \eqref{eq:admissible-initial-contact} and \eqref{eq:contact-gap-expansion},
this proves the limit in \eqref{eq:J-upper-initial}.

We next relate the horizontal position of a forward maximizer to the derivative of the envelope, following \cite[Lemma~6.1]{openai2026}. We  need the upper quadratic support in \eqref{eq:two-supports}, whose opening at a fixed height $t>0$ is independent of $\ell$.

\begin{lemma}\label{lem:forward-supports}
For $t,\ell>0$, the maximizer $y_*$ in $P_\ell W(x,t)$ is unique.
Writing $Q=\frac{y_*-x}\ell$, we have, for every $b\in\mathbb R^n$,
\begin{equation}\label{eq:two-supports}
 -\frac{|b|^2}{2\ell}\le
 P_\ell W(x+b,t)-P_\ell W(x,t)-Q\cdot b
 \le\frac{|b|^2}{2t}.
\end{equation}
In particular, $D_xP_\ell W(x,t)=Q$.
\end{lemma}

\begin{proof}
\noindent{\bf Step 1: Improve the support at the maximizing endpoint.}
The maximum is attained by Lemma~\ref{lem:quadratic-envelopes}.
For any displacement $d$, optimality at $y_*$ gives
\begin{equation}\label{eq:contact-optimizer-increment}
 W(y_*+d,t+\ell)-W(y_*,t+\ell)
  \le \frac{|y_*+d-x|^2-|y_*-x|^2}{2\ell} =Q\cdot d+\frac{|d|^2}{2\ell}.
\end{equation}
The bound in \eqref{eq:contact-optimizer-increment} becomes too large for our purposes when $\ell$ is small.
The semiconcavity of $W$ on the slice at height $t+\ell$ allows us to put $2(t+\ell)$ in the denominator instead. Indeed, by
\eqref{eq:admissible-pair-semiconcavity} the function
$$
 \theta\longmapsto W(y_*+\theta d,t+\ell) -\frac{\theta^2|d|^2}{2(t+\ell)}
$$
is concave, since replacing $|y_*+\theta d|^2$ by $\theta^2|d|^2$ in the penalty changes it by an affine function of $\theta$. Comparing the secant slopes over $[0,1]$ and $[0,\theta]$ and applying \eqref{eq:contact-optimizer-increment} with displacement $\theta d$, we get, for
$0<\theta<1$,
$$
 \begin{aligned}
 &W(y_*+d,t+\ell)-W(y_*,t+\ell)-\frac{|d|^2}{2(t+\ell)}\\
  \le&\ \frac{W(y_*+\theta d,t+\ell)-W(y_*,t+\ell)}\theta
 -\frac{\theta|d|^2}{2(t+\ell)}\\
  \le &\ Q\cdot d+\theta\left(\frac1{2\ell}-\frac1{2(t+\ell)}\right)|d|^2.
 \end{aligned}
$$
Letting $\theta\to0^+$ gives
\begin{equation}\label{eq:contact-endpoint-support}
 W(y_*+d,t+\ell)-W(y_*,t+\ell)\le Q\cdot d+\frac{|d|^2}{2(t+\ell)}.
\end{equation}
For $d\ne0$ the right-hand side of \eqref{eq:contact-endpoint-support}
is strictly smaller than the cost increment in \eqref{eq:contact-optimizer-increment},
since $t+\ell>\ell$. Thus, a second maximizer is impossible.

\medskip
\noindent{\bf Step 2: Compare the envelope at two centers.}
Keeping $y_*$ as a competitor at $x+b$ gives
$$
 P_\ell W(x+b,t)-P_\ell W(x,t)
 \ge \frac{|y_*-x|^2-|y_*-x-b|^2}{2\ell}
 =Q\cdot b-\frac{|b|^2}{2\ell}.
$$
For the upper bound allow a new endpoint $y_*+d$. The increment of the cost is now
\begin{equation}\label{eq:contact-shifted-cost}
 \frac{|\ell Q+d-b|^2-|\ell Q|^2}{2\ell}
 =Q\cdot(d-b)+\frac{|d-b|^2}{2\ell}.
\end{equation}
Subtracting \eqref{eq:contact-shifted-cost} from the bound in \eqref{eq:contact-endpoint-support} cancels $Q\cdot d$. For the remaining terms we complete the square,
$$
 \frac{|d|^2}{2(t+\ell)}-\frac{|d-b|^2}{2\ell}
 =\frac{|b|^2}{2t}
    -\frac{t}{2\ell(t+\ell)}
       \left|d-\frac{t+\ell}{t}b\right|^2.
$$
Taking the supremum over $d$ proves the upper bound in \eqref{eq:two-supports}. For fixed $\ell,t>0$ the error from $Q\cdot b$ is bounded in absolute value by $\frac{|b|^2}{2\min\{\ell,t\}}$.
Dividing by $|b|$ and letting $b\to0$ proves differentiability.
\end{proof}

To take a step of length $\epsilon$ we optimize at \emph{twice} this
length. For $t>\epsilon$ let $Y^+$ be the unique maximizer for
$P_{2\epsilon}W(x,t)$ and $Y^-$ any minimizer for $M_{2\epsilon}v(x,t)$.
We orient both velocities towards increasing time,
\begin{equation}\label{eq:velocities}
 Q_+=\frac{Y^+-x}{2\epsilon}=D_xP_{2\epsilon}W(z),
 \qquad
 Q_-=\frac{x-Y^-}{2\epsilon}.
\end{equation}
We use only the first half of each segment from $z$ to the chosen point.
Thus our two successors and their averaging operator are
\begin{equation}\label{eq:defn-xz-pm}
 z^\pm=(x\pm\epsilon Q_\pm,t\pm\epsilon),
 \qquad
 \mathcal T_\epsilon F(z)=\frac{F(z^+)+F(z^-)}2.
\end{equation}
At each point fix one choice of $Y^-$. The two successors now remain the same for every function $F$ being averaged, so $\mathcal T_\epsilon$ is linear in $F$.
The step has to leave enough of the segment to evaluate an envelope
of length $\epsilon$ at the new point. This explains the factor two
in the choice of $Y^\pm$. For example, the cost of the segment ending
at $Y^+$ is $\epsilon|Q_+|^2$, split equally between its two halves.
In the composition identity \eqref{eq:envelope-composition} we may
choose $z^+$ for the intermediate point and then $Y^+$ for the endpoint.
This gives
$$
 \begin{aligned}
 P_{2\epsilon}W(z)
 &=P_\epsilon(P_\epsilon W)(z) \ge P_\epsilon W(z^+)-\frac\epsilon2|Q_+|^2\\
 &\ge W(Y^+,t+2\epsilon)-\epsilon|Q_+|^2=P_{2\epsilon}W(z).
 \end{aligned}
$$
The backward composition uses infima and adds the two costs, giving
$$
 \begin{aligned}
 M_{2\epsilon}v(z)
 &=M_\epsilon(M_\epsilon v)(z)  \le M_\epsilon v(z^-)+\frac\epsilon2|Q_-|^2\\
 &\le v(Y^-,t-2\epsilon)+\epsilon|Q_-|^2=M_{2\epsilon}v(z).
 \end{aligned}
$$
Only $v$ is evaluated at $t-2\epsilon$, which may be nonpositive.
Each chain starts and ends at the same envelope value, so all its inequalities are equalities. In particular,
\begin{equation}\label{eq:halfway-identities}
 \begin{split}
 P_{2\epsilon}W(z) =P_\epsilon W(z^+)-\frac\epsilon2|Q_+|^2, \qquad
 M_{2\epsilon}v(z)=M_\epsilon v(z^-)+\frac\epsilon2|Q_-|^2.
 \end{split}
\end{equation}
Both envelopes on the right now have precisely the length in
the definition of $J_\epsilon$.

\begin{figure}[htbp]
\centering
\begin{tikzpicture}[black,font=\small]
\begin{scope}[x=1.75cm,y=1.42cm]
\foreach \t/\name in {-1/{t-\epsilon},0/t,1/{t+\epsilon}}
 \draw[thin] (-1.26,\t) node[left] {$\name$}--(1.79,\t);
\draw[thick] (-.82,-1) -- node[left] {$Q_-$} (-.62,0) -- node[above left] {$Q_+$} (1.49,1);
\draw[dashed] (-.82,-1)--(1.49,1);
\draw[very thick] (-.62,0)--(.335,0);
\fill (-.82,-1) circle (1.5pt) node[below] {$z^-$};
\fill (-.62,0) circle (1.5pt) node[above left] {$z$};
\fill (1.49,1) circle (1.5pt) node[above] {$z^+$};
\fill (.335,0) circle (1.4pt) node[below right] {$m_\epsilon$};
\end{scope}
\begin{scope}[xshift=7.5cm,yshift=-.68cm,x=2.1cm,y=2.23cm]
\draw[thin] (-1.48,0) node[above right] {$t=0$}--(1.48,0);
\draw[thick] (-.96,1)node[above] {$(x_j,r_j)$}--(.38,0)node[above right] {$y_j$};
\draw[thick,dashed] (.87,.50)node[above] {$(x_k,r_k)$}--(-.23,0)node[above left] {$y_k$};
\foreach \x/\t in {-.96/1,.87/.50,.38/0,-.23/0,0/0}
 \fill (\x,\t) circle (1.45pt);
\draw[|-|,thick] (-.57,-.265)--(1.33,-.265);
\draw[|-|,thick,dashed] (-.705,-.135)--(.245,-.135);
\draw[thin,densely dotted] (0,.24)--(0,-.31) node[below] {$x_{\rm end}$};
\end{scope}
\end{tikzpicture}
\caption{On the left the displacement from $z$ to the midpoint $m_\epsilon$
of $z^-$ and $z^+$ is horizontal. On the right the axes of two fits meet
$t=0$ at $y_i=x_i-r_i p_i$, $i=j,k$. The intervals about these points
contain a common $x_{\rm end}$, although neither interval contains the
other. The axes describe the fits at two different scales.}
\label{fig:contact-steps}
\end{figure}
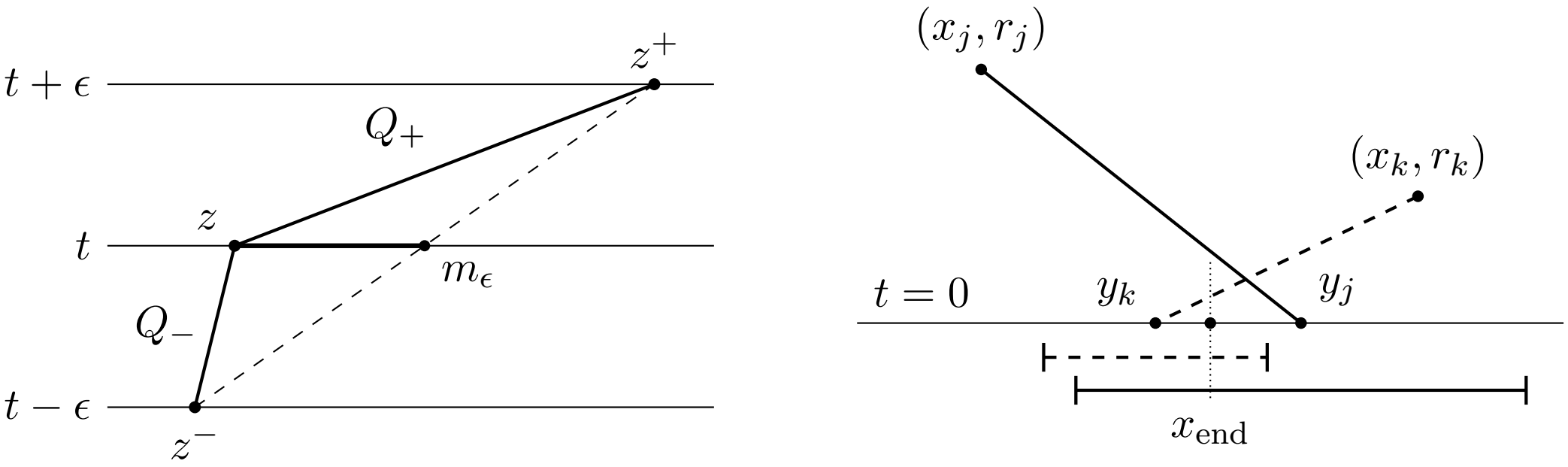

The midpoint of the two successors has height $t$, but its horizontal
component differs from $x$ by $\frac{\epsilon}{2}(Q_+-Q_-)$. For instance,
\begin{equation}\label{eq:horizontal-drift}
 (\mathcal T_\epsilon-I)|x|^2
 =\epsilon x\cdot(Q_+-Q_-)
 +\frac{\epsilon^2}{2}(|Q_+|^2+|Q_-|^2).
\end{equation}
Indeed, the two increments before averaging are
$\pm2\epsilon x\cdot Q_\pm+\epsilon^2|Q_\pm|^2$.
The first term in \eqref{eq:horizontal-drift} can have either sign. We will need to control this
displacement both in the original coordinates and in coordinates adapted
to the axes of the fits, as illustrated in Figure~\ref{fig:contact-steps}.

We now adapt the velocity estimate of \cite[Lemma~6.2, (6.10)]{openai2026}. There both velocities are compared with $D_xP_\epsilon W(z)$. Here \eqref{eq:horizontal-drift} suggests estimating $Q_+-Q_-$ directly. The idea is to move the two ends of a comparison by opposite amounts, so that the midpoint stays fixed and the linear terms from the forward support and the backward displacement give the difference of the velocities.
This is the key estimate for keeping the contacts from escaping in the horizontal direction.

\begin{lemma}[Coercivity of the velocity estimate]\label{lem:coercive-drift}
For every $t>\epsilon$ and every choice of backward minimizer,
\begin{equation}\label{eq:coercive-drift}
 (\mathcal T_\epsilon-I)J_\epsilon(z)
 \ge\frac{|Q_+-Q_-|^2}{16(1+2\log 2)}.
\end{equation}
\end{lemma}
\begin{proof}
\noindent{\bf Step 1: Cancel the forward cost.}
We start with the two terms in $J_\epsilon$ involving $v$ that can be estimated without moving any points. Going back from $z^+$ to $z$ costs $\frac{\epsilon}{2}|Q_+|^2$. Also, the concave function $\ell\mapsto M_\ell v(z)$ takes the value $v(z)$ at $\ell=0$.
Therefore
$$
 M_\epsilon v(z^+) \le v(z)+\frac{\epsilon}{2}|Q_+|^2,\qquad 
 2M_\epsilon v(z) \ge v(z)+M_{2\epsilon}v(z).
$$
Using the backward identity in \eqref{eq:halfway-identities} we obtain
 \begin{align*}
  2M_\epsilon v(z)-M_\epsilon v(z^+)-M_\epsilon v(z^-) 
  \ge &\ M_{2\epsilon}v(z)-M_\epsilon v(z^-)-\frac\epsilon2|Q_+|^2\\
  =&\ \frac\epsilon2|Q_-|^2-\frac\epsilon2|Q_+|^2.
 \end{align*}
The forward identity in \eqref{eq:halfway-identities} gives
$$P_\epsilon W(z^+)=P_{2\epsilon}W(z)+\frac{\epsilon}{2}|Q_+|^2.$$
Thus the term containing $|Q_+|^2$ cancels when we add the two differences. Recalling the factors $\frac12$ in the average and $(2\epsilon)^{-1}$ in $J_\epsilon$, we get
\begin{equation}\label{eq:contact-drift-before-shift}
 \begin{aligned}
  4\epsilon(\mathcal T_\epsilon-I)J_\epsilon(z) 
  =& \ P_\epsilon W(z^+)+P_\epsilon W(z^-)-2P_\epsilon W(z) -M_\epsilon v(z^+)-M_\epsilon v(z^-)+2M_\epsilon v(z)\\
 \ge & \ P_{2\epsilon}W(z)+P_\epsilon W(z^-)
        +\frac{\epsilon}{2}|Q_-|^2-2P_\epsilon W(z).
 \end{aligned}
\end{equation}
Taking $z$ as a competitor from $z^-$ gives
$P_\epsilon W(z^-)+\frac{\epsilon}{2}|Q_-|^2\ge W(z)$. Thus the lower bound in \eqref{eq:contact-drift-before-shift} is at least
$$
 P_{2\epsilon}W(z)+W(z)-2P_\epsilon W(z)\ge0,
$$
where we used convexity of $\ell\mapsto P_\ell W(z)$ and $P_0W(z)=W(z)$.

\medskip
\noindent{\bf Step 2: Shift the centers in opposite directions.}
The center of $P_\epsilon W(z)$ in \eqref{eq:contact-drift-before-shift} is fixed. To preserve the midpoint comparison, if we shift the center of $P_{2\epsilon}W$ to $x+b$, we must also move the competitor for $P_\epsilon W(z^-)$ to $x-b$. In \eqref{eq:moving-center-convexity} take $x_0=x-b$ and $d=\epsilon^{-1}b$. The centers at lengths $0,\epsilon,2\epsilon$ are then $x-b,x,x+b$. The second difference of the added term is
$$
 \frac{|b|^2}{\epsilon^2}
 \big(2\epsilon\log(2\epsilon)-2\epsilon\log\epsilon+0\big)
 =2(\log 2)\frac{|b|^2}{\epsilon}.
$$
Thus, convexity gives
\begin{equation}\label{eq:contact-shift-convexity}
 W(x-b,t)+P_{2\epsilon}W(x+b,t)-2P_\epsilon W(z)
 \ge -2(\log 2)\frac{|b|^2}{\epsilon}.
\end{equation}
The forward step from $z^-$ to $(x-b,t)$ costs
$$
 \frac{|\epsilon Q_--b|^2}{2\epsilon}
 =\frac\epsilon2|Q_-|^2-Q_-\cdot b+\frac{|b|^2}{2\epsilon}.
$$
Consequently, the new competitor and the upper bound in
\eqref{eq:two-supports} give, respectively,
\begin{equation}\label{eq:contact-shift-bounds}
 \begin{aligned}
 W(x-b,t)&\le P_\epsilon W(z^-)+\frac\epsilon2|Q_-|^2
-Q_-\cdot b+\frac{|b|^2}{2\epsilon},\\
 P_{2\epsilon}W(x+b,t)&\le P_{2\epsilon}W(z)+Q_+\cdot b+\frac{|b|^2}{2t}.
 \end{aligned}
\end{equation}
Substituting \eqref{eq:contact-shift-bounds} into \eqref{eq:contact-shift-convexity} gives a lower bound for the expression on the right of \eqref{eq:contact-drift-before-shift},
$$
P_{2\epsilon}W(z)+P_\epsilon W(z^-)
+\frac\epsilon2|Q_-|^2-2P_\epsilon W(z) \ge (Q_--Q_+)\cdot b
-\left(\frac1{2\epsilon}+\frac1{2t}+\frac{2\log 2}{\epsilon}\right)|b|^2.
$$
Using $t>\epsilon$ and \eqref{eq:contact-drift-before-shift}, we conclude that for every $b$,
$$
 4\epsilon(\mathcal T_\epsilon-I)J_\epsilon(z)
 \ge (Q_--Q_+)\cdot b-(1+2\log 2)\frac{|b|^2}{\epsilon}.
$$
\medskip
\noindent{\bf Step 3: Optimize the displacement.}
The linear term is the gain from changing the two centers. It is largest at any given $|b|$ when $b$ points along $Q_--Q_+$.
Choosing the length to maximize the quadratic, we take
$$
 b=\frac{\epsilon(Q_--Q_+)}{2(1+2\log 2)}.
$$
The linear term is now twice the quadratic cost, so their difference is 
$$\frac{\epsilon |Q_--Q_+|^2}{4(1+2\log 2)}.$$
Division by $4\epsilon$ gives \eqref{eq:coercive-drift}, also when the two velocities agree.
\end{proof}

Thus the mean increase in $J_\epsilon$ controls the square of the displacement of the midpoint divided by $\epsilon^2$, up to an absolute factor. This holds away from contact as well. In the next subsection we will use this square to absorb the linear term in \eqref{eq:horizontal-drift}.

\begin{remark}\label{rem:half-characteristics}
There is a useful comparison with the smooth case. Suppose for this calculation that $W=v$ and $v$ is $C^2$ near $z$, and that the optimizers approach $z$ as $\epsilon\to0^+$. At an interior maximum in the forward comparison and at an interior minimum in the backward comparison the derivatives with respect to the horizontal endpoints vanish, giving
$$
 \begin{aligned}
 D_xv(Y^+,t+2\epsilon)-\frac{Y^+-x}{2\epsilon}&=0,\\
 D_xv(Y^-,t-2\epsilon)+\frac{Y^--x}{2\epsilon}&=0.
 \end{aligned}
$$
Thus, both velocities satisfy the same equation with signed length $\sigma=\pm2\epsilon$,
\begin{equation}\label{eq:contact-signed-velocity}
 Q(\sigma)=D_xv(x+\sigma Q(\sigma),t+\sigma).
\end{equation}
Subtract the right-hand side of \eqref{eq:contact-signed-velocity} from the left. The derivative of this difference with respect to $Q$ is $I-\sigma D^2_{xx}v(x+\sigma Q,t+\sigma)$, which equals $I$ at $\sigma=0$. Hence the implicit function theorem gives a $C^1$ branch through $D_xv(z)$. Since the optimizers approach $z$ as $\epsilon\to0^+$, the stationarity equations show that their velocities tend to $D_xv(z)$, and they belong to this branch for small $\epsilon$. The chain rule applied to \eqref{eq:contact-signed-velocity} gives
$$
 Q'(\sigma)=D^2_{xx}v(x+\sigma Q(\sigma),t+\sigma)
\big(Q(\sigma)+\sigma Q'(\sigma)\big) +D_xv_t(x+\sigma Q(\sigma),t+\sigma).
$$
Evaluating at zero and using $Q_\pm=Q(\pm2\epsilon)$, we obtain
$$
 \lim_{\epsilon\to0^+}\frac{Q_+-Q_-}{4\epsilon} =Q'(0)=D^2_{xx}v(z)D_xv(z)+D_xv_t(z)=D_x\left(v_t+\frac12|D_xv|^2\right)(z).
$$
This is the horizontal acceleration of the trajectory $x'=D_xv(x,t)$. Indeed, along the trajectory,
$$
 \frac{d}{dt}D_xv(x(t),t)
 =D^2_{xx}v(x(t),t)x'(t)+D_xv_t(x(t),t),
$$
and substituting $x'=D_xv$ gives the expression for $Q'(0)$ at $z$. The derivative of $v_t+\frac12|D_xv|^2$ along the trajectory is
$$
 v_{tt}+D_xv_t\cdot D_xv+
 D_xv\cdot\big(D^2_{xx}v\,D_xv+D_xv_t\big)=\mathscr F[v],
$$
which vanishes for a solution. For $v(x,t)=u(x)+t$ the
acceleration becomes 
$$D^2u\,Du=|Du|^2D\log|Du|$$
where $Du\ne0$.

For instance, take $W=v=x_1t-\frac 1 3t^3$ from Remark~\ref{rem:two-conditions}. This example illustrates the local calculation even though $v$ fails the fit condition at large radii. On the slice at height $t+\ell$ the
horizontal slope is $(t+\ell)e_1$. The variable part in the forward optimization over displacements $d$ is
$$
 (t+\ell)d_1-\frac{|d|^2}{2\ell}
 =\frac\ell2(t+\ell)^2-\frac{|d-\ell(t+\ell)e_1|^2}{2\ell}.
$$
In the backward comparison we minimize
$(t-\ell)d_1+\frac{1}{2\ell}|d|^2$ at $d=-\ell(t-\ell)e_1$.
Taking $\ell=2\epsilon$ gives $Q_\pm=(t\pm2\epsilon)e_1$. Taking $\ell=\epsilon$ gives
$$
 J_\epsilon=x_1-\frac{(t+\epsilon)^3-(t-\epsilon)^3}{6\epsilon}+\frac{(t+\epsilon)^2+(t-\epsilon)^2}{4}=x_1-\frac12 t^2+\frac16\epsilon^2.
$$
Along a trajectory $x_1'=t$, so $x_1-\frac12 t^2$ is constant. In the average over the two successors, $x_1$ increases by $\frac{\epsilon}{2}\big((t+2\epsilon)-(t-2\epsilon)\big)=2\epsilon^2$ and the average
of $t^2$ increases by $\epsilon^2$. Hence
$$
 (\mathcal T_\epsilon-I)J_\epsilon=\frac32\epsilon^2,
 \qquad |Q_+-Q_-|^2=16\epsilon^2.
$$
For the actual pair, the functions on the two sides can be different, and we will use \eqref{eq:coercive-drift} without assuming that either velocity is a derivative along a common trajectory.
\end{remark}

To follow the contact towards the plane $t=0$, we will repeat the same comparison from different starting points. At height $r$ the natural coordinates straighten the axis of a fit of radius $r$ and send
$t=0$ to $s=0$. As in \cite[Lemma~6.3]{openai2026}, we subtract the same affine function from $v$ and $W$, even when the starting point is not a contact.

\begin{lemma}\label{lem:comparison-pair-covariance}
Let $(p,q)$ be a fit for $v$ at $(x_0,r)$ of radius $r$. Write
\begin{equation}\label{eq:terminal-frame}
 \begin{split}
 x&=x_0+r(y+p(s-1)),\qquad t=rs,\\
 A(y,s)&=\frac{v(x_0,r)}r+p\cdot y+(q+|p|^2)(s-1),\\
 \bar v(y,s)&=\frac{v(x,t)}r-A(y,s)\qquad\text{for any }s\in\mathbb R,\\
 \bar W(y,s)&=\frac{W(x,t)}r-A(y,s)\qquad\text{for any }s>0.
 \end{split}
\end{equation}
Then $(\bar v,\bar W)$ is an admissible pair with the same constants, and $\bar v$ is centered at $(0,1)$.

Moreover, for any $\ell>0$ we have
\begin{equation}\label{eq:frame-slopes}
 \begin{aligned}
 S_\ell^\pm\bar v(y,s)&=S_{r\ell}^\pm v(x,t)-q-\frac12|p|^2
     &&\text{for any }s\in\mathbb R,\\
 \bar J_\ell(y,s)&=J_{r\ell}(x,t)-q-\frac12|p|^2
     &&\text{for any }s>0,
 \end{aligned}
\end{equation}
where $\bar J_\ell$ is formed from $\bar W,\bar v$ as in \eqref{eq:discrete-J}. For $t>\epsilon>0$, the successors \eqref{eq:defn-xz-pm} become successors for the step $h=\frac{\epsilon}{r}$ with velocities $Q_\pm-p$.
\end{lemma}
\begin{proof}
\noindent{\bf Step 1: Center the fit and preserve admissibility.}
To see where $A$ comes from, insert 
$$x-x_0=r(y+p(s-1))\quad \text{ and } \quad t-r=r(s-1)$$
in the fitting plane $v(x_0,r)+p\cdot(x-x_0)+q(t-r)$ and divide by $r$. This gives precisely $A$, including the extra $|p|^2(s-1)$. 
Moreover
$$
 |t-r|\le r,\quad |x-x_0-p(t-r)|\le r
 \quad\Longleftrightarrow\quad
 |s-1|\le1,\quad |y|\le1.
$$
Thus $\bar v(0,1)=0$ and $|\bar v|\le C_0$ on the unit box about $(0,1)$. 

This is the change of frame \eqref{eq:fitted-frame} with a translation of the new time by $1$. The fit calculation in Section~\ref{sec:fitted-liouville} gives $\bar v\in\Aclass$. The same change of variables preserves the subsolution inequality for $\bar W$. Indeed, for an upper test $\bar\phi$ of $\bar W$, the function $\phi(x,t)=r(\bar\phi(y,s)+A(y,s))$ touches $W$ from above. By \eqref{eq:fit-pde-transform},
$$
 \mathscr F[\bar\phi](y,s)=r\mathscr F[\phi](x,t)\ge0.
$$
Subtracting the same plane from both functions gives
$$0\le\bar v-\bar W=r^{-1}(v-W)\le\kappa_0s. $$

Finally, at fixed $s>0$ we have
$$
 \bar W(y,s)-\frac{|y|^2}{2s}
=\frac1r\left(W(x,t)-\frac{|x|^2}{2t}\right)- A(y,s)+\frac{\left|y+\frac{x_0}{r}+p(s-1)\right|^2-|y|^2}{2s}.
$$
Both $-A(y,s)$ and the final quotient are affine in $y$, since the quadratic parts in the numerator
cancel. This gives the required concavity.

\medskip
\noindent{\bf Step 2: Transform the comparisons and slopes.}
For a forward step ending at $y'$ the horizontal cost in the original
variables, divided by $r$, is
$$
 \frac{|y'-y+p\ell|^2}{2\ell}
   =\frac{|y'-y|^2}{2\ell}+p\cdot(y'-y)+\frac{|p|^2\ell}{2}.
$$
The affine increment is $p\cdot(y'-y)+(q+|p|^2)\ell$. Subtracting the cost from it gives
$$
 \left(q+\frac12|p|^2\right)\ell-\frac{|y'-y|^2}{2\ell}.
$$
For a backward step ending at $y'$, the old horizontal increment is $r(y'-y-p\ell)$.
We now add the cost to the affine increment, giving
$$
p\cdot(y'-y)-(q+|p|^2)\ell+\frac{|y'-y-p\ell|^2}{2\ell}=-\left(q+\frac12|p|^2\right)\ell+\frac{|y'-y|^2}{2\ell}.
$$
In either case the extra term independent of $y'$ can be taken outside the optimization. Hence
\begin{equation}\label{eq:contact-envelope-transform}
 \begin{aligned}
 \frac{P_{r\ell}W(x,t)}r&=P_\ell\bar W(y,s)+A(y,s)+\left(q+\frac12|p|^2\right)\ell,\\
 \frac{M_{r\ell}v(x,t)}r&=M_\ell\bar v(y,s)+A(y,s)-\left(q+\frac12|p|^2\right)\ell.
 \end{aligned}
\end{equation}
The first identity of \eqref{eq:contact-envelope-transform} holds also for $v$. Subtracting the central value 
$$r^{-1}v(x,t)=\bar v(y,s)+A(y,s)$$
from that identity for $v$, subtracting the second identity from the central value, and dividing both differences by $\ell$ gives
$$
 S_{r\ell}^\pm v(x,t)=S_\ell^\pm\bar v(y,s)+q+\frac12|p|^2.
$$
If instead we subtract the second line of \eqref{eq:contact-envelope-transform} from its first line for $W$, $A$ cancels and the two corrections involving $q$ and $|p|^2$ add, giving
$$
 2\ell J_{r\ell}(x,t)
 =2\ell\bar J_\ell(y,s)+2\ell\left(q+\frac12|p|^2\right).
$$
This proves \eqref{eq:frame-slopes}. 

\medskip
\noindent{\bf Step 3: Transform the two velocities.}
The change of variables is bijective on the competitors, and the correction to the optimized
expression was independent of the competitor. Thus optimizers correspond in both directions. Since the transformation is affine, it preserves midpoints as well. Indeed, the new horizontal increment to a successor is
$$
 \frac{\pm\epsilon Q_\pm-p(\pm\epsilon)}r
 =\pm h(Q_\pm-p).
$$
Therefore, the transformed velocities are   $Q_\pm-p$, with the same choice of backward minimizer transported to the new coordinates.
\end{proof}

Since $Q_--p=(Q_+-p)-(Q_+-Q_-)$, the estimate \eqref{eq:coercive-drift} leaves us only the forward velocity to bound in the new coordinates. The gap and semiconcavity give the following logarithmic
bound, as in \cite[Lemma~6.4, (6.17)]{openai2026}.

\begin{lemma}\label{lem:log-velocity}
For any admissible pair with $v$ centered at $(0,1)$, $K\ge2$, $|x|\le K$,
$0<\ell\le1$ and $\ell<t\le K$, we have
\begin{equation}\label{eq:log-velocity}
 |D_xP_\ell W(x,t)|\le C(n,C_0,\kappa_0)(1+\log K+|\log t|).
\end{equation}
\end{lemma}

\begin{proof}
\noindent{\bf Step 1: Bound the supporting slope on the upper slice.}
We first bound the slope of a supporting paraboloid to $W$ at
$(x,t+\ell)$. By \eqref{eq:admissible-pair-semiconcavity}, the finite concave function
$$
 y\longmapsto W(y,t+\ell)-\frac{|y|^2}{2(t+\ell)}
$$
has a supporting hyperplane at $x$. Adding back the quadratic yields an additional term  $\frac{x}{t+\ell}$ to the slope. Denote the resulting slope by $b$. Then, for every $d\in\mathbb R^n$,
\begin{equation}\label{eq:contact-log-support}
 W(x+d,t+\ell)-W(x,t+\ell)\le b\cdot d+\frac{|d|^2}{2(t+\ell)}.
\end{equation}
When $b\ne0$, take a step of length $t+\ell$ in the direction $-\frac{b}{|b|}$. Thus 
$$d=-(t+\ell) \frac{b}{|b|} \quad \text{ and } \quad b\cdot d=-(t+\ell)|b|.$$
The length is chosen so that the quadratic cost, divided by $|d|$,
is just $\frac12$. The gap between $v$ and $W$ costs at most $\kappa_0$ after the same division. Indeed, using the lower bound for $W$ at
$x+d$ and the upper bound at $x$, we obtain
\begin{align*}
 -|b|+\frac12
 &\ge \frac{W(x+d,t+\ell)-W(x,t+\ell)}{t+\ell}\\
 &\ge \frac{v(x+d,t+\ell)-v(x,t+\ell)}{t+\ell}-\kappa_0\\
 &\ge -C(C_0,\kappa_0)(1+\log(2K)+|\log(t+\ell)|),
\end{align*}
where the lower bound for the increment of $v$ follows from \eqref{eq:fitted-horizontal-all-radii} at the point $(x,t+\ell)\in\mathcal B_{2K}$ and radius $t+\ell$.
Since $t<t+\ell<2t$, we have $|\log(t+\ell)|\le|\log t|+\log 2$. This yields 
\begin{equation}\label{eq:bound-on-b}
    |b|\le C(C_0,\kappa_0)(1+\log K+|\log t |)
\end{equation}
which also holds when $b=0$.

\medskip
\noindent{\bf Step 2: Bound the displacement of the maximizer.}
Now take $d=y_*-x$ where $y_*$ maximizes the forward envelope.
Comparison with the competitor $x$ and \eqref{eq:contact-log-support} yield
$$
 \frac{|d|^2}{2\ell}\le W(x+d,t+\ell)-W(x,t+\ell)
 \le b\cdot d+\frac{|d|^2}{2(t+\ell)}.
$$
Since $t>\ell$, subtracting $\frac1{2(t+\ell)}|d|^2$ gives
$$
 \frac{|d|^2}{4\ell}\le
 \frac{t}{2(t+\ell)}\frac{|d|^2}{\ell}
 \le b\cdot d\le |b|\,|d|.
$$
If $d\ne0$ we divide by $|d|$, and for $d=0$ the conclusion is immediate. Lemma~\ref{lem:forward-supports} now gives
$$|D_xP_\ell W|=\frac{ |d|}\ell\le4|b|$$
and \eqref{eq:bound-on-b} yields \eqref{eq:log-velocity}.
\end{proof}

\subsection{A common endpoint for infinitely many scales}
\label{sec:common-terminal}

We prove the localization statement of OpenAI \cite[Proposition~7.1]{openai2026} for the admissible pair in Theorem~\ref{thm:coercive-contact-principle}. We seek a single point on $t=0$ whose coordinates in \eqref{eq:terminal-frame} stay bounded along infinitely many scales.

Consider a contact $(x_j,r_j)$ at height $r_j=2^{-j}$ with a fit $(p_j,q_j)$ of radius $r_j$. In the coordinates \eqref{eq:terminal-frame},
a fixed point $(x_{\rm end},0)$ has horizontal coordinate
$$
 b_j=\frac{x_{\rm end}-(x_j-r_jp_j)}{r_j}.
$$
Thus $|b_j|$ measures the distance of $x_{\rm end}$ from the foot of
the fitted axis in units of $r_j$. Subtracting two slopes eliminates
the affine correction $q_j+\frac12|p_j|^2$. Indeed, for each $\ell>0$,
\eqref{eq:frame-slopes} leads to
\begin{equation}\label{eq:same-endpoint-cancellation}
S_\ell^\pm\bar v_j(b_j,0)-S_1^+\bar v_j(b_j,0) =S_{r_j\ell}^\pm v(x_{\rm end},0)-S_{r_j}^+v(x_{\rm end},0).
\end{equation}
On the right-hand side we need the two slopes to tend to the same finite value. The convergence in \eqref{eq:common-slope-limit} is pointwise. If the endpoint varied with $j$, even convergence of the endpoints would give no such conclusion at the shrinking lengths $r_j\ell$ and $r_j$.
On the left-hand side, we need $b_j$ to stay bounded so that local compactness applies. These are the two requirements in the following proposition.

\begin{proposition}\label{prop:common-terminal}
Under the assumptions of Theorem~\ref{thm:coercive-contact-principle},
there exist a point $x_{\rm end}\in\mathbb R^n$, a finite $K$ and an
infinite set $\mathcal J\subseteq\{1,2,\ldots\}$ such that for each $j\in
\mathcal J$ there are a point $x_j$ and a full fit $(p_j,q_j)$ of radius
$r_j=2^{-j}$ at $(x_j,r_j)$ satisfying
\begin{equation}\label{eq:common-terminal-result}
 \begin{gathered}
 H_v(x_{\rm end},0)\in\mathbb R,\qquad W(x_j,r_j)=v(x_j,r_j),\\
 |x_{\rm end}|\le K,\qquad |x_j|\le K,\qquad
 |x_{\rm end}-x_j+r_jp_j|\le Kr_j.
 \end{gathered}
\end{equation}
Here $K$ depends only on $n,C_0,\kappa_0$ and $|H_v(z_*)|$.
\end{proposition}

Let us explain why we introduce a measure on the bottom. For each $j$, consider the set of points within distance $Kr_j$ of the foot of some fitted axis at a contact of height $r_j$. Even if each set is nonempty, they could be pairwise disjoint. If a single finite measure gives each set mass at least $\frac12$, then every tail union has mass at least $\frac12$. By continuity from above, the same holds for the set of points belonging to infinitely many of these sets.

We construct this measure by solving a discrete Dirichlet problem. The lower bound on $J_\epsilon$ has two uses. At a fixed positive height, it leads to contact in the limit by \eqref{eq:J-contact-limit}. At the bottom, it gives a lower bound for the limiting slope by \eqref{eq:J-upper-initial}. Moreover, we will use the same barrier twice in the proof of Proposition~\ref{prop:common-terminal}, first to bound the mass on the bottom from below and then, in fitted coordinates at height $r_j$, to bound the mass outside the set described above.

Fix the two successors $z^\pm$ of each $z\in D$ and call any successor outside $D$ an \emph{exit}. For a function $F$ defined on $D$ and its exits, recall from \eqref{eq:defn-xz-pm} that
$$
 \mathcal T_\epsilon F(z)=\frac{F(z^+)+F(z^-)}2.
$$
We call $F$ \emph{harmonic} for $\mathcal T_\epsilon$ in $D$ if $\mathcal T_\epsilon F=F$ there. We call it \emph{subharmonic} if $\mathcal T_\epsilon F\ge F$ and \emph{superharmonic} if $\mathcal T_\epsilon F\le F$. These conditions are imposed only at points of $D$, even when one or both successors are exits.

\begin{lemma}\label{lem:det-green}
Consider a set $D$ of points with time coordinates in
$\epsilon\mathbb Z\cap(4\epsilon,8)$, where $\epsilon=2^{-N}$, $N\ge3$.
At each $z=(x,t)\in D$ fix two successors at times $t\pm\epsilon$.
Every bounded function $g$ on the exits has a unique bounded extension $U_g$ to $D$ that is harmonic for $\mathcal T_\epsilon$, i.e.
\begin{equation}\label{eq:discrete-equ}
    \mathcal T_{\epsilon} U_g=U_g\quad\text{in }D,\qquad U_g=g \quad \text{ on the exits of } D.
\end{equation} 
If a bounded subharmonic function lies below a bounded superharmonic function at every exit, the same order holds in $D$. This comparison also holds on any subset of $D$ with the same successors and the exits defined relative to that subset.
\end{lemma}

\begin{proof}
\medskip
\noindent{\bf Step 1: Solve the Dirichlet problem.}
On bounded functions $F$ on $D$ let $\mathcal K$ retain the terms of the average coming from successors in $D$. Each such term has weight $\frac12$ even if the other successor is an exit. For exit data $g$, set
$$
 \mathcal K F(z)=\frac12\sum_{z^\pm\in D}F(z^\pm),\qquad
 E_g(z)=\frac12\sum_{z^\pm\notin D}g(z^\pm).
$$
The interior equation reads $(I-\mathcal K)U_g=E_g$. We need a positive inverse for $I-\mathcal K$ in order to obtain both existence and comparison.

The usual supremum norm gives only $\|\mathcal K\|\le1$, with equality if some point has two interior successors. We therefore look for a bounded weight $b\ge1$ with 
$$\mathcal K b\le b-c$$
for some $c>0$. When a function depends only on height, the average (in height) minus its value equals half the second difference, and for a concave quadratic, that second difference is negative and constant. Thus, we consider
$$
 b(t)=1+(t-4\epsilon)(8-t).
$$
Since all interior and exit heights belong to $[4\epsilon,8]$, we have
$$1\le b\le1+\frac14(8-4\epsilon)^2\le17.$$ Since $b''=-2$, we have
$$
 \mathcal K b(z)\le\frac{b(t+\epsilon)+b(t-\epsilon)}2=b(t)-\epsilon^2
 \le \left(1-\frac{\epsilon^2}{17}\right)b(t),
$$
where the first inequality holds since the omitted terms are nonnegative.
If $|F(z)|\le M b(t)$ in $D$, then the positivity of the operator $\mathcal K$ gives
$$
 |\mathcal K F(z)|\le M\left(1-\frac{\epsilon^2}{17}\right)b(t)
 \qquad\text{for any }z=(x,t)\in D.
$$
Thus, in the equivalent norm $\sup_D b^{-1}|F|$ the operator norm is at most $1-\frac1{17}\epsilon^2<1$ for each fixed mesh.  

The Neumann series therefore converges in operator norm and gives
\begin{equation}\label{eq:contact-green-series}
 \mathcal G=\sum_{k\ge0}\mathcal K^k=(I-\mathcal K)^{-1},
 \qquad U_g=\mathcal G E_g.
\end{equation}
This proves existence and uniqueness, and $\mathcal G$ is positive as all its summands are positive operators.

\medskip
\noindent{\bf Step 2: Compare the two functions.}
For comparison, suppose a bounded $F$ satisfies
$F\le\mathcal T_\epsilon F$ in $D$ and $F\le0$ at every exit.
Then $F\le \mathcal K F$ in $D$ since the exit contributions are nonpositive. Applying the positive operator $\mathcal G$ to $(I-\mathcal K)F\le0$ gives $F\le0$. Since $\mathcal T_\epsilon$ is linear for the fixed successors, we can take $F$ to be the difference of the subharmonic and superharmonic functions. On a subset of $D$, we count any successor in the discarded part of $D$ as an exit.
\end{proof}

\begin{proof}[Proof of Proposition~\ref{prop:common-terminal}]
We work in a cylinder of radius $R\ge10$ about the vertical axis through $z_*=(0,1)$. We will first fix $R$ and then take $\epsilon=2^{-N}$ sufficiently small for this $R$ and the given pair $(v,W)$.

\medskip
\noindent{\bf Step 1: An upper bound for $J_\epsilon$.}
We first choose an upper bound for $J_\epsilon$ that grows more slowly than $R$.
The box $\mathcal B_{R+10}$ contains all $(x,t)$ with $|x|\le R+1$ and $0<t\le 8$, and the lengths $\epsilon\le1$ lie in the range of
\eqref{eq:uniform-slope-upper}. By \eqref{eq:J-upper-initial},
\begin{equation}\label{eq:contact-box-upper}
 J_\epsilon(x,t)
 \le \frac12\big(S_\epsilon^+v(x,t)+S_\epsilon^-v(x,t)\big)
 \le C(C_0)(1+\log(R+10))^2
\end{equation}
throughout this box at the indicated positive heights. The extra unit of horizontal space will allow us to use the upper bound at exits. Set
\begin{equation}\label{eq:contact-CR}
 C_R=1+|H_v(z_*)|+C(C_0)(1+\log(R+10))^2
\end{equation}
with the same constant as in \eqref{eq:contact-box-upper} or a larger one. Then $R^{-1}C_R\to0$ as $R\to\infty$, and \eqref{eq:J-upper-initial} gives $J_\epsilon(z_*)\ge-C_R$ for all sufficiently large $N$ (and sufficiently small $\epsilon$). In particular,
\begin{equation}\label{eq:contact-initial-budget}
 0\le C_R-J_\epsilon(z_*)\le2C_R.
\end{equation}

We want the boundary portion where $J_\epsilon$ is very negative to have small measure. The function $C_R-J_\epsilon$ is superharmonic by \eqref{eq:coercive-drift} and is at most $2C_R$ at $z_*$. Dividing it by $16C_R$ gives a function which is at most $\frac18$ at $z_*$ and at least one wherever $J_\epsilon\le-15C_R$. This suggests taking
\begin{equation}\label{eq:continuation-contact}
 D_\epsilon=\left\{(x,t)\,\colon |x|<R,\, t\in\epsilon\mathbb Z,\, 4\epsilon<t<8,\, J_\epsilon(x,t)>-15C_R\right\}.
\end{equation}
For $N\ge3$ we have $4\epsilon<1<8$ and $1\in\epsilon\mathbb Z$.
Thus $z_*\in D_\epsilon$ for all sufficiently large $N$.
At every point of $D_\epsilon$, choose the successors \eqref{eq:defn-xz-pm} once and for all. We keep these choices when restricting to smaller sets. 

Each successor lies in $\overline B_{R+1}\times[4\epsilon,8]$ for all sufficiently small $\epsilon$. Indeed, extend $W$ by $W(x,0)=v(x,0)$. The gap bound \eqref{eq:admissible-pair-gap} transfers the uniform subquadratic growth of $v$ to $W$ on $[0,10]$. As in Lemma~\ref{lem:quadratic-envelopes}, the quadratic cost then confines the optimizers of length $2\epsilon\le1$ to a common compact set for fixed $R$.
For these optimizers, comparison with the unchanged horizontal position gives
$$
 \begin{aligned}
 \frac{|Y^+-x|^2}{4\epsilon}
 &\le W(Y^+,t+2\epsilon)-W(x,t+2\epsilon),\\
 \frac{|Y^--x|^2}{4\epsilon}
 &\le v(x,t-2\epsilon)-v(Y^-,t-2\epsilon).
 \end{aligned}
$$
The right-hand sides are bounded in terms of $R,C_0,\kappa_0$ alone, by \eqref{eq:fitted-growth} and \eqref{eq:admissible-pair-gap}.
The horizontal displacement to a successor is only $\frac12 |Y^\pm-x|$, hence is less than one for all sufficiently large $N$.
Thus by \eqref{eq:contact-box-upper} and \eqref{eq:contact-CR}, $C_R-J_\epsilon$ is nonnegative in $D_\epsilon$ and at all its exits. It is bounded on this set for each fixed mesh by continuity of the two envelopes on $\overline B_{R+1}\times[4\epsilon,8]$.

\medskip
\noindent{\bf Step 2: Construct the measure on the bottom.}
Let $\mathscr E_\epsilon$ denote the exits from $D_\epsilon$. Fix $z\in D_\epsilon$. For each $k\ge0$, $\mathcal K^k f(z)$ is a finite linear combination of values of $f$ in $D_\epsilon$, with nonnegative coefficients. Indeed, each application of $\mathcal K$ replaces a value by half the sum over the interior successors. Similarly, $\mathcal K^k E_g(z)$ is a finite nonnegative linear combination of values of $g$ on $\mathscr E_\epsilon$.

Replacing each point evaluation by a Dirac mass at that point and summing over $k$ as in \eqref{eq:contact-green-series} gives two positive measures. To compute their masses, take the data identically one. We obtain, respectively,
$$
 (\mathcal G\mathbf 1)(z)<\infty,\qquad
 (\mathcal G E_{\mathbf 1})(z)
 =\big(\mathcal G(I-\mathcal K)\mathbf 1\big)(z)=1.
$$
Here $E_{\mathbf 1}=\mathbf 1-\mathcal K\mathbf 1$ since the full average preserves constants. Denote the two finite measures by $\Gamma_z$ and $\omega_z$, respectively. For bounded data the series converge absolutely and give
$$
 (\mathcal G f)(z)=\int_{D_\epsilon} f\,d\Gamma_z,\qquad
 (\mathcal G E_g)(z)=\int_{\mathscr E_\epsilon} g\,d\omega_z.
$$
These are countable sums of point masses for each fixed $z$. In particular, we need no measurability assumption on the choice of successors as $z$ varies.

We retain the bottom exits satisfying
$$
 t=4\epsilon,\qquad |x|<R,\qquad J_\epsilon(x,t)>-15C_R.
$$
Restrict $\omega_{z_*}$ to these exits and project by $(x,4\epsilon)\mapsto x$. Denote the resulting measure on $\overline B_{R+1}$ by $\mu_\epsilon$.
For a continuous function $f$ on this ball, let $U_f$  be the solution of the discrete Dirichlet problem \eqref{eq:discrete-equ}, with value $f(x)$ at the retained bottom exits and zero at all other exits. By the formula for $\omega_{z_*}$,
\begin{equation}\label{eq:bottom-measure}
 U_f(z_*)=\int f\,d\mu_\epsilon,\qquad
 \mu_\epsilon(\overline B_{R+1})=U_{\mathbf 1}(z_*)\le1.
\end{equation}
Comparison gives $0\le U_f\le U_{\mathbf 1}\le1$ whenever $0\le f\le1$.

\medskip
\noindent{\bf Step 3: Construct a barrier.}
To estimate the measure of the sides and the top, we look for a nonnegative superharmonic function which is at least one there and small at the center. We need this comparison both at $z_*$, with $(y,s,h)=(x,t,\epsilon)$ and $p=0$, and at any point $(x_0,r)\in D_\epsilon$ of fixed dyadic height $r=2^{-j}$, $j\ge1$.
In the latter case, we choose a radius-$r$ fit $(p,q)$ there and use the coordinates \eqref{eq:terminal-frame},
$$
 y=\frac{x-x_0-p(t-r)}r,\qquad s=\frac{t}{r},\qquad h=\frac{\epsilon}{r}.
$$
In both cases we start at $(y,s)=(0,1)$. For the second comparison, we always fix $j$ before taking $N>j+2$. Then $r$ is a grid level and $h=2^{j-N}<\frac14$. In particular the level $s=8$ is on the rescaled grid as well.

We first estimate the change of the horizontal coordinates in one step.
In the part of $D_\epsilon$ where $|y|<R$ and $s<8$, the successors have coordinates
$$
 (y\pm h(Q_\pm-p),s\pm h).
$$
The time step has changed, but the horizontal velocity difference is still $Q_+-Q_-$. In particular, to control this difference we can use the \emph{original} function $C_R-J_\epsilon(x,t)$ in both comparisons.
We continue to average over the same two successors in the original mesh. Only the coordinates in which we evaluate the terms of the
barrier will change. By \eqref{eq:coercive-drift},
\begin{equation}\label{eq:contact-drift-deficit}
 (\mathcal T_\epsilon-I)(C_R-J_\epsilon)
 \le -\frac{|Q_+-Q_-|^2}{16(1+2\log 2)}.
\end{equation}

To bound the forward velocity itself, recall that $t>4\epsilon$ implies $s>4h$. Then we have $2h<1$, $2h<s$ and $|y|,s\le R+10$.
In the second frame, Lemma~\ref{lem:comparison-pair-covariance}
ensures that $\bar v$ is centered at $(0,1)$. In the first frame $v$ has this centering by assumption. In either frame the forward
optimizer is at horizontal position $y+2h(Q_+-p)$, and the gradient of the forward envelope of length $2h$ is $Q_+-p$. Applying Lemma~\ref{lem:log-velocity} with $K=R+10$ gives
\begin{equation}\label{eq:contact-velocity-weight}
 |Q_+-p|^2\le C(1+\log(R+10)+|\log s|)^2\le \frac{C_1R}{s}.
\end{equation}
Both constants depend only on $n,C_0,\kappa_0$.
For the second inequality in \eqref{eq:contact-velocity-weight}, multiply the first bound by $s$ and use
$$
 s(1+\log(R+10)+|\log s|)^2
 \le 16(1+\log(R+10))^2+2s|\log s|^2.
$$
The second term is bounded on $(0,8]$ and the first is bounded
by a numerical multiple of $R$ for $R\ge10$.

To make the barrier at least one on the sides we begin with $R^{-2}|y|^2$. By \eqref{eq:horizontal-drift},
\begin{equation}\label{eq:contact-spatial-barrier}
 \begin{aligned}
 (\mathcal T_\epsilon-I)\frac{|y|^2}{R^2}
 &=\frac{h\,y\cdot(Q_+-Q_-)}{R^2}
   +\frac{h^2}{2R^2}\big(|Q_+-p|^2+|Q_--p|^2\big)\\
 &\le\frac{h|Q_+-Q_-|}{R}
     +\frac{h^2}{2R^2}\big(3|Q_+-p|^2+2|Q_+-Q_-|^2\big)\\
 &\le\frac{2|Q_+-Q_-|^2}{R}+\left(2+\frac{3C_1}{2}\right)\frac{h^2}{sR}.
 \end{aligned}
\end{equation}
For the first inequality in \eqref{eq:contact-spatial-barrier}, use $|y|<R$ and write $Q_--p$
as $(Q_+-p)-(Q_+-Q_-)$. This bounds $|Q_--p|^2$ by $2|Q_+-p|^2+2|Q_+-Q_-|^2$. For the second inequality in \eqref{eq:contact-spatial-barrier}, the mixed term satisfies
$$
 \frac{h|Q_+-Q_-|}{R}
 \le \frac{|Q_+-Q_-|^2}{R}+\frac{h^2}{4R}
 \le \frac{|Q_+-Q_-|^2}{R}+\frac{2h^2}{sR}
$$
since $\left(|Q_+-Q_-|-\frac h2\right)^2\ge0$ and $s\le8$. Also $R^{-2}h^2\le R^{-1}$, while \eqref{eq:contact-velocity-weight} gives
$$
 \frac{3h^2}{2R^2}|Q_+-p|^2\le\frac{3C_1h^2}{2sR}.
$$

Now we see exactly why we needed the square in \eqref{eq:coercive-drift}. Adding a sufficiently large multiple of $R^{-1}(C_R-J_\epsilon)$ contributes a negative multiple of
$R^{-1}|Q_+-Q_-|^2$ by \eqref{eq:contact-drift-deficit}. This absorbs the first term in the final bound of \eqref{eq:contact-spatial-barrier}. The inequality $\mathcal T_\epsilon J_\epsilon\ge J_\epsilon$ alone would give no control of the term linear in the displacement
of the midpoint.

To absorb the term involving $\frac{h^2}{sR}$, we need a concave function with second derivative $-s^{-1}$. We take $s\log\left(\frac8s\right)$, which vanishes at the top.
Indeed, a function of height alone is averaged at $s+h$ and $s-h$. For any twice differentiable function $g$ with continuous second derivative on this interval, integrating twice gives
$$
 g(s\pm h)-g(s)=\pm h g'(s)+\int_0^h(h-b)g''(s\pm b)\,db.
$$
On averaging, the first derivatives cancel. Substituting
$g(s)=s\log\left(\frac8s\right)$ gives $g'(s)=\log\left(\frac8s\right)-1$, $g''(s)=-s^{-1}$, and
\begin{equation}\label{eq:contact-time-barrier}
 (I-\mathcal T_\epsilon)g(s)
 =\frac12\int_{-h}^h\frac{h-|b|}{s+b}\,db
 \ge\frac1{4s}\int_{-h}^h(h-|b|)\,db=\frac{h^2}{4s}.
\end{equation}
Here $0<s-h\le s+b\le s+h<2s$ for every $b\in[-h,h]$. Finally $\frac s8$ is preserved by
the average and equals one at the top. Combining the three terms
with the correction for the velocity difference, we take
\begin{equation}\label{eq:contact-barrier}
 \Psi(x,t)=\frac{|y|^2}{R^2}
       +\frac C R\left(C_R-J_\epsilon(x,t)+s\log\left(\frac{8}{s}\right)\right)+\frac{s}{8}
\end{equation}
with a coefficient $C=C(n,C_0,\kappa_0)$ to be fixed. Combining \eqref{eq:contact-spatial-barrier},
\eqref{eq:contact-drift-deficit} and \eqref{eq:contact-time-barrier} gives
$$
 \begin{aligned}
 (\mathcal T_\epsilon-I)\Psi
 &\le \left(2-\frac{C}{16(1+2\log 2)}\right)
           \frac{|Q_+-Q_-|^2}{R}
     +\left(2+\frac{3C_1}2-\frac C4\right)\frac{h^2}{sR}.
 \end{aligned}
$$
We fix $C=\max\{32(1+2\log 2),8+6C_1\}$, independently of $R$, the mesh and the fitted coordinates. Then $\mathcal T_\epsilon\Psi\le\Psi$ throughout the restricted set.

Each exit from the restricted set is either in $D_\epsilon$ or an exit of $D_\epsilon$.
Thus $C_R-J_\epsilon\ge0$ there. Since $8$ is a grid level in either frame, the last step cannot cross it without hitting it. Hence $0<s\le8$ and $s\log(8/s)\ge0$  at exits. Consequently $\Psi\ge0$ there,
and $\Psi\ge1$ at any exit through $|y|\ge R$ or $s=8$,
irrespective of horizontal overshoot. For each fixed mesh and
frame $\Psi$ stays bounded on this set and its exits, as required
in Lemma~\ref{lem:det-green}. Since $R^{-1}C_R\to0$ as $R\to\infty$ by \eqref{eq:contact-CR}, we can now fix
$R$ so large that
\begin{equation}\label{eq:contact-choice-R}
 \frac C R(16C_R+\log 8)\le\frac1{16}.
\end{equation}
By \eqref{eq:contact-CR} and the choice of $C$, we can choose $R$ in terms of $n,C_0,\kappa_0$ and $|H_v(z_*)|$ alone. We then take $N$ large enough for the preceding estimates to hold. The threshold for $N$ may also depend on the pair $(v,W)$ through the convergence in \eqref{eq:J-upper-initial}. In the second comparison it may further depend on the fixed index $j$.

Every starting point belongs to $D_\epsilon$, so
$C_R-J_\epsilon<16C_R$ there. At $(y,s)=(0,1)$, the definition
\eqref{eq:contact-barrier} and the choice \eqref{eq:contact-choice-R} give
\begin{equation}\label{eq:contact-barrier-start}
 \Psi(x,t)\le\frac18+\frac{C}{R}(16C_R+\log 8)\le\frac18+\frac1{16}=\frac3{16}.
\end{equation}

\medskip
\noindent{\bf Step 4: A lower bound for the mass and finiteness of the slope.}
The function $1-U_{\mathbf 1}$ has boundary value one on the discarded exits and zero on the retained ones. To bound it from above we combine the barrier from Step~3 with the normalized function from Step~1. In the original coordinates we obtain on $\mathscr E_\epsilon$
$$
 1-U_{\mathbf 1}\le\Psi+\frac{C_R-J_\epsilon}{16C_R}.
$$
At a retained bottom exit $U_{\mathbf 1}=1$, so the left-hand side vanishes. At every other exit $U_{\mathbf 1}=0$. If $|x|\ge R$ or $t=8$, then $\Psi\ge1$. In all remaining cases $J_\epsilon\le-15C_R$, so the second term on the right is at least one.

In $D_\epsilon$, both $1$ and $U_{\mathbf 1}$ are harmonic for $\mathcal T_\epsilon$. Hence
$$
 (\mathcal T_\epsilon-I)(1-U_{\mathbf 1})=0.
$$
The two terms on the right of the exit inequality are superharmonic by Step~3 and \eqref{eq:contact-drift-deficit}, respectively. Lemma~\ref{lem:det-green} extends the inequality to $D_\epsilon$. Evaluating at $z_*$ and using \eqref{eq:contact-initial-budget} and \eqref{eq:contact-barrier-start}, we obtain
$$
 1-U_{\mathbf 1}(z_*)\le \Psi(z_*)+\frac{C_R-J_\epsilon(z_*)}{16C_R}
 \le\frac3{16}+\frac18.
$$
Consequently,
\begin{equation}\label{eq:contact-mass}
 \mu_\epsilon(\overline B_{R+1})=U_{\mathbf 1}(z_*)\ge 1-\frac3{16}-\frac18
   =\frac{11}{16}.
\end{equation}

We now let $N\to\infty$ with $R$ fixed. By weak compactness of positive measures of mass at most one on the compact ball, we can pass to a subsequence such that $\mu_\epsilon\rightharpoonup\mu$. We fix this subsequence before choosing any dyadic height.  In particular, testing with $f=1$ in \eqref{eq:bottom-measure} and using \eqref{eq:contact-mass} gives $\mu(\overline B_{R+1})\ge\frac{11}{16}$.

We claim that every point $x$ of $\operatorname{supp}\mu$ has finite slope at $(x,0)$. Indeed, each neighborhood of $x$ supports a nonnegative continuous function with positive $\mu$-integral. Its integral against $\mu_\epsilon$ is then positive for all small meshes in the subsequence. For instance, at radius $\delta$ we may test with $\max\{0,1-2\delta^{-1}|\,\cdot-x\,|\}$, which is at least $\frac12$ on $B_{\frac{\delta}{4}}(x)$. 
By the construction of \eqref{eq:bottom-measure}, there must be a retained bottom exit in $B_\delta(x)$. Taking $\delta=k^{-1}$ and successively smaller meshes, we obtain such exits
$(x_\epsilon,4\epsilon)$ with $x_\epsilon\to x$ as $\epsilon\to0^+$.  

For fixed $\ell>0$ and $\epsilon<\ell$, use \eqref{eq:J-upper-initial}
and the monotonicity of both slopes to obtain
$$
 -15C_R<J_\epsilon(x_\epsilon,4\epsilon)
 \le \frac{S_\ell^+ v(x_\epsilon,4\epsilon)+S_\ell^- v(x_\epsilon,4\epsilon)}{2}.
$$
It matters here that both slopes on the right are those of $v$,
which is defined for negative times as well. For a fixed $\ell$
the backward envelope eventually evaluates $v$ below $t=0$.
By Lemma~\ref{lem:quadratic-envelopes} the two slopes are continuous
at this fixed length. Letting $\epsilon\to0^+$ gives
$$
 -15C_R\le\frac12\big(S_\ell^+v(x,0)+S_\ell^-v(x,0)\big).
$$
Now let $\ell\to0^+$. The common limit in
\eqref{eq:common-slope-limit} is bounded below by $-15C_R$ and
above by the finite number $S_1^+v(x,0)$ by monotonicity. This
proves the claim.

\medskip
\noindent{\bf Step 5: Localize the bottom measure at each fixed height.}
For the second comparison, fix $j\ge1$ and $r=r_j=2^{-j}$. We show that the limiting measure assigns mass at least $\frac1 2$ to a
neighborhood of the feet of the fitted axes at contacts of height $r$.

Let $F_j$ consist of all $x\in\overline B_{R+1}$ for which there is a point $(x_0,r)$ with $|x_0|\le R$ and a full radius-$r$ fit $(p,q)$ for $v$ there, such that
\begin{equation}\label{eq:contact-window}
 W(x_0,r)=v(x_0,r),\qquad |x-(x_0-rp)|\le(R+1)r.
\end{equation}
This set does not depend on the mesh, and it is also compact. Indeed, for fixed $j$, \eqref{eq:fitted-parameters} bounds $p$ and $q+\frac12|p|^2$, hence also $q$. 
The full fit is a closed condition in $(x_0,p,q)$, since substituting $\ell=r\tau$ and $h=r(p\tau+\zeta)$ in \eqref{eq:fitted-class} gives a maximum of a continuous function over the fixed compact set $|\tau|,|\zeta|\le1$. Together with \eqref{eq:contact-window} this gives a compact set of tuples, whose projection to the first component is $F_j$.

The geometry of \eqref{eq:contact-window} can be understood as follows. The fitted axis is $x_0+p(t-r)$, and its foot at height zero is
$x_0-rp$. At height $4\epsilon$, the condition $|y|<R$ confines a point to within $Rr$ of $x_0-rp+4\epsilon p$. We have allowed an additional distance $r$ in \eqref{eq:contact-window} as the axis itself may move as the mesh tends to zero.

The points $(x_0,r)$ in $D_\epsilon$ need not themselves be contacts. We claim that, for all sufficiently large $N$ depending on the pair, $R$ and $j$, every radius-$r$ fit at any such point satisfies the following implication. If $(x,4\epsilon)$ is a retained bottom exit with $|y|<R$ in the fitted coordinates, then $x\in F_j$.

Indeed, suppose there is a sequence of counterexamples with $\epsilon\to0^+$. After passing to a subsequence, the centers $x_0$ and slopes $(p,q)$ converge to some $x_\infty$ and $(p_\infty,q_\infty)$.
By closedness, $(p_\infty,q_\infty)$ gives a full fit at $(x_\infty,r)$.
Since $J_\epsilon(x_0,r)>-15C_R$ and $r>0$ is fixed, \eqref{eq:J-contact-limit} gives $W(x_\infty,r)=v(x_\infty,r)$. To be more specific, the lower bound gives
$$2\epsilon J_\epsilon(x_0,r)>-30\epsilon C_R,$$ while local uniform convergence at this fixed positive height gives the limit
$$W(x_\infty,r)-v(x_\infty,r)\le 0. $$ 
Hence the limit is zero.
At a bottom exit the coordinate
condition reads $|x-x_0-p(4\epsilon-r)|<Rr$. Thus
$$
 |x-x_\infty+rp_\infty|
 \le Rr+4\epsilon |p|+|x_0-x_\infty|+r|p-p_\infty|<(R+1)r
$$
for large $N$, since the last three terms tend to zero and $r$ is fixed. The limiting contact and its fit therefore put the bottom points themselves in $F_j$, a contradiction. This explains
the extra $r$ in \eqref{eq:contact-window}.

To estimate the mass of the complement of $F_j$, let $0\le f\le1$ be continuous on $\overline B_{R+1}$ and vanish on $F_j$.
Compare $U_f$ with the barrier $\Psi$ of \eqref{eq:contact-barrier} in the part of $D_\epsilon$ with $|y|<R$, $s<8$ in the fitted
coordinates around $(x_0,r)$.
At the new sides and top $U_f\le 1\le\Psi$. At any other exit $U_f=0$, since a retained bottom exit there has $x\in F_j$ and discarded exits have zero data by definition. The choices of successors have stayed fixed, and hence the restriction of $U_f$ is still harmonic for $\mathcal T_\epsilon$, with its old values on the new exits. 
By Lemma~\ref{lem:det-green} and \eqref{eq:contact-barrier-start},
\begin{equation}\label{eq:contact-first-r-bound}
 U_f(x_0,r)\le\Psi(x_0,r)\le\frac3{16}
 \quad\text{for every } (x_0,r)\in D_\epsilon.
\end{equation}
To transfer this bound from height $r$ to $z_*$, restrict to $D_\epsilon\cap\{t>r\}$ in the original coordinates. The point $z_*$ belongs to this set since $r\le\frac12$.
Since $r$ is a grid level, any exit still in $D_\epsilon$ has height $r$ and satisfies \eqref{eq:contact-first-r-bound}. At every other exit $U_f$ vanishes since $t\ge r>4\epsilon$. Comparison with the constant $\frac{3}{16}$ gives
$$
 \int f\,d\mu_\epsilon=U_f(z_*)\le\frac3{16}.
$$
Pass to the already fixed weak limit, obtaining $\int f\,d\mu\le\frac3{16}$.
In particular $F_j$ cannot be empty, since otherwise $f=1$ would contradict the lower bound $\frac{11}{16}$ for the total mass from \eqref{eq:contact-mass}. We can therefore use
$$
 f_k(x)=\min\{1,k\,\operatorname{dist}(x,F_j)\}.
$$
These functions are continuous and vanish on $F_j$. Since $F_j$ is closed, the distance is positive at each point of its complement.
Thus $f_k$ increases pointwise to the indicator of the complement in $\overline B_{R+1}$. By monotone convergence,
$$
 \mu(\overline B_{R+1}\setminus F_j)\le\frac3{16},
 \qquad \mu(F_j)\ge\frac{11}{16}-\frac3{16}=\frac12
$$
by \eqref{eq:contact-mass}. We were free to take the mesh small depending on $j$, while the limiting measure is common to all $j$.

\medskip
\noindent{\bf Step 6: Choose a single endpoint for infinitely many heights.}
Since $\mu$ is finite, continuity from above applied to the decreasing tail unions gives
$$
 \mu\left(\bigcap_{k\ge1}\bigcup_{j\ge k}F_j\right)
 =\lim_{k\to\infty}\mu\left(\bigcup_{j\ge k}F_j\right)\ge\frac12.
$$
Indeed each tail union contains $F_k$, of mass at least $\frac12$. 
The complement of $\operatorname{supp}\mu$ is null, since it is covered by the members of a countable base which have measure zero.
We can therefore choose $x_{\rm end}$ in this intersection and in $\operatorname{supp}\mu$. Its slope is finite by the claim. For every $k$ some $j\ge k$ satisfies $x_{\rm end}\in F_j$, and then the set of such $j$ is infinite.
At each such height choose a contact and fit as in \eqref{eq:contact-window}. They satisfy \eqref{eq:common-terminal-result} with $K=R+1$, completing the proof.
\end{proof}

\begin{remark}\label{rem:discrete-green}
For a bounded function $F$ on $D_\epsilon\cup\mathscr E_\epsilon$, write $g=F|_{\mathscr E_\epsilon}$. In $D_\epsilon$ we have $(I-\mathcal K)F=E_g+(I-\mathcal T_\epsilon)F$. Applying $\mathcal G$ gives the discrete Green formula
\begin{equation}\label{eq:det-2-5}
 F(z)=\int_{\mathscr E_\epsilon} F\,d\omega_z
       +\int_{D_\epsilon}(I-\mathcal T_\epsilon)F\,d\Gamma_z,\qquad z\in D_\epsilon.
\end{equation}

Let us compare \eqref{eq:det-2-5} with Green's formula for the Laplacian in $B_1\subset\subset\mathbb R^{n+1}$. For $F\in C^2(\overline B_1)$ we have
$$
 F(z)=\int_{\partial B_1} F\,d\omega_z^{B_1}
       +\int_{B_1} G_{B_1}(z,y)(-\Delta F(y))\,dy,\qquad z\in B_1.
$$
Here $\omega_z^{B_1}$ is harmonic measure and $G_{B_1}$ is the Green function for $-\Delta$ with zero boundary values (cf.\ \cite[ (2.21)]{GT2001}, where the sign is reversed). In both formulas the first term is the harmonic extension of the boundary values. The second is the Green potential of the right-hand side, with $I-\mathcal T_\epsilon$ playing the role of $-\Delta$.

Nevertheless, the boundary measures can be quite different. In our problem, all the mass on the bottom can be concentrated at a single point. Indeed, let $v=W=0$. Then $J_\epsilon=0$ and $Q_+=Q_-=0$, and both successors have the same horizontal coordinate as their predecessor. By Step~2 in the proof of Proposition~\ref{prop:common-terminal}, the measure $\omega_{z_*}$ at $z_*=(0,1)$ is therefore supported on the two points $(0,4\epsilon)$ and $(0,8)$. The lower point is retained since $J_\epsilon(0,4\epsilon)=0>-15C_R$.

To compute its mass, take $F(x,t)=\frac{8-t}{8-4\epsilon}$. This function is harmonic for $\mathcal T_\epsilon$ since it is affine in $t$. Its values at the two points are one and zero, respectively. Thus \eqref{eq:det-2-5} gives
$$
 \omega_{z_*}(\{(0,4\epsilon)\})=F(0,1)=\frac{7}{8-4\epsilon},
 \qquad
 \mu_\epsilon=\frac{7}{8-4\epsilon}\,\delta_0
 \ \rightharpoonup\ \frac78\,\delta_0.
$$
For comparison, harmonic measure for the Laplacian in $\mathbb R^n\times(0,\infty)$ with the same pole $(0,1)$ has density $c_n(1+|y|^2)^{-\frac{n+1}{2}}$ with respect to $n$-dimensional Hausdorff measure on the boundary, by the Poisson formula (cf.\  \cite[(7.1) and Theorem~7.3]{ABR2001}). In Step~6 of the proof of Proposition~\ref{prop:common-terminal}, we used only the finiteness of $\mu$ and the common lower bound for $\mu(F_j)$. The argument applies equally well even to a point mass.

Let us finally compare the choice of the two successors, and the propagation argument, with some earlier constructions. In the plane, Savin's separation argument \cite[Lemma~1 and Proposition~3]{S2005}, together with comparison with cones, leads to a continuum along which the gradient remains small. For a precise formulation under the relevant flatness
assumption, see also Zhang and Zhou \cite{ZZ2020}. In their finite difference argument, Armstrong and Smart \cite[proof of Lemma~3.9, (3.25)]{AS2012} chose each successive point to realize the forward discrete slope when the function is continuous. See also the finite difference comparisons in \cite{AS2010} and the averaging of extrema in the tug-of-war equation of Peres, Schramm, Sheffield and Wilson \cite{PSSW2009}.

Here we take half steps towards two optimizers, one for $P_{2\epsilon}W$ and the other for $M_{2\epsilon}v$. Once these points are fixed, the same linear averaging operator acts on all the functions we compare. The common endpoint for infinitely many scales is selected from the limiting measure on the bottom.
\end{remark}

\begin{proof}[Proof of Theorem~\ref{thm:coercive-contact-principle}]
\medskip
\noindent{\bf Step 1: Keep the endpoint in a bounded set of rescaled coordinates.}
Take the contacts and fits of Proposition~\ref{prop:common-terminal}.
We let $j$ tend to infinity through the infinite set
$\mathcal J$. Since $|\log r_j|=j\log 2$ and $|x_j|\le K$,
\eqref{eq:fitted-parameters} gives $|p_j|\le C(C_0,K)(1+j)$.
The last bound in \eqref{eq:common-terminal-result} therefore gives
$$
 |x_j-x_{\rm end}|
 \le |x_{\rm end}-x_j+r_jp_j|+r_j|p_j| \le 2^{-j}\big(K+C(C_0,K)(1+j)\big)\to 0
$$
as $j\to\infty,\ j\in\mathcal J$. 
The normalized functions $\bar v_j$ in
\eqref{eq:contact-principle-normalization} are centered at $(0,1)$.
The same change of variables sends $(x_{\rm end},0)$ to $(b_j,0)$,
where
$$
 b_j=\frac{x_{\rm end}-x_j+r_jp_j}{r_j},\qquad |b_j|\le K.
$$
By compactness of $\overline B_K$ we may first choose a subsequence on which $b_j\to b$ as $j\to\infty$. We then use Lemma~\ref{lem:fitted-compactness} to pass to a further subsequence on which $\bar v_j\to L$ locally uniformly, with $L\in\Aclass$ centered at $(0,1)$. All these functions satisfy the common bound \eqref{eq:common-subquadratic}.

\medskip
\noindent{\bf Step 2: Identify the limiting slopes at every length.}
Now fix any $\ell>0$. Both lengths $r_j\ell$ and $r_j$ tend to
zero as $j\to\infty$ through $\mathcal J$. At the one fixed endpoint
\eqref{eq:common-slope-limit} gives
$$
 \begin{aligned}
 S_{r_j\ell}^\pm v(x_{\rm end},0)&\to H_v(x_{\rm end},0) &&
         \text{as }j\to\infty,\ j\in\mathcal J,\\
 S_{r_j}^+v(x_{\rm end},0)&\to H_v(x_{\rm end},0) &&
         \text{as }j\to\infty,\ j\in\mathcal J.
 \end{aligned}
$$
This common value is \emph{finite}, and hence the difference on the right-hand side of \eqref{eq:same-endpoint-cancellation} tends to zero. On the left-hand side the centers move and the lengths stay fixed. 

By the common growth bound, Lemma~\ref{lem:quadratic-envelopes} confines all relevant optimizers to a common compact set for these lengths. There the functions converge uniformly and the quadratic costs centered at $b_j$ converge uniformly to those centered at $b$. Both the extrema and the central values therefore converge. Passing to the limit in \eqref{eq:same-endpoint-cancellation} gives
$$
 S_\ell^+L(b,0)=S_\ell^-L(b,0)=S_1^+L(b,0)\qquad\text{for any }\ell>0.
$$
No further subsequence was chosen after fixing $\ell$, and this holds at every positive length for the same function $L$. By Lemma~\ref{lem:all-length-rigidity}, $L$ is affine, with $L(0,1)=0$ as claimed.
\end{proof}

\section{Interior regularity for infinity-harmonic functions}\label{sec:regularity}

Let us return to the problem of estimating the gradient of a bounded infinity-harmonic function in a ball. We first consider smooth solutions of
\begin{equation}\label{eq:regularized-equation}
 \Delta_\infty u+\eta\Delta u=0\qquad\text{with }\eta>0.
\end{equation}
The difficulty with the argument of Section~\ref{sec:energy} is that along a gradient trajectory $X'=Du(X)$ we now have
$$
 \frac{d}{ds}\frac{|Du(X)|^2}{2}
 =D^2u(X)\,X'\cdot Du(X)
 =\Delta_\infty u(X)=-\eta\Delta u(X),
$$
and the smallness of $\eta$ alone gives no control of the right-hand side. Indeed, the trace of $D^2u$ includes the second derivatives transverse to $Du$, whereas the infinity Laplacian only sees the second derivative in the gradient direction. We will instead compare the values of $u$ at three points. The second derivative test along the three gradient directions gives a combination of infinity Laplacians. Translating the points together in each coordinate direction gives the same combination of Laplacians. We can then use \eqref{eq:regularized-equation} at all three points.

For any prescribed accuracy this comparison will give an affine approximation at every sufficiently small scale, provided that $\eta$ is sufficiently small. We then improve this statement in two respects. For some $\gamma>0$, we obtain an error of order $r^{1+\gamma}$ on a neighborhood of the segment $\{p\ell:|\ell|\le r\}$ in the increment variables, where $p$ is the fitted slope. The width of this neighborhood is of order $r^{1+\frac{\gamma}{2}}$. We first prove the estimate when $\eta$ is small compared with $r^\gamma$ and then remove this restriction. The proof of the power decay is where we use Theorem~\ref{thm:fitted-liouville}.

For infinity-harmonic functions, this approach is due to OpenAI \cite[Sections~2 and~3]{openai2026}. In the current manuscript, we give the argument on the regularized family, keeping track of the coefficient of the Laplacian as we change scale.

\subsection{Regularization and uniform affine approximation}\label{sec:regularized-family}

Let $n\ge2$. We first fix the boundary values in the approximation, so that in the end we can identify the function to which the estimates apply. Suppose $w$ is viscosity infinity-harmonic in $B_6\subset\subset \mathbb R^n$, $w(0)=0$ and
\begin{equation}\label{eq:defn-A}
 \operatorname{Lip}(w;B_6)\le A\qquad\text{for some }A\ge1.
\end{equation}
On $B_5$, $w$ is bounded and Lipschitz and has a continuous trace. By Evans and Smart \cite[Theorem~2.1, (2.1)--(2.4)]{ES2011}, for all sufficiently small $\eta>0$ there are functions $w_\eta$ satisfying
\begin{equation}\label{eq:fixed-trace-v16}
 \begin{gathered}
 w_\eta\in C^\infty(B_5)\cap C(\overline B_5),\qquad
 \Delta_\infty w_\eta+\eta\Delta w_\eta=0\quad\text{in }B_5,\\
 w_\eta=w\text{ on }\partial B_5,\qquad
 \|w_\eta-w\|_{C(\overline B_5)} \to 0
 \quad\text{as }\eta\to0^+.
 \end{gathered}
\end{equation}
We use uniform convergence up to the boundary and smoothness only in the interior. The following rescaling of the interior estimate of Evans and Smart also applies when the boundary data vary.

\begin{lemma}\label{lem:amplitude-gradient-v16}
Let $h>0$ and suppose $u\in C^3(B_{2h}(x_0))$ satisfies \eqref{eq:regularized-equation}. For $b\in\mathbb R$ and $M>0$ we have
\begin{equation}\label{eq:agi-physical-v16}
 \|u-b\|_{L^\infty(B_{2h}(x_0))}\le M,\quad 0<\eta h^2\le M^2
 \quad\Longrightarrow\quad
 \|Du\|_{L^\infty(B_h(x_0))}\le C(n)\frac{M}{h}.
\end{equation}
\end{lemma}

\begin{proof}
Set $V(y)=M^{-1}\big(u(x_0+hy)-b\big)$. At corresponding points we have
$$
 DV=\frac hM Du,\qquad D^2V=\frac{h^2}M D^2u,\qquad
 \Delta_\infty V=\frac{h^4}{M^3}\Delta_\infty u,\qquad
 \Delta V=\frac{h^2}{M}\Delta u.
$$
Thus, multiplying \eqref{eq:regularized-equation} by $\frac{h^4}{M^3}$, we obtain
$$
 |V|\le1,\qquad \Delta_\infty V+\mu\Delta V=0\quad\text{in }B_2,\qquad
 \mu=\frac{\eta h^2}{M^2}\in(0,1].
$$
Apply the interior cutoff estimate of Evans and Smart \cite[proof of Theorem~2.1, Step~2, pp.~291--292]{ES2011} on $B_{\frac32}$ with a fixed cutoff equal to one on $B_1$. It gives $|DV|\le C(n)$ on $B_1$, which yields \eqref{eq:agi-physical-v16}.
\end{proof}

Since $w(0)=0$, we have $|w|\le5A$ on $\partial B_5$. By the maximum principle, $|w_\eta|\le5A$ on $\overline B_5$ as well.

For $\eta\le1$, we may therefore take $h=\frac{1}{2}$, $b=0$ and $M=5A$ in \eqref{eq:agi-physical-v16} at any $x_0\in B_4$. In fact, $B_{2h}(x_0)\subset\subset B_5$, $\eta h^2\le\frac{1}{4}\le(5A)^2$, and we obtain
\begin{equation}\label{eq:family-gradient-v16}
 \|Dw_\eta\|_{L^\infty(B_4)}\le C(n)A.
\end{equation}
We can now subtract $w_\eta(0)$. This changes the boundary values by a constant depending on $\eta$, but leaves the equation and the gradient unchanged. Since $w(0)=0$,
$$
 \|w_\eta-w_\eta(0)-w\|_{C(\overline B_4)}
 \le 2\|w_\eta-w\|_{C(\overline B_4)}\to 0\quad\text{as }\eta\to0^+.
$$

Accordingly, for any $L_0\ge1$ we consider the entire family
\begin{equation}\label{eq:regularized-class}
 \begin{gathered}
 u\in C^3(B_4),\qquad u(0)=0,\qquad |Du|\le L_0\quad\text{in }B_4,\\
 \Delta_\infty u+\eta\Delta u=0\quad\text{in }B_4,\qquad\text{with }0<\eta\le1.
 \end{gathered}
\end{equation}
The estimates for this family will be independent of the trace. In particular, they apply even when the boundary data vary with $\eta$.

We need a linear blow-up at a fixed center. For the proof by comparison with cones, see Crandall and Evans \cite[Section~2, pp.~125--127]{CE2001}. See also the formulation in \cite[Theorem~1.1]{ES2011} and \cite[Proposition~2.3]{openai2026}.

\begin{lemma}\label{lem:affine-tangent}
Let $w$ be viscosity infinity-harmonic on an open set $U\subset\subset\mathbb R^n$ and locally Lipschitz near $z\in U$. There are radii $R_k\to0^+$ as $k\to\infty$ and $p\in\mathbb R^n$ such that
\begin{equation}\label{eq:affine-tangent-v16}
 \sup_{|X|\le1}
 \left|\frac{w(z+R_kX)-w(z)}{R_k}-p\cdot X\right| \to 0\qquad\text{as }k\to\infty.
\end{equation}
If $w$ is $L$-Lipschitz near $z$, then $|p|\le L$.
\end{lemma}
 
We need to pass from one of these radii $R$ to every smaller radius $r$.  An error at most $\epsilon R$ on $B_R(z)$ gives only the bound $\frac{\epsilon R}{r}$ after rescaling $B_r(z)$ to the unit ball. This bound can be large even for very small $\epsilon$. 

To be more specific, let us see what can happen under a common Lipschitz bound.  Consider
$$
 f_r(x)=r\left(\cos\left(\frac{x_1}{r}\right)-1\right)\qquad\text{for any }r>0.
$$
Since $Df_r(x)=-\sin(r^{-1}x_1)e_1$ and $|f_r|\le2r$, these functions are uniformly Lipschitz and converge uniformly to zero as $r\to0^+$. However,
$$
 \frac{|f_r(re_1)+f_r(-re_1)-2f_r(0)|}{2r}=1-\cos 1.
$$
Subtracting any affine function $\ell$ leaves the numerator unchanged. By the triangle inequality the numerator is at most $4\sup_{\overline B_r}|f_r-\ell|$. Thus 
$$\sup_{\overline B_r}|f_r-\ell|\ge\frac{r}{2}(1-\cos 1).$$ 
This suggests using \eqref{eq:regularized-equation} to estimate the midpoint quotient for all pairs of points in a smaller ball, however close the points may be.

\begin{theorem}\label{thm:regularized-three-point}
Let $n\ge2$, $L\ge1$ and $\bar\eta>0$. On $B_1\subset\subset\mathbb R^n$, suppose that $u\in C^2(B_1)$ satisfies $|Du|\le L$ and
$$
 \Delta_\infty u+\eta\Delta u=0\quad\text{in }B_1,\qquad\text{with }0\le\eta\le\bar\eta.
$$
If $\|u-\ell\|_{L^\infty(B_1)}\le\epsilon\le1$ for an affine function $\ell$, then
\begin{equation}\label{eq:regularized-three-point}
 \sup_{\substack{x,y\in B_{\frac{1}{4}}\\x\ne y}}
 \frac{\left|u(x)+u(y)-2u\left(\frac{x+y}{2}\right)\right|}{|x-y|}
 \le C(n,L,\bar\eta)\sqrt{\epsilon}.
\end{equation}
\end{theorem}

We give the proof in Appendix~\ref{app:regularized-three-point}. The moving third point comes from the qualitative estimate of OpenAI \cite[Proposition~2.5]{openai2026} for infinity-harmonic functions. Here the factor $\sqrt\epsilon$ results from choosing the concavity of the penalty on the length scale where a violation could occur.

We now adapt the argument of \cite[Lemma~3.2]{openai2026} to the regularized family. A mollification at scale $r$ will turn the midpoint estimate directly into an affine approximation at that scale.

\begin{proposition}\label{prop:uniform-fits-v16}
For each $n\ge2$, $L\ge1$ and $\theta>0$, there exist
$0<\rho_\theta\le \frac 1 8$ and $0<\eta_\theta\le1$, depending only on
$n,L,\theta$, with the following property. Every $u\in C^3(B_4)$
with $|Du|\le L$, $\Delta_\infty u+\eta\Delta u=0$ and
$0<\eta\le\eta_\theta$ has, at each $x\in B_1$ and every
$0<r\le\rho_\theta$, a vector $p$ with $|p|\le L$ such that
\begin{equation}\label{eq:uniform-fit-v16}
 \sup_{|h|\le2r}|u(x+h)-u(x)-p\cdot h|\le\theta r.
\end{equation}
The slopes may vary with the center and radius.
\end{proposition}

\begin{proof}
\noindent{\bf Step 1: The midpoint estimate gives an affine approximation.}
Suppose the quotient in \eqref{eq:regularized-three-point} is bounded by $d$ for an $L$-Lipschitz function $u$. If $B_{3r}(x)\subset\subset B_{\frac{1}{4}}$, then
\begin{equation}\label{eq:regularized-midpoint-bound}
 |u(y+h)+u(y-h)-2u(y)|\le2d|h|
 \qquad\text{for any }y\in B_{2r}(x)\text{ and }h\in B_r.
\end{equation}
Take a smooth, even, nonnegative kernel $\zeta$ of integral one, compactly supported in $B_1$ and chosen once for each dimension. 

Set $\zeta_r(h)=r^{-n}\zeta(r^{-1}h)$. We use the second differences in \eqref{eq:regularized-midpoint-bound} twice. They control how closely the average approximates $u$ and how much the tangent plane to the average can turn.

Indeed, in $(u*\zeta_r)(y)=\int u(y-h)\zeta_r(h)\,dh$ change $h$ to $-h$ and average the two expressions. Subtracting $u(y)$ and using $\int\zeta_r=1$ gives
$$
 (u*\zeta_r)(y)-u(y)
 =\frac{1}{2}\int [u(y+h)+u(y-h)-2u(y)]\zeta_r(h)\,dh.
$$
To compute the second derivatives first write the integral as $\int u(z)\zeta_r(y-z)\,dz$, so that both derivatives fall on the kernel. This is valid in $B_{2r}(x)$ since we only use values of $u$ in $B_{3r}(x)$. Each second derivative of $\zeta_r$ is even and has integral zero by integration by parts. Therefore, the same symmetrization gives
$$
 D^2(u*\zeta_r)(y)
 =\frac{1}{2}\int [u(y+h)+u(y-h)-2u(y)]D^2\zeta_r(h)\,dh.
$$
Apply \eqref{eq:regularized-midpoint-bound} to the two integrals and substitute $h=rz$. Since
$$
 D^2\zeta_r(h)=r^{-n-2}D^2\zeta(r^{-1}h),
$$
we get
\begin{equation}\label{eq:regularized-mollifier-bounds}
 \begin{aligned}
 |(u*\zeta_r)(y)-u(y)|
 &\le d\,r\int |z|\zeta(z)\,dz\le d\,r,\\
 |D^2(u*\zeta_r)(y)|
 &\le \frac{d}{r}\int |z|\,|D^2\zeta(z)|\,dz\le C(n)\frac{d}{r}.
 \end{aligned}
\end{equation}
Moreover, averaging the inequality $|u(y-h)-u(y'-h)|\le L|y-y'|$ against $\zeta_r$ shows that $|D(u*\zeta_r)|\le L$.

Choose $p=D(u*\zeta_r)(x)$. For $|h|<2r$, use \eqref{eq:regularized-mollifier-bounds} at both $x+h$ and $x$, and Taylor's formula on the segment between them. We get
\begin{equation}\label{eq:regularized-mollifier-remainder}
 \begin{aligned}
 &|u(x+h)-u(x)-p\cdot h|\\
 \le &\ 2\sup_{B_{2r}(x)}|u-u*\zeta_r|
   +|h|^2\int_0^1(1-t)|D^2(u*\zeta_r)(x+th)|\,dt\\
 \le &\ C(n)\left(d\,r+\frac{d}{r}|h|^2\right)\le C(n)d\,r.
 \end{aligned}
\end{equation}
By continuity, \eqref{eq:regularized-mollifier-remainder} holds also for $|h|=2r$. The slope may depend on the averaging radius.

\medskip
\noindent{\bf Step 2: A linear blow-up of a single limit.}
Suppose now that the proposition fails for a fixed $\theta$. Setting both $\rho_\theta$ and $\eta_\theta$ equal to $\frac{1}{i}$ for integers $i\ge8$, we obtain functions $u_i$ as in the statement, parameters $0<\eta_i\le\frac{1}{i}$, points $x_i\in B_1$ and radii $0<r_i\le\frac{1}{i}$ at which \eqref{eq:uniform-fit-v16} fails for every $|p|\le L$. Subtracting $u_i(0)$ leaves both the equation and the failure unchanged. Now $|u_i|\le3L$ on $\overline B_3$, and hence by the common Lipschitz bound and Arzel\`a--Ascoli, we may assume that $x_i\to x_*\in\overline B_1$ and $u_i\to w$ uniformly on $\overline B_3$. The limit $w$ is $L$-Lipschitz. Since $\eta_i\to0$, the operators $-\Delta_\infty-\eta_i\Delta$ converge to $-\Delta_\infty$ uniformly on compact sets of first and second derivatives. Viscosity stability \cite[Lemma~6.1 and Remarks~6.2--6.3]{CIL1992} therefore gives $\Delta_\infty w=0$ in $B_3$.

Fix $0<\epsilon\le1$ so small that
\begin{equation}\label{eq:eps-theta}
C(n)C(n,L,1)\sqrt\epsilon<\theta,
\end{equation}
with the first constant from \eqref{eq:regularized-mollifier-remainder} and the second from Theorem~\ref{thm:regularized-three-point}. By Lemma~\ref{lem:affine-tangent}, we may choose $0<R<\frac18$ and $\ell(y)=w(x_*)+p\cdot(y-x_*)$ such that
$$
 \sup_{\overline B_R(x_*)}|w-\ell|<\frac{\epsilon R}{2}.
$$

\medskip
\noindent{\bf Step 3: Transfer to the radii $r_i$.}
With $R$ fixed, take $i$ large enough that $\sup_{\overline B_3}|u_i-w|<\frac{1}{2}\epsilon R$. Then the function
$$
 X\longmapsto\frac{u_i(x_*+RX)-\ell(x_*)}{R}
$$
differs from $p\cdot X$ by at most $\epsilon$ on $B_1$. Its gradient is $Du_i(x_*+RX)$, and its Hessian is $R D^2u_i(x_*+RX)$. Both terms in the equation acquire the same factor $R$, and the parameter is still $\eta_i\le1$. Theorem~\ref{thm:regularized-three-point} now bounds the midpoint quotient for this function by $C(n,L,1)\sqrt\epsilon$ in $B_{\frac{1}{4}}$.

Scaling back gives the same bound for $u_i$ throughout $B_{\frac{R}{4}}(x_*)$, since the numerator and the distance in the quotient have both been divided by $R$. Eventually, 
$$|x_i-x_*|+3r_i<\frac{R}{4}.$$ 
Step~1 only used the midpoint estimate on $B_{3r}(x)$. We can therefore apply \eqref{eq:regularized-mollifier-remainder} with $x=x_i$, $r=r_i$ and $d=C(n,L,1)\sqrt\epsilon$. The resulting slope $p_i=D(u_i*\zeta_{r_i})(x_i)$ has length at most $L$. It may differ from the slope $p$ chosen at radius $R$. The convergence of $u_i$ to $w$ was used only at that fixed radius, and hence we need no estimate of $\|u_i-w\|_{C(\overline B_3)}$ in terms of $r_i$. By \eqref{eq:eps-theta} the error on $\overline B_{2r_i}(x_i)$ is less than $\theta r_i$, contradicting the choice of $u_i$.
\end{proof}

\subsection{Affine approximation on thin cylinders}\label{sec:selected-scale}

We know from Proposition~\ref{prop:uniform-fits-v16} that we can approximate $u$ by affine functions on small balls. To obtain a rate of approximation, we use cylinders whose axes are determined by the slopes of these affine functions. The equation itself tells us how to choose the width of each cylinder. 

We follow the scale selection and compactness argument of OpenAI \cite[Sections~3.2--3.3]{openai2026}. Applying the shears of Section~\ref{sec:fitted-liouville} directly to the regularized equation shows when the Laplacian term becomes important.

Fix $n\ge2$ and $L_0\ge1$, and let $u$ be as in \eqref{eq:regularized-class}. To keep the cylinders inside $B_{\frac{3}{4}}$, set
\begin{equation}\label{eq:physical-G-v16}
 \begin{gathered}
 D(y)=\operatorname{dist}(y,\partial B_{\frac{3}{4}})
 =\frac{3}{4}-|y|,\quad y\in B_{\frac{3}{4}},\qquad
 s_0=\frac{1}{8(L_0+2)}.
 \end{gathered}
\end{equation}
Given $y\in B_{\frac{3}{4}}$, $0<r\le s_0D(y)$ and $0<\lambda<1$, we seek $p\in\mathbb R^n$, $|p|\le L_0+1$, and $q\in\mathbb R$ such that
\begin{equation}\label{eq:sheared-fit}
 |u(y+h)-u(y)-p\cdot h-q\ell|\le\lambda r
 \quad\text{whenever }|\ell|\le r\text{ and }|h-p\ell|\le\sqrt\lambda\,r.
\end{equation}
As in Section~\ref{sec:fitted-liouville}, $p$ plays two roles. It is the horizontal slope of the affine function and $(p,1)$ is the direction of the axis of the cylinder. On each slice where $\ell$ is constant, the center is $p\ell$. Thus, every point of this closed cylinder satisfies
\begin{equation}\label{eq:physical-fit-displacement}
 |h|\le |h-p\ell|+|p|\,|\ell|
       \le (L_0+2)r\le \frac{D(y)}{8}.
\end{equation}
In particular $y+h$ stays in $B_{\frac{3}{4}}$, even at the ends of the cylinder. The horizontal projection is the closed $\sqrt\lambda\,r$-neighborhood of the segment $\{p\ell:|\ell|\le r\}$. When $p=0$ this projection is simply $\overline B_{\sqrt\lambda\,r}$. We call a pair satisfying $|p|\le L_0+1$ and \eqref{eq:sheared-fit} a \emph{$\lambda$-fit} at $(y,r)$.

Here we view $u$ as a function of $(y,t)$ independent of $t$. We could equally well start with $u(y)+t$ and replace $q$ by $q+1$, since the value increment and the plane increment would both increase by $\ell$. Adding $t$ leaves the horizontal gradient and the full Hessian unchanged, hence also $\mathscr F$ and the horizontal Laplacian. For the entire functions of Section~\ref{sec:fitted-liouville}, the definitions in \eqref{eq:quadratic-envelopes} give
$$
 P_\ell(f+t)(x,t)=P_\ell f(x,t)+t+\ell,\qquad
 M_\ell(f+t)(x,t)=M_\ell f(x,t)+t-\ell.
$$
After subtracting the value at $(x,t)$ in the forward comparison, and subtracting the backward envelope from that value in the other comparison, both increments increase by $\ell$. Thus both slopes increase by one. In \eqref{eq:barycentric-envelope}, all points have the same height $t$ and the weights sum to one, so $\mathcal C_s(f+t)-(f+t)=\mathcal C_s f-f$.

Taking first $\ell=0$ and then $h=0$ in \eqref{eq:sheared-fit} gives
\begin{equation}\label{eq:sheared-bounds}
 |p|\le L_0+\sqrt\lambda,\qquad
 |q|\le\max\{\lambda,|p|\sqrt\lambda\}.
\end{equation}
Indeed, with $\ell=0$ and $h=\sqrt\lambda\,r e$ for any unit vector $e\in \mathbb S^{n-1}$ we have
$$
 \sqrt\lambda\,r\,|p\cdot e|
 \le |u(y+h)-u(y)|+\lambda r
 \le L_0\sqrt\lambda\,r+\lambda r.
$$
Divide by $\sqrt\lambda\,r$ and take the supremum over $e$. On the line $h=0$ the conditions are $|\ell|\le r$ and $|p|\,|\ell|\le\sqrt\lambda\,r$. If $|p|\le\sqrt\lambda$, we can take $\ell=r$, giving $|q|r\le\lambda r$. Otherwise we take $\ell=|p|^{-1}\sqrt\lambda\,r$, obtaining $|p|^{-1}|q|\sqrt\lambda\,r\le\lambda r$.
This proves \eqref{eq:sheared-bounds}.

Although the function is independent of $t$, we cannot simply omit $q$ from a given fit. For instance, take simply  $u(y)=y_1$ and set
$$
 p=\left(1-\frac{1}{2}\sqrt\lambda\right)e_1,\qquad q=(e_1-p)\cdot p.
$$
Since $|e_1-p|=\frac{1}{2}\sqrt\lambda$, the error is
$$
 |(e_1-p)\cdot h-q\ell|
 =|(e_1-p)\cdot(h-p\ell)|\le\frac{\lambda r}{2}.
$$
Then, omitting $q$ gives an error of $\frac{1}{2}\sqrt\lambda\left(1-\frac{1}{2}\sqrt\lambda\right)r$ at $(h,\ell)=(pr,r)$. This exceeds $\lambda r$ for all sufficiently small $\lambda$. However, note that
$$
 \widehat H(p,q)=e_1\cdot p-\frac{1}{2}|p|^2
 =\frac{1}{2}-\frac{1}{2}|e_1-p|^2=\frac{1}{2}-\frac{1}{8}\lambda.
$$
Thus, the two slopes differ from those of the exact fit $(e_1,0)$ by order $\sqrt\lambda$, whereas the discrepancy between the Hamiltonians is of order $\lambda$. We will also see the same cancellation when comparing arbitrary fits in Section~\ref{sec:target-gradient}.

\begin{remark}\label{rem:transverse-scale}
There is a simple way to see the transverse scale in \eqref{eq:sheared-fit}. Let the width be $\rho$ for the moment. We straighten the cylinder and divide the error by $\lambda r$, putting
$$
 Y=y+\rho x+rpt,\qquad
 v(x,t)=\frac{u(Y)-u(y)-p\cdot(Y-y)-rqt}{\lambda r}.
$$
The map $(x,t)\mapsto Y$ sends the increment $(h,\ell)$ to $\rho h+rp\ell$. In particular, differentiating in the $j$th horizontal direction gives
$$
 \partial_{x_j}v
 =\frac{Du(Y)\cdot(\rho e_j)-p\cdot(\rho e_j)}{\lambda r}
 =\frac{\rho}{\lambda r}\big(\partial_j u(Y)-p_j\big).
$$
The original equation singles out the direction $Du(Y)$, while $\mathscr F[v]$ singles out $(D_xv,1)$. The image of $(D_xv,1)$ is
$$
 \rho D_xv+rp
 =\frac{\rho^2}{\lambda r}(Du(Y)-p)+rp.
$$
To make this equal to $rDu(Y)$ for every possible gradient, we need $\rho^2=\lambda r^2$. This determines $\rho=\sqrt\lambda\,r$. With this choice the quadratic cost $\frac{\rho^2}{2r}$ is half the allowed error.
\end{remark}

We now subtract the affine approximation and normalize the error by $\lambda r$. Set
\begin{equation}\label{eq:anisotropic-normalization-v16}
 Y=y+r(\sqrt\lambda\,x+pt),\qquad
 v(x,t)=\frac{u(Y)-u(y)-p\cdot(Y-y)-rqt}{\lambda r}.
\end{equation}
We compute both second-order terms. Here $\partial_{x_j}Y=r\sqrt\lambda\,e_j$ and $\partial_tY=rp$, hence the first derivatives are
\begin{equation}\label{eq:fit-first-derivatives}
 \begin{aligned}
 D_xv&=\frac{r\sqrt\lambda}{\lambda r}(Du(Y)-p)
=\frac{Du(Y)-p}{\sqrt\lambda},\\
 v_t&=\frac{Du(Y)\cdot rp-p\cdot rp-rq}{\lambda r}
=\frac{(Du(Y)-p)\cdot p-q}{\lambda}.
 \end{aligned}
\end{equation}
Only $Du(Y)$ varies when we differentiate \eqref{eq:fit-first-derivatives} again. Thus
\begin{equation}\label{eq:fit-second-derivatives}
 \begin{aligned}
 \partial_{x_i x_j}v
    &=\frac{D^2u(Y)[r\sqrt\lambda\, e_i,e_j]}{\sqrt\lambda}
      =r\partial_{ij}u(Y),\\
 \partial_{x_jt}v
    &=\frac{D^2u(Y)[rp,e_j]}{\sqrt\lambda}
      =\frac r{\sqrt\lambda}D^2u(Y)[p,e_j],\\
 \partial_{tt}v
    &=\frac{D^2u(Y)[rp,p]}{\lambda}
      =\frac r\lambda D^2u(Y)[p,p].
 \end{aligned}
\end{equation}
In particular $\Delta_xv=r\Delta u(Y)$. To evaluate the Hessian in the distinguished direction, keep $(D_xv,1)$ fixed at the point of evaluation. Inserting \eqref{eq:fit-second-derivatives} and then using 
$$\sqrt\lambda D_xv+p=Du(Y)$$
from \eqref{eq:fit-first-derivatives} gives
$$
 \begin{aligned}
 \mathscr F[v]
&=D^2_{xx}v[D_xv,D_xv]+2D_xv_t\cdot D_xv+v_{tt}\\
&=\frac r\lambda\big(\lambda D^2u(Y)[D_xv,D_xv]
+2\sqrt\lambda D^2u(Y)[p,D_xv]+D^2u(Y)[p,p]\big)\\
&=\frac r\lambda D^2u(Y)
[\sqrt\lambda D_xv+p,\sqrt\lambda D_xv+p] =\frac r\lambda\Delta_\infty u(Y).
 \end{aligned}
$$
Multiplying the original equation by $\frac{r}{\lambda}$ now gives
\begin{equation}\label{eq:stretched-equation-v16}
 \mathscr F[v]+\frac{\eta}{\lambda}\Delta_xv=0.
\end{equation}
Thus, dividing the error by $\lambda r$ replaces the coefficient $\eta$ by $\frac{\eta}{\lambda}$. To recover \eqref{eq:fitted-pde} in the limit, we  choose the scales and tolerances so that this ratio tends to zero.

Suppose now that $(p,q)$ is a $\lambda$-fit at $(y,r)$. For $(x,t)\in\mathcal B_1=\overline B_1\times[-1,1]\subset\subset\mathbb R^{n+1}$, take $\ell=rt$ and $h=Y-y$ in \eqref{eq:sheared-fit}. Since $h-p\ell=r\sqrt\lambda\,x$, the numerator in \eqref{eq:anisotropic-normalization-v16} has absolute value at most $\lambda r$. Thus $v(0)=0$ and $|v|\le1$ on all of $\mathcal B_1$.

We next apply the same change of variables to a second fit. Let $X=(x,t)$, let $Y$ be its image in \eqref{eq:anisotropic-normalization-v16} and suppose that $(p',q')$ is a $\lambda'$-fit at $(Y,rS)$. The new slopes and the ratio of the two tolerances are
\begin{equation}\label{eq:normalized-coefficients-v16}
 P=\frac{p'-p}{\sqrt\lambda},\qquad
 Q=\frac{q'-q+(p'-p)\cdot p}{\lambda},\qquad
 k=\frac{\lambda'}{\lambda}.
\end{equation}
Indeed, an increment $(h,\ell)$ at $X$ corresponds in the original variables to
$$
 (h',r\ell)=\big(r(\sqrt\lambda\,h+p\ell),r\ell\big).
$$
The distance in the horizontal slice from the new axis is given by
$$
 |h'-rp'\ell|=r\sqrt\lambda\,|h-P\ell|.
$$
Consequently $|r\ell|\le rS$ and $|h'-rp'\ell|\le\sqrt{\lambda'}\,rS$ are equivalent to $|\ell|\le S$ and $|h-P\ell|\le\sqrt k\,S$. For the affine terms, we have
\begin{equation}\label{eq:fit-affine-increment}
 \begin{aligned}
 (p'-p)\cdot h'+(q'-q)r\ell
 &=r\sqrt\lambda(p'-p)\cdot h+r\big((p'-p)\cdot p+q'-q\big)\ell\\
 &=r\lambda(P\cdot h+Q\ell).
 \end{aligned}
\end{equation}
Subtracting \eqref{eq:fit-affine-increment} from the formula for $r\lambda$ times the increment of $v$ in \eqref{eq:anisotropic-normalization-v16}, we find
\begin{equation}\label{eq:fit-change-of-error}
 \begin{aligned}
 &r\lambda\big(v(X+(h,\ell))-v(X)-P\cdot h-Q\ell\big)\\
 &\quad=u(Y+h')-u(Y)-p\cdot h'-qr\ell -(p'-p)\cdot h'-(q'-q)r\ell\\
 &\quad=u(Y+h')-u(Y)-p'\cdot h'-q'r\ell.
 \end{aligned}
\end{equation}
By the fit at $(Y,rS)$, the right-hand side of \eqref{eq:fit-change-of-error} has absolute value at most $\lambda' rS$. Dividing by $r\lambda$ gives, for all $(h,\ell)$ with $|\ell|\le S$ and $|h-P\ell|\le\sqrt k\,S$,
\begin{equation}\label{eq:normalized-value-fit-v16}
 |v(X+(h,\ell))-v(X)-P\cdot h-Q\ell|\le kS.
\end{equation}
The computation is reversible whenever $p'$ is admissible. Indeed, given any original increments $h'$ and $r\ell$, we recover $h=\lambda^{-\frac{1}{2}}\big(r^{-1}h'-p\ell\big)$. The change in the vertical slope also has a geometric consequence. As in Section~\ref{sec:fitted-liouville}, the mixed term in $Q$ completes the square in the Hamiltonian,
$$
 \begin{aligned}
 \lambda\widehat H(P,Q)
 &=q'-q+(p'-p)\cdot p+\frac{1}{2}|p'-p|^2\\
 &=q'-q+\frac{1}{2}|p'|^2-\frac{1}{2}|p|^2
   =\widehat H(p',q')-\widehat H(p,q).
 \end{aligned}
$$
In particular, if the two fits have the same tolerance, then $k=1$ and \eqref{eq:normalized-value-fit-v16} is precisely \eqref{eq:fitted-class} at $X$ and radius $S$ with slopes $(P,Q)$ and $C_0=1$.

\begin{theorem}\label{thm:budgeted-power}
There exist $\delta\in(0,1]$, $C\ge1$ and $\gamma\in(0,1]$, depending only on $n,L_0$, such that every member of \eqref{eq:regularized-class} admits a fit \eqref{eq:sheared-fit} at every $y\in B_{\frac{3}{4}}$ and $0<r\le s_0D(y)$ whenever
\begin{equation}\label{eq:budgeted-power-bound}
  C\left(\frac{r}{D(y)}\right)^\gamma<\lambda<1,
  \qquad\text{and}\qquad \eta\le\delta\lambda.
\end{equation}
In Section~\ref{sec:target-gradient} we will take $\lambda=A_0r^\gamma$ for $y\in B_{\frac58}$ and $r$ sufficiently small, with $A_0=A_0(n,L_0)$.
\end{theorem}

\begin{proof}
We argue by contradiction. If every power bound fails, we  rescale about points and radii where the prescribed approximation fails. We want the limit to satisfy \eqref{eq:fitted-pde} and to admit fits at every center and radius. By Theorem~\ref{thm:fitted-liouville}, it must then be affine. To reach a contradiction we must also retain, for each candidate affine function, a positive lower bound on the supremum of the error on its unit cylinder.

We say that $\lambda$ is \emph{good} at $(y,r)$ if \eqref{eq:sheared-fit} holds for some admissible $(p,q)$, and \emph{bad} otherwise. Increasing $\lambda$ relaxes the error bound but enlarges the cylinder. Therefore, we need to find good parameters without assuming any monotonicity of the set of good parameters.

\medskip
\noindent{\bf Step 1: The supremum of the bad parameters.}
It suffices to prove the theorem with $\delta=\frac{1}{i}$ for some integer $i\ge2$. For each such $i$ and $0<s\le s_0$, let
\begin{equation}\label{eq:budgeted-modulus-v16}
 b_i(s)=\sup\left\{\lambda\in(0,1)\ \colon   \lambda\text{ is bad at }(y,r),\,
   0<r\le sD(y),\, \eta\le\frac{\lambda}{i}
 \right\},
\end{equation}
where the supremum is over all pairs $(u,\eta)$ satisfying \eqref{eq:regularized-class} and all $y\in B_{\frac{3}{4}}$. We assign value zero to the empty supremum. 

For fixed $i$, increasing $s$ only adds possible choices of $(u,\eta,y,r,\lambda)$, so $b_i$ is nondecreasing and $0\le b_i\le1$. The definition gives
\begin{equation}\label{eq:fit-budget-strict}
 0<r\le sD(y),\quad \eta\le\frac{\lambda}{i},\quad b_i(s)<\lambda<1
 \quad\Longrightarrow\quad \lambda\text{ is good at }(y,r).
\end{equation}
Indeed, a failure would place $\lambda$ in the set in \eqref{eq:budgeted-modulus-v16}. This holds simultaneously for every member of \eqref{eq:regularized-class}.

\medskip
\noindent{\bf Step 2: Choose a bad parameter and a nearby good one.}
Suppose the theorem fails. Then for every integer $i\ge2$, $b_i$ has no upper bound of the form $Cs^\gamma$, $\gamma>0$, near zero. Indeed, suppose such a bound holds for one fixed $i$ and $0<s\le s_1\le s_0$. We may decrease $\gamma$ to at most one since $s<1$. On $s_1\le s\le s_0$ we have $b_i(s)\le1\le s_1^{-\gamma}s^\gamma$. Thus, increasing $C$ gives the bound on the whole interval. Taking $s=\frac{r}{D(y)}$ in \eqref{eq:fit-budget-strict} proves the theorem with $\delta=\frac{1}{i}$. The constants and $s_1$ may depend on $n,L_0$ and this fixed $i$, since the supremum in \eqref{eq:budgeted-modulus-v16} already includes the entire family.

Once we have selected a center $y_i$ and a radius $r_i$, we want fits at all centers within distance $ir_i$ of $y_i$ and all radii up to $ir_i$. As long as $ir_i\le\frac12D(y_i)$, the distance to the boundary at these centers is at least $\frac12D(y_i)$. This leads us to compare $b_i(s)$ and $b_i(2is)$. 

We claim that there exists $s_i\in\left(0,\frac{s_0}{2i}\right)$ such that
\begin{equation}\label{eq:fit-small-growth}
 b_i(2is_i)<\left(1+\frac{1}{i}\right)b_i(s_i).
\end{equation}
Indeed, suppose instead that $b_i(2is)\ge\left(1+\frac{1}{i}\right)b_i(s)$ for every $0<s<\frac{s_0}{2i}$. For any such $s$, choose the first integer $j$ with $(2i)^j s\ge \frac{s_0}{2i}$. By minimality of $j$, $(2i)^{j-1}s<\frac{s_0}{2i}$, so $(2i)^j s<s_0$. Iteration gives
$$
 \left(1+\frac{1}{i}\right)^j b_i(s)\le b_i((2i)^j s)\le 1.
$$
Taking logarithms in $(2i)^js\ge\frac{s_0}{2i}$, we have
$$
 j\ge\frac{\log\left(\frac{s_0}{2is}\right)}{\log(2i)}.
$$
Hence, writing $\gamma_i=\frac{\log(1+i^{-1})}{\log(2i)}$, we get
$$
 b_i(s)\le \left(1+\frac{1}{i}\right)^{-j}
 \le \left(\frac{2is}{s_0}\right)^{\gamma_i}.
$$
For this fixed $i$ we have $\gamma_i>0$, contradicting the absence of a power bound for $b_i$.

In particular $b_i(s_i)>0$. By the definition of the supremum, there exist a solution $u_i$ with parameter $\eta_i$, a center $y_i$, a radius $r_i$ and a bad parameter $\lambda_i$ satisfying
\begin{equation}\label{eq:s8-selected-failure}
 \frac{i}{i+1}b_i(s_i)<\lambda_i\le b_i(s_i),\qquad
 0<r_i\le s_iD(y_i),\qquad 0<\eta_i\le\frac{\lambda_i}{i}.
\end{equation}
Since $s_i<\frac{s_0}{2i}$, we have $r_i\le\frac{3}{4}s_i\to0$ and $\eta_i<\frac{1}{i}\to0$ as $i\to\infty$. 

We claim that $\lambda_i\to0$ as well. Otherwise, $\lambda_i\ge d>0$ on a subsequence. In Proposition~\ref{prop:uniform-fits-v16}, take  $L=L_0$ and $\theta=\frac{d}{2(L_0+2)}$. The thresholds $\rho_\theta$ and $\eta_\theta$ are now fixed in terms of $n,L_0,d$, so eventually $(L_0+2)r_i\le\rho_\theta$ and $\eta_i\le\eta_\theta$. Applying the proposition at $y_i\in B_1$ with radius $(L_0+2)r_i$ gives $|p|\le L_0$ and
$$
 |u_i(y_i+h)-u_i(y_i)-p\cdot h|
 \le\theta (L_0+2)r_i=\frac{dr_i}{2}
 \quad\text{for any }h\text{ with }|h|\le2(L_0+2)r_i.
$$
This ball contains the horizontal projection of the whole cylinder of \eqref{eq:sheared-fit} with slope $p$ and tolerance $\lambda_i$, since $|h|\le(\sqrt{\lambda_i}+|p|)r_i$ there. As $\frac{1}{2}dr_i<\lambda_i r_i$, taking $q=0$ contradicts the failure at $\lambda_i$.

The choice of $s_i$ in \eqref{eq:fit-small-growth} allows us to increase the tolerance by a factor tending to $1$ and obtain fits on a region much larger than the original cylinder. To be more precise, set $\mu_i=\left(1+\frac{1}{i}\right)^2\lambda_i$. By \eqref{eq:s8-selected-failure} we have $b_i(s_i)<\left(1+\frac{1}{i}\right)\lambda_i$. Combining this bound with \eqref{eq:fit-small-growth} and $\lambda_i\to0$ gives
\begin{equation}\label{eq:fit-good-tolerance}
 \begin{gathered}
 b_i(2is_i)<\left(1+\frac{1}{i}\right)b_i(s_i)<\mu_i<1
 \qquad\text{for all sufficiently large }i,\\
 \frac{\lambda_i}{\mu_i}=\left(1+\frac{1}{i}\right)^{-2}\to 1
 \qquad\text{as }i\to\infty.
 \end{gathered}
\end{equation}
For $|y-y_i|\le i r_i$ we have 
$$i r_i\le i s_iD(y_i)<\frac{1}{2}s_0D(y_i)<\frac{1}{2}D(y_i).$$
Hence, $y\in B_{\frac{3}{4}}$ and $D(y)\ge D(y_i)-|y-y_i|\ge \frac{1}{2}D(y_i)$. For every $0<r\le i r_i$,
$$
 \frac r{D(y)}\le \frac{2i r_i}{D(y_i)}\le 2is_i<s_0,
 \qquad \eta_i\le\frac{\lambda_i}{i}<\frac{\mu_i}{i}.
$$
A failure at any such $(y,r)$ for this same $u_i$ would give $b_i(2is_i)\ge\mu_i$, contradicting \eqref{eq:fit-good-tolerance}. Thus $\mu_i$ is good at every one of these centers and radii. The two factors of $1+\frac{1}{i}$ allow for choosing a point near the supremum and for enlarging the region, respectively.

\medskip
\noindent{\bf Step 3: The normalized sequence.}
Choose a $\mu_i$-fit $(p_i,q_i)$ at $(y_i,r_i)$ and use \eqref{eq:anisotropic-normalization-v16} with $\lambda=\mu_i$ to obtain $v_i$. In particular,
$$
 v_i(0)=0,\qquad \sup_{\mathcal B_1}|v_i|\le1,\qquad
 \mathscr F[v_i]+\frac{\eta_i}{\mu_i}\Delta_xv_i=0,\qquad
 \frac{\eta_i}{\mu_i}\le\frac1i.
$$
We normalized with the good parameter $\mu_i$ to obtain a bound on the whole unit cylinder. To see what the failure at $\lambda_i$ gives, first keep the same slopes $(p_i,q_i)$. With $k_i=\frac{\lambda_i}{\mu_i}$, the change of variables in \eqref{eq:fit-change-of-error} gives
$$
 k_i<\sup_{\substack{|\ell|\le1\\|h|\le\sqrt{k_i}}}|v_i(h,\ell)|
 \le\sup_{\mathcal B_1}|v_i|\le1.
$$
Since $k_i\to1$, this rules out the zero function as a limit. To exclude every affine limit, we  vary the slopes in Step~7.

Fix $K\ge1$. For $X=(x,t)\in\mathcal B_K=\overline B_K\times[-K,K]\subset\subset\mathbb R^{n+1}$ the corresponding point $Y$ satisfies
$$
 |Y-y_i|\le r_i(\sqrt{\mu_i}\,|x|+|p_i|\,|t|)
          \le (L_0+2)Kr_i.
$$
Once $i\ge(L_0+2)K$, $v_i$ is defined on a neighborhood of $\mathcal B_K$, and every such $Y$ is an allowed center. Given $0<S\le i$, the original radius $r_i S$ is at most $ir_i$. Therefore, applying \eqref{eq:normalized-value-fit-v16} with both tolerances equal to $\mu_i$ gives a fit with $k=1$ at $X$ and radius $S$. Even if the normalized cylinder extends beyond $\mathcal B_K$, the entire cylinder maps into the original domain by \eqref{eq:physical-fit-displacement} applied at $Y$.

\medskip
\noindent{\bf Step 4: Convergence of the normalized sequence.}
We use the local estimates following Lemma~\ref{lem:fitted-compactness}. By \eqref{eq:finite-fit-modulus}, each cylinder with $k=1$ contains the straight box
\begin{equation}\label{eq:sheared-subset-v16}
 |h|\le \frac{S}{2},\qquad |\ell|\le\frac{S}{2(1+|P|)}.
\end{equation}
We first use these boxes to bound $v_i$ on $\mathcal B_K$. The height of the box depends on the slope. We therefore need to know how fast the slope can grow as we double the radius. At the origin take fits $(P_j,Q_j)$ at radii $2^j\le i$ for $j\ge0$, starting with $(P_0,Q_0)=(0,0)$. Whenever $2^{j+1}\le i$ and $|e|=1$, the point $(2^je,0)$ belongs to the cylinders at two consecutive radii $2^j,2^{j+1}$. Subtraction of the two approximations gives
$$
 2^j |(P_{j+1}-P_j)\cdot e|\le 2^j+2^{j+1},
 \qquad |P_{j+1}-P_j|\le3.
$$
Thus $|P_j|\le3j$. Choose $j$ large enough that $2^j\ge2(1+3j)K$, and then take $i\ge2^j$ so that the fits through radius $2^j$ exist. The box \eqref{eq:sheared-subset-v16} for this $j$ contains $\mathcal B_K$. In particular, $(0,1)$ belongs to it. Since $|v_i(0,1)|\le1$ and $v_i(0)=0$, we have $|Q_j|\le1+2^j$. At every $(x,t)\in\mathcal B_K$ we arrive at
\begin{equation}\label{eq:fit-compact-bound}
 |v_i(x,t)|\le 2^j+3jK+(1+2^j)K\le C(K).
\end{equation}
The choice of $j$ depends only on $K$, so \eqref{eq:fit-compact-bound} holds with the same constant for all sufficiently large $i$.

Next fix $S>0$. For all sufficiently large $i$, at each $X\in\mathcal B_K$ we have a fit $(P,Q)$ of radius $S$ with $k=1$. The horizontal and vertical endpoints of \eqref{eq:sheared-subset-v16} lie in $\mathcal B_{K+S}$. Applying the estimates following \eqref{eq:finite-fit-modulus} with $C_0=1$ and using \eqref{eq:fit-compact-bound} on $\mathcal B_{K+S}$ yields
\begin{equation}\label{eq:fit-compact-slopes}
 \frac{S}{2}|P|\le 2C(K+S)+S,\qquad
 \frac{S|Q|}{2(1+|P|)}\le 2C(K+S)+S.
\end{equation}
Inserting the bound for $|P|$ into the estimate for $|Q|$ in \eqref{eq:fit-compact-slopes} gives $|P|+|Q|\le C(K,S)$. For 
$$|h|+|\ell|\le \frac{S}{2(1+C(K,S))}$$
we are inside the box, and hence
\begin{equation}\label{eq:equicontinuity}
  |v_i(X+(h,\ell))-v_i(X)|\le S+C(K,S)(|h|+|\ell|).   
\end{equation}
Given $\epsilon>0$, choose $S<\frac{\epsilon}{2}$, and then choose the increments small enough to stay in the box and make the second term in \eqref{eq:equicontinuity} less than $\frac{\epsilon}{2}$. These choices work for every $X\in\mathcal B_K$ and all sufficiently large $i$. On a fixed tail where the functions are defined on $\mathcal B_K$, the finitely many exceptions for each $\epsilon$ are uniformly continuous there. Thus the tail is equicontinuous and, by \eqref{eq:fit-compact-bound}, uniformly bounded. Applying Arzel\`a--Ascoli for integer $K$ and taking a diagonal subsequence gives $v_i\to v$ locally uniformly in $\mathbb R^{n+1}$ with $v$ continuous, $v(0)=0$ and $|v|\le1$ on $\mathcal B_1$.

\medskip
\noindent{\bf Step 5: Equation for the limit.}
On every fixed ball the equations of Step~3 hold for all sufficiently large $i$. Since $0<\frac{\eta_i}{\mu_i}\le\frac{1}{i}$, the operators 
$$-\mathscr F-\frac{\eta_i}{\mu_i}\Delta_x$$
converge to $-\mathscr F$ uniformly on compact sets of first and second derivatives. Viscosity stability \cite[Lemma~6.1 and Remarks~6.2--6.3]{CIL1992} gives $\mathscr F[v]=0$ throughout $\mathbb R^{n+1}$.

\medskip
\noindent{\bf Step 6: Fits in the limit.}
We next pass the fits to the limit, including the end faces of their cylinders. Fix any $X$ and $S>0$. Take $K$ large enough that $X\in\mathcal B_K$. By \eqref{eq:fit-compact-slopes}, a sequence of fits $(P_i,Q_i)$ at this center and radius has a subsequence converging to some $(P,Q)$. Parametrize the moving cylinders by $h=P_i\ell+\zeta$ with $|\ell|,|\zeta|\le S$. By the bound $|P_i|+|Q_i|\le C(K,S)$ in Step~4, all evaluation points lie in $\mathcal B_{K_1}$ with $K_1=K+(1+C(K,S))S$. We have
 \begin{multline*}
 |v_i(X+(P_i\ell+\zeta,\ell))-v(X+(P\ell+\zeta,\ell))|\\
\le \sup_{\mathcal B_{K_1}}|v_i-v|
 +|v(X+(P_i\ell+\zeta,\ell))-v(X+(P\ell+\zeta,\ell))|.     
 \end{multline*}
The first term tends to zero by local uniform convergence. The arguments in the second term differ by at most $S|P_i-P|$, and hence this term tends to zero uniformly by uniform continuity on $\mathcal B_{K_1}$. Passing to the limit in \eqref{eq:normalized-value-fit-v16} now gives
$$
|v(X+(P\ell+\zeta,\ell))-v(X)-P\cdot(P\ell+\zeta)-Q\ell|\le S\qquad (|\ell|,|\zeta|\le S).
$$
The subsequence may depend on $X$ and $S$ since $v$ is already fixed. Hence $v\in\mathcal A_{n,1}$.

\medskip
\noindent{\bf Step 7: The limit cannot be affine.}
It remains to check that the failure of the original fits has survived the rescaling. Fix \emph{any} $(P,Q)$ and invert \eqref{eq:normalized-coefficients-v16} at the origin,
$$
 p'=p_i+\sqrt{\mu_i}P,\qquad q'=q_i-\sqrt{\mu_i}P\cdot p_i+\mu_i Q.
$$
By \eqref{eq:sheared-bounds},
$$
 |p'|\le |p_i|+\sqrt{\mu_i}|P|
        \le L_0+\sqrt{\mu_i}(1+|P|)\le L_0+1
$$
for all sufficiently large $i$, since $P$ is fixed and $\mu_i\to0$. Thus $(p',q')$ is among the pairs excluded by failure at $\lambda_i$. By the reversibility of \eqref{eq:fit-change-of-error}, with $S=1$ and $k=k_i<1$ there must be an increment with $|\ell|\le1$, $|h-P\ell|\le\sqrt k$ and error strictly larger than $k$. This particular increment still belongs to the cylinder if we enlarge the transverse radius to one and keep $P$ fixed. We obtain
$$
 \sup_{\substack{|\ell|\le1\\|h-P\ell|\le1}}
 |v_i(h,\ell)-P\cdot h-Q\ell|>\frac{\lambda_i}{\mu_i}.
$$
The cylinder on the left is now fixed and compact. Replacing $v_i$ by $v$ changes the supremum by at most the supremum of $|v_i-v|$ there. Thus the strict inequality may become equality in the limit, while by \eqref{eq:fit-good-tolerance} we have $\frac{\lambda_i}{\mu_i}\to1$ as $i\to\infty$, so
$$
 \sup_{\substack{|\ell|\le1\\|h-P\ell|\le1}}
 |v(h,\ell)-P\cdot h-Q\ell|\ge1.
$$
Equality holds for $(P,Q)=(0,0)$ by the normalization. However, Theorem~\ref{thm:fitted-liouville} makes $v$ affine, and $v(0)=0$. Taking its own slopes gives zero on the left. This proves the theorem.
\end{proof}

\subsection{The transition to the uniformly elliptic regime}\label{sec:budgeted-power}

For a viscosity solution of the infinity Laplace equation, Theorem~\ref{thm:budgeted-power} already suffices. For each fixed $0<\lambda<1$, the condition $\eta\le\delta\lambda$ holds once $\eta$ is sufficiently small. To estimate the gradients of the approximating functions themselves, however, we need fits on arbitrarily small cylinders for a \emph{fixed} $\eta>0$. We show that the exponent in Theorem~\ref{thm:budgeted-power} still works.

\begin{theorem}\label{thm:all-parameter-fits}
For every $u$ in \eqref{eq:regularized-class}, $y\in B_{\frac{3}{4}}$ and $0<r\le s_0D(y)$, the fit \eqref{eq:sheared-fit} holds whenever
$$
 C\left(\frac{r}{D(y)}\right)^\gamma\le\lambda<1,
$$
where $C=C(n,L_0)$ and $\gamma$ is as in Theorem~\ref{thm:budgeted-power}. The constant is independent of $0<\eta\le1$.
\end{theorem}

If $\eta$ is small, the smallest tolerance allowed by the condition $\eta\le\delta\lambda$ in \eqref{eq:budgeted-power-bound} is $\lambda_*=\frac{\eta}{\delta}$. At this value the diffusion coefficient in \eqref{eq:stretched-equation-v16} is exactly $\delta$. The coefficient matrix $\mathscr A$ of the equation for $v$ has quadratic form
$$
 \mathscr A[(\xi,\tau),(\xi,\tau)]=\delta|\xi|^2+(D_xv\cdot\xi+\tau)^2.
$$
The coefficient $\delta$ controls only horizontal directions. For $\xi\in \mathbb S^{n-1}$ a unit vector parallel to $D_xv\ne0$ and $\tau=-D_xv\cdot\xi$, the second square vanishes while $|(\xi,\tau)|^2=1+|D_xv|^2$. The Rayleigh quotient is therefore only $\delta(1+|D_xv|^2)^{-1}$. Using \eqref{eq:fit-first-derivatives}, our original gradient bound gives at best
$$
 |D_xv|=\frac{|Du(Y)-p|}{\sqrt{\lambda_*}}
       \le\frac{2L_0+1}{\sqrt{\lambda_*}},
$$
which gives no uniform bound as $\eta\to0^+$. We first use neighboring fits to obtain a modulus of continuity for $v$. The equation then gives a bound for $Dv$, and hence the uniform ellipticity needed for the second derivative estimate.

A bound for $D^2v$ after a single change of scale will suffice for all smaller radii. Indeed, we  choose $r_*$ so that $\lambda_*$ is a fixed multiple of $\left(\frac{r_*}{D(y)}\right)^\gamma$. At a smaller radius $r=r_*S$, the tolerance given by the same power law is $\lambda_*S^\gamma$. By \eqref{eq:normalized-value-fit-v16}, the corresponding error in the new variables is $S^{1+\gamma}$. Since $\gamma\le1$, a Taylor estimate of order $S^2$ gives this bound up to a constant.

\begin{lemma}\label{lem:critical-gradient}
Let $0<\delta\le1$. Suppose that $v$ is $C^2$ on a neighborhood of $\mathcal B_1$, $|v|\le1$ on $\mathcal B_1$, and
$$
 \mathscr F[v]+\delta\Delta_xv=0\qquad\text{in } B_1\subset\subset \mathbb R^{n+1}.
$$
Assume that for every $X\in\overline B_{\frac{1}{2}}$ and $0<S\le\frac{1}{4}$ there are slopes $(P,Q)$ satisfying \eqref{eq:normalized-value-fit-v16} with $k=1$ for all the indicated increments with endpoint in $\mathcal B_1$. Then $|Dv|\le C(n,\delta)$ in $B_{\frac{1}{8}}$.
\end{lemma}

\begin{proof}
\noindent{\bf Step 1: Bounds on the fitted slopes.}
We need a local version of the modulus of continuity in Lemma~\ref{lem:fitted-compactness}. Here only increments with endpoints in $\mathcal B_1$ are available, and we use horizontal and vertical segments that stay in this box. Fix $X\in\overline B_{\frac{1}{2}}$ and choose fits $(P_j,Q_j)$ with $S_j=2^{-j-2}$, $j\ge0$. 

At $j=0$ use \eqref{eq:normalized-value-fit-v16} first with $(h,\ell)=(S_0e,0)$ for each $e\in\mathbb S^{n-1}$ and then with
$$
 (h,\ell)=\left(0,\frac{S_0}{2(1+|P_0|)}\right).
$$
All these increments have length at most $\frac{1}{4}$, so their endpoints belong to $\mathcal B_1$. Since $|v|\le1$ there, we get
$$
 S_0|P_0|\le2+S_0,\qquad
 \frac{S_0}{2(1+|P_0|)}|Q_0|\le2+S_0.
$$
Since $S_0=\frac 1 4$, these inequalities give $|P_0|\le9$ and $|Q_0|\le180$.

For two consecutive radii, the common horizontal slice contains $(h,\ell)=(S_{j+1}e,0)$. Subtracting the two approximations given by \eqref{eq:normalized-value-fit-v16} yields
$$
 S_{j+1}|(P_{j+1}-P_j)\cdot e|\le S_j+S_{j+1}=3S_{j+1}.
$$
Taking the supremum over $e\in \mathbb S^{n-1}$ and summing over consecutive radii gives $|P_j|\le |P_0|+3j$. 

In the vertical direction, the available length depends on both slopes. Take 
$$h=0 \quad \text{ and } \quad 
 \ell=\frac{S_{j+1}}{2(1+|P_j|+|P_{j+1}|)}.
$$
This increment belongs to both boxes in \eqref{eq:sheared-subset-v16}. Again the endpoints used in the comparisons are in $\mathcal B_1$. Subtracting the approximations and dividing by $\ell$ gives
$$
 |Q_{j+1}-Q_j|
 \le\frac{3S_{j+1}}{\ell}
 =6(1+|P_j|+|P_{j+1}|)\le C(1+j).
$$
Since $\sum_{l=0}^{j-1}(1+l)=\frac{1}{2}j(j+1)$, we have proven
$$
 |P_j|\le C(1+j),\qquad |Q_j|\le C(1+j)^2.
$$
Thus the two bounds grow at most linearly and quadratically, respectively, in $\log(1/S_j)$.

\medskip
\noindent{\bf Step 2: A H\"older estimate for $v$.}
Let $X,Y\in\overline B_{\frac{1}{2}}$ and set $s=|X-Y|>0$. For $s^{\frac{7}{8}}\le\frac{1}{4}$, we take the last $j$ with $S_j\ge s^{\frac{7}{8}}$. Then 
$$s^{\frac{7}{8}} \le S_j<2s^{\frac{7}{8}} \quad \text{ and } \quad j\le \frac{7}{8}\log_2(s^{-1}).$$ 
It follows that
$$
 \frac{s(1+j)^2}{S_j}\le
 s^{\frac{1}{8}}\left(1+\frac{7}{8}\log_2\left(\frac{1}{s}\right)\right)^2\to 0\quad\text{as }s\to0^+.
$$
Thus, for all sufficiently small $s$, we have both $s\le \frac{S_j}{2}$ and $s(1+|P_j|)\le \frac{S_j}{2}$. 
Then each component of $Y-X$ has length at most $s$, and hence this increment lies in \eqref{eq:sheared-subset-v16}. 
The fit at $X$ yields
\begin{equation}\label{eq:critical-modulus}
 |v(X)-v(Y)|\le C(1+j)^2s+S_j\le C s^{\frac{7}{8}}.
\end{equation}
For larger $s$ we use $|v(X)-v(Y)|\le2$. Thus \eqref{eq:critical-modulus} holds throughout $\overline B_{\frac 1 2}$ with an absolute constant. The same argument works with any fixed exponent $\alpha\in(0,1)$, with a constant depending on $\alpha$. We explain the choice of $\frac78$ at the end of Step~5.

\medskip
\noindent{\bf Step 3: Localization of the two points.}
We now use the equation to improve \eqref{eq:critical-modulus} to a Lipschitz estimate. Fix $Z\in B_{\frac{1}{8}}$. A quadratic penalty will keep both points in the interior. If we move the points at constant speeds along the line joining them, their distance $s=|X-Y|$ is affine until they meet. We subtract a small multiple of $s^{\frac32}$ to obtain a negative second derivative in this direction while keeping the first derivative bounded.

For $M\ge1$ consider the maximum over $\overline B_{\frac{1}{2}}\times\overline B_{\frac{1}{2}}$ of
\begin{equation}\label{eq:critical-maximum}
 v(X)-v(Y)-M\phi(|X-Y|)-100\big(|X-Z|^2+|Y-Z|^2\big)
\end{equation}
with $\phi(s)=s-\frac{1}{4}s^{\frac{3}{2}}$.
On $[0,1]$ we have $\phi(s)\ge\frac34s$. For $0<s\le1$,
$$
 \phi'(s)=1-\frac38\sqrt s,\qquad \phi''(s)=-\frac{3}{16\sqrt s}<0.
$$

Suppose that the maximum is positive, attained at $(X,Y)$. We have $s:=|X-Y|\le 1$. Neither $X$ nor $Y$ can be on $\partial B_{\frac 1 2}$, since ${\rm dist}(Z,\partial B_{\frac 1 2})>\frac 3 8$ and
$$100\left(\frac{3}{8}\right)^2>2\ge v(X)-v(Y).$$
Also $s>0$, as the expression is nonpositive when $X=Y$. Then the positivity assumption on the maximum and \eqref{eq:critical-modulus} imply
$$
 \frac{3}{4} Ms+100\big(|X-Z|^2+|Y-Z|^2\big)
 < v(X)-v(Y)\le Cs^{\frac{7}{8}}.
$$
Hence,
\begin{equation}\label{eq:critical-localization}
 s\le CM^{-8},\qquad |X-Z|+|Y-Z|\le C s^{\frac{7}{16}}.
\end{equation}

Let $e=s^{-1}(X-Y)\in\mathbb S^n\subset\subset\mathbb R^{n+1}$.
Since $D_Xs=e$ and $D_Ys=-e$, vanishing of the first derivatives of \eqref{eq:critical-maximum} at the maximum gives
$$
 Dv(X)=M\phi'(s)e+200(X-Z),\qquad
 Dv(Y)=M\phi'(s)e-200(Y-Z).
$$
Since $0<\phi'(s)\le1$, we obtain
\begin{equation}\label{eq:upper-bound-M}
|Dv(X)|+|Dv(Y)|\le CM.
\end{equation}
The terms of size $M$ cancel on subtraction, so
\begin{equation}\label{eq:critical-pair-gradients}
 |Dv(X)-Dv(Y)|\le200\big(|X-Z|+|Y-Z|\big)\le Cs^{\frac{7}{16}}.
\end{equation}

\medskip
\noindent{\bf Step 4: Choice of directions for the second derivative test.}
At $X$ the equation is the sum of the second directional derivatives of $v$ along the columns of
$$
 \Sigma_X=
 \begin{pmatrix}D_xv(X)&\sqrt\delta\, I_n\\1&0\end{pmatrix}.
$$
The first column supplies $\mathscr F[v]$ and the remaining $n$ columns supply $\delta\Delta_x v$. Indeed, $\mathscr A(X)=\Sigma_X\Sigma_X^{\mathsf T}$. For any orthonormal basis $b_1,\ldots,b_{n+1}$ we have $\sum_j b_j b_j^{\mathsf T}=I_{n+1}$, and hence
$$
 \sum_j(\Sigma_X b_j)(\Sigma_X b_j)^{\mathsf T}
 =\Sigma_X\Big(\sum_j b_j b_j^{\mathsf T}\Big)\Sigma_X^{\mathsf T}=\mathscr A(X).
$$
Multiplying entry by entry by $D^2v(X)$ and summing gives
\begin{equation}\label{eq:critical-hessian-sum}
 \sum_{j=1}^{n+1}D^2v(X)[\Sigma_X b_j,\Sigma_X b_j]
 =\mathscr F[v](X)+\delta\Delta_xv(X)=0.
\end{equation}
The same freedom is available at $Y$, independently of the basis at $X$. This is important since moving the two points together leaves their distance unchanged. To exploit the concavity of $\phi$, we want opposite motions along the line joining them and equal motions in the remaining tests.

We can realize these motions up to an error controlled by the difference of the two gradients. To obtain a displacement at $X$ parallel to $e=(e_x,e_t)$, observe that $\Sigma_X$ maps $(b_t,b_x)\in\mathbb R\times\mathbb R^n$ to
$$
 (b_tD_xv(X)+\sqrt\delta\,b_x,b_t)\in\mathbb R^n\times\mathbb R.
$$
Thus $\Sigma_X$ is invertible and, by \eqref{eq:upper-bound-M},
\begin{equation}\label{eq:Sigma-x-e}
 \Sigma_X^{-1}e=\left(e_t,\frac{e_x-e_tD_xv(X)}{\sqrt\delta}\right),
 \qquad |\Sigma_X^{-1}e|\le C(n,\delta)M.
\end{equation}
Take
$$
 b_1=\frac{\Sigma_X^{-1}e}{|\Sigma_X^{-1}e|},\qquad
 \Sigma_X b_1=\frac{e}{|\Sigma_X^{-1}e|},
$$
and complete $b_1$ to an orthonormal basis. Use the same basis at $Y$ with the sign of the first vector reversed. Then the relative displacements of the two points are
\begin{equation}\label{eq:critical-relative-directions}
 \begin{aligned}
 d_1&=\Sigma_X b_1+\Sigma_Y b_1
=\frac{2e}{|\Sigma_X^{-1}e|}+(\Sigma_Y-\Sigma_X)b_1,\\
 d_j&=(\Sigma_X-\Sigma_Y)b_j,\qquad\text{for any }j\in\{2,\ldots,n+1\}.
 \end{aligned}
\end{equation}
The matrices $\Sigma_X$ and $\Sigma_Y$ differ only in their first columns. In the Frobenius norm, \eqref{eq:critical-pair-gradients} and \eqref{eq:critical-localization} give
$$
 |\Sigma_X-\Sigma_Y|=|D_xv(X)-D_xv(Y)|
 \le Cs^{\frac{7}{16}}\le CM^{-\frac{7}{2}}.
$$
In the formula for $d_1$ in \eqref{eq:critical-relative-directions}, the main term is parallel to $e$ and its length is at least $2\big(C(n,\delta)M\big)^{-1}$ by \eqref{eq:Sigma-x-e}. Thus, for $M$ sufficiently large in terms of $n,\delta$,
\begin{equation}\label{eq:critical-longitudinal}
 |d_1\cdot e|
 \ge\frac{2}{|\Sigma_X^{-1}e|}-|\Sigma_Y-\Sigma_X|
 \ge\frac{1}{C(n,\delta)M}.
\end{equation}
Projection perpendicular to $e$ removes this main term altogether. Since projection does not increase lengths and the vectors $\{b_j\}_{j=1}^{n+1}$ form an orthonormal basis,
\begin{equation}\label{eq:critical-transverse}
 \begin{aligned}
 \sum_{j=1}^{n+1}|d_j-(d_j\cdot e)e|^2
 &\le \sum_{j=1}^{n+1}|(\Sigma_X-\Sigma_Y)b_j|^2\\
 &=|\Sigma_X-\Sigma_Y|^2\le Cs^{\frac{7}{8}}.
 \end{aligned}
\end{equation}

\medskip
\noindent{\bf Step 5: Summation of the second derivative inequalities.}
First take a single pair of directions $(a,b)$ at the maximum. We keep them fixed when differentiating, even when they are chosen using $Dv(X)$ and $Dv(Y)$. Along $(X+\tau a,Y+\tau b)$ the distance $s(\tau)=|X-Y+\tau(a-b)|$ satisfies $s(0)=s>0$ and
$$
 s(\tau)^2=s^2+2\tau s\,e\cdot(a-b)+\tau^2|a-b|^2.
$$
Differentiating once and then twice at $\tau=0$ gives, respectively,
$$
 2s\,s'(0)=2s\,e\cdot(a-b),\qquad
 2s\,s''(0)+2s'(0)^2=2|a-b|^2.
$$
It follows that $s'(0)=e\cdot(a-b)$ and
$$
 s''(0)=\frac{|a-b|^2-|e\cdot(a-b)|^2}{s}
 =\frac{|(a-b)-(e\cdot(a-b))e|^2}{s}.
$$
In particular, if $a-b=d_j$, the chain rule gives
$$
 \begin{aligned}
 \left.\frac{d^2}{d\tau^2}\phi(s(\tau))\right|_{\tau=0}
 &=\phi''(s)s'(0)^2+\phi'(s)s''(0)\\
 &=\phi''(s)|d_j\cdot e|^2
 +\frac{\phi'(s)}{s}|d_j-(d_j\cdot e)e|^2.
 \end{aligned}
$$
The second derivative of \eqref{eq:critical-maximum} along this variation is nonpositive. Moving the penalty terms to the right gives
\begin{multline}\label{eq:critical-directional-variation}
 D^2v(X)[a,a]-D^2v(Y)[b,b] \\
 \le M\phi''(s)|d_j\cdot e|^2 +M\frac{\phi'(s)}s |d_j-(d_j\cdot e)e|^2 +200(|a|^2+|b|^2).
\end{multline}
Take $(a,b)=(\Sigma_X b_1,-\Sigma_Y b_1)$ for $j=1$ and $(a,b)=(\Sigma_X b_j,\Sigma_Y b_j)$ for $j\ge2$. Sum \eqref{eq:critical-directional-variation} over $j$. The two Hessian sums on the left-hand side vanish by \eqref{eq:critical-hessian-sum} at $X$ and $Y$, since the sign change preserves orthonormality. On the right-hand side,
$$
 \phi''(s)=-\frac{3}{16\sqrt s},\qquad
 |\Sigma_X|^2=|D_xv(X)|^2+1+n\delta\le C(n,\delta) M^2,
$$
and the same matrix bound holds at $Y$.
Since $\phi''(s)<0$, discarding the terms with $j\ge2$ from the longitudinal sum gives an upper bound. Using \eqref{eq:critical-longitudinal}, we obtain
$$
 M\phi''(s)\sum_{j=1}^{n+1}|d_j\cdot e|^2
 \le -\frac{3M}{16\sqrt s}|d_1\cdot e|^2
 \le -\frac{c}{M\sqrt s},
$$
where $c=c(n,\delta)>0$. By \eqref{eq:critical-transverse}, the transverse terms contribute at most $CMs^{-\frac18}$. Hence, with $C=C(n,\delta)$,
$$
 \begin{aligned}
 0&\le M\sum_{j=1}^{n+1}\left(\phi''(s)|d_j\cdot e|^2+ \frac{\phi'(s)}s|d_j-(d_j\cdot e)e|^2\right)\\
 &\qquad +200\big(|\Sigma_X|^2+|\Sigma_Y|^2\big)\\
 &\le -\frac{c}{M\sqrt s}+CMs^{-\frac18}+CM^2.
 \end{aligned}
$$
Multiplying by $M\sqrt s$ gives
$$
 0\le -c+CM^2s^{\frac{3}{8}}+CM^3\sqrt s.
$$
On the other hand, the bound $s\le CM^{-8}$ from \eqref{eq:critical-localization} implies
$$
 M^2s^{\frac{3}{8}}\le CM^{2-3}=\frac{C}{M},\qquad
 M^3\sqrt s\le CM^{3-4}=\frac{C}{M}.
$$
This explains the choice of exponent in Step~2. To have $M^3\sqrt{s}\le CM^{-1}$ we need $s\le CM^{-8}$. In Step~3 this is exactly the bound obtained from $Ms\le Cs^{\frac78}$, and the transverse error then has the same decay.

Thus, for a sufficiently large $M=M(n,\delta)$, independent of $Z$, a positive maximum of \eqref{eq:critical-maximum} is impossible.
For this choice of $M$, take $Y=Z$ and $X=Z+he$ with any $e\in\mathbb S^n$ and $h>0$ small. The nonpositivity of \eqref{eq:critical-maximum} gives
$$
 \frac{v(Z+he)-v(Z)}h  \le M\left(1-\frac{\sqrt h}{4}\right)+100h.
$$
Letting $h\to0^+$ and taking the supremum over unit vectors $e\in \mathbb S^n$ proves $|Dv(Z)|\le M$.
\end{proof}

Once the gradient is bounded, we can use linear elliptic estimates. We recall the interior Schauder estimate in the form needed below. For $C^2$ solutions, Gilbarg and Trudinger \cite[Lemma~6.16, p.~109]{GT2001} give the local $C^{2,\sigma}$ regularity required in \cite[Corollary~6.3, p.~93]{GT2001}.

\begin{lemma}\label{lem:frozen-interior}
Let $B_2\subset\subset\mathbb R^n$, $n\ge2$, and let $f\in C^2(B_2)$ be a bounded solution of $\operatorname{tr}(\mathscr A D^2f)=0$. Suppose that $\mathscr A$ is symmetric, $\Lambda^{-1}I_n\le\mathscr A\le\Lambda I_n$ and $[\mathscr A]_{C^{0,\sigma}(B_2)}\le\Lambda$ for some $\Lambda\ge1$ and $0<\sigma<1$. Here we use the Frobenius norm for matrices. Then
$$
 \sup_{B_1}(|Df|+|D^2f|)\le C(n,\Lambda,\sigma)\|f\|_{L^\infty(B_2)}.
$$
\end{lemma}

\begin{proof}[Proof of Theorem~\ref{thm:all-parameter-fits}]
Fix $\delta,\gamma$ from Theorem~\ref{thm:budgeted-power} and let $C_0$ denote the constant in \eqref{eq:budgeted-power-bound}.  In particular, our bounds are uniform in $\eta$, the center and the radius of the fit.

\medskip
\noindent{\bf Step 1: Choice of the critical radius $r_*$.}
First assume $\eta<\frac{\delta}{2}$. At each $y\in B_{\frac{3}{4}}$, we choose a radius at which Theorem~\ref{thm:budgeted-power} applies with the smallest permitted tolerance. More precisely, choose $A>2^\gamma C_0$ with $A^{-\frac{1}{\gamma}}<\frac{s_0}{4}$ and let
\begin{equation}\label{eq:critical-cylinder}
 \lambda_*=\frac{\eta}{\delta},\qquad
 r_*=D(y)\left(\frac{\lambda_*}{A}\right)^{\frac{1}{\gamma}}.
\end{equation}
Indeed, $0<\lambda_*<\frac{1}{2}$, $\eta=\delta\lambda_*$ and
$$
 r_*<\frac{1}{4}s_0D(y),\qquad
 C_0\left(\frac{r_*}{D(y)}\right)^\gamma
     =\frac{C_0}A\lambda_*<\lambda_*.
$$
Thus, Theorem~\ref{thm:budgeted-power} gives a $\lambda_*$-fit $(p_*,q_*)$ at $(y,r_*)$. 

\medskip
\noindent{\bf Step 2: Normalization and Lipschitz estimate.}
Apply \eqref{eq:anisotropic-normalization-v16} with this fit. By \eqref{eq:physical-fit-displacement}, the image of $\mathcal B_1$ lies in $B_{\frac{3}{4}}\subset\subset\mathbb R^n$. Thus $u\in C^3(B_4)$ gives $v\in C^3$ on a neighborhood of $\mathcal B_1\subset\subset\mathbb R^{n+1}$. The fit and \eqref{eq:stretched-equation-v16} give
$$
 |v|\le1\quad\text{on }\mathcal B_1,\qquad
 \mathscr F[v]+\delta\Delta_xv=0.
$$
To apply Lemma~\ref{lem:critical-gradient}, we need the same tolerance at nearby centers. For $X=(x,t)\in\overline B_{\frac{1}{2}}$, its image $Y$ satisfies
$$
 |Y-y|\le r_*(\sqrt{\lambda_*}|x|+|p_*|\,|t|)
      \le \frac{(L_0+2)r_*}{2}<\frac{D(y)}{2}.
$$
Thus, $D(Y)\ge \frac{1}{2}D(y)$. If $0<S\le\frac{1}{4}$, then 
$$r_*S\le \frac{1}{16}s_0D(y)\le s_0D(Y)$$
and
$$
 C_0\left(\frac{r_*S}{D(Y)}\right)^\gamma
 \le \frac{C_0}{A}(2S)^\gamma\lambda_*<\lambda_*.
$$
Hence, the same $\lambda_*$ works at $(Y,r_*S)$. 

By \eqref{eq:normalized-value-fit-v16} we have the required fits with $k=1$, and Lemma~\ref{lem:critical-gradient} gives $|Dv|\le C(n,\delta)$ in $B_{\frac{1}{8}}$. Since $\delta$ was fixed in terms of $n,L_0$, this is a bound in terms of $n,L_0$ alone.

\medskip
\noindent{\bf Step 3: H\"older continuity of the gradient.}
To use Lemma~\ref{lem:frozen-interior}, we need a uniform H\"older bound for the coefficients, which depend on $D_xv$. Therefore, we seek an equation in divergence form for each first derivative of $v$, since the interior H\"older estimate for such equations requires only that the coefficient matrix be bounded, measurable and uniformly elliptic. 

Recall from \eqref{eq:joint-hamiltonian-motivation} that $\widehat H(Dv)=v_t+\frac{1}{2}|D_xv|^2$. For every coordinate $j$ of $(x,t)$,
$$
 \partial_j\big(\widehat H(Dv)\big)
 =\partial_j v_t+\sum_{l=1}^n v_{x_l}\partial_j v_{x_l}
 =(D_xv,1)\cdot D(\partial_jv).
$$
In vector form, 
$$D(\widehat H(Dv))=D^2v(D_xv,1).$$ 
Taking the scalar product with $(D_xv,1)$ gives $\mathscr F[v]$, while the divergence of $(D_xv,1)$ is $\Delta_xv$. This suggests multiplying $(D_xv,1)$ by a function of $\widehat H(Dv)$. Indeed, for any smooth function $a$ of one variable,
$$
 \operatorname{div}_{x,t}\big(a(\widehat H(Dv))(D_xv,1)\big)
 =a'(\widehat H(Dv))\mathscr F[v]+a(\widehat H(Dv))\Delta_xv.
$$
To obtain a multiple of our equation we need $a=\delta a'$. Taking $a(s)=e^{\frac{s}{\delta}}$ gives
$$
 \operatorname{div}_{x,t}\left(e^{\frac{\widehat H(Dv)}{\delta}}(D_xv,1)\right)
 =\frac{e^{\frac{\widehat H(Dv)}{\delta}}}{\delta}
 \big(\mathscr F[v]+\delta\Delta_xv\big)=0.
$$
Differentiating the vector field inside the divergence and multiplying by $\delta$, we obtain
 \begin{align*}
 \delta\partial_j\left(e^{\frac{\widehat H(Dv)}{\delta}}(D_xv,1)\right) =&\ e^{\frac{\widehat H(Dv)}{\delta}}
\big(\delta(D_x\partial_j v,0)+((D_xv,1)\cdot D(\partial_jv))(D_xv,1)\big)\\
 =&\ e^{\frac{\widehat H(Dv)}{\delta}} \mathscr A\,D(\partial_j v),
 \end{align*}
where
$$
 \mathscr A=\delta
 \begin{pmatrix} I_n&0\\0&0\end{pmatrix}
 +(D_xv,1)\otimes(D_xv,1).
$$
This is exactly the matrix for which 
$$\operatorname{tr}(\mathscr A D^2v)=\mathscr F[v]+\delta\Delta_x v.$$
Since $v\in C^3$, we can commute $\partial_j$ with the divergence. Thus, for each $j$,
$$
 \operatorname{div}_{x,t}\left(e^{\frac{\widehat H(Dv)}{\delta}}\mathscr A\,D(\partial_j v)\right)=0.
$$
In particular, these equations hold in the weak sense.

On $B_{\frac{1}{8}}$, the bound for $Dv$ gives
$|\widehat H(Dv)|\le |v_t|+\frac{1}{2}|D_xv|^2\le C$. Thus the exponential lies between $e^{-\frac{C}{\delta}}$ and $e^{\frac{C}{\delta}}$. We also have uniform ellipticity of $\mathscr A$. Indeed,
$$
 \begin{aligned}
 |\xi|^2+|\tau|^2
 &\le (1+2|D_xv|^2)|\xi|^2+2|\tau+D_xv\cdot\xi|^2\\
 &\le C\big(\delta|\xi|^2+|\tau+D_xv\cdot\xi|^2\big)
 =C \mathscr A[(\xi,\tau),(\xi,\tau)].
 \end{aligned}
$$
For the upper bound use $|\tau+D_xv\cdot\xi|^2\le2|\tau|^2+2|D_xv|^2|\xi|^2$. Combining these bounds with those for the exponential, we obtain
$$
 c I_{n+1}\le e^{\frac{\widehat H(Dv)}{\delta}}\mathscr A\le C I_{n+1}
 \qquad\text{in }B_{\frac18},
$$
where $c>0$ and $C<\infty$ depend only on $n,L_0$ since $\delta$ was fixed in terms of $n,L_0$.

Apply the De Giorgi--Nash--Moser interior estimate \cite[Theorem~8.24, p.~202]{GT2001} to each $\partial_j v$ on $B_{\frac18}\subset\subset\mathbb R^{n+1}$. These derivatives belong to $W^{1,2}$ there, their $L^2$ norms are bounded by Step~2, and both the lower order terms and the right hand side vanish. Thus for some $\sigma=\sigma(n,L_0)\in(0,1)$,
$$
 [Dv]_{C^{0,\sigma}(B_{\frac{1}{16}})}\le C(n,L_0).
$$

\medskip
\noindent{\bf Step 4: Estimates on the Hessian.}
The coefficients of $\mathscr A$ are now H\"older continuous, since for vectors $\xi,\zeta$,
\begin{equation}\label{eq:regularized-tensor-product}
 |\xi\otimes\xi-\zeta\otimes\zeta|
 =|(\xi-\zeta)\otimes\xi+\zeta\otimes(\xi-\zeta)|
 \le (|\xi|+|\zeta|)|\xi-\zeta|,
\end{equation}
and we can take $\xi=(D_xv(X),1)$, $\zeta=(D_xv(Y),1)$. Regarding $\mathscr A$ as a given coefficient field, apply Lemma~\ref{lem:frozen-interior} in dimension $n+1$ to $f(z)=v(32^{-1}z)$ on $B_2$. Indeed $D^2f(z)=32^{-2}D^2v(32^{-1}z)$, and hence $${\rm tr}(\mathscr A(32^{-1}z)D^2f(z))=0.$$
The ellipticity bounds are unchanged, the H\"older seminorm is multiplied by $32^{-\sigma}$ and $|f|\le1$. Multiplying the resulting Hessian estimate by $32^2$ gives
\begin{equation}\label{eq:critical-hessian}
 \sup_{B_{\frac{1}{32}}}|D^2v|\le C(n,L_0).
\end{equation}

\medskip
\noindent{\bf Step 5: Return to the original variables.}
 Choose $A'>A$, to be fixed below, and suppose
$A'\left(\frac{r}{D(y)}\right)^\gamma\le\lambda<1$. If $\lambda\ge\lambda_*$ then $\eta=\delta\lambda_*\le\delta\lambda$ and $C_0\left(\frac{r}{D(y)}\right)^\gamma<\lambda$. Theorem~\ref{thm:budgeted-power} already gives \eqref{eq:sheared-fit}. If $\lambda<\lambda_*$, divide the assumed lower bound for $\lambda$ by $\lambda_*=A\left(\frac{r_*}{D(y)}\right)^\gamma$ to obtain
\begin{equation}\label{eq:critical-radii-ratio}
 S=\frac r{r_*},\qquad k=\frac{\lambda}{\lambda_*},\qquad
 1>k\ge\frac{A'}{A}S^\gamma.
\end{equation}
At these scales take the tangent plane of $u$ at $y$, that is, $(p',q')=(Du(y),0)$. The slope is admissible since $|Du(y)|\le L_0$. The normalized slopes in \eqref{eq:normalized-coefficients-v16} are
$$
 P=\frac{Du(y)-p_*}{\sqrt{\lambda_*}}=D_xv(0),\qquad
 Q=\frac{(Du(y)-p_*)\cdot p_*-q_*}{\lambda_*}=v_t(0).
$$
Thus in the new variables we have precisely the tangent plane of $v$ at zero. If $|\ell|\le S$ and $|h-D_xv(0)\ell|\le\sqrt k\,S$, then
$$
 |(h,\ell)|\le |h-D_xv(0)\ell|+(1+|D_xv(0)|)|\ell|
 \le (2+|D_xv(0)|)S\le C_1 S,
$$
where $C_1$ is fixed by Lemma~\ref{lem:critical-gradient}. Once $C_1S<\frac{1}{32}$, the segment joining zero to $(h,\ell)$ lies in the ball of \eqref{eq:critical-hessian}. Taylor's formula then gives
$$
 |v(h,\ell)-v(0)-P\cdot h-Q\ell|
 \le \frac{1}{2}\sup_{B_{\frac{1}{32}}}|D^2v|\,|(h,\ell)|^2\le C_2 S^2,
$$
where $C_2$ is half the uniform bound in \eqref{eq:critical-hessian} times $C_1^2$.

We can now choose 
$$\frac{A'}{A}>\max\{1,(32C_1)^\gamma,C_2\}$$ 
independently of $y,\eta$ and $r$. Indeed, \eqref{eq:critical-radii-ratio} implies $S<\left(\frac{A}{A'}\right)^{\frac{1}{\gamma}}$, so $C_1 S<\frac{1}{32}$. Since $S<1$ and $\gamma\le1$,
$$
 C_2S^2\le C_2 S^{1+\gamma}\le \frac{A'}{A}S^\gamma S\le kS.
$$
This proves \eqref{eq:normalized-value-fit-v16} on the whole closed cylinder. Upon undoing the change of variables, its transverse radius becomes $r_*\sqrt{\lambda_*}\sqrt k\,S=\sqrt\lambda\,r$, its vertical half-length is $r_* S=r$ and the error bound becomes $\lambda_* r_* kS=\lambda r$. This gives \eqref{eq:sheared-fit} at all the remaining scales for $0<\eta<\frac{\delta}{2}$.

\medskip
\noindent{\bf Step 6: The range $\frac{\delta}{2}\le\eta\le1$.}
We can now work directly in the original variables. Since $D\left(\frac{1}{2}|Du|^2\right)=D^2u\,Du$,
$$
 \begin{aligned}
 \operatorname{div}\left(e^{\frac{|Du|^2}{2\eta}} Du\right)
 &= e^{\frac{|Du|^2}{2\eta}}
    \big(\Delta u+\eta^{-1}D^2u[Du,Du]\big)=0,\\
 \partial_j\left(e^{\frac{|Du|^2}{2\eta}} Du\right)
 &=e^{\frac{|Du|^2}{2\eta}}
      \big(D\partial_j u+\eta^{-1}(Du\cdot D\partial_j u)Du\big).
 \end{aligned}
$$
Since $u\in C^3(B_4)$, we can differentiate the divergence equation in $x_j$. Thus $\partial_j u$ solves the homogeneous divergence form equation with matrix
$$
 e^{\frac{|Du|^2}{2\eta}}\big(I_n+\eta^{-1}Du\otimes Du\big).
$$
The factor $e^{\frac{|Du|^2}{2\eta}}$ lies between $1$ and $e^{\frac{L_0^2}{\delta}}$. For any vector $\xi$,
$$
 |\xi|^2\le |\xi|^2+\eta^{-1}(Du\cdot\xi)^2
\le \left(1+\frac{2L_0^2}{\delta}\right)|\xi|^2.
$$
The ellipticity bounds are uniform in this range of $\eta$. As in Step~3, apply the interior H\"older estimate \cite[Theorem~8.24, p.~202]{GT2001} to $\partial_j u$ on $B_{\frac72}\subset\subset\mathbb R^n$. Since $\overline B_{\frac72}\subset\subset B_4$, we have $\partial_j u\in W^{1,2}(B_{\frac72})$, and $|Du|\le L_0$ controls its $L^2$-norm. Decreasing $\sigma$ if necessary, we obtain
$$
 [Du]_{C^{0,\sigma}(B_3)}\le C(n,L_0).
$$

The tensor product estimate \eqref{eq:regularized-tensor-product} gives a H\"older bound for $\eta I_n+Du\otimes Du$ on $B_3$, and this matrix lies between $\frac{\delta}{2} I_n$ and $(1+L_0^2)I_n$. Its contraction with $D^2u$ is zero by the original equation. At any $X\in B_2$ take $f(z)=u\left(X+\frac{1}{2}z\right)$ on $B_2$, so $X+\frac{1}{2}z\in B_3$. The first and second derivatives of $f$ are those of $u$ multiplied by $\frac{1}{2}$ and $\frac{1}{4}$, respectively. Applying Lemma~\ref{lem:frozen-interior} at zero and undoing these factors gives
\begin{equation}\label{eq:strong-diffusion}
 \sup_{B_2}(|Du|+|D^2u|)\le C(n,L_0)\|u\|_{L^\infty(B_4)}.
\end{equation}
We retain the factor $\|u\|_{L^\infty(B_4)}$ in \eqref{eq:strong-diffusion} since we will apply it to functions of small amplitude in Theorem~\ref{thm:interior-uniform}. For the present purpose, we can use 
$$|u(x)|=|u(x)-u(0)|\le L_0|x|\le4L_0$$
on $B_4$. For the proposed fit $(Du(y),0)$, every allowed increment satisfies
$$
 |h|\le \sqrt\lambda\,r+|Du(y)|\,|\ell|\le(1+L_0)r.
$$
By \eqref{eq:physical-fit-displacement}, $|h|\le\frac18 D(y)$, so the segment from $y$ to $y+h$ stays in $B_{\frac{3}{4}}$. Hence
$$
 |u(y+h)-u(y)-Du(y)\cdot h|
 \le \frac{1}{2}\sup_{B_2}|D^2u|\,|h|^2\le C(n,L_0)r^2.
$$
Since $D(y)\le1$, $0<r<D(y)$ and $0<\gamma\le1$, we have
$$
 r\le \frac{r}{D(y)}\le \left(\frac{r}{D(y)}\right)^\gamma.
$$
Thus the Taylor remainder at $y$ is at most $\lambda r$ whenever $\lambda\ge C(n,L_0)\left(\frac{r}{D(y)}\right)^\gamma$. Taking the larger of this constant and $A'$ covers both ranges of $\eta$.
\end{proof}

\subsection{The gradient and its squared length}\label{sec:target-gradient}

By comparing the slopes of successive affine approximations on a ball, we recover the gradient as in \cite[Section~3.4, pp.~16--17, (3.21)--(3.23)]{openai2026}. To estimate $|Du|^2$, we use the rest of the cylinder as well. Here we work directly with the sheared fits in \eqref{eq:sheared-fit}. As in the proof of Lemma~\ref{lem:fitted-compactness}, a comparison across the short direction first controls the angle between two axes. This allows us to compare the same affine functions on a much longer segment whose slope is the average of the two slopes.

Let $\gamma=\gamma(n,L_0)$ be the exponent in Theorem~\ref{thm:all-parameter-fits} and set
\begin{equation}\label{eq:return-exponent}
 \beta=\frac{\gamma}{2},\qquad
 \alpha=\frac{\beta}{1+\beta}=\frac{\gamma}{2+\gamma}.
\end{equation}
In particular $0<\beta\le\frac{1}{2}$ and $0<\alpha\le\frac{1}{3}$, since $0<\gamma\le1$. We first remove the dependence of the admissible radii on the center. Take 
$$A_0 := 2\cdot 8^\gamma \max\left\{1, C(n, L_0)\right\}$$
where $C(n,L_0)$ is the maximum of the constants in Theorems~\ref{thm:budgeted-power} and~\ref{thm:all-parameter-fits}, and set
$$
 r_0=\min\left\{\frac{s_0}{8},(2A_0)^{-\frac{1}{\gamma}}\right\}.
$$
Here $s_0$ is given by \eqref{eq:physical-G-v16}. The constants $A_0$ and $r_0$ depend only on $n,L_0$. For every $u$ in \eqref{eq:regularized-class} and every $y\in B_{\frac{5}{8}}$, we then have a fit \eqref{eq:sheared-fit} for
\begin{equation}\label{eq:return-radii}
 0<r\le r_0,\qquad
 \lambda=A_0r^\gamma\le \frac12.
\end{equation}
Indeed, \eqref{eq:physical-G-v16} gives $D(y)=\frac34-|y|\ge\frac18$, so $r\le s_0D(y)$ and
\begin{equation}\label{eq:return-strict}
 C\left(\frac{r}{D(y)}\right)^\gamma\le 8^\gamma C r^\gamma<A_0r^\gamma.
\end{equation}
Here, $C$ can be either of the two constants used to choose $A_0$. We will use the strict inequality in \eqref{eq:return-strict} when we return to Theorem~\ref{thm:budgeted-power}. The transverse radius is $r\sqrt\lambda=\sqrt{A_0}\,r^{1+\beta}$ and the error is at most $\lambda r=A_0r^{1+2\beta}$.

The two exponents in the next theorem can already be read from these scales. Dividing the error by the transverse radius gives $\sqrt\lambda$, of order $r^\beta$. Dividing it by the length parameter $r$ gives $\lambda$, of order $r^{2\beta}$. Since points at distance of order $r^{1+\beta}$ can be compared in every direction, these powers give $\alpha$ and $2\alpha$, respectively. The point is to identify the quantity controlled by the longer segment.

Evans and Smart \cite[Theorem~5.3]{ESAdjoint2011} and \cite[(1.4), p.~290]{ES2011} proved everywhere differentiability for infinity-harmonic functions. The next statement concerns any Lipschitz function satisfying the indicated approximation estimates. We use the fits to recover the derivative and to estimate its variation without assuming an equation for $u$.

\begin{theorem}\label{thm:normalized-target-gradient}
Let $u$ be $L_0$-Lipschitz on $B_4$ and suppose that at every $y\in B_{\frac58}$ it admits a fit \eqref{eq:sheared-fit} for each $r,\lambda$ in \eqref{eq:return-radii}. Then $u$ is differentiable on $B_{\frac{5}{8}}$. 

Moreover, there exist $c>0$ and $C<\infty$, depending only on $n,L_0$, with the following property. For any $y\in B_{\frac12}$ and $0<r\le r_0$, set
$$
 y'=y+\tau Du(y)+k\qquad\text{for any }\tau,k\text{ with } |\tau|\le cr,\quad |k|\le cr^{1+\beta}.
$$
Then $y'\in B_{\frac{5}{8}}$ and
\begin{equation}\label{eq:true-gradient-cylinder}
 \begin{aligned}
 |Du(y')-Du(y)|&\le Cr^\beta,\\
 \big||Du(y')|^2-|Du(y)|^2\big|&\le Cr^{2\beta},\\
 |u(y')-u(y)-Du(y)\cdot(y'-y)|&\le Cr^{1+2\beta}.
 \end{aligned}
\end{equation}
In particular,
\begin{equation}\label{eq:normalized-target-control}
 [Du]_{C^{0,\alpha}(B_{\frac{1}{2}})}
   +[|Du|^2]_{C^{0,2\alpha}(B_{\frac{1}{2}})}\le C.
\end{equation}
\end{theorem}

\begin{proof}
\noindent{\bf Step 1: Comparison on a common horizontal slice.}
Regard $u$ as a function of $(x,t)$ independent of $t$. Take two fits $(p,q)$ and $(p',q')$ at $y,y'\in B_{\frac{5}{8}}$ with respective radii $r$ and $r'$ satisfying $\frac r2\le r'\le r\le r_0$. We place the first center at $(y,0)$ and the second at $(y',\tau)$. Since $u$ is independent of $t$, we are free to choose $\tau$. For now suppose
\begin{equation}\label{eq:return-center}
 |\tau|\le \frac r4,\qquad |y'-y-p\tau|\le\frac{r\sqrt\lambda}4.
\end{equation}
Write $\lambda'=A_0(r')^\gamma$. A point $(x,t)$ belongs to both cylinders precisely when
$$
 \begin{aligned}
 |t|&\le r,& |x-y-pt|&\le r\sqrt\lambda,\\
 |t-\tau|&\le r',& |x-y'-p'(t-\tau)|&\le r'\sqrt{\lambda'}.
 \end{aligned}
$$
There the affine functions
$$
 u(y)+p\cdot(x-y)+qt,\qquad
 u(y')+p'\cdot(x-y')+q'(t-\tau)
$$
differ by at most $\lambda r+\lambda'r'\le2\lambda r$, since each approximates $u(x)$. If the two points $(y',\tau)\pm(h,\ell)$ belong to the intersection, we can subtract the values of this affine difference at them. The constant terms cancel and we obtain
\begin{equation}\label{eq:return-chord}
 2|(p-p')\cdot h+(q-q')\ell|\le 4\lambda r.
\end{equation}
We choose the two increments in turn so as to recover first $p-p'$ and then the difference of the two Hamiltonians.

For a unit vector $e$ take $(h,\ell)=\big(\frac14r\sqrt\lambda\,e,0\big)$. On the slice $t=\tau$ the horizontal distances of the two points from the first axis are at most
$$
 |y'-y-p\tau|+|h|\le \frac{r\sqrt\lambda}2.
$$
Their horizontal distances from the second axis on this slice are $|h|$. Both points fit since
\begin{equation}\label{eq:return-width}
 r'\sqrt{\lambda'}=\left(\frac{r'}r\right)^{1+\beta}r\sqrt\lambda
 \ge 2^{-\frac32}r\sqrt\lambda>\frac{r\sqrt\lambda}4.
\end{equation}
Here we used $\frac{r'}r\ge\frac12$ and $1+\beta\le\frac32$. With this horizontal increment \eqref{eq:return-chord} becomes
$$
 \frac{r\sqrt\lambda}{2}|(p-p')\cdot e|\le4\lambda r.
$$
Dividing by $\frac12 r\sqrt\lambda$ and taking the supremum over all $e$ gives $|p-p'|\le8\sqrt\lambda$.

\medskip
\noindent{\bf Step 2: Comparison along the mean direction.}
We can now use a longer segment. Indeed, Step~1 shows that, over an interval of length $r$ in the $t$-variable, the difference between the displacements of the two axes is at most $8r\sqrt\lambda$. Thus, on a fixed fraction of this interval, we can follow the mean of the two slopes and stay close to both axes. Take
$$
 \ell=\frac r{32},\qquad h=\ell\frac{p+p'}2.
$$
The endpoints satisfy $|\tau\pm\ell|\le \frac r4+\frac r{32}<r$ and $|\ell|\le r'$. On their respective slices the transverse displacements due to the increments satisfy
$$
 |h-p\ell|=|h-p'\ell|=\frac r{64}|p-p'|\le \frac{r\sqrt\lambda}8.
$$
Thus for the first cylinder
$$
 |y'-y-p\tau\pm(h-p\ell)|
 \le\frac{r\sqrt\lambda}4+\frac{r\sqrt\lambda}8<r\sqrt\lambda.
$$
For the second cylinder, \eqref{eq:return-width} gives $\frac18 r\sqrt\lambda<r'\sqrt{\lambda'}$. We can therefore apply \eqref{eq:return-chord} again. Substituting $\ell$ and $h$ gives
$$
 \frac r{16}\left|q-q'+(p-p')\cdot\frac{p+p'}2\right|\le4\lambda r.
$$
Recall from \eqref{eq:joint-hamiltonian-motivation} that $\widehat H(p,q)=q+\frac12 |p|^2$. The average direction was chosen because
$$
 (p-p')\cdot\frac{p+p'}2=\frac{|p|^2-|p'|^2}{2}.
$$
Thus $q-q'+(p-p')\cdot\frac{p+p'}2=\widehat H(p,q)-\widehat H(p',q')$. Dividing the bound $4\lambda r$ by $\frac r{16}$ gives $64\lambda$. We have proved
\begin{equation}\label{eq:return-consecutive}
 |p-p'|\le8\sqrt\lambda,\qquad
 \left|\widehat H(p,q)-\widehat H(p',q')\right|\le64\lambda.
\end{equation}
Dividing the same error by the length $r$ in place of the width $r\sqrt\lambda$ accounts for the extra factor $\sqrt\lambda$.

\medskip
\noindent{\bf Step 3: The limit of the slopes and the derivative.}
First let $y'=y$ and $\tau=0$. Starting with any fit at radius $r$, choose fits $(p_j,q_j)$ at
$$
 \rho_j=2^{-j}r,\qquad \lambda_j=A_0 \rho_j^\gamma=2^{-2j\beta}\lambda
 \qquad\text{for any integer } j\ge0,
$$
where $(p_0,q_0)=(p,q)$. Applying \eqref{eq:return-consecutive} to consecutive pairs and adding from $j=m$ to $j=N-1$ gives
\begin{equation}\label{eq:return-dyadic}
 \begin{aligned}
 |p_m-p_N|&\le8\sqrt\lambda\sum_{j=m}^{N-1}2^{-j\beta}
 \le\frac{8\sqrt{\lambda_m}}{1-2^{-\beta}},\\
 |\widehat H(p_m,q_m)-\widehat H(p_N,q_N)|
 &\le64\lambda\sum_{j=m}^{N-1}2^{-2j\beta}
 \le\frac{64\lambda_m}{1-2^{-2\beta}}.
 \end{aligned}
\end{equation}
Since $\lambda_m\to0$ as $m\to\infty$, \eqref{eq:return-dyadic} shows that the spatial slopes form a Cauchy sequence. Denote their limit by $p_*$. This limit is independent of the starting radius and the choices of the fits. Indeed, fix a second sequence of fits starting at any radius $\widetilde r$ allowed by \eqref{eq:return-radii}. Once $\rho_j<\widetilde r$, the first radius of this second sequence at or below $\rho_j$ lies in $\left(\frac{\rho_j}{2},\rho_j\right]$. Its predecessor is strictly greater than $\rho_j$ and the radii are halved at each step. By \eqref{eq:return-consecutive}, the corresponding two slopes differ by at most $8\sqrt{\lambda_j}$, which tends to zero as $j\to\infty$. Also \eqref{eq:sheared-bounds} gives
$$
 |q_j|\le\max\big\{\lambda_j,(L_0+\sqrt{\lambda_j})\sqrt{\lambda_j}\big\}\to 0\qquad\text{as }j\to\infty.
$$
Hence $\widehat H(p_j,q_j)\to\frac12|p_*|^2$ as $j\to\infty$. Taking $m=0$ in \eqref{eq:return-dyadic} and letting $N\to\infty$ proves
\begin{equation}\label{eq:return-slope-tail}
 |p-p_*|\le C\sqrt\lambda,\qquad
 \left|q+\frac12|p|^2-\frac12|p_*|^2\right|\le C\lambda.
\end{equation}
In both estimates in \eqref{eq:return-slope-tail} we can take $C=64(1-2^{-\beta})^{-1}$, since $1-2^{-2\beta}\ge1-2^{-\beta}$. To identify $p_*$, take any $0<|h|\le \sqrt{A_0}\,r_0^{1+\beta}$ and choose
$$
 r=\left(\frac{|h|}{\sqrt{A_0}}\right)^{\frac{1}{1+\beta}},\qquad r\sqrt\lambda=|h|.
$$
By the bound on $|h|$ we have $r\le r_0$. For a fit $(p,q)$ at this radius, the point $(y+h,0)$ lies on the edge of the central slice. By \eqref{eq:sheared-fit} with $\ell=0$,
$$
 \frac{|u(y+h)-u(y)-p_*\cdot h|}{|h|}
 \le\frac{\lambda r}{r\sqrt\lambda}+|p-p_*|
 \le (1+C)\sqrt\lambda.
$$
As $h\to0$ we have $r\to0^+$ and $\lambda\to0^+$, proving differentiability at $y$ with $Du(y)=p_*$. In particular $|Du(y)|\le L_0$ by the Lipschitz bound.

\medskip
\noindent{\bf Step 4: Variation of $Du$ and $|Du|^2$ inside the cylinder.}
Now let $y'=y+\tau Du(y)+k$ as in the statement. Fix $c$ so that $c(L_0+1)\le\frac{1}{8}$ and $c(C+1)\le\frac{1}{4}$, with $C$ from \eqref{eq:return-slope-tail}. Since $r\le1$,
$$
 |y'-y|\le cr L_0+cr^{1+\beta}\le \frac{1}{8},
$$
so $y'\in B_{\frac{5}{8}}$. Moreover $|\tau|\le \frac r4$ and, since $A_0\ge1$,
$$
 |y'-y-p\tau|\le|\tau|\,|Du(y)-p|+|k|
       \le cr C\sqrt\lambda+cr^{1+\beta}\le \frac{r\sqrt\lambda}4.
$$
Thus \eqref{eq:return-center} holds. Use equal radii at the two centers. By \eqref{eq:return-slope-tail} and \eqref{eq:return-consecutive},
$$
 \begin{aligned}
 |Du(y)-Du(y')|
 &\le |Du(y)-p|+|p-p'|+|p'-Du(y')|\\
 &\le (2C+8)\sqrt\lambda,\\
 \frac12\big||Du(y)|^2-|Du(y')|^2\big|
 &\le \left|\frac{|Du(y)|^2}{2}-\widehat H(p,q)\right| +|\widehat H(p,q)-\widehat H(p',q')|\\
 &\quad+\left|\widehat H(p',q')-\frac{|Du(y')|^2}{2}\right|\\
 &\le (2C+64)\lambda.
 \end{aligned}
$$
Since $\sqrt\lambda=\sqrt{A_0}\,r^\beta$, these are the first two estimates in \eqref{eq:true-gradient-cylinder}. Passing through $\widehat H$ matters here, since estimating $|q|$ and $|q'|$ separately would in general give only an error of order $\sqrt\lambda$.

\medskip
\noindent{\bf Step 5: The error of the tangent plane.}
It remains to replace the fitted plane at $y$ by the tangent plane. The error in the spatial slope is of order $\sqrt\lambda$, which is small enough across the cylinder. Along the axis the displacement is of order $r$, so we need an error of order $\lambda$ in the directional slope. To see the cancellation, expand the square
$$
 |p-Du(y)|^2=|p|^2-2p\cdot Du(y)+|Du(y)|^2.
$$
This gives
\begin{equation}\label{eq:return-axial}
 q+(p-Du(y))\cdot p
 =\widehat H(p,q)-\frac12|Du(y)|^2+\frac12|p-Du(y)|^2.
\end{equation}
By \eqref{eq:return-slope-tail} with $p_*=Du(y)$ the difference $\widehat H(p,q)-\frac12|Du(y)|^2$ is bounded in absolute value by $C\lambda$, and $|p-Du(y)|^2\le C^2\lambda$. Thus the absolute value of the left hand side of \eqref{eq:return-axial} is at most $(C+\frac12 C^2)\lambda$. From now on we allow $C=C(n,L_0)$ to increase. For the tangent plane we add and subtract the fitted value and separate the two directions,
\begin{multline}\label{eq:return-plane}
 u(y')-u(y)-Du(y)\cdot(y'-y) \\
  = u(y')-u(y)-p\cdot(y'-y)-q\tau
 +\big(q+(p-Du(y))\cdot p\big)\tau +(p-Du(y))\cdot(y'-y-p\tau).    
\end{multline}
In \eqref{eq:return-plane} the first four terms on the right give the error of the fit at $(y',\tau)$, whose absolute value is at most $\lambda r$ by \eqref{eq:sheared-fit}. Using \eqref{eq:return-center} in the remaining two terms gives
$$
 \lambda r+C\lambda\frac r4+C\sqrt\lambda\,\frac{r\sqrt\lambda}4
 \le C\lambda r\le Cr^{1+2\beta}.
$$

\medskip
\noindent{\bf Step 6: The H\"older estimates.}
Finally, take $\tau=0$ and $k=y'-y$. For two distinct points of $B_{\frac{1}{2}}$ with $|y'-y|\le cr_0^{1+\beta}$ take $r=\big(c^{-1}|y'-y|\big)^{\frac{1}{1+\beta}}$. This gives $r\le r_0$, $|k|=cr^{1+\beta}$ and, by \eqref{eq:return-exponent},
$$
 r^\beta=c^{-\alpha}|y'-y|^\alpha,\qquad
 r^{2\beta}=c^{-2\alpha}|y'-y|^{2\alpha}.
$$
Thus the first two inequalities in \eqref{eq:true-gradient-cylinder} give the required H\"older bounds at these distances. For larger distances the two numerators in the H\"older quotients are bounded by $2L_0$ and $2L_0^2$, and the denominators are bounded below by $(cr_0^{1+\beta})^\alpha$ and $(cr_0^{1+\beta})^{2\alpha}$, respectively. This proves \eqref{eq:normalized-target-control}.
\end{proof}

For viscosity solutions in dimensions $n\ge3$, the first estimate in \eqref{eq:interior-uniform} is due to OpenAI \cite[Theorem~1.1]{openai2026}. We derive both estimates in \eqref{eq:interior-uniform} from the same family of affine fits, with constants uniform in the diffusion coefficient $\eta>0$. In the viscosity case we use Jensen's interior Lipschitz estimate to start the approximation.

\begin{theorem}\label{thm:interior-uniform}
There are $\alpha=\alpha(n)\in\big(0,\frac13\big]$ and $C=C(n)$ with the following property. Let $u$ be bounded on $B_1\subset\subset\mathbb R^n$. Suppose either that $n\ge2$ and $u\in C^3(B_1)$ solves
$$
 \Delta_\infty u+\eta\Delta u=0\qquad\text{in }B_1
$$
for a constant $\eta>0$, or that $n\ge3$ and $u\in C(B_1)$ is infinity-harmonic in the viscosity sense. Then $u\in C^{1,\alpha}_{\rm loc}(B_1)$ and, with $M=\osc_{B_1}u$,
\begin{equation}\label{eq:interior-uniform}
 \begin{aligned}
 \|Du\|_{L^\infty(B_{\frac{1}{2}})}+[Du]_{C^{0,\alpha}(B_{\frac{1}{2}})}&\le CM,\quad 
 [|Du|^2]_{C^{0,2\alpha}(B_{\frac{1}{2}})}&\le CM^2.
 \end{aligned}
\end{equation}
Moreover, for every $x,y\in B_1$,
\begin{equation}\label{eq:original-remainder}
 |u(y)-u(x)-Du(x)\cdot(y-x)|
 \le CM\left(\frac{|y-x|}{1-|x|}\right)^{1+\alpha}.
\end{equation}
The constants are independent of $\eta$.
\end{theorem}

\begin{proof}[\proofname]
\noindent{\bf Step 1: Normalization at an arbitrary point.}
The case $M=0$ is immediate. For $M>0$ and $x\in B_1$ set
$$
 h=\frac{1-|x|}{7},\qquad
 w(z)=\frac{u(x+hz)-u(x)}{M}\qquad\text{for }z\in B_6.
$$
Then $w(0)=0$ and $|w|\le1$. In the smooth case
$$
 \Delta_\infty w+\mu\Delta w=0,\qquad \mu=\frac{\eta h^2}{M^2}.
$$
The same scaling of test functions preserves viscosity infinity-harmonicity. 

For the Lipschitz bound in the viscosity case, fix $z,z'\in B_6$. Both $x+hz$ and $x+hz'$ have distance greater than $h$ from $\partial B_1$. Choose $\rho<1$ so close to $1$ that they still have distance greater than $h$ from $\partial B_\rho$ and lie in $B_\rho$. On $\overline B_\rho$ the function
$$
 U=u-\frac12\big(\sup_{B_1}u+\inf_{B_1}u\big)
$$
is continuous, satisfies $|U|\le\frac{M}{2}$ and is infinity-harmonic in the interior. We subtract the midpoint of the range as Jensen's estimate \cite[Corollary~3.8, (3.9), p.~72]{J1993} uses twice the supremum norm. Applying it with $\epsilon=h<1$ gives
$$
 |U(x+hz)-U(x+hz')|\le \frac{M}{h}\,h|z-z'|.
$$
Thus $\operatorname{Lip}(w;B_6)\le1$.

Fix $L_0=L_0(n)\ge1$ large enough for both the estimate \eqref{eq:agi-physical-v16} at unit radius and amplitude and the estimate \eqref{eq:family-gradient-v16} with $A=1$. This fixes $\alpha$ in \eqref{eq:return-exponent} in terms of $n$ alone. We claim that in both cases
$$
 \|Dw\|_{L^\infty(B_{\frac12})}
 +[Dw]_{C^{0,\alpha}(B_{\frac12})}
 +[|Dw|^2]_{C^{0,2\alpha}(B_{\frac12})}\le C(n).
$$

\medskip
\noindent{\bf Step 2: Smooth solutions for all $\mu>0$.}
If $0<\mu\le1$, apply Lemma~\ref{lem:amplitude-gradient-v16} on $B_2(z)\subset\subset B_6$ for every $z\in B_4$, with unit radius and amplitude. Thus $|Dw|\le L_0$ on $B_4$, and the claim follows from Theorems~\ref{thm:all-parameter-fits} and~\ref{thm:normalized-target-gradient}.

If $\mu>1$, we can reduce the coefficient to $1$ by changing the amplitude. Since $\Delta_\infty$ is cubic and $\Delta$ is linear, setting $v=\mu^{-\frac12}w$ gives
$$
 \Delta_\infty v+\Delta v
 =\mu^{-\frac32}(\Delta_\infty w+\mu\Delta w)=0,\qquad
 \|v\|_{L^\infty(B_6)}\le\mu^{-\frac12}<1.
$$
Applying the same gradient estimate with unit radius and amplitude gives $|Dv|\le L_0$ on $B_4$. We now use the linear dependence on the amplitude in \eqref{eq:strong-diffusion} at parameter $1$ to obtain
$$
 \sup_{B_2}(|Dw|+|D^2w|)
 \le C(n)\sqrt{\mu}\,\|v\|_{L^\infty(B_4)}\le C(n).
$$
In particular, $|D(|Dw|^2)|=2|D^2w\,Dw|\le C(n)$ on $B_2$. This proves the claim since $2\alpha\le1$ and $B_{\frac12}$ has diameter $1$.

\medskip
\noindent{\bf Step 3: Passing to a viscosity solution.}
We use the approximations $w_\eta$ in \eqref{eq:fixed-trace-v16}. By \eqref{eq:family-gradient-v16}, $w_\eta-w_\eta(0)$ belongs to \eqref{eq:regularized-class} for all sufficiently small $\eta$. Fix $y,r,\lambda$ as in \eqref{eq:return-radii}, with $y\in B_{\frac58}$. By \eqref{eq:return-strict} and $\eta\le\delta\lambda$ for small $\eta$, Theorem~\ref{thm:budgeted-power} gives fits $(p_\eta,q_\eta)$ at $(y,r)$. Adding back the constant has no effect on the fits.

By \eqref{eq:sheared-bounds}, a subsequence of these slopes converges to some $(p,q)$. Write the admissible increments as $(p_\eta\ell+\zeta,\ell)$, with $|\ell|\le r$ and $|\zeta|\le r\sqrt\lambda$. All evaluation points stay in $B_{\frac34}$ by \eqref{eq:physical-fit-displacement}, and
$$
 \big|w_\eta(y+p_\eta\ell+\zeta)-w(y+p\ell+\zeta)\big|
 \le \|w_\eta-w\|_{C(\overline B_5)}+r|p_\eta-p|.
$$
Thus \eqref{eq:sheared-fit} passes to the limit on the entire closed cylinder. The subsequence may depend on $y,r$ because the limit function $w$ is fixed. Theorem~\ref{thm:normalized-target-gradient} and the Lipschitz bound for $w$ prove the claim.

\medskip
\noindent{\bf Step 4: Return to $B_1$.}
The claim gives local $C^{1,\alpha}$ regularity and $|Du(x)|\le Ch^{-1}M$. Set $z=h^{-1}(y-x)$ and $s=|z|$. For $s\le\frac14$, the segment from $0$ to $z$ lies in $B_{\frac12}$ and
$$
 \begin{aligned}
 |u(y)-u(x)-Du(x)\cdot(y-x)|
 &=M\left|\int_0^1\big(Dw(tz)-Dw(0)\big)\cdot z\,dt\right|\\
 &\le CMs^{1+\alpha}\int_0^1 t^\alpha\,dt\le CMs^{1+\alpha}.
 \end{aligned}
$$
For $s>\frac 1 4$, one uses $M+CMs\le CM s^{1+\alpha}$ after enlarging $C$. The definition of $h$ now gives \eqref{eq:original-remainder}.

Finally, if $x,y\in B_{\frac12}$, then $h\ge\frac1{14}$ and $|Du|\le CM$ on this ball. For $s\le\frac14$, the claim gives
$$
 |Du(y)-Du(x)|\le \frac{CM}{h}s^\alpha,\qquad
 \big||Du(y)|^2-|Du(x)|^2\big|\le \frac{CM^2}{h^2}s^{2\alpha}.
$$
For $s>\frac14$, one uses $|y-x|>\frac1{56}$ and the gradient bound at both points. This proves \eqref{eq:interior-uniform}.
\end{proof}

\appendix

\section{The three-point estimate} \label{app:regularized-three-point}

We prove Theorem~\ref{thm:regularized-three-point}. Two choices in the argument are worth explaining. First, subtracting $\ell$ leaves the midpoint difference unchanged and bounds its absolute value by $4\epsilon$. Thus, if the quotient in \eqref{eq:regularized-three-point} exceeds $\delta$, the two points must be less than $\frac{4\epsilon}{\delta}$ apart. To obtain a square root bound for this quotient we show that such a violation is impossible when $\epsilon\le\frac{c\delta^2}{100}$, with $c=c(n,L,\bar\eta)>0$. The distance between the points would then be less than $\frac{c\delta}{25}$. Thus we only need the penalty to be increasing up to distance $c\delta$. On this interval we can take its second derivative to be $-(2c\delta)^{-1}$.

Second, we would like to move each point in the direction of its own gradient, so that we can use the equation there. If the third point were constrained to be the midpoint, we would need
$$
 Du\left(\frac{x+y}{2}\right)=\frac{Du(x)+Du(y)}2.
$$
However, the equation gives us no such identity in general. Instead, we use the free third point and the displacement penalty from \cite[Proposition~2.5, pp.~7--9]{openai2026}. That proposition gives qualitative decay of the midpoint quotient as the error of affine approximation tends to zero, for viscosity solutions of the unregularized equation with a common Lipschitz bound. Here we use the $C^2$ assumption to take second derivatives directly. Simultaneous translations of the three points account for $\eta\Delta u$.

\begin{proof}[Proof of Theorem~\ref{thm:regularized-three-point}]
Fix $0<\delta\le1$. Let $0<c\le(2048L^2)^{-1}$. We will choose $c$ in terms of $n,L,\bar\eta$ in Step~6. We claim that
\begin{equation}\label{eq:three-threshold}
 \epsilon\le \frac{c\delta^2}{100}\quad\Longrightarrow\quad
 \sup_{\substack{x,y\in B_{\frac 1 4}\\x\ne y}}
 \frac{\left|u(x)+u(y)-2u\left(\frac{x+y}{2}\right)\right|}{|x-y|}
 \le \delta.
\end{equation}
Suppose $\epsilon\le \frac{c\delta^2}{100}$ and the bound fails. Replacing $u,\ell$ by $-u,-\ell$ if necessary, we can find $x,y\in B_{\frac 1 4}$ such that
$$
 u(x)+u(y)-2u\left(\frac{x+y}{2}\right)>\delta|x-y|.
$$

\medskip
\noindent{\bf Step 1: The three-point penalty.}
For a freely moving third point $z$ write
$$
 b=\frac{x+y}2,\qquad r=|x-y|,\qquad h=z-b.
$$
When $z=b$ the three-point difference of any affine function vanishes. For general $z$ it is
$$
 \ell(x)+\ell(y)-2\ell(z)=2\ell(b)-2\ell(z)=-2D\ell\cdot h.
$$
Thus adding $2D\ell\cdot h$ to the three-point difference of $u$ makes it the corresponding difference of $u-\ell$, of absolute value at most $4\epsilon$. This correction is affine in all three points and will disappear from the second derivative test. For $|b|<\frac 1 2$, $0<r\le c\delta$ and $|z|\le\frac 3 4$, consider
\begin{equation}\label{eq:three-penalty}
 \begin{aligned}
 J(x,y,z)&=u(x)+u(y)-2u(z)+2D\ell\cdot h-g(b)f(r)-\frac{|h|^2}{r^2},\\
 f(r)&=r-\frac{r^2}{4c\delta},\qquad
 g(b)=\frac{\delta}{4(1-4|b|^2)^2}.
 \end{aligned}
\end{equation}
We explain the choices of $f$, $g$ and the displacement penalty in \eqref{eq:three-penalty}. For $0<r\le c\delta$,
\begin{equation}\label{eq:three-concavity}
 \frac34 r\le f(r)\le r,\qquad
 \frac12\le f'(r)=1-\frac r{2c\delta}\le1,\qquad
 f''(r)=-\frac1{2c\delta}.
\end{equation}
The concavity of $f$ gives the negative term in the second derivative test. The factor $g$ localizes the midpoint while keeping $gf$ small for the original pair. Indeed, for that pair $|b|<\frac 1 4$, and
$$
 \delta r<4\epsilon,\qquad r< \frac{c\delta}{25},\qquad
 g(b)\le\frac{\delta}{4\left(1-\frac 1 4\right)^2}=\frac{4\delta}{9}.
$$
Consequently $J(x,y,b)>\delta r-\frac{4\delta r}{9}>0$. Finally the term $r^{-2}|h|^2$ will keep the moving point $z$ within distance $8Lr^2$ of $b$ at the maximum.

\medskip
\noindent{\bf Step 2: An interior maximum.}
We check that $J$ attains a positive maximum with all three points free to move. Since $c\le\frac 1 2$, $|x|,|y|\le|b|+\frac r2<\frac 3 4$. For any unit vector $e$,
$$
 |D\ell\cdot e|=\left|\ell\left(\frac e2\right)-\ell\left(-\frac e2\right)\right|
 \le \left|u\left(\frac e2\right)-u\left(-\frac e2\right)\right|+2\epsilon\le L+2.
$$
Taking the supremum over $e$ gives $|D\ell|\le L+2$, so $|D(u-\ell)|\le 2L+2\le4L$ on $B_1$. We have
$$
 \begin{aligned}
 u(x)+u(y)-2u(z)+2D\ell\cdot h
 &=u(x)+u(y)-2u(b)\\
 &\quad+2\big((u-\ell)(b)-(u-\ell)(z)\big)\\
 &\le L(|x-b|+|y-b|)+8L|h|.
 \end{aligned}
$$
Using $|x-b|=|y-b|=\frac r2$ and completing the square yields
$$
 J\le Lr+16L^2r^2-\left(\frac{|h|}{r}-4Lr\right)^2-g(b)f(r).
$$
As $r\to0^+$ the sum $Lr+16L^2r^2$ tends to zero and the two remaining terms are nonpositive. Hence $r$ is bounded away from zero on the tail of any maximizing sequence. By \eqref{eq:three-concavity}, $f(r)\ge\frac 34 r$ is then bounded away from zero as well. Since $g(b)\to\infty$ as $|b|\to\left(\frac 1 2\right)^-$, the midpoint cannot approach the boundary of $B_{\frac 1 2}$. We can now take a convergent subsequence and obtain a maximum by continuity. At $r=c\delta$ we would have
$$
 J\le 4\epsilon-\frac\delta4 f(c\delta)
 \le c\delta^2\left(\frac4{100}-\frac3{16}\right)<0.
$$
Thus $0<r<c\delta$. Keep $x,y$ fixed and compare the maximizing value of $J$ with $J(x,y,b)$. The term $g(b)f(r)$ cancels in the difference, giving
$$
 \frac{|h|^2}{r^2}\le 2\big((u-\ell)(b)-(u-\ell)(z)\big)\le8L|h|.
$$
Dividing by $|h|$ when $h\ne0$, and including the case $h=0$, we obtain
\begin{equation}\label{eq:three-displacement}
 |h|\le8Lr^2.
\end{equation}
Consequently $|z|\le|b|+|h|\le\frac 12+8Lc^2<\frac 34$. This proves interiority.

\medskip
\noindent{\bf Step 3: First variations and the relative velocities.}
When we move each point with its own gradient as velocity, both the distance $r$ and the displacement $h$ can change. We first compute their velocities using the vanishing of the first derivatives of $J$. At the maximum replace $(x,y,z)$ by $(x+t v,y-t v,z)$ for an arbitrary $v\in\mathbb R^n$. This leaves $b,h$ fixed, and the derivative of $t\mapsto|x-y+2tv|$ at zero is $\frac{2}{r}(x-y)\cdot v$. Differentiating $J$ gives
$$
 0=(Du(x)-Du(y))\cdot v-
 \left(gf'-\frac{2|h|^2}{r^3}\right)\frac{2(x-y)\cdot v}{r}.
$$
Here and below $f$ and $g$ are evaluated at $r$ and $b$. Next translate all three points by $tv$. Only $b$ changes among $b,r,h$, with derivative $v$. Thus
$$
 0=\big(Du(x)+Du(y)-2Du(z)-fDg\big)\cdot v.
$$
Since $v$ was arbitrary, we obtain
\begin{equation}\label{eq:three-stationary}
 \begin{aligned}
 Du(x)-Du(y)&=2\left(gf'-\frac{2|h|^2}{r^3}\right)\frac{x-y}{r},\\
 \frac{Du(x)+Du(y)}2-Du(z)&=\frac12 fDg.
 \end{aligned}
\end{equation}
The correction $2D\ell\cdot h$ disappeared in both calculations because $h$ was fixed. By \eqref{eq:three-displacement} and our choice of $c$,
$$
 \frac{2|h|^2}{r^3}\le128 L^2r\le128L^2c\delta\le\frac{\delta}{16}\le\frac g4.
$$
Since $\frac 1 2\le f'\le1$ by \eqref{eq:three-concavity}, we have $gf'-2r^{-3}|h|^2\ge\frac g4>0$. Thus the first identity in \eqref{eq:three-stationary} shows that $Du(x)-Du(y)$ points from $y$ towards $x$.

Now move the points along the straight lines
$$
 x+tDu(x),\qquad y+tDu(y),\qquad z+tDu(z).
$$
Their velocities are fixed at the gradients at time zero. A dot denotes differentiation at $t=0$ along this motion. Taking the scalar product of the first identity in \eqref{eq:three-stationary} with $r^{-1}(x-y)$ gives
\begin{equation}\label{eq:three-distance-variation}
 \dot r=\frac{x-y}{r}\cdot(Du(x)-Du(y))
 =2\left(gf'-\frac{2|h|^2}{r^3}\right),\qquad
 \frac g2\le\dot r\le 2g.
\end{equation}
In fact $Du(x)-Du(y)=r^{-1}\dot r(x-y)$ by \eqref{eq:three-stationary} and \eqref{eq:three-distance-variation}. Hence along the motion the new distance is exactly
$$
 \big|x-y+t(Du(x)-Du(y))\big|
 =\left|1+\frac{t\dot r}{r}\right|r=r+t\dot r
 \quad\text{for sufficiently small } |t|.
$$
In particular $\ddot r=0$. The midpoint and the displacement are affine in $t$. Using the second identity in \eqref{eq:three-stationary}, we get
\begin{equation}\label{eq:three-midpoint-variation}
 \begin{aligned}
 \dot b&=\frac{Du(x)+Du(y)}2,& |\dot b|&\le L,\\
 \dot h&=Du(z)-\dot b=-\frac12 fDg,& |\dot h|&\le \frac{r|Dg|}{2},\\
 \ddot b&=0,&\ddot h&=0.
 \end{aligned}
\end{equation}

\medskip
\noindent{\bf Step 4: Second variations and the equation.}
We can now use the equation at $x,y,z$. For the line through $x$ we have
$$
 \begin{aligned}
 \frac{d}{dt}u(x+tDu(x))&=Du(x+tDu(x))\cdot Du(x),\\
 \left.\frac{d^2}{dt^2}u(x+tDu(x))\right|_{t=0}
 &=D^2u(x)[Du(x),Du(x)]=\Delta_\infty u(x).
 \end{aligned}
$$
The factor $Du(x)$ in the formula for the first derivative is the fixed velocity, so its derivative in $t$ is zero. The same calculation applies at $y,z$. The affine correction has zero second derivative. Since $J$ has a maximum, we deduce
\begin{equation}\label{eq:three-infinity-variation}
 \Delta_\infty u(x)+\Delta_\infty u(y)-2\Delta_\infty u(z)
 \le \left(gf+\frac{|h|^2}{r^2}\right)^{\!\cdot\cdot}.
\end{equation}
To obtain the Laplacians, take the simultaneous translation $(x+te_j,y+te_j,z+te_j)$ for each vector $e_j$ of an orthonormal basis of $\mathbb R^n$. This leaves $r,h$ unchanged and translates $b$ by $te_j$. The second derivative inequality is now
\begin{equation}\label{eq:three-translation}
 D^2u(x)[e_j,e_j]+D^2u(y)[e_j,e_j]-2D^2u(z)[e_j,e_j]
 \le fD^2g(b)[e_j,e_j].
\end{equation}
Sum \eqref{eq:three-translation} over $j$, multiply by $\eta\ge0$ and add the result to \eqref{eq:three-infinity-variation}. On the left we obtain the sum, with coefficients $1,1,-2$, of the values of $\Delta_\infty u+\eta\Delta u$ at $x,y,z$. Each vanishes. Thus
\begin{equation}\label{eq:three-second}
 0\le \left(gf+\frac{|h|^2}{r^2}\right)^{\!\cdot\cdot}+\eta f\Delta g.
\end{equation}
This explains why the second set of variations translates the points together. The term singular at $r=0$ incurs no additional cost from the Laplacian.

\medskip
\noindent{\bf Step 5: The concavity term and the error terms.}
For the product $g(b)f(r)$ in \eqref{eq:three-second}, the chain rule gives
$$
 \begin{aligned}
 \dot g&=Dg\cdot\dot b,&
 \ddot g&=D^2g[\dot b,\dot b]+Dg\cdot\ddot b=D^2g[\dot b,\dot b],\\
 \dot f&=f'\dot r,&
 \ddot f&=f''\dot r^2+f'\ddot r=-\frac{\dot r^2}{2c\delta}.
 \end{aligned}
$$
Consequently
\begin{equation}\label{eq:three-product}
 \begin{aligned}
 (gf)^{\cdot\cdot}
 &=f\ddot g+2\dot f\dot g+g\ddot f\\
 &= fD^2g[\dot b,\dot b]+2\dot r f'Dg\cdot\dot b
      -\frac{g\dot r^2}{2c\delta}\\
 &\le L^2r\|D^2g\|_{\rm op}+4Lg|Dg|-\frac{g^3}{8c\delta}.
 \end{aligned}
\end{equation}
Here we used the bounds in \eqref{eq:three-distance-variation}. The lower bound $\dot r\ge\frac g2$ gives the negative term, whereas $\dot r\le2g$ bounds the mixed term. For the product $|h|^2r^{-2}$ in \eqref{eq:three-second} we have
$$
 \begin{aligned}
 (|h|^2)^{\cdot}&=2h\cdot\dot h,&
 (|h|^2)^{\cdot\cdot}&=2|\dot h|^2,\\
 (r^{-2})^{\cdot}&=-2r^{-3}\dot r,&
 (r^{-2})^{\cdot\cdot}&=6r^{-4}\dot r^2,
 \end{aligned}
$$
since $\ddot h=0$ and $\ddot r=0$. Applying the product rule and then \eqref{eq:three-displacement}, \eqref{eq:three-distance-variation} and \eqref{eq:three-midpoint-variation}, we get
\begin{equation}\label{eq:three-singular}
 \begin{aligned}
 \left(\frac{|h|^2}{r^2}\right)^{\!\cdot\cdot}
 &=\frac{2|\dot h|^2}{r^2}
    -\frac{8\dot r\,h\cdot\dot h}{r^3}
    +\frac{6\dot r^2|h|^2}{r^4}\\
 &\le \frac12|Dg|^2
   +\frac{8(2g)(8Lr^2)\left(\frac{r|Dg|}2\right)}{r^3}
   +\frac{6(2g)^2(8Lr^2)^2}{r^4}\\
 &=\frac12|Dg|^2+64Lg|Dg|+1536 L^2g^2.
 \end{aligned}
\end{equation}
All the negative powers of $r$ have canceled. This calculation also explains the exponent in the penalty. Suppose we try $|h|^2r^{-a}$ with $a>0$. At an interior maximum, comparison with $z=b$ as in Step~2 gives $|h|\le8Lr^a$, while the simultaneous translation in Step~3 still gives $|\dot h|\le\frac12 r|Dg|$. Hence
$$
 \frac{|\dot h|^2}{r^a}\le\frac14 r^{2-a}|Dg|^2,\qquad
 \frac{|h|^2}{r^{a+2}}\le64L^2r^{a-2}.
$$
These are the factors arising when both derivatives fall on $|h|^2$ or both fall on $r^{-a}$. To avoid a negative power of $r$ in either bound, we take $a=2$.

Finally 
$$\eta f\Delta g\le n\bar\eta r\|D^2g\|_{\rm op},$$ since the absolute value of a trace is at most $n$ times the operator norm $\|\cdot\|_{\rm op}$. Inserting the trace bound together with \eqref{eq:three-product} and \eqref{eq:three-singular} in \eqref{eq:three-second} gives
\begin{equation}\label{eq:three-absorption}
 \begin{aligned}
 0&\le -\frac{g^3}{8c\delta}
 +\frac12|Dg|^2+68Lg|Dg|+1536L^2g^2 +(L^2+n\bar\eta)r\|D^2g\|_{\rm op}.
 \end{aligned}
\end{equation}

\medskip
\noindent{\bf Step 6: Choice of $c$ and conclusion.}
We can now explain the power in the definition of $g$. The derivatives of $g$ can become large near the boundary, so we must compare $|Dg|^2$ with the magnitude of the negative term, which is $\frac{g^3}{8c\delta}$ in \eqref{eq:three-absorption}. If we tried $g=\frac{\delta}{4}(1-4|b|^2)^{-a}$ with $a>0$, then
$$
 Dg=\frac{8a b}{1-4|b|^2}\,g,\qquad
 \frac{\delta|Dg|^2}{g^3}
 =256a^2|b|^2(1-4|b|^2)^{a-2}.
$$
A uniform bound as $|b|\to\left(\frac 1 2\right)^-$ requires $a\ge2$. We chose the smallest such power. We check that it also works for the remaining terms.

Differentiating $(1-4|b|^2)^{-2}$ brings down the factor $(-2)(-8b)$. Differentiating once more, we obtain
$$
 Dg=\frac{4\delta b}{(1-4|b|^2)^3},\qquad
 D^2g=\frac{4\delta I}{(1-4|b|^2)^3}
       +\frac{96\delta b\otimes b}{(1-4|b|^2)^4}.
$$
Since $|b|<\frac 1 2$ and $0<1-4|b|^2\le1$,
$$
 \begin{aligned}
 |Dg|&\le\frac{2\delta}{(1-4|b|^2)^3}
      =\frac{16g^{\frac 3 2}}{\sqrt\delta},\\
 \|D^2g\|_{\rm op}
 &\le\frac{\left(4+\frac{96}4\right)\delta}{(1-4|b|^2)^4}
      =\frac{448g^2}{\delta}.
 \end{aligned}
$$
Using $\delta\le4g$ and $r\le\delta$ we now have
$$
 \begin{aligned}
 |Dg|^2&\le \frac{256 g^3}{\delta},
 &g|Dg|&\le \frac{16g^3}{\delta}\sqrt{\frac{\delta}{g}}\le\frac{32g^3}{\delta},\\
 g^2&\le\frac{4g^3}{\delta},
 &r\|D^2g\|_{\rm op}&\le448g^2\le\frac{1792g^3}{\delta}.
 \end{aligned}
$$
Substitution of these four bounds into \eqref{eq:three-absorption} yields
$$
 0\le \left(-\frac1{8c}+C_*\right)\frac{g^3}{\delta},\qquad
 C_* =128+2176L+7936L^2+1792n\bar\eta.
$$
Taking $c=(16C_*)^{-1}$ ensures $c\le(2048L^2)^{-1}$ and makes the right hand side strictly negative since $g>0$. This proves \eqref{eq:three-threshold}.

If $0<\epsilon\le \frac{c}{100}$, choose $\delta=10\sqrt{\frac{\epsilon}{c}}\le1$. Then $\epsilon=\frac{c\delta^2}{100}$, so \eqref{eq:three-threshold} bounds the quotient by $10c^{-\frac12}\sqrt{\epsilon}$. If $\epsilon>\frac{c}{100}$, the Lipschitz bound gives a quotient at most $L\le10Lc^{-\frac12}\sqrt{\epsilon}$. When $\epsilon=0$ the function is affine and the quotient vanishes. Thus $C(n,L,\bar\eta)=10Lc^{-\frac12}$ suffices in \eqref{eq:regularized-three-point}.
\end{proof}

\section{The hodograph in higher dimensions}\label{app:hodograph}

In two dimensions, the tangent space to a circle in the gradient plane is one-dimensional. In higher dimensions, the tangent space to $\mathbb S^{n-1}$ has dimension $n-1$. We show that, wherever the Hessian of $u$ is invertible and the gradient is nonzero, the equation singles out a line in this tangent space. This line is spanned by the curvature vector $\xi$ of the gradient trajectory in Section~\ref{sec:c2-characteristics}.
 
\medskip
\noindent{\bf Step 1: The restriction of the dual Hessian.}
Let $u$ be a $C^2$ infinity-harmonic function in an open subset of $\mathbb R^n$, $n\ge2$. For now we restrict ourselves to a connected neighborhood where $Du\ne0$ and $D^2u$ is invertible. Shrinking the neighborhood if necessary, we may use the local inverse $X$ of $Du$. As in the planar calculation of Aronsson \cite[Lemma~2, pp.~401--402]{A1968}, set $\Psi(p)=p\cdot X(p)-u(X(p))$. By the same differentiation as in \eqref{eq:hodograph-dual},
$$
 Du(X(p))=p,\qquad D_p\Psi(p)=X(p),\qquad
 D_p^2\Psi(p)=(D^2u(X(p)))^{-1}.
$$
The independent variable $p$ belongs to the gradient image. We write
$$
 p=e^{-\varrho}\omega,\qquad \psi(\varrho,\omega)=\Psi(e^{-\varrho}\omega),
 \qquad\text{where }\omega\in\mathbb S^{n-1}.
$$
Then $\omega=\nu(X(p))$ and $\varrho=-\log|Du(X(p))|$. In the following calculation we evaluate quantities in physical space at $X(p)$.

To see the role of the Euclidean Hamiltonian, recall the direction $DH(Du)$ in \eqref{eq:energy-transport}. The pointwise calculation below only requires $H\in C^1$. In the new variables,
$$
 D^2u[DH(Du),DH(Du)]
 =\big\langle(D_p^2\Psi)^{-1}DH(p),DH(p)\big\rangle.
$$
For $H(p)=\frac 12|p|^2$ this direction is radial, since $DH(p)=p=e^{-\varrho}\omega$. Dividing $\Delta_\infty u=0$ by $e^{-2\varrho}$ thus gives
$$
 \big\langle(D_p^2\Psi)^{-1}\omega,\omega\big\rangle=0.
$$
Use an orthonormal basis with first vector $\omega$. The scalar product $\langle(D_p^2\Psi)^{-1}\omega,\omega\rangle$ is the first diagonal entry of the inverse matrix. In the cofactor formula for this entry we delete the first row and column of $D_p^2\Psi$. The remaining entries are precisely those of its restriction as a bilinear form to the tangent space $\omega^\perp$. Thus
\begin{equation}\label{eq:hodograph-cofactor}
 0=\frac{\det\big(D_p^2\Psi\big|_{\omega^\perp}\big)}
          {\det D_p^2\Psi},\qquad
 \det\big(D_p^2\Psi\big|_{\omega^\perp}\big)=0.
\end{equation}
Thus, the restriction has a nontrivial kernel even though the full Hessian is invertible.

\medskip
\noindent{\bf Step 2: The spherical Hessian.}
We next express this restricted form in terms of angular derivatives. Denote by $g_{\mathbb S}$ the metric on the unit sphere, given on each tangent space by the Euclidean scalar product. We keep $\varrho$ fixed. For a unit tangent vector $v$ at $\omega$, the great circle
$$
 \omega(t)=\omega\cos t+v\sin t
$$
has velocity $v$ and acceleration $-\omega$ at $t=0$. Its acceleration is normal to the sphere. Hence the covariant acceleration, the projection of the acceleration onto the tangent space, vanishes. It follows that the second derivative of $\psi(\varrho,\omega(t))$ at zero is the spherical Hessian $\nabla_{\mathbb S}^2\psi[v,v]$.

On the other hand, differentiation of the composition with $\Psi$ gives
$$
 \frac{d}{dt}\Psi(e^{-\varrho}\omega(t))
 =D_p\Psi(e^{-\varrho}\omega(t))\cdot e^{-\varrho}\omega'(t).
$$
Differentiating both factors at $t=0$ gives
$$
 \begin{aligned}
 \nabla_{\mathbb S}^2\psi[v,v]
 &=D_p^2\Psi(p)[e^{-\varrho}v,e^{-\varrho}v]
    +D_p\Psi(p)\cdot(-e^{-\varrho}\omega)\\
 &=e^{-2\varrho}D_p^2\Psi(p)[v,v]-X(p)\cdot p.
 \end{aligned}
$$
The acceleration term is $-X(p)\cdot p=D_p\Psi\cdot\partial_\varrho p=\psi_\varrho$. For an arbitrary tangent vector $v\ne0$ we apply the formula for $\nabla_{\mathbb S}^2\psi$ to $|v|^{-1}v$ and multiply by $|v|^2$. Thus
\begin{equation}\label{eq:hodograph-quadratic}
 \nabla_{\mathbb S}^2\psi[v,v]-|v|^2\psi_\varrho
 = e^{-2\varrho}D_p^2\Psi[v,v].
\end{equation}
This includes $v=0$ since both sides then vanish. Applying \eqref{eq:hodograph-quadratic} to $v+w$ and subtracting the two identities for $v$ and $w$ gives twice the corresponding mixed term. We have proved the identity of bilinear forms
\begin{equation}\label{eq:hodograph-tangent-block}
 \nabla_{\mathbb S}^2\psi-\psi_\varrho g_{\mathbb S}
   =e^{-2\varrho}D_p^2\Psi\big|_{\omega^\perp}.
\end{equation}
In an orthonormal tangent frame the determinant on the right of \eqref{eq:hodograph-tangent-block} is $e^{-2(n-1)\varrho}$ times the vanishing cofactor in \eqref{eq:hodograph-cofactor}. Consequently
\begin{equation}\label{eq:hodograph-sphere}
 \det(\nabla_{\mathbb S}^2\psi-\psi_\varrho g_{\mathbb S})=0.
\end{equation}
In dimension two, the determinant in \eqref{eq:hodograph-sphere} consists of the single entry $\psi_{\theta\theta}-\psi_\varrho$, giving \eqref{eq:hodograph-heat}.  

\medskip
\noindent{\bf Step 3: The direction of the kernel.}
By \eqref{eq:energy-curvature-fields} and \eqref{eq:energy-curvature},
$$
 D^2u\,\omega=|Du|\xi,\qquad \xi\perp\omega.
$$
In particular $\xi\ne0$ since $D^2u$ is invertible. To see why this direction occurs, follow the unit speed trajectory through $X(p)$. Its image under $Du$ stays on the sphere of radius $|p|$ and has velocity $D^2u\,\omega=|Du|\xi$ at $p$. The inverse map sends this velocity back to the radial direction,
$$
 D_p^2\Psi\,(|Du|\xi)=D_pX\,(|Du|\xi)=\omega.
$$
Thus, $D_p^2\Psi[\xi,w]=0$ for every $w\perp\omega$. Conversely, if $v\perp\omega$ and $D_p^2\Psi[v,w]=0$ for every $w\perp\omega$, then $D_p^2\Psi\,v$ is parallel to $\omega$. Since $D_p^2\Psi$ is invertible, $v$ is a multiple of $\xi$. By \eqref{eq:hodograph-tangent-block},
$$
 \ker\big(\nabla_{\mathbb S}^2\psi-\psi_\varrho g_{\mathbb S}\big)
 =\operatorname{span}\{\xi\}.
$$
Since the spherical Hessian is symmetric, $\psi_\varrho$ is a simple eigenvalue.

The geometric interpretation still makes sense at a point $x$ where $Du(x)\ne0$ and $D^2u(x)$ is singular. Along the trajectory $Y_s(x)$, the speed is constant and \eqref{eq:energy-curvature} gives
$$
 \left.\frac{d}{ds}\nu(Y_s(x))\right|_{s=0}=\xi(x).
$$
Where $\kappa(x)>0$, this angular velocity determines a line without any inverse map. Where $\kappa(x)=0$, the angular velocity vanishes and determines no line.

\end{document}